\allowbreak\title{\bf Existence of solutions in $L^p$ spaces for one-dimensional semilinear hyperbolic systems with boundary conditions given by inclusions}

\author{Yacine Chitour$^{1}$, Swann Marx$^{2}$, Guilherme Mazanti$^{3}$}

\documentclass[12pt]{article}
\usepackage{amsfonts,latexsym,amsmath,amssymb,amsthm}
\usepackage[mathscr]{eucal}
\usepackage{graphicx,color}
\usepackage{comment}
\usepackage[hidelinks]{hyperref}
\usepackage{epstopdf}
\usepackage[margin = 2cm]{geometry}
\usepackage[inline]{enumitem}
\usepackage{mathtools}
\usepackage{cite}
\usepackage{xcolor}
\usepackage{cleveref}
\usepackage{tikz}
\usepackage{array}
\usepackage{calc}
\usepackage[normalem]{ulem}
\usepackage{stmaryrd}
\usepackage{bbm}

\usepackage{setspace}
\usetikzlibrary{arrows, arrows.meta, intersections}

\newcommand{\ind}{\mathbbmss 1}

\newtheorem{theorem}{Theorem}
\newtheorem{lemma}[theorem]{Lemma}
\newtheorem{proposition}[theorem]{Proposition}
\newtheorem{corollary}[theorem]{Corollary}
\theoremstyle{definition}
\newtheorem{definition}[theorem]{Definition}
\newtheorem{assumption}[theorem]{Assumption}

\newtheorem{remarkx}[theorem]{Remark}

\newtheorem{examplex}[theorem]{Example}
\newenvironment{remark}
  {\pushQED{\qed}\remarkx}
  {\popQED\endremarkx}
\newenvironment{example}
  {\pushQED{\qed}\examplex}
  {\popQED\endexamplex}

\DeclarePairedDelimiter{\norm}{\lVert}{\rVert}
\DeclarePairedDelimiter{\abs}{\lvert}{\rvert}

\DeclarePairedDelimiter{\sm}{\lceil}{\rfloor}

\DeclareMathOperator{\loc}{loc}

\DeclareMathOperator{\sign}{sign}

\DeclareMathOperator{\id}{id}
\DeclareMathOperator{\Id}{Id}

\newcommand{\suchthat}{\ifnum\currentgrouptype=16 \mathrel{}\middle|\mathrel{}\else\mid\fi}
\newcommand{\diff}{\,\mathrm{d}}

\makeatletter
\newcommand{\customlabel}[2]{%
   \protected@write \@auxout {}{\string \newlabel {#1}{{#2}{\thepage}{#2}{#1}{}} }%
   \hypertarget{#1}{#2}
}
\makeatother

\begin{document}

\setlist[enumerate]{label={(\alph*)}}
\setlist[enumerate, 2]{label={(\alph{enumi}-\roman*)}}
\newlist{listhypo}{enumerate}{1}
\setlist[listhypo]{label={\textup{(H\arabic*)}}, ref={\textup{(H\arabic*)}}}

\makeatletter
{\def\@thefnmark{}\def\hyper@@anchor{}\@footnotetext{This work was partially supported by the French government under the France 2030 program, reference ANR-11-IDEX-0003 within the OI H-Code.}}
\makeatother

\footnotetext[1]{Universit\'e Paris-Saclay, CNRS, CentraleSup\'elec, Laboratoire des signaux et syst\`emes, 91190, Gif-sur-Yvette, France (\texttt{yacine.chitour@l2s.centralesupelec.fr}).}
\footnotetext[2]{LS2N, \'Ecole Centrale de Nantes \& CNRS UMR 6004, F-44000 Nantes, France (\texttt{swann.marx@ls2n.fr}).}
\footnotetext[3]{Universit\'e Paris-Saclay, CNRS, CentraleSup\'elec, Inria, Laboratoire des signaux et syst\`emes, 91190, Gif-sur-Yvette, France (\texttt{guilherme.mazanti@inria.fr}) \& Fédération de Mathématiques de CentraleSupélec, 91190, Gif-sur-Yvette, France.}

\maketitle

\begin{abstract}
This work considers a semilinear hyperbolic system in a bounded one-dimensional space domain, with a boundary condition stating that the boundary value at one extremity of the domain is a set-valued function of the boundary value at the other extremity. This general class of equations appear in many applications, with the set-valued boundary condition allowing for considering nonsmooth or even discontinuous phenomena. The main aim of the present work is to prove existence and uniqueness of solutions of such a system in a weak sense. The well-posedness result is proved by considering first an associated open-loop system, whose analysis, of independent interest, relies on the method of characteristics and a fixed-point formulation. We then study the original system in terms of another fixed-point formulation involving sums of set-valued maps. The paper also illustrates through a series of examples how our main results can be applied to many systems of practical relevance.

\medskip


\medskip

\end{abstract}

\tableofcontents

\section{Introduction}

\subsection{Presentation and motivation of the system of interest}

The objective of this paper is to prove existence of solutions (in a mild sense) within an $L^p$  functional framework, $p\in [1, +\infty]$, for the semilinear hyperbolic system
\begin{equation}
\label{eq:HyperbolicClosed}
\Sigma(\Lambda, \mathbf g, F)\colon \quad
\left\{
\begin{aligned}
& \partial_t \mathbf{u}(t, x) + \Lambda(t, x) \partial_x \mathbf{u}(t, x) = \mathbf g(t, x, \mathbf{u}_{|t}), & \quad & (t, x) \in (T_0, +\infty) \times (0, 1), \\
& \mathbf{u}(T_0, x) = \mathbf{u}_0(x), & & x \in (0, 1), \\
& \mathbf u_{|x = 0} \in F(\mathbf u_{|x = 1}), & &
\end{aligned}
\right.
\end{equation}
where $T_0 \in \mathbb R$ is the initial time, $\mathbf u_0\colon (0, 1) \to \mathbb R^N$ is the initial condition, $\Lambda(t, x)$ is a diagonal matrix whose diagonal entries $\lambda_1(t, x), \dotsc,\allowbreak \lambda_N(t, x)$, corresponding to the transport velocities, are assumed to be positive, and the nonlinear source term $\mathbf g$ is a function of $t \in (T_0, +\infty)$, $x \in (0, 1)$, and the \emph{function} $\mathbf u_{|t}$ of the variable $x$, which in particular allows for a dependence of $\mathbf g$ on $\mathbf u$ as nonlocal in the space variable $x$. As for the map $F$ in the boundary condition, we assume that it is a set-valued map defined on spaces of functions of the time $t$ and taking as values nonempty subsets in these spaces, which allows one to take into account nonlocal effects in time, including memory effects, as well as discontinuities. 

When local in space, the source term $\mathbf g$ may describe viscous damping or distributed couplings between state components. Note that, when the transport velocities \(\lambda_1(t, x), \dotsc,\allowbreak \lambda_N(t, x)\) keep a constant sign but are not necessarily positive, one can perform a spatial reflection of components of \(\mathbf u\) corresponding to negative velocities, but this has the effect of making an originally local coupling term through \(\mathbf g\) to become nonlocal \cite{Hayat2021Global}.
Allowing for spatially nonlocal source terms also enables one to describe semilinear damped wave equations through their classical formulation in terms of Riemann invariants, followed once again by a spatial reflection of the characteristic velocities associated with negative propagation speeds. When local in time, the set-valued boundary map $F$ may account for nonsmooth or discontinuous mechanical effects \cite{Brogliato2016}, such as dry friction at the boundary of an elastic medium. Nonlocal boundary maps may arise from the interconnection of hyperbolic systems with nonlinear ordinary differential equations, as in~\cite{TerrandJeanne2020Regulation, Barreau2021Practical}, by eliminating the finite-dimensional state.

The practical motivation for the analysis of hyperbolic systems $\Sigma(\Lambda, \mathbf g, F)$ of the form \eqref{eq:HyperbolicClosed} is that it encompasses many systems found in applicative domains involving propagation phenomena that can be reduced to a single space dimension. Particular instances appear in the study of the movement of overhead cranes \cite{Conrad1998Strong, dandreanovel1994mcss, dAndreaNovel2000Exponential, Bohm2013Modeling} and more general systems involving an interconnection between a string and a point mass \cite{Hansen1995Exact, Cabannes1984Mouvement, Morgul1994Stabilization}, including drilling systems \cite{TerrandJeanne2020Regulation, Barreau2021Practical, Basturk2017Observer}. Some works also use systems encompassed in $\Sigma(\Lambda, \mathbf g, F)$ to model seismic activity \cite{GutierrezOribio2022Advances, GutierrezOribio2022Tracking}. Nonsmooth terms may appear in such equations both when modelling physical phenomena, such as Coulomb friction \cite{TerrandJeanne2020Regulation, Barreau2021Practical, Basturk2017Observer}, or from a control perspective \cite{Vanspranghe2020Control, Vanspranghe2022Velocity, Chitour2021One}, for instance when taking into account saturation phenomena of control devices \cite{Dus2020Linfty, Hayat2021Global, Xu2019Saturated} or through the design of sliding-mode controllers in order to achieve finite- or fixed-time convergence \cite{Pisano2011Tracking, GutierrezOribio2022Advances, GutierrezOribio2022Tracking}. While not all of the models from the previously cited references can be written under the form \eqref{eq:HyperbolicClosed}, we show in Section~\ref{sec:expls} that $\Sigma(\Lambda, \mathbf g, F)$ contains the models from \cite{Chitour2021One, Dus2020Linfty, Vanspranghe2020Control, Vanspranghe2022Velocity, GutierrezOribio2022Advances, GutierrezOribio2022Tracking, Hayat2021Global, Barreau2021Practical, Basturk2017Observer, TerrandJeanne2020Regulation} as particular cases and that our main results can be applied to them.

The technical issues raised by the study of hyperbolic systems such as $\Sigma(\Lambda, \mathbf g, F)$ stem from the combination of the nonlinear and nonlocal characters of both the source term $\mathbf g$ and the set-valued boundary map $F$, and even more for the latter since it may model discontinuous phenomena. Our interest also consists in considering $L^p$  functional frameworks for $p\in [1, +\infty]$, with a special emphasis on the case $p = +\infty$, which corresponds to the study of the amplitude of the state $\mathbf u$, rather than an energy functional associated to it as in the case of finite $p$. We remark that, in the linear case (i.e., the source term $\mathbf g$ and the boundary condition $F$ are both linear) corresponding to $p=+\infty$, most of the results of semigroup theory are not available for \(p = +\infty\) since the semigroup associated with solutions of $\Sigma(\Lambda, \mathbf g, F)$ is not strongly continuous.

\subsection{Description of the main results}

The strategy adopted in this paper to prove existence of solutions for $\Sigma(\Lambda, \mathbf g, F)$ is classical and it finds its roots in control theory. It is decomposed into two steps (see \cite{BastinGlobal} and references therein). The first one consists in ``opening the loop'' in the boundary condition, i.e., one replaces the boundary condition at $x=0$ by setting $\mathbf u(t, 0) = \mathbf v(t)$, where the arbitrary function $\mathbf v\colon (T_0, +\infty) \to \mathbb R^N$ is seen as a functional parameter and referred to as the control input function.
The original semilinear hyperbolic system  $\Sigma(\Lambda, \mathbf g, F)$ given in \eqref{eq:HyperbolicClosed} therefore becomes the following control system, referred to as the \emph{open-loop} system associated with $(\Lambda, \mathbf g)$,
\begin{equation}
\label{eq:Hyperbolic}
\Sigma(\Lambda, \mathbf g)\colon \quad 
\left\{
\begin{aligned}
& \partial_t \mathbf{u}(t, x) + \Lambda(t, x) \partial_x \mathbf{u}(t, x) = \mathbf g(t, x, \mathbf{u}_{|t}), & \quad & (t, x) \in (T_0, +\infty) \times (0, 1), \\
& \mathbf{u}(T_0, x) = \mathbf{u}_0(x), & & x \in (0, 1), \\
& \mathbf{u}(t, 0) = \mathbf{v}(t), & & t \in (T_0, +\infty).
\end{aligned}
\right.
\end{equation}
To get solutions of $\Sigma(\Lambda, \mathbf g)$, one  relies on the characteristic method, i.e., one considers the integrated form of \eqref{eq:Hyperbolic} along the characteristic lines of the transport equation, resulting in a formulation of the type $\mathbf{u}=\Upsilon_{T_0}^{T_1}(\mathbf{u})$ for $\Sigma(\Lambda, \mathbf g)$ (see \eqref{eq:main-fixed-point} below). Here, the times $T_0<T_1$ are arbitrary and define the time interval $(T_0,T_1)$ where such a solution is sought. The latter will be called \emph{mild solution} of $\Sigma(\Lambda, \mathbf g)$, since no derivation is involved in its definition. A detailed and nontrivial analysis of $\Upsilon_{T_0}^{T_1}$ is needed in order to apply the Banach fixed point theorem and to obtain precise energy estimates. As a consequence, we prove that, for every $p\in [1, +\infty]$, initial condition $\mathbf{u}_0$ and boundary condition $\mathbf{v}$ in (appropriate) $L^p$-spaces, there exists a unique mild solution $\mathbf{u}$ in an (appropriate) $L^p$-space, see Theorem~\ref{th-p-finite}. One needs to assume a Lipschitz property with respect to the space variable $x$ for the velocities $\lambda_i$'s and a Lipschitz property with respect to the functional variable $\mathbf{u}$ for the source term $\mathbf{g}$. We then derive precise energy estimates for these solutions which will be useful when ``closing the loop''. We also explain how our concept of mild solutions essentially coincides with that of solutions in the sense of distributions and we provide further results for the traces of solutions at $x=1$.

The second step then consists in  ``closing the loop'' (according to the control terminology \cite{SontagBook}), i.e., given an initial condition $\mathbf u_0$, one considers the  map  
$\mathcal T_{\mathbf u_0}$ which associates, with every control input $\mathbf v$, the trace at $x=1$ of the solution $\mathbf u$, i.e., $\mathcal T_{\mathbf u_0}(\mathbf v)=\mathbf u_{|x = 1}$. Then, writing the boundary conditions of $\Sigma(\Lambda, \mathbf g,F)$ into the form $\mathbf u_{|x = 0} \in F(\mathbf u_{|x = 1})$, one looks for the solution $\mathbf u$ of $\Sigma(\Lambda, \mathbf g,F)$ through the determination of 
its trace $\mathbf u_{|x = 0}$ at $x=0$ as a fixed point of the map $F\circ \mathcal T_{\mathbf u_0}$. One usually refers to $F$ as the feedback map since the closed-loop system $\Sigma(\Lambda, \mathbf g,F)$ can be seen as follows: one first considers $\mathbf u$ as the output of $\Sigma(\Lambda, \mathbf g)$ and then the latter is fed 
back at $x=0$ with the control input $\mathbf v=F(\mathbf u_{|x = 1}$. For $\Sigma(\Lambda, \mathbf g,F)$, we prove that, for every $p\in [1, +\infty]$ and initial condition $\mathbf{u}_0$ in (appropriate) $L^p$-spaces, there exists a unique mild solution $\mathbf{u}$ in 
an (appropriate) $L^p$-space. 
Here, one needs to assume for the velocities $\lambda_i$ and  $\mathbf{g}$ the same assumptions as before, with the additional fact that the $\lambda_i$'s are bounded below by a positive constant. As for the feedback map $F$, only causality and non emptiness of its images are required if the source term $\mathbf{g}$ is local, see Theorem~\ref{thm:exist-closed-local}. This is due to the fact that a solution $\mathbf{u}$ of $\Sigma(\Lambda, \mathbf g)$ is independent of the boundary condition on a certain region of the $(x,t)$ plane, as detailed in Section~\ref{ssec:local}. Such a remark has already been made in \cite{BastinGlobal}.

In the case where source term $\mathbf g$ is nonlocal, the situation is more involved and one needs to assume for $F$, in addition of causality and nonempty images, the fact that it is equal to the a $F_1 + F_2$ where $F_1$ is Lipschitz (with respect to the Hausdorff distance) while the images of bounded sets by $F_2$ are relatively compact. We then had to device an appropriate set-valued version of existing fixed-points results for sums of maps, detailed in Appendix~\ref{app:fixed-point}, before obtaining our main existence result in this case, see Theorem~\ref{th:closed-loop}.

Other strategies to get solutions for $\Sigma(\Lambda, \mathbf g,F)$ exist. Let us mention those based on approximation techniques as in 
\cite{Dus2020Linfty, Hayat2021Global, Orlov2009Discontinuous} and also note that, in some of these references, the concept of solution itself involves an approximation. As for 
the techniques from \cite{DiPerna1989Ordinary, Ambrosio2008Transport, Bouchut1998One, Bouchut2006Uniqueness} relying on renormalized solutions, they were developed mostly to deal with the case where the velocities $\Lambda(t, x)$ are not smooth with respect to $x$ and may present discontinuities, while in our setting we restrict our attention to functions $\Lambda$ that are Lipschitz continuous with respect to $x$. In addition, the systems considered in those references do not have neither a nonlocal term $\mathbf g$ as in $\Sigma(\Lambda, \mathbf g,F)$ nor boundary conditions, since they are usually set in the whole space $\mathbb R^d$. Finally, another standard strategy in the analysis of nonlinear partial differential equations, including nonsmooth or set-valued terms, is through the theory of monotone operators \cite{Brezis1973Operateurs, Showalter1997Monotone, Bauschke2017Convex}. Among the previously cited works, monotonicity arguments are used in \cite{Dus2020Linfty, Hayat2021Global, Vanspranghe2020Control, Vanspranghe2023Stabilization} to show existence of solutions. While this strategy is well-adapted to a large number of PDEs, its scope is limited to operators generating contraction semigroups (up to a shift by the identity), which is not the case in all applications, in particular in the context of hyperbolic PDEs in \(L^\infty\) framework. One of the aims of the present paper is to provide an existence result which can also include systems falling out of the scope of the theory of monotone operators.

One of the limitations of our analysis is that nonsmooth or set-valued phenomena in $\Sigma(\Lambda, \mathbf g,F)$ only concern the feedback map \(F\), as we assume \(\mathbf g\) to be Lipschitz continuous with respect to its third variable. While requiring (at least local) Lipschitz continuity of \(\mathbf g\) is crucial for our analysis of the open-loop system $\Sigma(\Lambda, \mathbf g)$, relaxing this assumption would have a practical interest, as illustrated, for instance, by \cite{Pisano2011Tracking}, which considers an in-domain sliding mode control of a hyperbolic system, which could be written under the form \eqref{eq:HyperbolicClosed} but with a nonsmooth \(\mathbf g\) that is not encompassed by the assumptions of this paper. As remarked in \cite{LabbadiRobust}, a proper mathematical justification of the existence of solutions for hyperbolic systems with nonsmooth source term such as the one from \cite{Pisano2011Tracking} is still not available in the literature, and would likely require a substantially different approach with respect to the present paper.

Another limitation is that we assume the velocity matrix \(\Lambda\) to be Lipschitz continuous with respect to its second variable, a hypothesis that is important in our strategy for the analysis of characteristic curves in order to obtain good regularity properties of the characteristic flow. The study of hyperbolic systems with less regular velocities, including in higher space dimensions, is a research domain on its own, and we refer to the seminal work \cite{DiPerna1989Ordinary} as well as to \cite{Ambrosio2008Transport, Bouchut1998One, Bouchut2006Uniqueness} for some more recent developments. Techniques to address these problems are quite different from the ones in this paper, and usually go through the notion of renormalized solutions. Most works in this direction focus on the effects of the nonsmooth velocity and only deal with equations on the whole space $\mathbb R^d$, with a local source term \(\mathbf g\) and a scalar unknown \(\mathbf u\). Considering nonsmooth velocities for vector-valued equations in a bounded domain with nonsmooth boundary conditions and nonlocal source term brings many additional challenges both with respect to the classical theory of \cite{DiPerna1989Ordinary} and subsequent works and to the techniques of the present paper.

The quasilinear counterparts of the 
semilinear hyperbolic systems~\eqref{eq:HyperbolicClosed} and \eqref{eq:Hyperbolic} with state-dependent velocities also make an important class of hyperbolic systems, appearing, for instance, in models of waves on open channels, of water or gas flow in rigid pipes, or of traffic flow \cite{Bastin2016Stability, Karafyllis2019Feedback, Garavello2006Traffic}, to cite only a few examples. Such systems may possess many qualitatively different behavior with respect to \eqref{eq:HyperbolicClosed} and \eqref{eq:Hyperbolic}, including the appearance of shocks, and the construction of physically relevant solutions for them usually go through notions such as entropy solutions for conservation laws. While these considerations fall out of the scope of the present paper, it is worth noting that some works, such as \cite[Appendix~B]{Bastin2016Stability}, consider quasilinear hyperbolic systems through a fixed-point technique based on the analysis of a linear counterpart. A deeper discussion on the result of \cite[Appendix~B]{Bastin2016Stability} and its relation to our present work is provided in Section~\ref{sec:expl-nonlocal-static}.

Finally, it has to be noted that this work only deals with \emph{mild} solutions, i.e., solutions in \(L^p\) for space and time satisfying \eqref{eq:HyperbolicClosed} in an integrated sense along trajectories. Existence of stronger notions of solutions is also of practical importance, as we discuss in Remark~\ref{rem:strong-solutions}, but it would require a different set of techniques and stronger assumptions, falling out of the scope of the present paper.

\subsection{Organization of the paper}

The paper is organized as follows. Section~\ref{sec:notations} introduces all the notations used in the paper as well as the various assumptions that are verified by the data of the problem, namely the velocities $\lambda_i$, the source term $\mathbf{g}$ and the feedback map $F$. 
In Section~\ref{sec:open-loop}, we introduce our concept of mild solution for the open-loop system $\Sigma(\Lambda, \mathbf g)$ and study in details the operator $\Upsilon_{T_0}^{T_1}$ whose fixed points are exactly the sought mild solutions. After proving well-posedness for \eqref{eq:Hyperbolic}, we provide energy estimates and further properties for traces of solutions at $x=1$ and in the local case. We next turn in Section~\ref{sec:closed-loop} to define solutions for the original closed-loop system $\Sigma(\Lambda, \mathbf g,F)$ and separate our analysis depending whether the local term $\mathbf g$ is local or not. On the way, we provide precise energy estimates for solutions as well as conditions ensuring uniqueness. In Section~\ref{sec:expls}, we illustrate our previous results to some particular settings of hyperbolic systems corresponding to a selection of works in the literature that deal with nonlinear hyperbolic systems that can be written under the form \eqref{eq:HyperbolicClosed}. We especially distinguish two sets of examples depending whether the source term $\mathbf g$ is local or not. We finally provide four appendices: in the first one we recall a nonsmooth version of the change of variables in an integral and give flow estimates along characteristics. The second appendix provides sufficient conditions on the source term $\mathbf g$ (whether it is local or not) in order to verify Assumption~\ref{assump:g}. The third appendix describes the fixed point results needed in the paper, in particular our generalization to set-valued maps of Krasnoselskii's fixed point theorem for the sum of two operators. The fourth and last appendix gathers miscellaneous technical results needed across the paper.

\section{Notations and hypotheses}\label{sec:notations}

\subsection{Notations}

Let us introduce the notation used along this paper. We use \(\mathbb R_+\) and \(\mathbb R_+^\ast\) to denote the sets of nonnegative and positive real numbers, respectively. Given two integers \(a, b\), we use \(\llbracket a, b\rrbracket\) to denote the set of integers \([a, b] \cap \mathbb Z\). The Lebesgue measure on \(\mathbb R^n\) is denoted by \(\mathcal L\) and, when referring to functions, the word ``measurable'' is used to refer to ``Lebesgue measurable''. For simplicity, we use the notation \(\sup\) to refer both to the classical supremum of a set or function as well as to the essential supremum of measurable functions defined almost everywhere.

For \(p \in [1, +\infty]\), we use \(\abs{\cdot}_p\) to denote the standard \(\ell^p\) norm in \(\mathbb R^n\), and we omit the index \(p\) when it is clear from the context. We shall always denote by \(p^\prime\) the conjugate index of \(p\), i.e., the unique element of \([1, +\infty]\) such that \(\frac{1}{p} + \frac{1}{p^\prime} = 1\), with the convention \(\frac{1}{p} = 0\) for \(p = +\infty\). We also recall the classical power mean inequality
\begin{equation}
\label{eq:sum-power-p}
\abs{x}_1^p \leq n^{p-1} \abs{x}_p^p, \qquad \text{ for every } p \in [1, +\infty), n \in \mathbb N^\ast, \text{ and } x \in \mathbb R^n,
\end{equation}
which we use many times along the paper and which is a trivial consequence of Jensen's inequality. We shall also often use in this paper the entire function \(\mathcal E\colon \mathbb C \to \mathbb C\) defined by
\begin{equation}
\mathcal E(z) = \frac{e^z - 1}{z}, \qquad \text{ for } z \in \mathbb C \setminus \{0\}.
\end{equation}

Given a metric space, the open and closed balls centered at a point \(x\) and with radius \(r\) are denoted by \(B(x, r)\) and \(\overline B(x, r)\), respectively, and, given a subset \(A\), its indicator function is denoted by $\ind_A$. We shall make use of set-valued functions along this paper and, for that purpose, given two sets \(A\) and \(B\), we write \(f\colon A \rightrightarrows B\) to indicate that \(f\) is a function taking as arguments elements of \(A\) and taking as values (possibly empty) subsets of \(B\).

Given a nonempty open set \(\Omega \subset \mathbb R^n\) and \(p \in [1, +\infty]\), we will make use in this paper of the standard Lebesgue space \(L^p(\Omega, \mathbb R^n)\) and Sobolev space \(W^{1, p}(\Omega, \mathbb R^n)\), which are assumed to be endowed with their standard norms. We use \(L^p_{\loc}(\Omega, \mathbb R^n)\) (respectively, \(W^{1, p}_{\loc}(\Omega, \mathbb R^n)\)) to denote the set of functions whose restriction to any nonempty open bounded set \(\omega \subset \Omega\) belongs to \(L^p(\omega, \mathbb R^n)\) (respectively, \(W^{1, p}(\omega, \mathbb R^n)\)). Since we often work with \(\Omega\) representing a time, space, or space-time domain and with functions taking values in \(\mathbb R^N\), we introduce, for $T_0, T_1 \in \mathbb R$ with $T_0 < T_1$ and $p \in [1, +\infty]$, the notation
\[
\begin{aligned}
\mathsf X^p(T_0, T_1) & = L^p((T_0, T_1) \times (0, 1), \mathbb R^N), & \qquad \mathsf Y^p(T_0, T_1) & = L^p((T_0, T_1), \mathbb R^N), \\
\mathsf X^p(T_0) & = L^p_{\loc}((T_0, +\infty) \times (0, 1), \mathbb R^N), & \mathsf Y^p(T_0) & = L^p_{\loc}((T_0, +\infty), \mathbb R^N), \\
 & & \overline{\mathsf Y}^p & = \mathsf Y^p(0, 1).
\end{aligned}
\]
In the previous notation, we single out $\mathsf Y^p(0, 1)$, denoting it by $\overline{\mathsf Y}^p$, when it is used for functions depending on the space variable $x \in (0, 1)$.

Given an element \(\mathbf u\) in \(\mathsf X^p(T_0)\) or \(\mathsf X^p(T_0, T_1)\), we use $\mathbf u_{|t}$ (respectively, $\mathbf u_{|x}$) to denote the trace of $\mathbf u$ given by $\mathbf u(t, \cdot)$ (respectively, $\mathbf u(\cdot, x)$), which, thanks to Fubini's theorem, is well-defined and belongs to \(\overline{\mathsf Y}^p\) for almost every \(t\) (respectively, to \(\mathsf Y^p(T_0)\) or \(\mathsf Y^p(T_0, T_1)\) for almost every \(x\)). If $t$ (respectively, $x$) takes a value we want to emphasize, for instance $t = t_0$ (respectively, $x=x_0$), then we use $\mathbf u_{|t=t_0}$ (respectively, $\mathbf u_{|x=x_0}$) to denote $\mathbf u(t_0,\cdot)$ (respectively, $\mathbf u(\cdot,x_0)$).

We will need to work in this paper not only with restrictions of functions, but also with restrictions of sets of functions. For that purpose, given a set $A \subset \mathsf Y^p(T_0)$, we use $A_{(T_0, T_1)}$ to denote the set of restrictions $\{\mathbf v_{(T_0, T_1)} \suchthat \mathbf v \in A\}$. We shall also often need to consider concatenations of functions. Given real numbers $T_0, T_1, T_2$ with $T_0 < T_1 < T_2$, $n \in \mathbb N$, and $v_1\colon [T_0, T_1] \to \mathbb R^n$, $v_2\colon [T_1, T_2] \to \mathbb R^n$, we denote by \(v_1 \diamond v_2\) the \emph{concatenation} of $v_1$ and $v_2$, defined by $v_1 \diamond v_2(t) = v_1(t)$ if $t \in [T_0, T_1]$ and $v_1 \diamond v_2(t) = v_2(t)$ if $t \in (T_1, T_2]$.

\subsection{Hypotheses}

We next provide assumptions on $\Lambda$, $\mathbf g$, and \(F\) used in this paper in order to define solutions for \eqref{eq:HyperbolicClosed} and \eqref{eq:Hyperbolic}. We start with the following assumption on \(\Lambda\).

\begin{assumption}
\label{assumption:lambda}
The function $\Lambda$ is diagonal with diagonal entries equal to $\lambda_1,\dotsc,\lambda_N$. For every $i \in \llbracket 1, N\rrbracket$, the function $\lambda_i\colon \mathbb R \times (0, 1) \to \mathbb R_+^\ast$ is defined everywhere, and the following assumptions are satisfied.

\begin{enumerate}
\item\label{assumption:lambda-measurable-t} For every $i \in \llbracket 1, N\rrbracket$ and $x \in (0, 1)$, $t \mapsto \lambda_i(t, x)$ is Lebesgue measurable.

\item\label{assumption:lambda-Lipschitz-x} There exists a function $m \in L^1_{\loc}(\mathbb R, \mathbb R_+)$ such that, for every $i \in \llbracket 1, N\rrbracket$, $t \in \mathbb R$, and $x_1, x_2 \in (0, 1)$, we have
\[
\abs{\lambda_i(t, x_1) - \lambda_i(t, x_2)} \leq m(t) \abs{x_1 - x_2},
\]
and, for $T_0, T_1 \in \mathbb R$ with $T_0 < T_1$, we denote $M(T_0, T_1) = e^{\int_{T_0}^{T_1} m(r) \diff r}$.

\item\label{assumption:lambda-max} There exists a positive real number $\lambda_{\max}$ such that $\lambda_i(t, x) \leq \lambda_{\max}$ for every $(t, x) \in \mathbb R \times (0, 1)$ and $i \in \llbracket 1, N\rrbracket$.
\end{enumerate}
\end{assumption}

Assumption~\ref{assumption:lambda} on \(\Lambda\) turns out to be sufficient to obtain existence of mild solutions of the open-loop system \(\Sigma(\Lambda, \mathbf g)\) from \eqref{eq:Hyperbolic} (see Theorem~\ref{th-p-finite} below). However, in order to obtain further properties of traces of solutions at a given \(x\), which are crucial in our strategy to obtain mild solutions of the closed-loop system \(\Sigma(\Lambda, \mathbf g, F)\) from \eqref{eq:HyperbolicClosed}, we require the following further assumption on \(\Lambda\).

\begin{assumption}
\label{assumption:lambda-including-lambda-min}
Assumption~\ref{assumption:lambda} is satisfied and we also have the following assertion.
\begin{enumerate}[start=4]
\item\label{assumption:lambda-min} There exists a positive real number $\lambda_{\min}$ such that $\lambda_i(t, x) \geq \lambda_{\min}$ for every $(t, x) \in \mathbb R \times (0, 1)$ and $i \in \llbracket 1, N\rrbracket$. 
\end{enumerate}
\end{assumption}

\begin{remark}
The importance of the upper and lower bounds on \(\Lambda\) from Assumptions~\ref{assumption:lambda}\ref{assumption:lambda-max} and \ref{assumption:lambda-including-lambda-min}\ref{assumption:lambda-min} is illustrated by Examples~\ref{example:lambda-max} and \ref{example:lambda-min} in Appendix~\ref{app:counterexamples}, which shows that the other assumptions on \(\Lambda\) are not sufficient to guarantee some of the properties that we use to study mild solutions in this paper.
\end{remark}

We now turn to our standard set of assumptions on \(\mathbf g\).

\begin{assumption}
\label{assump:g}
Let $p \in [1, +\infty]$. The function $\mathbf g\colon \mathbb R \times (0, 1) \times \overline{\mathsf Y}^p \to \mathbb R^N$ satisfies the following assumptions.
\begin{enumerate}

\item\label{assump:g-measurable} For every $\mathbf u \in \mathsf X^p$, the function $(t, x) \mapsto \mathbf g(t, x, \mathbf u_{|t})$ defined on $\mathbb R \times (0, 1)$ and taking values in $\mathbb R^N$ is measurable.

\item\label{assump:g-g0} For every $T_0, T_1 \in \mathbb R$ with $T_0 < T_1$, the function $(t, x) \mapsto \mathbf g(t, x, \mathbf 0)$ belongs to $\mathsf X^p(T_0, T_1)$, and we denote $C_g^{\mathbf 0}(T_0, T_1) = \norm{\mathbf g(\cdot, \cdot, \mathbf 0)}_{\mathsf X^p(T_0, T_1)}$.

\item\label{assump:g-Lip} There exists $c_g \in L^\infty_{\loc}(\mathbb R, \mathbb R_+)$ such that, for almost every $t \in \mathbb R$, we have
\[
\norm{\mathbf g(t, \cdot, \mathbf u) - \mathbf g(t, \cdot, \mathbf v)}_{\overline{\mathsf Y}^p} \leq c_g(t) \norm{\mathbf u - \mathbf v}_{\overline{\mathsf Y}^p}, \qquad \text{ for every } (\mathbf u, \mathbf v) \in \overline{\mathsf Y}^p \times \overline{\mathsf Y}^p,
\]
and, for $T_0, T_1 \in \mathbb R$ with $T_0 < T_1$, we set $C_g(T_0, T_1) = \sup_{t \in (T_0, T_1)} c_g(t)$.
\end{enumerate}
\end{assumption}

\begin{remark}
\label{remk:more-general}
The more general semilinear hyperbolic control system defined by
\[\partial_t u_i(t, x) + \lambda_i(t, x) \partial_x u_i(t, x) = g_i(t, x, \mathbf u_{|t}) \qquad \text{ for } i \in \llbracket 1, N\rrbracket \text{ and }(t, x) \in (T_0, +\infty) \times (0, L_i)\]
(and with the appropriate modifications in the initial and boundary conditions and the functional space for $\mathbf u_{|t}$) can be reduced to \eqref{eq:Hyperbolic} by a standard linear change of variables in space, which will also modify accordingly $\lambda_i$ and $g_i$ for $i \in \llbracket 1, N\rrbracket$.

We restrict our attention in this paper to the case where the diagonal entries of $\Lambda(t, x)$ are positive, since it is standard to reduce to that case the more general setting where, for every $i \in \llbracket 1, N\rrbracket$, $\lambda_i(t, x)$ is assumed to be non vanishing and keep a constant sign (see, e.g., the transformation in \cite[(A.5)]{Hayat2021Global}). Indeed, under the latter assumption, let us denote by $I_+$ (resp., $I_-$) the set of $i \in \llbracket 1, N\rrbracket$ such that $\lambda_i(t, x) > 0$ (resp., $\lambda_i(t, x) < 0$) for every $(t, x) \in \mathbb R \times (0, 1)$. We set $\widetilde u_i(t, x) = u_i(t, x)$ and $\widetilde \lambda_i(t, x) = \lambda_i(t, x)$ for $i \in I_+$ and $\widetilde u_i(t, x) = u_i(t, 1 - x)$ and $\widetilde \lambda_i(t, x) = -\lambda_i(t, x)$ for $i \in I_-$. Then $\widetilde{\mathbf u}$ satisfies \eqref{eq:Hyperbolic} with $\Lambda(t, x)$ replaced by the diagonal matrix with positive diagonal entries $\widetilde\lambda_1(t, x), \dotsc, \widetilde\lambda_N(t, x)$ and $\mathbf g$ replaced by a suitable function $\widetilde{\mathbf g}$. More general transformations are detailed in Proposition~\ref{prop:change-vars} in Appendix~\ref{app:hypo-g}, in which we prove that the standing assumptions on \eqref{eq:Hyperbolic} are preserved under such change of variables.
\end{remark}

\begin{remark}
Contrarily to Assumptions~\ref{assumption:lambda} and \ref{assumption:lambda-including-lambda-min}, Assumption~\ref{assump:g} depends on $p \in [1, +\infty]$ and, in particular, the constants $C_g^0(T_0, T_1)$ and $C_g(T_0, T_1)$ depend on $p$, even though this fact is not explicit in their notation for sake of simplicity.

Notice also that, if $\mathbf g\colon \mathbb R \times (0, 1) \times \overline{\mathsf Y}^p$ satisfies Assumption~\ref{assump:g}\ref{assump:g-Lip} for some $p \in [1, +\infty]$ then, in general, $\mathbf g$ does not admit an extension to $\mathbb R \times (0, 1) \times \overline{\mathsf Y}^q$ satisfying Assumption~\ref{assump:g}\ref{assump:g-Lip} for any $q \in [1, p)$. An illustration of this fact is provided in Example~\ref{expl:assump:g}.
\end{remark}

\begin{remark}
\label{remk:g-in-Yp}
As an immediate consequence of Assumption~\ref{assump:g}\ref{assump:g-g0} and Fubini's theorem, for almost every $t \in \mathbb R$, the function $x \mapsto \mathbf g(t, x, \mathbf 0)$ belongs to $\overline{\mathsf Y}^p$. Moreover, using also Assumption~\ref{assump:g}\ref{assump:g-Lip}, for every $\mathbf u \in \overline{\mathsf Y}^p$, one has that, for almost every $t \in \mathbb R$, the function $x \mapsto \mathbf g(t, x, \mathbf u)$ belongs to $\overline{\mathsf Y}^p$, with
\begin{equation}
\label{eq:estim-gt-u}
\norm{\mathbf g(t, \cdot, \mathbf u)}_{\overline{\mathsf Y}^p} \leq \norm{\mathbf g(t, \cdot, \mathbf 0)}_{\overline{\mathsf Y}^p} + c_g(t) \norm{\mathbf u}_{\overline{\mathsf Y}^p}.
\end{equation}
\end{remark}

One important particular case of \eqref{eq:HyperbolicClosed} is when $\mathbf g$ depends locally on its third variable, in which case we consider the following assumptions on $g$.

\begin{assumption}
\label{assump:g-local}
Let $p \in [1, +\infty]$. The function $\mathbf g\colon \mathbb R \times (0, 1) \times \overline{\mathsf Y}^p \to \mathbb R^N$ is defined, for every $\mathbf u \in \overline{\mathsf Y}^p$, by
\begin{equation}
\label{eq:g-local}
\mathbf g(t, x, \mathbf u) = g(t, x, \mathbf u(x)) \qquad \text{for a.e.\ } (t, x) \in \mathbb R \times (0, 1)
\end{equation}
for some function $g\colon \mathbb R \times (0, 1) \times \mathbb R^N \to \mathbb R^N$ satisfying the following assumptions.
\begin{enumerate}
\item\label{item:tildeg-measurable} For every $v \in \mathbb R^N$, the function $(t, x) \mapsto g(t, x, v)$ defined on $\mathbb R \times (0, 1)$ is measurable.

\item\label{item:tildeg-0} For every $T_0$ and $T_1$ in $\mathbb R$ with $T_0 < T_1$, the function $(t, x) \mapsto g(t, x, 0)$ belongs to $\mathsf X^p(T_0, T_1)$.

\item\label{item:tildeg-Lip} There exists $c_g \in L^\infty_{\loc}(\mathbb R, \mathbb R_+)$ such that, for every $(t, x) \in \mathbb R \times (0, 1)$, $v \mapsto g(t, x, v)$ is Lipschitz continuous with Lipschitz constant upper bounded by $c_g(t)$.
\end{enumerate}
\end{assumption}

\begin{remark}
We provide in Appendix~\ref{app:hypo-g} examples of functions $\mathbf g$ verifying Assumption~\ref{assump:g}. They are of two types, depending on the local or nonlocal character of $\mathbf g$ with respect to its third argument $\mathbf{u}$. If $\mathbf g$ satisfies Assumption~\ref{assump:g-local} for some $p \in [1, +\infty]$, then it also satisfies Assumption~\ref{assump:g}, as proved in Proposition~\ref{prop:g-local} in Appendix~\ref{app:hypo-g}.
\end{remark}

\begin{remark} 
Note that for $\mathbf g$ local, i.e., satisfying Assumption~\ref{assump:g-local}, the Lipschitz constant $c_g$ only depends on the time variable $t$ and hence does not depend on the space variable $x$, which implies that 
$\mathbf g$ is globally Lipschitz with respect to the third variable $v\in\mathbb{R}^n$. It is then obviously possible to weaken that last condition (i.e., $\mathbf g$ only locally Lipschitz with respect to its third variable) and getting only local existence in time.
\end{remark}

We now turn to the elementary assumptions to be required on \(F\). We shall also need further assumptions on \(F\) in the case where \(\mathbf g\) is nonlocal but, since those additional assumptions are too technical, we defer them to the part of the paper where the corresponding analysis is carried out (see Assumption~\ref{assump:F1-F2}).

\begin{definition}
\label{def:static-causal}
Let $T_0\in \mathbb{R}$ and $d_1,d_2$ two positive integers. Consider $F\colon L^p_{\mathrm{loc}}((T_0, +\infty), \mathbb R^{d_1}) \rightrightarrows L^p_{\mathrm{loc}}((T_0, +\infty), \mathbb R^{d_2})$.
\begin{enumerate}
\item\label{item:def-static} We say that $F$ is \emph{static} if there exists a function $f\colon \mathbb{R}\times\mathbb R^{d_1} \rightrightarrows \mathbb R^{d_2}$ such that, for every $\mathbf w \in L^p_{\mathrm{loc}}((T_0, +\infty), \mathbb R^{d_1})$, we have
\begin{equation}
\label{eq:F-static}
F(\mathbf w) = \left\{
\mathbf v \in L^p_{\mathrm{loc}}((T_0, +\infty), \mathbb R^{d_2}) \suchthat \mathbf v(t) \in f(t,\mathbf w(t)) \text{ for a.e.\ } t \in (T_0, +\infty)
\right\}.
\end{equation}
Otherwise, we say that $F$ is \emph{dynamic}.

\item\label{item:def-causal} We say that $F$ is \emph{causal} if, for every $T_1 > T_0$, $\mathbf w_1, \mathbf w_2 \in L^p_{\mathrm{loc}}((T_0, +\infty), \mathbb R^{d_1})$ verifying ${\mathbf w_1}_{|(T_0, T_1)} = {\mathbf w_2}_{|(T_0, T_1)}$, it holds $F(\mathbf w_1)_{|(T_0, T_1)} = F({\mathbf w_2})_{|(T_0, T_1)}$.
\end{enumerate}
\end{definition}

\begin{remark}
\label{remk:F}
\begin{enumerate}
\item\label{item:F-static-is-causal} Clearly, if $F$ is static, then it is also causal.

\item If $F\colon L^p_{\mathrm{loc}}((T_0, +\infty), \mathbb R^{d_1}) \rightrightarrows L^p_{\mathrm{loc}}((T_0, +\infty), \mathbb R^{d_2})$ is causal, then, for every $T_1 > T_0$, one can canonically identify $F$ with a set-valued map defined on $L^p((T_0, T_1), \mathbb R^{d_1})$ and taking values on subsets of $L^p((T_0, T_1), \mathbb R^{d_2})$.

\item\label{item:F-univ-meas-lin-growth} When $F$ is static, $F(\mathbf w)$ may be empty for some $\mathbf w \in L^p_{\mathrm{loc}}((T_0, +\infty), \mathbb R^{d_1})$, even if $f$ takes nonempty empty values. For instance, in the case $d_1 = d_2 = 1$, $T_0 = 0$, $p = 1$, and $f(\xi) = \{\xi^2\}$, we have $F(\mathbf w) = \emptyset$ for $\mathbf w(t) = \frac{1}{\abs{t - 1}^{\frac{1}{2}}}$. A sufficient condition on $f$ to ensure that the corresponding $F$ takes nonempty values is that $f$ admits a selection $\varphi$ with linear growth with respect to its second variable, uniformly with respect to the first variable, and which is universally measurable (for the definition of the latter, see, for instance, \cite[Definition~A.1]{Chitour2021One}). The linear growth of $\varphi$ can be replaced by the assumption that $\varphi$ maps bounded sets into bounded sets in the case $p = +\infty$.
\end{enumerate}
\end{remark}

\section{Open-loop system}
\label{sec:open-loop}

In this section, we consider the semilinear hyperbolic control system \eqref{eq:Hyperbolic} and aim at establishing well-posedness of \eqref{eq:Hyperbolic}, i.e., existence and uniqueness of mild solutions as well as energy estimates. We moreover prove our concept of mild solution essentially coincides with that of solution in the sense of distribution.

\subsection{Definition and representation formula of mild solutions}

Unless otherwise stated, we assume in this section that $\Lambda$ satisfies Assumption~\ref{assumption:lambda}. In order to define solutions for \eqref{eq:Hyperbolic}, we need to define the flows associated with $\lambda_1, \dotsc, \lambda_N$ as well as some other useful functions.

\begin{definition}
\label{def:flow}
Consider the extension of $\Lambda$ (still denoted by $\Lambda$) defined in $\mathbb R \times \mathbb R$ by $\Lambda(t, x) = \Lambda(t, 1)$ if $x > 1$ and $\Lambda(t, x) = \Lambda(t, 0)$ if $x < 0$.

\begin{enumerate}
\item For $i \in \llbracket 1, N\rrbracket$, we use $\Phi_i$ to denote the flow of the nonautonomous differential equation $\dot x(t) = \lambda_i(t, x(t))$, i.e., for every $(t_0, x_0) \in \mathbb R \times \mathbb R$, the function $t \mapsto \Phi_i(t, t_0, x_0)$ is the unique solution of the above differential equation satisfying $\Phi_i(t_0, t_0, x_0) = x_0$.

\item For $i \in \llbracket 1, N\rrbracket$ and $T_0 \in \mathbb R$, let $\gamma_i^{T_0}\colon \mathbb R \to \mathbb R$ be the function defined for $t \in \mathbb R$ by $\gamma_i^{T_0}(t) = \Phi_i(t, T_0, 0)$. Note that $\gamma_i^{T_0}(t) > 0$ for every $t > T_0$ since $\lambda_i$ is positive. Moreover, we define
\begin{align*}
\Gamma_i^+(T_0) & = \left\{(t, x) \in [T_0, +\infty) \times [0, 1] \suchthat x \geq \gamma_i^{T_0}(t)\right\}, \\
\Gamma_i^-(T_0) & = \left\{(t, x) \in [T_0, +\infty) \times [0, 1] \suchthat x \leq \gamma_i^{T_0}(t)\right\}.
\end{align*}
When the value of $T_0$ is clear from the context, we drop it from the notation of $\gamma_i^{T_0}$ and write it simply as $\gamma_i$.
\end{enumerate}
\end{definition}

Thanks to Assumption~\ref{assumption:lambda}, for every $i \in \llbracket 1, N\rrbracket$, the flow $\Phi_i$ is well-defined on $\mathbb R^3$ and satisfies standard properties of flows.

\begin{figure}[ht]
\centering
\begin{tikzpicture}[x = 2cm, y = 1cm]
\draw[->] (-0.2, 0) -- (2.2, 0) node[right] {$x$};
\draw[->] (0, -0.2) -- (0, 4.2) node[right] {$t$};
\draw[dashed] (2, 4.2) -- (2, -0.2) node[below] {$1$};
\draw[dashed] (-0.2, 0.5) node[left] {$T_0$} -- (2.2, 0.5);
\draw (0, 0.5) to[out=45, in=190] (1, 2) to[out=10, in=-100] (2, 3.5) node[right] {$\gamma_i^{T_0}$};
\node at (1.2, 1.2) {$\Gamma_i^+(T_0)$};
\node at (0.8, 2.8) {$\Gamma_i^-(T_0)$};
\draw (0, -0.2) node[below] {$0$};
\end{tikzpicture}
\caption{Representation of the sets \(\Gamma_i^{+}(T_0)\) and \(\Gamma_i^{-}(T_0)\) and the curve \(\gamma_i^{T_0}\) from Definition~\ref{def:flow}.}
\label{fig:gamma-p-m}
\end{figure}
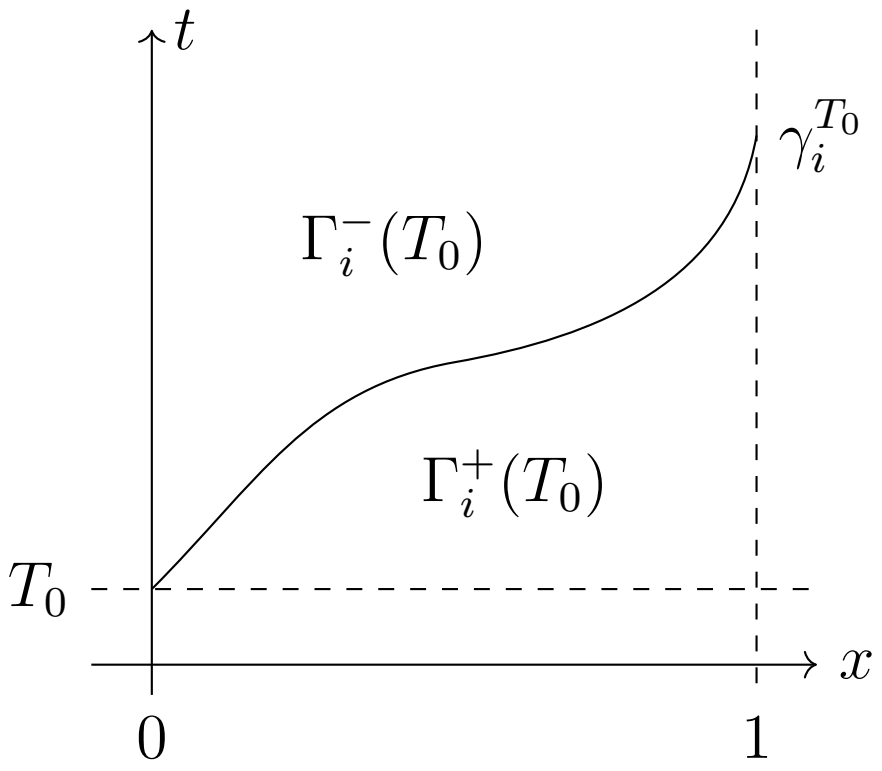

An illustration of the sets \(\Gamma_i^{+}(T_0)\) and \(\Gamma_i^{-}(T_0)\) introduced in Definition~\ref{def:flow} is provided in Figure~\ref{fig:gamma-p-m}, which also represents the curve \(\gamma_i^{T_0}\) defining the common boundary of those sets. Note that, even though we represent \(\Gamma_i^{+}(T_0)\) as a bounded set in Figure~\ref{fig:gamma-p-m}, Assumption~\ref{assumption:lambda} is not sufficient to ensure boundedness of this set. For instance, if some \(\lambda_i\) is given by
\[\lambda_i(t, x) = 1 - \frac{t}{t + 1} \left(1 - 2 \abs*{\frac{1}{2} - x}\right),\]
then \(\lambda_i\) satisfies Assumption~\ref{assumption:lambda}, but, for \(T_0 = 0\), \(\gamma_i^{0}\) is given by
\[
\gamma_i^{0}(t) = (t + 1)^2 \int_{0}^t \frac{e^{-2 (t - s)}}{(s + 1)^2} \diff s,\quad t\geq 0.
\]
One immediately verifies that \(\gamma_i^0\) is an increasing function satisfying \(\gamma_i^0(t) \to \frac{1}{2}\) as \(t \to +\infty\), showing that \(\Gamma_i^+(0)\) is unbounded. However, \(\Gamma_i^+(T_0)\) is necessarily bounded when working with the stronger hypothesis from Assumption~\ref{assumption:lambda-including-lambda-min}.

\begin{remark}
Fix $i \in \llbracket 1, N\rrbracket$ and assume that $\widetilde \lambda_i\colon \mathbb R \times (0, 1) \to \mathbb R_+$ is such that $\widetilde \lambda_i(t, x) = \lambda_i(t, x)$ for almost every $(t, x) \in \mathbb R \times (0, 1)$ and that $\widetilde \lambda_i$ satisfies \ref{assumption:lambda-measurable-t} and \ref{assumption:lambda-Lipschitz-x} from Assumption~\ref{assumption:lambda} (in particular, $\widetilde\lambda_i$ may be zero on a set of measure zero). Then the flow of the nonautonomous differential equation $\dot x(t) = \widetilde \lambda_i(t, x(t))$ (obtained by extending $\widetilde\lambda_i$ as in Definition~\ref{def:flow}) coincides with $\Phi_i$. This result, however, is not guaranteed if one does not assume that $\widetilde \lambda_i$ satisfies \ref{assumption:lambda-measurable-t} and \ref{assumption:lambda-Lipschitz-x} from Assumption~\ref{assumption:lambda}.
\end{remark}

\begin{proposition}
\label{prop:definition-tau}
Let $i \in \llbracket 1, N\rrbracket$ and $\Gamma_i^- = \bigcup_{T_0 \in \mathbb R} \Gamma_i^-(T_0)$. For every $(t, x) \in \Gamma_i^-$, there exists a unique $\tau_i(t, x) \in \mathbb R$ such that $\Phi_i(\tau_i(t, x), t, x) = 0$. Moreover, the function $\Gamma_i^-(T_0) \ni (t, x) \mapsto \tau_i(t, x) \in [T_0, +\infty)$ is continuous and, for every $T_0 \in \mathbb R$, if $(t, x) \in \Gamma_i^-(T_0)$, then $\tau_i(t, x) \in [T_0, t]$.
\end{proposition}

\begin{proof}
Recall that, by standard arguments on ODEs (see, e.g., \cite[Chapter~III, Section~2.4]{Piccinini1984Ordinary}), for every $(s_1, s_2) \in \mathbb R \times \mathbb R$, the map $x \mapsto \Phi_i(s_1, s_2, x)$ is increasing. Since $(t, x) \in \Gamma_i^-$, there exists $T_0 \in \mathbb R$ such that $(t, x) \in \Gamma_i^-(T_0)$. We then have $x \leq \gamma_i^{T_0}(t)$ and thus $\Phi_i(s, t, x) \leq \Phi_i(s, t, \gamma_i^{T_0}(t)) = \gamma_i^{T_0}(s)$ for every $s \in [T_0, t]$. Hence $\Phi_i(T_0, t, x) \leq \gamma_i^{T_0}(T_0) = 0$ and $\Phi_i(t, t, x) = x \geq 0$, and thus the intermediate value theorem implies the existence of $\sigma \in [T_0, t]$ such that $\Phi_i(\sigma, t, x) = 0$. On the other hand, since the function $\lambda_i$ is positive, the function $s \mapsto \Phi_i(s, t, x)$ is increasing, yielding uniqueness of $\sigma$ in $\mathbb R$, as required.

Let us now prove the continuity of $\tau_i$. Let $(t, x) \in \Gamma_i^-$ and consider a sequence $(t_n, x_n)_{n \in \mathbb N}$ in $\Gamma_i^-$ such that $(t_n, x_n) \to (t, x)$ as $n \to +\infty$. Let $\tau$ be a limit point of the bounded sequence $(\tau_i(t_n, x_n))_{n \in \mathbb N}$. Then, by continuity of $\Phi_i$, we have $\Phi_i(\tau, t, x) = 0$, and thus $\tau = \tau_i(t, x)$ by uniqueness of the latter in $\mathbb R$.
\end{proof}

\begin{remark}
The conclusion of Proposition~\ref{prop:definition-tau} still holds true if one replaces the positivity of $\lambda_i$ on $\mathbb R \times (0, 1)$ by the assumption that $\lambda_i$ is nonnegative and $\lambda_i(t, 0) > 0$ for almost every $t \in \mathbb R$.
\end{remark}

We next provide our concept of solutions for the system $\Sigma(\Lambda, \mathbf g)$ given in \eqref{eq:Hyperbolic}.

\begin{definition}
\label{def:mild-sol}
Let $p \in [1, +\infty]$, $T_0 \in \mathbb R$, and $\mathbf u_0 \in \overline{\mathsf Y}^p$. For $T_1 > T_0$ and $\mathbf v \in \mathsf Y^p(T_0, T_1)$, we say that $\mathbf u \in \mathsf X^p(T_0, T_1)$ is a \emph{mild solution} of $\Sigma(\Lambda, \mathbf g)$ in $\mathsf X^p(T_0, T_1)$ with initial condition $\mathbf u_0$ and boundary condition $\mathbf v$ if, for every $i \in \llbracket 1, N\rrbracket$ and almost every $(t, x) \in (T_0, T_1) \times (0, 1)$, we have
\begin{equation}
\label{eq:main-fixed-point}
u_i(t, x) = \begin{dcases*}
u_{0i}(\Phi_i(T_0, t, x)) + \int_{T_0}^t g_i(s, \Phi_i(s, t, x), \mathbf u_{|s}) \diff s, & if $(t, x) \in \Gamma_i^+(T_0)$, \\
v_i\left(\tau_i(t, x)\right) + \int_{\tau_i(t, x)}^{t} g_i(s, \Phi_i(s, t, x), \mathbf u_{|s}) \diff s, & if $(t, x) \in \Gamma_i^-(T_0)$.
\end{dcases*}
\end{equation}
Similarly, for $\mathbf v \in \mathsf Y^p(T_0)$, we say that $\mathbf u \in \mathsf X^p(T_0)$ is a \emph{mild solution} of $\Sigma(\Lambda, \mathbf g)$ in $\mathsf X^p(T_0)$ with initial condition $\mathbf u_0$ and boundary condition $\mathbf v$ if \eqref{eq:main-fixed-point} is satisfied for every $i \in \llbracket 1, N\rrbracket$ and almost every $(t, x) \in (T_0, +\infty) \times (0, 1)$.
\end{definition}

\begin{remark}
Definition~\ref{def:mild-sol} is motivated by the standard fact that, if $\Sigma(\Lambda, \mathbf g)$ admits a classical solution $\mathbf u$ (which requires additional regularity and compatibility assumptions on $\mathbf u_0$, $\mathbf v$, $\mathbf g$, and $\Lambda$), then the latter is characterized by the representation formula \eqref{eq:main-fixed-point}.

One may also define other weak notions of solutions of $\Sigma(\Lambda, \mathbf g)$, such as solutions in the sense of distributions in $L^\infty((T_0, T_1), \overline{\mathsf Y}^p)$, $p \in [1, +\infty]$, by easily adapting for instance the definition of \cite{DiPerna1989Ordinary} to our setting of a bounded domain and a right-hand side term which is nonlinear in the unknown $\mathbf u$. We will provide in Remark~\ref{remk:distributions} an argument for the equivalence between these two concepts of solutions.
\end{remark}

Since the representation of solutions of \eqref{eq:Hyperbolic} given by \eqref{eq:main-fixed-point} is implicit, our subsequent existence result relies on a fixed-point argument and the main ingredient of that analysis is the study of the operator $\Upsilon_{T_0}^{T_1}$ defined as the right-hand side of \eqref{eq:main-fixed-point}.

More precisely, given $T_0, T_1 \in \mathbb R$ with $T_0 < T_1$, $p \in [1, +\infty]$, $\mathbf u_0 \in \overline{\mathsf Y}^p$, and $\mathbf v \in \mathsf Y^p(T_0, T_1)$, we rewrite \eqref{eq:main-fixed-point} as 
\begin{equation}
\label{eq:fixed-point-compact}
\mathbf u(t, x) = \Upsilon_{T_0}^{T_1}(t, x, \mathbf u) \qquad \text{ for a.e.\ } (t, x) \in (T_0, T_1) \times (0, 1),
\end{equation}
where $\Upsilon_{T_0}^{T_1}\colon (T_0, T_1) \times (0, 1) \times \mathsf X^p \to \mathbb R^N$ is defined by
\begin{equation}
\label{eq:def-psi-T}
\Upsilon_{T_0}^{T_1}(t, x, \mathbf u) = \mathbf U(t, x) + \mathbf V(t, x) + \mathbf G(t, x, \mathbf u),
\end{equation}
$\mathbf U\colon (T_0, T_1) \times (0, 1) \to \mathbb R^N$ is defined for $i \in \llbracket 1, N\rrbracket$ by
\begin{equation}
\label{eq:U0}
U_{i}(t, x) = \begin{dcases*}
u_{0i}(\Phi_i(T_0, t, x)), & if $(t, x) \in \Gamma_i^+(T_0)$, \\
0, & otherwise,
\end{dcases*}
\end{equation}
$\mathbf V\colon (T_0, T_1) \times (0, 1) \to \mathbb R^N$ is defined for $i \in \llbracket 1, N\rrbracket$ by 
\begin{equation}
\label{eq:V}
V_i(t, x) = \begin{dcases*}
v_i(\tau_i(t, x)), & if $(t, x) \in \Gamma_i^-(T_0)$, \\
0, & otherwise,
\end{dcases*}
\end{equation}
$\mathbf G\colon (T_0, T_1) \times (0, 1) \times \mathsf X^p \to \mathbb R^N$ is defined for $i \in \llbracket 1, N\rrbracket$ and $\mathbf u \in \mathsf X^p$ by
\begin{equation}
\label{eq:G}
G_i(t, x, \mathbf u) = \int_{\tau_i^\ast(t, x)}^t g_i(s, \Phi_i(s, t, x), \mathbf u_{|s}) \diff s,
\end{equation}
and $\tau_i^\ast$ is defined as
\begin{equation}
\label{eq:tau*}
\tau_i^\ast(t, x) = \begin{dcases*}
\tau_i(t, x), & if $(t, x) \in \Gamma_i^-(T_0)$, \\
T_0, & otherwise.
\end{dcases*}
\end{equation}

\begin{remark}
\label{remk:tau-ast-continuous}
For every $i \in \llbracket 1, N\rrbracket$, the function $\tau_i^\ast$ defined by \eqref{eq:tau*} is continuous. Indeed, by definition of $\gamma_i^{T_0}$, for every $t \in \mathbb R$, we have $\Phi_i(T_0, t, \gamma_i^{T_0}(t)) = 0$ and, by definition of $\tau_i$, this implies that $\tau_i(t, \gamma_i^{T_0}(t)) = T_0$.
\end{remark}

\subsection{Properties of the operator \texorpdfstring{$\Upsilon_{T_0}^{T_1}$}{Upsilon T0 T1}}

We next provide technical results handling separately each of the three terms of the right-hand side of \eqref{eq:fixed-point-compact}.

\begin{lemma}[Function $\mathbf U$]
\label{lemma:U}
Let $p \in [1, +\infty]$, $T_0, T_1 \in \mathbb R$ with $T_0 < T_1$, and $\mathbf u_0 \in \overline{\mathsf Y}^p$. Suppose that Assumption~\ref{assumption:lambda} holds. Consider the function $\mathbf U\colon (T_0, T_1) \times (0, 1) \to \mathbb R^N$ defined in \eqref{eq:U0}. Then the following assertions hold.
\begin{enumerate}
\item\label{item:U-in-Lp} We have $\mathbf U \in \mathsf X^p(T_0, T_1)$ and
\begin{subequations}
\begin{alignat}{2}
\norm*{\mathbf U}_{\mathsf X^p(T_0, T_1)}^p & \leq (T_1 - T_0) M(T_0, T_1) \norm{\mathbf u_0}_{\overline{\mathsf Y}^p}^p, & \quad & \text{ if }p < +\infty, \label{eq:U-in-Lp} \\
\norm*{\mathbf U}_{\mathsf X^\infty(T_0, T_1)} & \leq \norm{\mathbf u_0}_{\overline{\mathsf Y}^\infty}, & & \text{ if }p = +\infty, \label{eq:U-in-Linfi}
\end{alignat}
\end{subequations}
where $M$ is defined in Assumption~\ref{assumption:lambda}\ref{assumption:lambda-Lipschitz-x}.

\item\label{item:U-cont-t} If $p < +\infty$, then the function $t \mapsto {\mathbf U}_{|t}$ is a continuous function defined on $[T_0, T_1]$ and taking values in $\overline{\mathsf Y}^p$. Moreover,
\begin{equation}
\label{eq:estim-U-cont-t}
\sup_{t \in [T_0, T_1]} \norm{{\mathbf U}_{|t}}_{\overline{\mathsf Y}^p}^p \leq M(T_0, T_1) \norm{\mathbf u_0}_{\overline{\mathsf Y}^p}^p.
\end{equation}

\item\label{item:U-cont-x} If $p < +\infty$ and in addition Assumption~\ref{assumption:lambda-including-lambda-min} is satisfied, then the function $x \mapsto {\mathbf U}_{|x}$ is a continuous function defined on $[0, 1]$ and taking values in $\mathsf Y^p(T_0, T_1)$ and we have
\begin{equation}
\label{eq:estim-U-cont-x}
\sup_{x \in [0, 1]} \norm{{\mathbf U}_{|x}}_{\mathsf Y^p(T_0, T_1)}^p \leq \frac{M(T_0, T_1)}{\lambda_{\min}} \norm{\mathbf u_0}_{\overline{\mathsf Y}^p}^p.
\end{equation}

\item\label{item:U-cont-weak-ast} If $p = +\infty$, then, for every $q \in [1, +\infty)$, the function $t \mapsto {\mathbf U}_{|t}$ defined on $[T_0, T_1]$ and taking values in $\overline{\mathsf Y}^q$ is continuous. If in addition Assumption~\ref{assumption:lambda-including-lambda-min} is satisfied, then, for every $q \in [1, +\infty)$, the function $x \mapsto {\mathbf U}_{|x}$ defined on $[0, 1]$ and taking values in $\mathsf Y^q(T_0, T_1)$ is continuous.
\end{enumerate}
\end{lemma}

\begin{proof}
Let us first provide an argument for the fact that $\mathbf U$ is measurable. Let $i \in \llbracket 1, N\rrbracket$, $f\colon \mathbb R^2 \to \mathbb R^2$ be defined by $f(t, y) = (t, \Phi_i(t, T_0, y))$, and $\varphi_1 = \mathbbm 1_{A} u_{0i} \circ \pi_2$, where $A = \{(t, y) \in [T_0, T_1] \times [0, 1] \suchthat y \leq \Phi_i(T_0, t, 1)\}$ is such that $f(A) = \Gamma_i^+(T_0) \cap ([T_0, T_1] \times [0, 1])$ and $\pi_2\colon \mathbb R^2 \to \mathbb R$ is the projection onto the second coordinate. It is clear that $f$ is invertible. We then have $\varphi_1 \in L^1(\mathbb R^2, \mathbb R)$ and $f$ is Lipschitz continuous thanks to Lemma~\ref{lemma:Phii-Partial}, and thus, by Proposition~\ref{prop:Evans-Gariepy}\ref{item:EG-measurable}, the function $U_{i} = u_{0i} \circ \pi_2 \circ f^{-1}$ is measurable.

To prove \ref{item:U-in-Lp} in the case $p < +\infty$, we apply Proposition~\ref{prop:Evans-Gariepy}\ref{item:EG-change-of-vars} with $f$ defined previously and $\varphi_2 = \mathbbm 1_A \abs*{u_{0i} \circ \pi_2}^p$. We get, using also Lemma~\ref{lemma:Phii-Partial}\ref{item:Phii-Partial3}, that
\begin{align*}
\int_{\Gamma_i^+(T_0)\cap((T_0, T_1) \times (0, 1))} \abs*{U_{i}(t, x)}^p \diff t \diff x & = \int_{A} \abs*{u_{0i}(y)}^p \abs*{J f(t, y)}\diff t \diff y \\
& \leq \left(\int_{T_0}^{T_1} e^{\int_{T_0}^t m(s) \diff s} \diff t\right) \norm{u_{0i}}_{L^p((0, 1), \mathbb R)}^p.
\end{align*}
By summing on $i \in \llbracket 1, N\rrbracket$, we obtain at once \eqref{eq:U-in-Lp}. If $p = +\infty$, Estimate \eqref{eq:U-in-Linfi} is immediate from the definition of $\mathbf U$.

\begin{figure}[ht]
\centering
\begin{tikzpicture}[x = 2cm, y = 1cm]
\draw[->] (-0.2, 0) -- (2.2, 0) node[right] {$x$};
\draw[->] (0, -0.2) -- (0, 4.2) node[right] {$t$};
\draw[dashed] (2, 4.2) -- (2, -0.2) node[below] {$1$};
\draw[dashed] (-0.2, 0.5) node[left] {$T_0$} -- (2.2, 0.5);
\draw[thin, dotted, name path=tprime] (0.6, -0.2) node[below] {\(\xi^\prime\)} -- (0.6, 4.2);
\draw[thin, dotted, name path=t] (1.5, -0.2) node[below] {\(\xi\)} -- (1.5, 4.2);
\draw[name path=gammai] (0, 0.5) to[out=45, in=190] (1, 2) to[out=10, in=-100] (2, 3.5) node[right] {$\gamma_i$};
\node at (1.05, 1.2) {$\Gamma_i^+(T_0)$};
\node at (1.05, 3) {$\Gamma_i^-(T_0)$};
\draw (0, -0.2) node[below] {$0$};
\path[name intersections={of=gammai and tprime, by=Iprime}];
\path[name intersections={of=gammai and t, by=I}];
\draw[thin, dotted] (-0.2, 0 |- Iprime) node[left] {\(t^\prime\)} -- (2.2, 0 |- Iprime);
\draw[thin, dotted] (-0.2, 0 |- I) node[left] {\(t\)} -- (2.2, 0 |- I);
\end{tikzpicture}
\caption{Representation of the construction used in the proof of Lemma~\ref{lemma:U}\ref{item:U-cont-t} in the case \(\gamma_i(t) < 1\).}
\label{fig:t-tprime}
\end{figure}
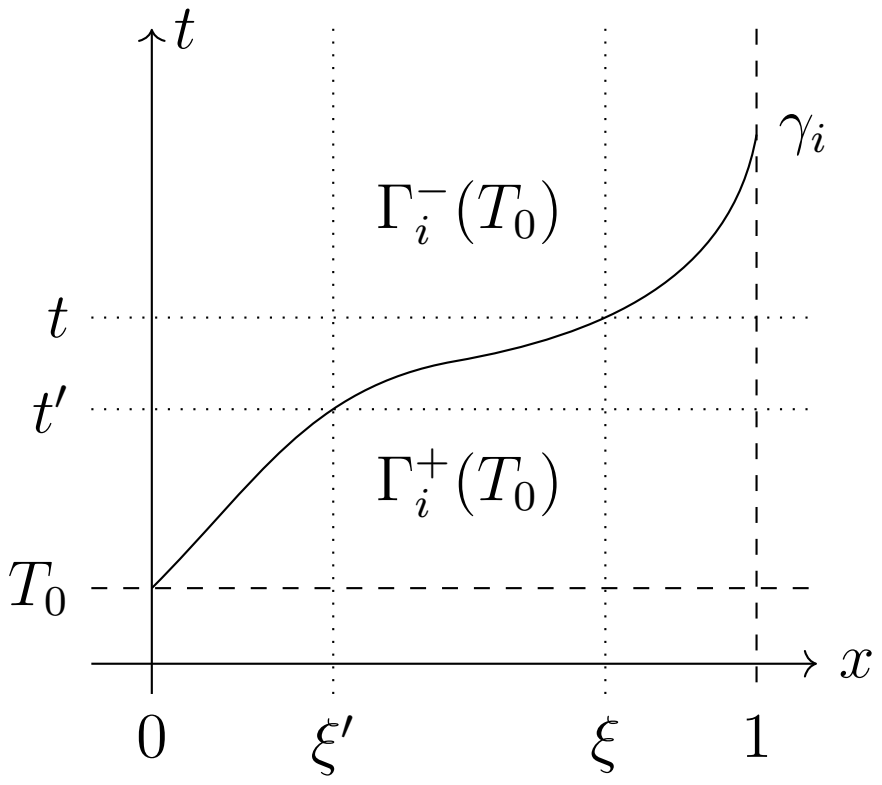

Let us now prove \ref{item:U-cont-t}. Let $T_0 \leq t^\prime \leq t \leq T_1$ and $i \in \llbracket 1, N\rrbracket$. Set $\xi^\prime = \min(\gamma_i(t^\prime), 1)$ and $\xi = \min(\gamma_i(t), 1)$ and notice that $0 \leq \xi^\prime \leq \xi \leq 1$. An illustration of \(t^\prime\), \(t\), \(\xi^\prime\), \(\xi\) is provided in Figure~\ref{fig:t-tprime} in the case \(\gamma_i(t) < 1\). We have
\begin{multline}
\label{eq:U-0i-decompose}
\int_0^1 \abs*{U_{i}(t, x) - U_{i}(t^\prime, x)}^p \diff x \\ = \int_{\xi^\prime}^\xi \abs*{u_{0i}(\Phi_i(T_0, t^\prime, x))}^p \diff x + \int_\xi^1 \abs*{u_{0i}(\Phi_i(T_0, t, x)) - u_{0i}(\Phi_i(T_0, t^\prime, x))}^p \diff x.
\end{multline}
Let $\varepsilon > 0$. Since $u_{0i} \in L^p((0, 1), \mathbb R)$, there exists $\widetilde{u}_{0i} \in \mathcal C([0, 1], \mathbb R)$ such that $\norm{u_{0i} - \widetilde{u}_{0i}}_{L^p((0, 1), \mathbb R)}^p < \varepsilon$. We then decompose the second integral of the right-hand side of the previous equation to obtain
\begin{align}
\int_0^1 \abs*{U_{i}(t, x) - U_{i}(t^\prime, x)}^p \diff x \leq & \int_{\xi^\prime}^\xi \abs*{u_{0i}(\Phi_i(T_0, t^\prime, x))}^p \diff x \notag \\
& {} + 3^{p-1} \int_\xi^1 \abs*{u_{0i}(\Phi_i(T_0, t, x)) - \widetilde u_{0i}(\Phi_i(T_0, t, x))}^p \diff x \notag \\
& {} + 3^{p-1} \int_\xi^1 \abs*{\widetilde u_{0i}(\Phi_i(T_0, t, x)) - \widetilde u_{0i}(\Phi_i(T_0, t^\prime, x))}^p \diff x \notag \\
& {} + 3^{p-1} \int_\xi^1 \abs*{\widetilde u_{0i}(\Phi_i(T_0, t^\prime, x)) - u_{0i}(\Phi_i(T_0, t^\prime, x))}^p \diff x. \label{eq:estim-continuity-U}
\end{align}
The third integral in the right-hand side of \eqref{eq:estim-continuity-U} is a uniformly continuous function of $(t, t^\prime)$, and thus there exists $\delta > 0$ such that, if $\abs{t - t^\prime} < \delta$, then that integral is less than $\varepsilon$. As for the three other integral terms of the right-hand side of \eqref{eq:estim-continuity-U}, they are handled by appropriate uses of Proposition~\ref{prop:Evans-Gariepy}. For the first integral, we consider $f(y) = \Phi_i(t^\prime, T_0, y)$ and $\varphi = \mathbbm 1_I \abs*{u_{0i}}^p$ where $I = (\Phi_i(T_0, t^\prime, \xi^\prime), \Phi_i(T_0, t^\prime, \xi))$, to deduce that 
\[
\int_{\xi^\prime}^\xi \abs*{u_{0i}(\Phi_i(T_0, t^\prime, x))}^p \diff x \leq M(T_0, T_1) \int_{\Phi_i(T_0, t^\prime, \xi^\prime)}^{\Phi_i(T_0, t^\prime, \xi)} \abs*{u_{0i}(x)}^p \diff x.
\]
The integral in the right-hand side of the above inequality is a continuous function of $(t, t^\prime)$, and thus, up to decreasing $\delta$, that integral is smaller than $\varepsilon$ as soon as $\abs{t - t^\prime} < \delta$. As for the second (resp., fourth) term, we apply Proposition~\ref{prop:Evans-Gariepy}\ref{item:EG-change-of-vars} with $f(y) = \Phi_i(t, T_0, y)$ (resp., $f(y) = \Phi_i(t^\prime, T_0, y)$) and $g = \mathbbm 1_I \abs*{u_{0i} - \widetilde u_{0i}}^p$ where \[
I = (\Phi_i(T_0, t, \xi), \Phi_i(T_0, t, 1)) (\mathrm{resp.}, I = (\Phi_i(T_0, t^\prime, \xi), \Phi_i(T_0, t^\prime, 1)))
\]
to obtain that
\begin{align*}
\int_\xi^1 \abs*{u_{0i}(\Phi_i(T_0, t, x)) - \widetilde u_{0i}(\Phi_i(T_0, t, x))}^p \diff x & \leq M(T_0, T_1) \norm{u_{0i} - \widetilde u_{0i}}_{L^p((0, 1), \mathbb R)}^p \\
\text{(resp., } \int_\xi^1 \abs*{\widetilde u_{0i}(\Phi_i(T_0, t^\prime, x)) - u_{0i}(\Phi_i(T_0, t^\prime, x))}^p \diff x & \leq M(T_0, T_1) \norm{u_{0i} - \widetilde u_{0i}}_{L^p((0, 1), \mathbb R)}^p \text{)}.
\end{align*}
Reinserting the above estimates into \eqref{eq:estim-continuity-U}, we deduce that, if $\abs{t - t^\prime} < \delta$, we have
\[
\int_0^1 \abs*{U_{i}(t, x) - U_{i}(t^\prime, x)}^p \diff x < (M(T_0, T_1) + 3^{p-1} + 2 \cdot 3^{p-1} M(T_0, T_1)) \varepsilon,
\]
yielding the continuity of $t \mapsto {U_{i}}_{|t}$.

For $i \in \llbracket 1, N\rrbracket$ and $t \in [T_0, T_1]$, applying Proposition~\ref{prop:Evans-Gariepy}\ref{item:EG-change-of-vars} with $f(y) = \Phi_i(t, T_0, y)$ and $\varphi = \mathbbm 1_I \abs*{u_{0i}}^p$ where $I = (\Phi_i(T_0, t, \xi), \Phi_i(T_0, t, 1))$, we deduce that
\[
\int_0^1 \abs*{U_{i}(t, x)}^p \diff x = \int_\xi^1 \abs*{u_{0i}(\Phi_i(T_0, t, x))}^p \diff x \leq M(T_0, T_1) \int_0^1 \abs*{u_{0i}(x)}^p \diff x,
\]
and then \eqref{eq:estim-U-cont-t} follows by summing over $i \in \llbracket 1, N\rrbracket$ and then taking the supremum on $t \in [T_0, T_1]$.

We now prove \ref{item:U-cont-x}. Notice that, under Assumption~\ref{assumption:lambda-including-lambda-min}, $\gamma_i\colon [T_0, +\infty) \to \mathbb R_+$ is bijective and $\gamma_i^{-1}\colon \mathbb R_+ \to [T_0, +\infty)$ is $\frac{1}{\lambda_{\min}}$-Lipschitz continuous. Let $0 \leq x^\prime \leq x \leq 1$ and $i \in \llbracket 1, N\rrbracket$. Set $\sigma^\prime = \min(\gamma_i^{-1}(x^\prime), T_1)$ and $\sigma = \min(\gamma_i^{-1}(x), T_1)$ and notice that $T_0 \leq \sigma^\prime \leq \sigma \leq T_1$. We have
\begin{multline*}
\int_{T_0}^{T_1} \abs*{U_{i}(t, x) - U_{i}(t, x^\prime)}^p \diff t \\ = \int_{T_0}^{\sigma^\prime} \abs*{u_{0i}(\Phi_i(T_0, t, x)) - u_{0i}(\Phi_i(T_0, t, x^\prime))}^p \diff t + \int_{\sigma^\prime}^{\sigma} \abs*{u_{0i}(\Phi_i(T_0, t, x))}^p \diff t.
\end{multline*}
From the previous equation, the argument for the continuity of $x \mapsto {\mathbf U}_{|x}$ goes on as in the part of the proof of the continuity of $t \mapsto {\mathbf U}_{|t}$ in \ref{item:U-cont-t} which starts from \eqref{eq:U-0i-decompose}. We still rely on an approximation of $u_{0i}$ by a continuous function and appropriate uses of Proposition~\ref{prop:Evans-Gariepy}\ref{item:EG-change-of-vars}, taking this time $f$ as the inverse function of $t \mapsto \Phi_i(T_0, t, x)$ (or $t \mapsto \Phi_i(T_0, t, x^\prime)$), which is Lipschitz continuous thanks to Lemma~\ref{lemma:Phii-Partial}\ref{item:lower-Lipschitz-Phi-lambda-min}. As for \eqref{eq:estim-U-cont-x}, we proceed in a similar manner to the proof of \eqref{eq:estim-U-cont-t}.

Finally, for every $q \in [1, +\infty)$, we have $\mathbf u_0 \in \overline{\mathsf Y}^\infty \subset \overline{\mathsf Y}^q$, and hence \ref{item:U-cont-weak-ast} follows from \ref{item:U-cont-t} and \ref{item:U-cont-x}.
\end{proof}

\begin{remark}
\label{remk:Ux-not-optimal}
Note that \eqref{eq:estim-U-cont-x} is not optimal as $T_1 \to T_0^+$, since the left-hand side tends to $0$ while the right-hand side tends to $\lambda_{\min}^{-1} \norm{\mathbf u_0}_{\overline{\mathsf Y}^p}^p$. The proof of Lemma~\ref{lemma:U}\ref{item:U-cont-x} actually provides the more precise estimate
\[
\norm{{\mathbf U}_{|x}}_{\mathsf Y^p(T_0, T_1)}^p \leq \frac{M(T_0, T_1)}{\lambda_{\min}} \norm{\mathbf u_0}_{\mathsf Y^p(\zeta, x)}^p, \qquad \text{for every } x \in [0, 1],
\]
where $\zeta = \max(0, x - \lambda_{\max} (T_1 - T_0))$.
\end{remark}

Our second technical result deals with the function $\mathbf V$.

\begin{lemma}[Function $\mathbf V$]
\label{lemma:V}
Let $p \in [1, +\infty]$, $T_0, T_1 \in \mathbb R$ with $T_0 < T_1$, and $\mathbf v \in \mathsf Y^p(T_0, T_1)$. Suppose that Assumption~\ref{assumption:lambda} holds. Consider the function $\mathbf V\colon (T_0, T_1) \times (0, 1) \to \mathbb R^N$ defined by \eqref{eq:V}. Then the following assertions hold.
\begin{enumerate}
\item\label{item:V-in-Lp} We have $\mathbf V \in \mathsf X^p(T_0, T_1)$ and
\begin{subequations}
\begin{alignat}{2}
\norm*{\mathbf V}_{\mathsf X^p(T_0, T_1)}^p & \leq (T_1 - T_0) M(T_0, T_1) \lambda_{\max} \norm{\mathbf v}_{\mathsf Y^p(T_0, T_1)}^p, & \quad & \text{ if }p < +\infty, \label{eq:V-in-Lp} \\
\norm*{\mathbf V}_{\mathsf X^\infty(T_0, T_1)} & \leq \norm{\mathbf v}_{\mathsf Y^\infty(T_0, T_1)}, & & \text{ if }p = +\infty, \label{eq:V-in-Linfi}
\end{alignat}
\end{subequations}
where $M$ is defined in Assumption~\ref{assumption:lambda}\ref{assumption:lambda-Lipschitz-x}.

\item\label{item:V-cont-t} If $p < +\infty$, then the function $t \mapsto {\mathbf V}_{|t}$ is a continuous function defined on $[T_0, T_1]$ and taking values in $\overline{\mathsf Y}^p$. Moreover,
\begin{equation}
\label{eq:estim-V-cont-t}
\sup_{t \in [T_0, T_1]} \norm{{\mathbf V}_{|t}}_{\overline{\mathsf Y}^p}^p \leq \lambda_{\max} M(T_0, T_1) \norm{\mathbf v}_{\mathsf Y^p(T_0, T_1)}^p.
\end{equation}

\item\label{item:V-cont-x} If $p < +\infty$, and in addition Assumption~\ref{assumption:lambda-including-lambda-min} is satisfied, then the function $x \mapsto {\mathbf V}_{|x}$ is a continuous function defined on $[0, 1]$ and taking values in $\mathsf Y^p(T_0, T_1)$. Moreover, we have
\begin{equation}
\label{eq:estim-V-cont-x}
\sup_{x \in [0, 1]} \norm{{\mathbf V}_{|x}}_{\mathsf Y^p(T_0, T_1)}^p \leq \frac{\lambda_{\max} M(T_0, T_1)}{\lambda_{\min}} \norm{\mathbf v}_{\mathsf Y^p(T_0, T_1)}^p.
\end{equation}

\item\label{item:V-cont-weak-ast} If $p = +\infty$, then, for every $q \in [1, +\infty)$, the function $t \mapsto {\mathbf V}_{|t}$ defined on $[T_0, T_1]$ and taking values in $\overline{\mathsf Y}^q$ is continuous. If in addition Assumption~\ref{assumption:lambda-including-lambda-min} is satisfied, then, for every $q \in [1, +\infty)$, the function $x \mapsto {\mathbf V}_{|x}$ defined on $[0, 1]$ and taking values in $\mathsf Y^q(T_0, T_1)$ is continuous.
\end{enumerate}
\end{lemma}

\begin{proof}
We first provide an argument for the measurability of $\mathbf V$. Let $i \in \llbracket 1, N\rrbracket$, $f\colon \mathbb R^2 \to \mathbb R^2$ be defined by $f(t, s) = (t, \Phi_i(t, s, 0))$, and $\varphi_1 = \mathbbm 1_{A} v_{i} \circ \pi_2$, where $A = \{(t, s) \in [T_0, T_1]^2 \suchthat T_0 \leq s \leq t \leq T_1\}$ is such that $f(A) = \Gamma_i^-(T_0) \cap ([T_0, T_1] \times [0, 1])$ and $\pi_2\colon \mathbb R^2 \to \mathbb R$ is the projection onto the second coordinate. It is clear that $f$ is invertible with $f^{-1}(t, x) = (t, \tau_i(t, x))$. We then have $\varphi_1 \in L^1(\mathbb R^2, \mathbb R)$ and $f$ is Lipschitz continuous thanks to Lemma~\ref{lemma:Phii-Partial}, and thus, by Proposition~\ref{prop:Evans-Gariepy}\ref{item:EG-measurable}, the function $V_{i} = v_{i} \circ \pi_2 \circ f^{-1}$ is measurable.

To prove \ref{item:V-in-Lp} in the case $p < +\infty$, we apply Proposition~\ref{prop:Evans-Gariepy}\ref{item:EG-change-of-vars} with $f$ defined previously and $\varphi_2 = \mathbbm 1_A \abs*{v_{i} \circ \pi_2}^p$, and we deduce, using also Lemma~\ref{lemma:Phii-Partial}\ref{item:Phii-Partial2}, that
\begin{align*}
\int_{\Gamma_i^-(T_0)\cap((T_0, T_1) \times (0, 1))} \abs*{V_{i}(t, x)}^p \diff t \diff x & = \int_{A} \abs*{v_{i}(s)}^p \abs*{J f(t, s)}\diff t \diff s \\
& \leq \lambda_{\max} \left(\int_{T_0}^{T_1} e^{\int_{T_0}^t m(s) \diff s} \diff t\right) \norm{v_{i}}_{L^p((T_0, T_1), \mathbb R)}^p,
\end{align*}
where $J f(t, s)$ denotes the Jacobian of $f$ at $(t,s)$.
By summing on $i \in \llbracket 1, N\rrbracket$, we obtain at once \eqref{eq:V-in-Lp}. If $p = +\infty$, Estimate \eqref{eq:V-in-Linfi} is immediate from the definition of $\mathbf V$.

To prove \ref{item:V-cont-t}, we proceed similarly to the proof of Lemma~\ref{lemma:U}\ref{item:U-cont-t}. Let $T_0 \leq t^\prime \leq t \leq T_1$ and $i \in \llbracket 1, N\rrbracket$, define $\xi^\prime = \min(\gamma_i(t^\prime), 1)$ and $\xi = \min(\gamma_i(t), 1)$, and notice that $0 \leq \xi^\prime \leq \xi \leq 1$. We have
\begin{equation*}
\int_0^1 \abs*{V_{i}(t, x) - V_{i}(t^\prime, x)}^p \diff x = \int_0^{\xi^\prime} \abs*{v_{i}(\tau_i(t, x)) - v_{i}(\tau_i(t^\prime, x))}^p \diff x + \int_{\xi^\prime}^\xi \abs*{v_{i}(\tau_i(t, x))}^p \diff x,
\end{equation*}
and the continuity of $t \mapsto {V_i}_{|t}$ follows by proceeding as in the argument for the continuity of $t \mapsto {U_{i}}_{|t}$ in Lemma~\ref{lemma:U}\ref{item:U-cont-t}. Estimate \eqref{eq:estim-V-cont-t} follows from an application of Proposition~\ref{prop:Evans-Gariepy} and Lemma~\ref{lemma:Phii-Partial}\ref{item:Phii-Partial2} similar to that done in the proof of \eqref{eq:estim-U-cont-t}.

We now turn to the proof of \ref{item:V-cont-x}. Let $0 \leq x^\prime \leq x \leq 1$ and $i \in \llbracket 1, N\rrbracket$, and define $\sigma^\prime = \min(\gamma_i^{-1}(x^\prime), T_1)$ and $\sigma = \min(\gamma_i^{-1}(x), T_1)$, which satisfy $T_0 \leq \sigma^\prime \leq \sigma \leq T_1$. Recall also that $\gamma_i^{-1}$ is $\frac{1}{\lambda_{\min}}$-Lipschitz continuous. We have
\begin{equation*}
\int_{T_0}^{T_1} \abs*{V_i(t, x) - V_i(t, x^\prime)}^p \diff t = \int_{\sigma^\prime}^\sigma \abs{v_i(\tau_i(t, x^\prime))}^p \diff t + \int_{\sigma}^{T_1} \abs{v_i(\tau_i(t, x)) - v_i(\tau_i(t, x^\prime))}^p \diff t.
\end{equation*}
The continuity of $x \mapsto {V_i}_{|x}$ and the estimate \eqref{eq:estim-V-cont-x} follow by the same arguments as before, relying now on Lemma~\ref{lemma:Phii-Partial}\ref{item:lower-Lipschitz-tau-lambda-min}.

Finally, the proof of \ref{item:V-cont-weak-ast} follows exactly as in the proof of Lemma~\ref{lemma:U}.
\end{proof}

We next derive results for the function $\mathbf G$ similar to those in Lemmas~\ref{lemma:U} and \ref{lemma:V}.

\begin{lemma}[Function $\mathbf G$]
\label{lemma:G}
Let $p \in [1, +\infty]$ and $T_0, T_1 \in \mathbb R$ with $T_0 < T_1$. Suppose that Assumptions~\ref{assumption:lambda} and \ref{assump:g} hold. Consider the function $\mathbf G\colon (T_0, T_1) \times (0, 1) \times \mathsf X^p(T_0, T_1) \to \mathbb R^N$ defined by \eqref{eq:G}. Then the following assertions hold.
\begin{enumerate}
\item\label{item:G-in-Lp} For every $\mathbf u \in \mathsf X^p(T_0, T_1)$, we have $\mathbf G(\cdot, \cdot, \mathbf u) \in \mathsf X^p(T_0, T_1)$ and
\begin{subequations}
\begin{align}
\norm*{\mathbf G(\cdot, \cdot, \mathbf u)}_{\mathsf X^p(T_0, T_1)}^p & \leq 2^{p-1} \int_{T_0}^{T_1} (t - T_0)^{p-1} M(T_0, t) \left(C_g^0(T_0, t)^p + C_g(T_0, t)^p \norm{\mathbf u}_{\mathsf X^p(T_0, t)}^p\right) \diff t, \notag \\
& \hphantom{\displaystyle {} \leq (T_1 - T_0) \bigl(C_g^0(T_0, T_1) + C_g(T_0, T_1) \norm{\mathbf u}_{\mathsf X^\infty(T_0, T_1)}\bigr),} \; \text{ if } p < +\infty,\label{eq:G-in-Lp} \\
\norm*{\mathbf G(\cdot, \cdot, \mathbf u)}_{\mathsf X^\infty(T_0, T_1)} & \leq (T_1 - T_0) \left(C_g^0(T_0, T_1) + C_g(T_0, T_1) \norm{\mathbf u}_{\mathsf X^\infty(T_0, T_1)}\right), \; \text{ if } p = +\infty, \label{eq:G-in-Linfty}
\end{align}
\end{subequations}
where $M(T_0, T_1)$ is defined in Assumption~\ref{assumption:lambda}\ref{assumption:lambda-Lipschitz-x}.

\item\label{item:G-Lipschitz} For every $\mathbf u_1, \mathbf u_2 \in \mathsf X^p(T_0, T_1)$, we have
\[
\norm*{\mathbf G(\cdot, \cdot, \mathbf u_1) - \mathbf G(\cdot, \cdot, \mathbf u_2)}_{\mathsf X^p(T_0, T_1)} \leq (T_1 - T_0) M(T_0, T_1)^{1/p} C_g(T_0, T_1) \norm*{\mathbf u_1 - \mathbf u_2}_{\mathsf X^p(T_0, T_1)},
\]
with $M(T_0, T_1)^{1/p} = 1$ if $p = +\infty$.

\item\label{item:G-cont-t} If $p < +\infty$, then, for every $\mathbf u \in \mathsf X^p(T_0, T_1)$, the function $t \mapsto \mathbf G(t, \cdot, \mathbf u)$ is a continuous function defined on $[T_0, T_1]$ and taking values in $\overline{\mathsf Y}^p$. Moreover, we have
\begin{multline}
\label{eq:estim-G-cont-t}
\sup_{t \in [T_0, T_1]} \norm{\mathbf G(t, \cdot, \mathbf u)}_{\overline{\mathsf Y}^p}^p \leq (2(T_1 - T_0))^{p-1} M(T_0, T_1) \Bigl(C_g^0(T_0, T_1)^p \\ {} + C_g(T_0, T_1)^p \norm{\mathbf u}_{\mathsf X^p(T_0, T_1)}^p\Bigr).
\end{multline}

\item\label{item:G-cont-x} If $p < +\infty$ and in addition Assumption~\ref{assumption:lambda-including-lambda-min} is satisfied, then, for every $\mathbf u \in \mathsf X^p(T_0, T_1)$, the function $x \mapsto \mathbf G(\cdot, x, \mathbf u)$ is a continuous function defined on $[0, 1]$ and taking values in $\mathsf Y^p(T_0, T_1)$. Moreover, we have
\begin{multline}
\label{eq:estim-G-cont-x}
\sup_{x \in [0, 1]} \norm{\mathbf G(\cdot, x, \mathbf u)}_{\mathsf Y^p(T_0, T_1)}^p \leq (2(T_1 - T_0))^{p-1} \frac{M(T_0, T_1)}{\lambda_{\min}} \Bigl(C_g^0(T_0, T_1)^p \\ {} + C_g(T_0, T_1)^p \norm{\mathbf u}_{\mathsf X^p(T_0, T_1)}^p\Bigr).
\end{multline}

\item\label{item:G-cont-Linfty} If $p = +\infty$, for every $\mathbf u \in \mathsf X^\infty(T_0, T_1)$ and $q \in [1, +\infty)$, the function $t \mapsto \mathbf G(t, \cdot, \mathbf u)$ defined on $[T_0, T_1]$ and taking values in $\overline{\mathsf Y}^q$ is continuous. If in addition Assumption~\ref{assumption:lambda-including-lambda-min} is satisfied, then, for every $q \in [1, +\infty)$, the function $x \mapsto \mathbf G(\cdot, x, \mathbf u)$ defined on $[0, 1]$ and taking values in $\mathsf Y^q(T_0, T_1)$ is continuous.
\end{enumerate}
\end{lemma}

\begin{proof}
Consider the function $\mathbf H\colon (T_0, T_1) \times (0, 1) \times \mathsf X^p(T_0, T_1) \to \mathbb R^N$ defined by
\begin{equation}\label{eq:def-Hi}
H_i(t, x, \mathbf u) = g_i(t, x, \mathbf u_{|t}) \qquad \text{ for } i \in \llbracket 1, N\rrbracket.
\end{equation}
Fix $\mathbf u \in \mathsf X^p(T_0, T_1)$. By Assumption~\ref{assump:g}\ref{assump:g-measurable}, $\mathbf H(\cdot, \cdot, \mathbf u)$ is measurable and, for almost every $t \in (T_0, T_1)$, we have $\mathbf u_{|t} \in \overline{\mathsf Y}^p$. Hence, by \eqref{eq:estim-gt-u}, we have
\begin{equation}\label{eq:g}
\norm{\mathbf g(t, \cdot, \mathbf u_{|t})}_{\overline{\mathsf Y}^p} \leq \norm{\mathbf g(t, \cdot, \mathbf 0)}_{\overline{\mathsf Y}^p} + c_g(t) \norm{\mathbf u_{|t}}_{\overline{\mathsf Y}^p}.
\end{equation}
We then deduce that $\mathbf H(\cdot, \cdot, \mathbf u) \in \mathsf X^p(T_0, T_1)$ and
\begin{subequations}
\label{eqs:H-estims}
\begin{alignat}{2}
\norm{\mathbf H(\cdot, \cdot, \mathbf u)}_{\mathsf X^p(T_0, T_1)}^p & \leq 2^{p-1} \left(C_g^0(T_0, T_1)^p + C_g(T_0, T_1)^p \norm{\mathbf u}_{\mathsf X^p(T_0, T_1)}^p\right), & \quad & \text{ if } p < +\infty, \label{eq:H-estim} \\
\norm{\mathbf H(\cdot, \cdot, \mathbf u)}_{\mathsf X^\infty(T_0, T_1)} & \leq C_g^0(T_0, T_1) + C_g(T_0, T_1) \norm{\mathbf u}_{\mathsf X^\infty(T_0, T_1)}, & & \text{ if } p = +\infty. \label{eq:H-estim-infty}
\end{alignat}
\end{subequations}

We claim that, for every $i \in \llbracket 1, N\rrbracket$ and $\mathbf u \in \mathsf X^p(T_0, T_1)$, the function $(s, t, x) \mapsto H_i(s, \Phi_i(s, t, x),\allowbreak \mathbf u)$ is measurable. For that purpose, define $f\colon \mathbb R^3 \to \mathbb R^3$ by $f(s, t, y) = (s, t,\allowbreak \Phi_i(t, s, y))$ and notice that $f$ is invertible, with $f^{-1}(s, t, x) = (s, t, \Phi_i(s, t, x))$. Let $\varphi\colon \mathbb R^3 \to \mathbb R$ be given by $\varphi(s, t, y) = \mathbbm 1_A(s, t, y) H_i(\pi_{13}(s, t, y), \mathbf u)$, where $A = \{(s, t, y) \in [T_0, T_1] \times [T_0, T_1] \times [0, 1] \suchthat \Phi_i(s, t, 0) \leq y \leq \Phi_i(s, t, 1)\}$ and $\pi_{13}\colon \mathbb R^3 \to \mathbb R^2$ is the projection onto the first and third coordinates. The claim follows by applying Proposition~\ref{prop:Evans-Gariepy}\ref{item:EG-measurable}. We deduce that $(t, x) \mapsto G_i(t, x, \mathbf u)$ is also measurable since
\begin{equation}
\label{eq:G-in-terms-of-H}
G_i(t, x, \mathbf u) = \int_{\tau_i^\ast(t, x)}^t H_i(s, \Phi_i(s, t, x), \mathbf u) \diff s.
\end{equation}

Let us prove \ref{item:G-in-Lp}. For $p < +\infty$, using \eqref{eq:G-in-terms-of-H}, we have
\begin{equation}
\label{eq:estim-integral-G}
\begin{aligned}
\int_{T_0}^{T_1} \int_0^1 \abs*{\mathbf G(t, x, \mathbf u)}^p \diff x \diff t & = \sum_{i=1}^N \int_{T_0}^{T_1} \int_0^1 \abs*{\int_{\tau_i^\ast(t, x)}^t H_i(s, \Phi_i(s, t, x), \mathbf u)\diff s}^p \diff x \diff t \\
& \leq \int_{T_0}^{T_1} (t - T_0)^{p-1} \sum_{i=1}^N \int_0^1 \int_{\tau_i^{\ast}(t, x)}^{t} \abs*{H_i(s, \Phi_i(s, t, x), \mathbf u)}^p \diff s \diff x \diff t.
\end{aligned}
\end{equation}
For fixed $i \in \llbracket 1, N\rrbracket$ and $t \in [T_0, T_1]$, we set $f\colon \mathbb R^2 \to \mathbb R^2$ by $f(s, y) = (s, \Phi_i(t, s, y))$ and we remark that $f$ is invertible, with $f^{-1}(s, x) = (s, \Phi_i(s, t, x))$. We also define $\varphi(s, y) = \mathbbm 1_A(s, y) \abs*{H_i(s, y, \mathbf u)}^p$, where $A = \{(s, y) \in [T_0, t] \times [0, 1] \suchthat \tau_i^\ast(s, y) \leq s \leq t \text{ and } \Phi_i(s, t, 0) \leq y \leq \Phi_i(s, t, 1)\}$. Then, by Proposition~\ref{prop:Evans-Gariepy}\ref{item:EG-change-of-vars} and Lemma~\ref{lemma:Phii-Partial}\ref{item:Phii-Partial3}, we obtain that
\[
\int_0^1 \int_{\tau_i^{\ast}(t, x)}^{t} \abs*{H_i(s, \Phi_i(s, t, x), \mathbf u)}^p \diff s \diff x \leq M(T_0, t) \int_{T_0}^t \int_0^1 \abs*{H_i(s, x, \mathbf u)}^p \diff x \diff s.
\]
Summing over $i \in \llbracket 1, N\rrbracket$ and using \eqref{eq:H-estim}, we get
\begin{align*}
\sum_{i=1}^N \int_0^1 \int_{\tau_i^{\ast}(t, x)}^{t} \abs*{H_i(s, \Phi_i(s, t, x), \mathbf u)}^p \diff s \diff x & \leq M(T_0, t) \norm{\mathbf H(\cdot, \cdot, \mathbf u)}_{\mathsf X^p(T_0, t)}^p \\
& \leq 2^{p-1} M(T_0, t) \left(C_g^0(T_0, t)^p + C_g(T_0, t)^p \norm{\mathbf u}_{\mathsf X^p(T_0, t)}^p\right).
\end{align*}
Combining the above with \eqref{eq:estim-integral-G}, we deduce \eqref{eq:G-in-Lp}. In the case $p = +\infty$, Estimate \eqref{eq:G-in-Linfty} follows immediately from \eqref{eq:G-in-terms-of-H} and \eqref{eq:H-estim-infty}.

Let us now show \ref{item:G-Lipschitz}. We consider first the case $p < +\infty$. Take $\mathbf u_1, \mathbf u_2 \in \mathsf X^p(T_0, T_1)$ and set $\mathbf w_j = \mathbf G(\cdot, \cdot, \mathbf u_j)$ for $j \in \{1, 2\}$. Then, for every $i \in \llbracket 1, N\rrbracket$ and almost every $(t, x) \in (T_0, T_1) \times (0, 1)$, we have, by using Hölder's inequality, that
\begin{multline*}
\int_{T_0}^{T_1} \int_0^1 \abs{w_{1, i}(t, x) - w_{2, i}(t, x)}^p \diff x \diff t \\ \leq (T_1 - T_0)^{p-1} \int_{T_0}^{T_1} \int_0^1 \int_{\tau_i^\ast(t, x)}^t \abs*{H_i(s, \Phi_i(s, t, x), \mathbf u_1) - H_i(s, \Phi_i(s, t, x), \mathbf u_2)}^p \diff s \diff x \diff t.
\end{multline*}
By performing a similar change of variables to above, we deduce that
\begin{multline}
\int_{T_0}^{T_1} \int_0^1 \abs{w_{1, i}(t, x) - w_{2, i}(t, x)}^p \diff x \diff t \\ \leq (T_1 - T_0)^{p} M(T_0, T_1) \int_{T_0}^{T_1} \int_0^1 \abs*{H_i(s, y, \mathbf u_1) - H_i(s, y, \mathbf u_2)}^p \diff y \diff s.
\label{eq:estim-diff-w}
\end{multline}
Summing over $i \in \llbracket 1, N\rrbracket$ and using Assumption~\ref{assump:g}\ref{assump:g-Lip}, we get
\[
\norm{\mathbf w_1 - \mathbf w_2}_{\mathsf X^p(T_0, T_1)}^p \leq (T_1 - T_0)^{p} M(T_0, T_1) \int_{T_0}^{T_1} C_g(s)^p \norm{{\mathbf{u}_1}_{|s} - {\mathbf{u}_2}_{|s}}_{\overline{\mathsf Y}^p}^p \diff s,
\]
yielding the conclusion of \ref{item:G-Lipschitz}.

Let us now prove \ref{item:G-Lipschitz} in the case $p = +\infty$. Take $\mathbf u_1, \mathbf u_2 \in \mathsf X^\infty(T_0, T_1)$ and set $\mathbf w_j = \mathbf G(\cdot, \cdot, \mathbf u_j) \in \mathsf X^\infty(T_0, T_1)$ for $j \in \{1, 2\}$. Proceeding as before, we deduce that, for every $p \in [1, +\infty)$, \eqref{eq:estim-diff-w} holds. Taking the power $\frac{1}{p}$ in \eqref{eq:estim-diff-w}, letting $p \to +\infty$ and taking the maximum over $i \in \llbracket 1, N\rrbracket$, we deduce that
\begin{equation}
\label{eq:estim-w-Linfty}
\norm{\mathbf w_1 - \mathbf w_2}_{\mathsf X^\infty(T_0, T_1)} \leq (T_1 - T_0) \norm{\mathbf H(\cdot, \cdot, \mathbf u_1) - \mathbf H(\cdot, \cdot, \mathbf u_2)}_{X_\infty(T_0, T_1)}.
\end{equation}
Moreover, using Assumption~\ref{assump:g}\ref{assump:g-Lip}, we deduce that
\begin{align*}
\norm{\mathbf H(\cdot, \cdot, \mathbf u_1) - \mathbf H(\cdot, \cdot, \mathbf u_2)}_{X_\infty(T_0, T_1)} & = \sup_{t \in (T_0, T_1)} \norm{\mathbf g(t, \cdot, \mathbf{u_1}_{|t}) - \mathbf g(t, \cdot, \mathbf{u_2}_{|t})}_{\overline{\mathsf Y}^\infty} \\
& \leq \sup_{t \in (T_0, T_1)} c_g(t) \norm{\mathbf{u_1}_{|t} - \mathbf{u_2}_{|t}}_{\overline{\mathsf Y}^\infty} \\
& \leq C_g(T_0, T_1) \norm{\mathbf u_1 - \mathbf u_2}_{\mathsf X^\infty(T_0, T_1)},
\end{align*}
and the conclusion follows by combining with \eqref{eq:estim-w-Linfty}.

We now prove the continuity of the map $t \mapsto \mathbf G(t, \cdot, \mathbf u)$ in the case $p < +\infty$ stated in \ref{item:G-cont-t}. Let $T_0 \leq t^\prime \leq t \leq T_1$ and $i \in \llbracket 1, N\rrbracket$. We have
\begin{align}
& \int_0^1 \abs*{G_i(t, x, \mathbf u) - G_i(t^\prime, x, \mathbf u)}^p \diff x \notag \\
{} = {} & \int_0^1 \abs*{\int_{\tau_i^\ast(t, x)}^t H_i(s, \Phi_i(s, t, x), \mathbf u) \diff s - \int_{\tau_i^\ast(t^\prime, x)}^{t^\prime} H_i(s, \Phi_i(s, t^\prime, x), \mathbf u) \diff s }^p \diff x \displaybreak[0] \notag \\
{} = {} & \int_0^1 \Biggl\lvert \int_{t^\prime}^t H_i(s, \Phi_i(s, t, x), \mathbf u) \diff s  - \int_{\tau_i^\ast(t^\prime, x)}^{\tau_i^\ast(t, x)} H_i(s, \Phi_i(s, t^\prime, x), \mathbf u) \diff s \notag \\
& \hphantom{\int_0^1 \Biggl\lvert} + \int_{\tau_i^\ast(t, x)}^{t^\prime} \left[H_i(s, \Phi_i(s, t, x), \mathbf u) - H_i(s, \Phi_i(s, t^\prime, x), \mathbf u)\right] \diff s \Biggr\rvert^p \diff x  \displaybreak[0] \notag \\
{} \leq {} & (3(T_1 - T_0))^{p-1} \int_0^1 \int_{t^\prime}^t \abs*{H_i(s, \Phi_i(s, t, x), \mathbf u)}^p \diff s \diff x \notag \\
& + (3(T_1 - T_0))^{p-1}\int_0^1 \int_{\tau_i^\ast(t^\prime, x)}^{\tau_i^\ast(t, x)} \abs*{H_i(s, \Phi_i(s, t^\prime, x), \mathbf u)}^p \diff s \diff x \notag \\
& + (3(T_1 - T_0))^{p-1} \int_0^1 \abs*{\int_{\tau_i^\ast(t, x)}^{t^\prime} \abs*{H_i(s, \Phi_i(s, t, x), \mathbf u) - H_i(s, \Phi_i(s, t^\prime, x), \mathbf u)}^p \diff s} \diff x. \label{eq:intermediate-estim-G-cont-t}
\end{align}
In order to handle the first two integral terms in the above equation, we apply Proposition~\ref{prop:Evans-Gariepy} to
\[
\int_0^1 \int_{T_0}^{T_1} \abs*{H_i(s, \Phi_i(s, t_\ast, x), \mathbf u)}^p \mathbbm 1_{A_{t, t^\prime}}(s, \Phi_i(s, t_\ast, x)) \diff s \diff x
\]
for any measurable subset $A_{t, t^\prime}$ of $(T_0, T_1) \times (0, 1)$ and $t_\ast \in \{t, t^\prime\}$. We then obtain
\begin{multline*}
\int_0^1 \int_{T_0}^{T_1} \abs*{H_i(s, \Phi_i(s, t_\ast, x), \mathbf u)}^p \mathbbm 1_{A_{t, t^\prime}}(s, \Phi_i(s, t_\ast, x)) \diff s \diff x \\ \leq (T_1 - T_0) M(T_0, T_1) \int_0^1 \int_{T_0}^{T_1} \abs*{H_i(s, y, \mathbf u)}^p \mathbbm 1_{A_{t, t^\prime}}(s, y) \diff s \diff y,
\end{multline*}
and the latter integral converges to $0$ as $\abs{t - t^\prime} \to 0$ if the Lebesgue measure of $A_{t, t^\prime}$ goes to $0$ as $\abs{t - t^\prime} \to 0$.

For the first integral in the right-hand side of \eqref{eq:intermediate-estim-G-cont-t}, we have $t_\ast = t$ and
\[
A_{t, t^\prime} = \{(s, y) \in [T_0, T_1] \times [0, 1] \suchthat t^\prime \leq s \leq t \text{ and } \exists\ x \in [0, 1] \text{ s.t.\ } y = \Phi_i(s, t, x)\}.
\]
Clearly, $A_{t, t^\prime} \subset [t^\prime, t] \times [0, 1]$, hence its measure tends to $0$ as $\abs{t - t^\prime} \to 0$.

For the second integral in the right-hand side of \eqref{eq:intermediate-estim-G-cont-t}, we have $t_\ast = t^\prime$ and
\begin{align*}
A_{t, t^\prime} & = \{(s, y) \in [T_0, T_1] \times [0, 1] \suchthat \exists\ x \in [0, 1] \text{ s.t.\ } y = \Phi_i(s, t^\prime, x) \text{ and } \tau_i^\ast(t^\prime, x) \leq s \leq \tau_i^\ast(t, x)\} \\
& = \{(s, y) \in [T_0, T_1] \times [0, 1] \suchthat \tau_i^\ast(t^\prime, \Phi_i(t^\prime, s, y)) \leq s \leq \tau_i^\ast(t, \Phi_i(t^\prime, s, y))\}.
\end{align*}
Recalling that $\tau_i^\ast$ is uniformly continuous, we have that
\[
\lim_{\abs{t - t^\prime} \to 0} \sup_{(s, y) \in [T_0, T_1] \times [0, 1]} \abs*{\tau_i^\ast(t, \Phi_i(t^\prime, s, y)) - \tau_i^\ast(t^\prime, \Phi_i(t^\prime, s, y))} = 0,
\]
and thus the measure of $A_{t, t^\prime}$ goes to $0$ as $\abs{t - t^\prime} \to 0$.

We are thus left to treat the third integral in the right-hand side of \eqref{eq:intermediate-estim-G-cont-t}. For every $\widetilde H_i \in \mathcal C([T_0, T_1] \times [0, 1], \mathbb R)$, we have
\begin{align*}
& \int_0^1 \abs*{\int_{\tau_i^\ast(t, x)}^{t^\prime} \abs*{H_i(s, \Phi_i(s, t, x), \mathbf u) - H_i(s, \Phi_i(s, t^\prime, x), \mathbf u)}^p \diff s} \diff x \\
{} \leq {} & 3^{p-1} \int_0^1 \int_{T_0}^{T_1} \abs*{H_i(s, \Phi_i(s, t, x), \mathbf u) - \widetilde H_i(s, \Phi_i(s, t, x))}^p \diff s \diff x \\
& + 3^{p-1} \int_0^1 \int_{T_0}^{T_1} \abs*{\widetilde H_i(s, \Phi_i(s, t, x)) - \widetilde H_i(s, \Phi_i(s, t^\prime, x))}^p \diff s \diff x \\
& + 3^{p-1} \int_0^1 \int_{T_0}^{T_1} \abs*{\widetilde H_i(s, \Phi_i(s, t^\prime, x)) - H_i(s, \Phi_i(s, t^\prime, x), \mathbf u)}^p \diff s \diff x.
\end{align*}
The conclusion follows by proceeding as in the proof of Lemma~\ref{lemma:U}\ref{item:U-cont-t}, taking $\widetilde H_i$ as a continuous approximation of $H_i(\cdot, \cdot, \mathbf u)$ and using appropriately Proposition~\ref{prop:Evans-Gariepy}.

As for the estimate \eqref{eq:estim-G-cont-t}, note that, for $i \in \llbracket 1, N\rrbracket$, $t \in [T_0, T_1]$, and $\mathbf u \in \mathsf X^p(T_0, T_1)$, we have
\begin{align*}
\int_0^1 \abs*{G_i(t, x, \mathbf u)}^p \diff x & = \int_0^1 \abs*{\int_{\tau_i^\ast(t, x)}^t H_i(s, \Phi_i(s, t, x), \mathbf u) \diff s}^p \diff x \\
& \leq (T_1 - T_0)^{p-1} \int_0^1 \int_{T_0}^{T_1} \abs*{H_i(s, \Phi_i(s, t, x), \mathbf u)}^p \diff s \diff x,
\end{align*}
and the conclusion follows by summing over $i \in \llbracket 1, N\rrbracket$, using \eqref{eq:H-estim} and Proposition~\ref{prop:Evans-Gariepy}, and taking the supremum over $t \in [T_0, T_1]$.

We turn to the proof of \ref{item:G-cont-x}. Let $0 \leq x^\prime \leq x \leq 1$ and $i \in \llbracket 1, N\rrbracket$. We have
\begin{align}
& \int_{T_0}^{T_1} \abs*{G_i(t, x, \mathbf u) - G_i(t, x^\prime, \mathbf u)}^p \diff t \notag \\
{} = {} & \int_{T_0}^{T_1} \abs*{\int_{\tau_i^\ast(t, x)}^t H_i(s, \Phi_i(s, t, x), \mathbf u) \diff s - \int_{\tau_i^\ast(t, x^\prime)}^{t} H_i(s, \Phi_i(s, t, x^\prime), \mathbf u) \diff s }^p \diff t \displaybreak[0] \notag \\
{} = {} & \int_{T_0}^{T_1} \Biggl\lvert \int_{\tau_i^\ast(t, x)}^{\tau_i^\ast(t, x^\prime)} H_i(s, \Phi_i(s, t, x), \mathbf u) \diff s \notag \\
& \hphantom{\int_{T_0}^{T_1} \Biggl\lvert} + \int_{\tau_i^\ast(t, x^\prime)}^{t} \left[H_i(s, \Phi_i(s, t, x), \mathbf u) - H_i(s, \Phi_i(s, t, x^\prime), \mathbf u)\right] \diff s \Biggr\rvert^p \diff t \displaybreak[0] \notag \\
{} \leq {} & (2(T_1-T_0))^{p-1} \int_{T_0}^{T_1} \int_{\tau_i^\ast(t, x)}^{\tau_i^\ast(t, x^\prime)} \abs*{H_i(s, \Phi_i(s, t, x), \mathbf u)}^p \diff s \diff t \notag \\
& + (2(T_1-T_0))^{p-1} \int_{T_0}^{T_1} \abs*{\int_{\tau_i^\ast(t, x^\prime)}^{t} \abs*{H_i(s, \Phi_i(s, t, x), \mathbf u) - H_i(s, \Phi_i(s, t, x^\prime), \mathbf u)}^p \diff s} \diff t. \label{eq:intermediate-estim-G-cont-x}
\end{align}
We first handle the first integral in the right-hand side of \eqref{eq:intermediate-estim-G-cont-x}, which we rewrite as
\begin{equation}
\label{eq:B_x_xprime}
\int_{T_0}^{T_1} \int_{T_0}^{T_1} \abs*{H_i(s, \Phi_i(s, t, x), \mathbf u)}^p \mathbbm 1_{B_{x, x^\prime}}(s, \Phi_i(s, t, x)) \diff s \diff t,
\end{equation}
where
\begin{align*}
B_{x, x^\prime} & = \{(s, y) \in [T_0, T_1] \times [0, 1] \suchthat \exists\ t \in [T_0, T_1] \text{ s.t.\ } y = \Phi_i(s, t, x) \text{ and } \tau_i^\ast(t, x) \leq s \leq \tau_i^\ast(t, x^\prime)\} \\
& = \{(s, y) \in [T_0, T_1] \times [0, 1] \suchthat \exists\ t \in [T_0, T_1] \text{ s.t.\ } x = \Phi_i(t, s, y) \text{ and } \tau_i^\ast(t, x) \leq s \leq \tau_i^\ast(t, x^\prime)\}.
\end{align*}
Thanks to Assumption~\ref{assumption:lambda-including-lambda-min}, for every $(s, y) \in [T_0, T_1] \times [0, 1]$, the map $t \mapsto \Phi_i(t, s, y)$ is bi-Lipschitz, and we denote its inverse by $x \mapsto \Psi_i(x, s, y)$. We can then rewrite $B_{x, x^\prime}$ as
\begin{equation}
\label{eq:charact-B_x_xprime}
B_{x, x^\prime} = \{(s, y) \in [T_0, T_1] \times [0, 1] \suchthat \tau_i^\ast(\Psi_i(x, s, y), x) \leq s \leq \tau_i^\ast(\Psi_i(x, s, y), x^\prime)\}.
\end{equation}
Applying Proposition~\ref{prop:Evans-Gariepy}, we obtain from \eqref{eq:B_x_xprime} that
\begin{multline*}
\int_{T_0}^{T_1} \int_{T_0}^{T_1} \abs*{H_i(s, \Phi_i(s, t, x), \mathbf u)}^p \mathbbm 1_{B_{x, x^\prime}}(s, \Phi_i(s, t, x)) \diff s \diff t \\ \leq \frac{M(T_0, T_1)}{\lambda_{\min}} \int_{T_0}^{T_1} \int_{0}^{1} \abs*{H_i(s, y, \mathbf u)}^p \mathbbm 1_{B_{x, x^\prime}}(s, y) \diff y \diff s.
\end{multline*}
As in the proof of \ref{item:G-cont-t}, one can show using \eqref{eq:charact-B_x_xprime} that the Lebesgue measure of $B_{x, x^\prime}$ converges to $0$ as $\abs{x - x^\prime} \to 0$. This implies that the first integral in the right-hand side of \eqref{eq:intermediate-estim-G-cont-x} converges to $0$ as $\abs{x - x^\prime} \to 0$. The second integral in the right-hand side of \eqref{eq:intermediate-estim-G-cont-x} can be treated exactly as the third integral in the right-hand side of \eqref{eq:intermediate-estim-G-cont-t}, by approximating $H_i(\cdot, \cdot, \mathbf u)$ by a continuous function and suitably applying Proposition~\ref{prop:Evans-Gariepy}.

As for the estimate \eqref{eq:estim-G-cont-x}, note that, for $i \in \llbracket 1, N\rrbracket$, $x \in [0, 1]$, and $\mathbf u \in \mathsf X^p(T_0,T_1)$, we have
\begin{align*}
\int_{T_0}^{T_1} \abs*{G_i(t, x, \mathbf u)}^p \diff t & = \int_{T_0}^{T_1} \abs*{\int_{\tau_i^\ast(t, x)}^t H_i(s, \Phi_i(s, t, x), \mathbf u) \diff s}^p \diff t \\
& \leq (T_1-T_0)^{p-1} \int_{T_0}^{T_1}\int_{T_0}^{T_1} \abs*{H_i(s, \Phi_i(s, t, x), \mathbf u)}^p \diff s \diff t,
\end{align*}
and the conclusion follows by summing over $i \in \llbracket 1, N\rrbracket$, using \eqref{eq:H-estim} and Proposition~\ref{prop:Evans-Gariepy}, and taking the supremum over $x \in [0, 1]$.

To prove \ref{item:G-cont-Linfty}, notice that the arguments provided to prove \ref{item:G-cont-t} and \ref{item:G-cont-x} do not involve Assumption~\ref{assump:g}\ref{assump:g-Lip}, hence the conclusion of \ref{item:G-cont-Linfty} is a consequence of the inclusion $\overline{\mathsf Y}^\infty \subset \overline{\mathsf Y}^q$ for every $q \in [1, +\infty)$.
\end{proof}

Gathering Lemmas~\ref{lemma:U}, \ref{lemma:V}, and \ref{lemma:G}, we obtain at once the main result of this subsection.

\begin{proposition}
\label{prop:Upsilon}
Let $p \in [1, +\infty]$, $T_0, T_1 \in \mathbb R$ with $T_0 < T_1$, $\mathbf u_0 \in \overline{\mathsf Y}^p$, and $\mathbf v \in \mathsf Y^p(T_0, T_1)$. Suppose that Assumptions~\ref{assumption:lambda} and \ref{assump:g} hold. Consider the function $\Upsilon_{T_0}^{T_1}\colon (T_0, T_1) \times (0, 1) \times \mathsf X^p(T_0,T_1) \to \mathbb R^N$ defined by \eqref{eq:def-psi-T} and let
\begin{align}
\mathfrak A_p & = \begin{dcases*}
M(T_0, T_1)^{\frac{1}{p}} \left[\norm{\mathbf u_0}_{\overline{\mathsf Y}^p} + \lambda_{\max}^{1/p} \norm{\mathbf v}_{\mathsf Y^p(T_0, T_1)} + (2(T_1 - T_0))^{1 - \frac{1}{p}} C^0_g(T_0, T_1)\right], & if $p < +\infty$, \\
\max\left(\norm{\mathbf u_0}_{\overline{\mathsf Y}^\infty}, \norm{\mathbf v}_{\mathsf Y^\infty(T_0, T_1)}\right) + (T_1 - T_0) C^0_g(T_0, T_1) & if $p = +\infty$,
\end{dcases*}
\label{eq:mathfrak-A} \displaybreak[0] \\
\mathfrak B_p & = 
\begin{dcases*}
(2 (T_1 - T_0))^{1 - \frac{1}{p}} M(T_0, T_1)^{\frac{1}{p}}  C_g(T_0, T_1), & if $p < +\infty$, \\
(T_1 - T_0) C_g(T_0, T_1), & if $p = +\infty$,
\end{dcases*}
\label{eq:mathfrak-B}
\end{align}
where $M(T_0, T_1)$ is defined in Assumption~\ref{assumption:lambda}\ref{assumption:lambda-Lipschitz-x}. Then the following assertions hold.
\begin{enumerate}
\item\label{item:Psi-in-Lp} For every $\mathbf u \in \mathsf X^p(T_0, T_1)$, we have $\Upsilon_{T_0}^{T_1}(\cdot, \cdot, \mathbf u) \in \mathsf X^p(T_0, T_1)$ and
\begin{subequations}
\begin{align}
\label{eq:Upsilon-in-Lp}
\norm*{\Upsilon_{T_0}^{T_1}(\cdot, \cdot, \mathbf u)}_{\mathsf X^p(T_0, T_1)} & \leq (T_1 - T_0)^{\frac{1}{p}} \mathfrak A_p + \mathfrak B_p \left[\int_{T_0}^{T_1} \norm{\mathbf u}_{\mathsf X^p(T_0, t)}^p \diff t\right]^{\frac{1}{p}}, & & \text{ if } p < +\infty, \displaybreak[0] \\
\norm*{\Upsilon_{T_0}^{T_1}(\cdot, \cdot, \mathbf u)}_{\mathsf X^\infty(T_0, T_1)} & \leq \mathfrak A_\infty + \mathfrak B_\infty \norm{\mathbf u}_{\mathsf X^\infty(T_0, T_1)}, & & \text{ if } p = +\infty.
\end{align}
\end{subequations}

\item\label{item:Psi-Lipschitz} For every $\mathbf u_1, \mathbf u_2 \in \mathsf X^p(T_0, T_1)$, we have
\[
\norm*{\Upsilon_{T_0}^{T_1}(\cdot, \cdot, \mathbf u_1) - \Upsilon_{T_0}^{T_1}(\cdot, \cdot, \mathbf u_2)}_{\mathsf X^p(T_0, T_1)} \leq (T_1 - T_0) M(T_0, T_1)^{1/p} C_g(T_0, T_1) \norm*{\mathbf u_1 - \mathbf u_2}_{\mathsf X^p(T_0, T_1)},
\]
with $M(T_0, T_1)^{1/p} = 1$ if $p = +\infty$.

\item\label{item:Psi-cont-t} If $p < +\infty$, then, for every $\mathbf u \in \mathsf X^p(T_0, T_1)$, the function $t \mapsto \Upsilon_{T_0}^{T_1}(t, \cdot, \mathbf u)$ is a continuous function defined on $[T_0, T_1]$ and taking values in $\overline{\mathsf Y}^p$. Moreover, we have
\begin{equation}
\label{eq:estim-Psi-cont-t}
\sup_{t \in [T_0, T_1]} \norm{\Upsilon_{T_0}^{T_1}(t, \cdot, \mathbf u)}_{\overline{\mathsf Y}^p} \leq \mathfrak A_p + \mathfrak B_p \norm{\mathbf u}_{\mathsf X^p(T_0, T_1)}.
\end{equation}

\item\label{item:Psi-cont-x} If $p < +\infty$ and in addition Assumption~\ref{assumption:lambda-including-lambda-min} is satisfied, then, for every $\mathbf u \in \mathsf X^p(T_0, T_1)$, the function $x \mapsto \Upsilon_{T_0}^{T_1}(\cdot, x, \mathbf u)$ is a continuous function defined on $[0, 1]$ and taking values in $\mathsf Y^p(T_0, T_1)$. Moreover, we have
\begin{equation}
\label{eq:estim-Psi-cont-x}
\sup_{x \in [0, 1]} \norm{\Upsilon_{T_0}^{T_1}(\cdot, x, \mathbf u)}_{\mathsf Y^p(T_0, T_1)} \leq \lambda_{\min}^{-1/p} \left[\mathfrak A_p + \mathfrak B_p \norm{\mathbf u}_{\mathsf X^p(T_0, T_1)}\right].
\end{equation}

\item If $p = +\infty$, for every $\mathbf u \in \mathsf X^\infty$ and $q \in [1, +\infty)$, the function $t \mapsto \Upsilon_{T_0}^{T_1}(t, \cdot, \mathbf u)$ defined on $[T_0, T_1]$ and taking values in $\overline{\mathsf Y}^q$ is continuous. If in addition Assumption~\ref{assumption:lambda-including-lambda-min} is satisfied, then, for every $q \in [1, +\infty)$, the function $x \mapsto \Upsilon_{T_0}^{T_1}(\cdot, x, \mathbf u)$ defined on $[0, 1]$ and taking values in $\mathsf Y^q(T_0, T_1)$ is continuous.
\end{enumerate}
\end{proposition}

\begin{proof}
Note that \ref{item:Psi-Lipschitz} is an immediate consequence of \eqref{eq:def-psi-T} and Lemma~\ref{lemma:G}\ref{item:G-Lipschitz}. To prove \ref{item:Psi-in-Lp}, in the case $p < +\infty$, we use \eqref{eq:def-psi-T} and combine it with \eqref{eq:U-in-Lp}, \eqref{eq:V-in-Lp}, and \eqref{eq:G-in-Lp} to deduce that
\begin{multline*}
\norm*{\Upsilon_{T_0}^{T_1}(\cdot, \cdot, \mathbf u)}_{\mathsf X^p(T_0, T_1)} \leq ((T_1 - T_0) M(T_0, T_1))^{\frac{1}{p}} \Bigl[\norm{\mathbf u_0}_{\overline{\mathsf Y}^p} + \lambda_{\max}^{1/p} \norm{\mathbf v}_{\mathsf Y^p(T_0, T_1)}  \Bigr] \\ {} + (2 (T_1 - T_0))^{1 - \frac{1}{p}} M(T_0, T_1)^{\frac{1}{p}} \left[\int_{T_0}^{T_1}\left(C_g^0(T_0, t)^p + C_g(T_0, t)^p \norm{\mathbf u}_{\mathsf X^p(T_0, t)}^p\right) \diff t\right]^{\frac{1}{p}},
\end{multline*}
yielding \eqref{eq:Upsilon-in-Lp}, and the case $p = +\infty$ can be treated by similar arguments, noticing that the supports of $\mathbf U$ and $\mathbf V$ are disjoint. The rest of the argument is immediate using \eqref{eq:def-psi-T} and, for \ref{item:Psi-cont-t} and \ref{item:Psi-cont-x}, the inequality
\[
(C_g^0(T_0, T_1)^p + C_g(T_0, T_1)^p \norm{\mathbf u}_{\mathsf X^p(T_0, T_1)}^p)^{1/p} \leq C_g^0(T_0, T_1) + C_g(T_0, T_1) \norm{\mathbf u}_{\mathsf X^p(T_0, T_1)}. \qedhere
\]
\end{proof}

As a consequence of the above proposition, we have the following corollary after noticing that a mild solution of $\Sigma(\Lambda, \mathbf g)$ satisfies $\mathbf u = \Upsilon_{T_0}^{T_1}(\cdot, \cdot, \mathbf u)$.

\begin{corollary}[Hidden regularity for mild solutions of $\Sigma(\Lambda, \mathbf g)$]
\label{coro:continuous}
Let $p \in [1, +\infty]$, $T_0, T_1 \in \mathbb R$ with $T_0 < T_1$, $\mathbf u_0 \in \overline{\mathsf Y}^p$, and $\mathbf v \in \mathsf Y^p(T_0, T_1)$. Suppose that Assumptions~\ref{assumption:lambda} and \ref{assump:g} hold. Assume that $\mathbf u \in \mathsf X^p(T_0, T_1)$ is a mild solution of $\Sigma(\Lambda, \mathbf g)$ with initial condition $\mathbf u_0$ and boundary condition $\mathbf v$. If $p<+\infty$, then $t \mapsto \mathbf u_{|t}$ belongs to $\mathcal C([T_0, T_1], \overline{\mathsf Y}^p)$ and, if in addition Assumption~\ref{assumption:lambda-including-lambda-min} is satisfied, then $x \mapsto \mathbf u_{|x}$ belongs to $\mathcal C([0, 1], \mathsf Y^p(T_0, T_1))$. If $p = +\infty$, then, for every $q\in [1,+\infty)$, $t \mapsto \mathbf u_{|t}$ belongs to $\mathcal C([T_0, T_1], \overline{\mathsf Y}^q)$ and takes values in $\overline{\mathsf Y}^\infty$; if in addition Assumption~\ref{assumption:lambda-including-lambda-min} is satisfied, then $x \mapsto \mathbf u_{|x}$ belongs to $\mathcal C([0, 1], \mathsf Y^q(T_0, T_1))$ and takes values in $\mathsf Y^\infty(T_0, T_1)$.
\end{corollary}

\begin{proof}
We only provide an argument for the fact that, if $p = +\infty$, then $\mathbf u_{|t} \in \overline{\mathsf Y}^\infty$ for every $t \in [T_0, T_1]$. Indeed, it follows from the facts that $t \mapsto \mathbf u_{|t}$ belongs to $\mathcal C([T_0, T_1], \overline{\mathsf Y}^q)$ for some $q \in [1, +\infty)$ and $\mathbf u \in \mathsf X^\infty(T_0, T_1)$ that $t \mapsto \mathbf u_{|t}$ is continuous with respect to the weak-$\ast$ topology of $\overline{\mathsf Y}^\infty$, and hence takes values in $\overline{\mathsf Y}^\infty$ for every $t \in [T_0, T_1]$.
\end{proof}

We next provide a technical result which will be useful to derive energy estimates for solutions of \eqref{eq:Hyperbolic} in the case $p < +\infty$.

\begin{lemma}
\label{lemm:estim-cont-t-power-p}
Let $p \in [1, +\infty)$, $T_0, T_1 \in \mathbb R$ with $T_0 < T_1$, $\mathbf u_0 \in \overline{\mathsf Y}^p$, $\mathbf v \in \mathsf Y^p(T_0, T_1)$, and $\mathbf u \in \mathsf X^p(T_0, T_1)$. Suppose that Assumptions~\ref{assumption:lambda} and \ref{assump:g} hold. Then the function $\Upsilon_{T_0}^{T_1}\colon (T_0, T_1) \times (0, 1) \times \mathsf X^p(T_0,T_1) \to \mathbb R^N$ defined by \eqref{eq:def-psi-T} satisfies, for every $\varepsilon > 0$,
\begin{multline*}
\sup_{t \in [T_0, T_1]} \norm{\Upsilon_{T_0}^{T_1}(t, \cdot, \mathbf u)}_{\overline{\mathsf Y}^p}^p \leq (1 + \varepsilon)^{p-1} M(T_0, T_1) \Biggl[\norm{\mathbf u_0}_{\overline{\mathsf Y}^p}^p + \lambda_{\max} \norm{\mathbf v}_{\mathsf Y^p(T_0, T_1)}^p \\ {} + \left(\frac{2(T_1 - T_0)}{\varepsilon}\right)^{p-1} \left(C^0_g(T_0, T_1)^p + C_g(T_0, T_1)^p \norm{\mathbf u}_{\mathsf X^p(T_0, T_1)}^p\right)\Biggr].
\end{multline*}
\end{lemma}

\begin{proof}
Note first that 
\begin{equation}
\label{eq:Jensen}
(a + b)^p \leq (1 + \varepsilon)^{p-1} \left(a^p + \frac{b^p}{\varepsilon^{p-1}}\right) \qquad \text{for every } a, b \in \mathbb R_+,
\end{equation}
which is obtained by applying Jensen's inequality to the convex function $x \mapsto x^p$ and the convex combination $\frac{1}{1 + \varepsilon} a + \frac{\varepsilon}{1 + \varepsilon} \frac{b}{\varepsilon}$ between $a$ and $\frac{b}{\varepsilon}$.

Let $\mathbf w = \Upsilon_{T_0}^{T_1}(\cdot, \cdot, \mathbf u)$, $i \in \llbracket 1, N\rrbracket$, and $(t, x) \in (T_0, T_1) \times (0, 1)$. Using \eqref{eq:def-psi-T} and recalling that, from \eqref{eq:U0}, $U_{i}(t, x) = 0$ if $x < \gamma_i^{T_0}(t)$ and, from \eqref{eq:V}, $V_i(t, x) = 0$ if $x > \gamma_i^{T_0}(t)$, we have
\[
\int_0^1 \abs*{w_i(t, x)}^p \diff x = \int_{0}^{\xi_t} \abs*{V_i(t, x) + G_i(t, x, \mathbf u)}^p \diff x + \int_{\xi_t}^1 \abs*{U_{i}(t, x) + G_i(t, x, \mathbf u)}^p \diff x,
\]
where $\xi_t = \min(\gamma_i^{T_0}(t), 1)$. Using \eqref{eq:Jensen}, we then deduce that
\[
\int_0^1 \abs*{w_i(t, x)}^p \diff x \leq (1 + \varepsilon)^{p-1} \left[\int_{\xi_t}^1 \abs*{U_{i}(t, x)}^p \diff x + \int_{0}^{\xi_t} \abs*{V_i(t, x)}^p \diff x + \frac{1}{\varepsilon^{p-1}} \int_0^1 \abs*{G_i(t, x, \mathbf u)}^p \diff x\right].
\]
The conclusion now follows by summing over $i$ and combining with \eqref{eq:estim-U-cont-t}, \eqref{eq:estim-V-cont-t}, and \eqref{eq:estim-G-cont-t}.
\end{proof}

\subsection{Well-posedness and energy estimates for the open-loop system}
\label{sec:well-posed-mild-ol}

Using the results of the previous section, we will next provide our main results regarding existence and uniqueness of solutions of \eqref{eq:Hyperbolic} for finite $p$. 
For that purpose, we first need two technical results given in the following two lemmas. 

\begin{lemma}[Concatenation of two mild solutions of $\Sigma(\Lambda, \mathbf g)$]
\label{lemma:recollement}
Let $p \in [1, +\infty]$, $T_0, T_1, T_2 \in \mathbb R$ with $T_0 < T_1 < T_2$, $\mathbf u_0 \in \overline{\mathsf Y}^p$, and $\mathbf v \in \mathsf Y^p(T_0, T_2)$. Suppose that Assumptions~\ref{assumption:lambda} and \ref{assump:g} hold. Let $\mathbf u^{(1)}$ be a mild solution of $\Sigma(\Lambda, \mathbf g)$ in $\mathsf X^p(T_0, T_1)$ with initial condition $\mathbf u_0$ and boundary condition $\mathbf v\rvert_{(T_0, T_1)}$, and define $\mathbf u_1 := {\mathbf u^{(1)}}_{|t = T_1} \in \overline{\mathsf Y}^p$. Let $\mathbf u^{(2)}$ be a mild solution of $\Sigma(\Lambda, \mathbf g)$ in $\mathsf X^p(T_1, T_2)$ with initial condition $\mathbf u_1$ and boundary condition $\mathbf v\rvert_{(T_1, T_2)}$. Define $\mathbf u \in \mathsf X^p(T_0, T_2)$ by
\begin{equation}
\label{eq:u-recollement}
\mathbf u(t, x) = \begin{dcases*}
\mathbf u^{(1)}(t, x), & if $t \in (T_0, T_1)$, \\
\mathbf u^{(2)}(t, x), & if $t \in (T_1, T_2)$.
\end{dcases*}
\end{equation}
Then $\mathbf u$ is a mild solution of $\Sigma(\Lambda, \mathbf g)$ in $\mathsf X^p(T_0, T_2)$ with initial condition $\mathbf u_0$ and boundary condition $\mathbf v$.
\end{lemma}

\begin{proof}
By the definition of $\mathbf u$ and using the representation formula \eqref{eq:main-fixed-point} for $\mathbf u^{(1)}$ and $\mathbf u^{(2)}$, one gets at once that, for $i \in \llbracket 1, N\rrbracket$ and almost every $(t, x) \in (T_0, T_2) \times (0, 1)$,
\begin{equation}
\label{eq:ui-recollement}
u_i(t, x) = \begin{dcases*}
u_{0i}(\Phi_i(T_0, t, x)) + \int_{T_0}^t g_i(s, \Phi_i(s, t, x), \mathbf u_{|s}) \diff s, & if $t \in [T_0, T_1]$ and $x \geq \Phi_i(t, T_0, 0)$, \\
v_i\left(\tau_i(t, x)\right) + \int_{\tau_i(t, x)}^{t} g_i(s, \Phi_i(s, t, x), \mathbf u_{|s}) \diff s, & if $t \in [T_0, T_1]$ and $x \leq \Phi_i(t, T_0, 0)$, \\
u_{i}(T_1, \Phi_i(T_1, t, x)) + \int_{T_1}^t g_i(s, \Phi_i(s, t, x), \mathbf u_{|s}) \diff s, & if $t \in [T_1, T_2]$ and $x \geq \Phi_i(t, T_1, 0)$, \\
v_i\left(\tau_i(t, x)\right) + \int_{\tau_i(t, x)}^{t} g_i(s, \Phi_i(s, t, x), \mathbf u_{|s}) \diff s, & if $t \in [T_1, T_2]$ and $x \leq \Phi_i(t, T_1, 0)$.
\end{dcases*}
\end{equation}
We define a subdivision of $[T_0, T_2] \times [0, 1]$ (see Figure~\ref{fig:A1A2A3A4A5}) by considering the subsets
\begin{align*}
A_1 & = \{(t, x) \in [T_0, T_1] \times [0, 1] \suchthat x \geq \Phi_i(t, T_0, 0)\}, \\
A_2 & = \{(t, x) \in [T_0, T_1] \times [0, 1] \suchthat x \leq \Phi_i(t, T_0, 0)\}, \\
A_3 & = \{(t, x) \in [T_1, T_2] \times [0, 1] \suchthat x \geq \Phi_i(t, T_0, 0)\}, \\
A_4 & = \{(t, x) \in [T_1, T_2] \times [0, 1] \suchthat \Phi_i(t, T_1, 0) \leq x \leq \Phi_i(t, T_0, 0)\}, \\
A_5 & = \{(t, x) \in [T_1, T_2] \times [0, 1] \suchthat x \leq \Phi_i(t, T_1, 0)\},
\end{align*}
and we prove next that $\mathbf u$ is a mild solution of $\Sigma(\Lambda, \mathbf g)$ in $\mathsf X^p(T_0, T_2)$ by showing that it satisfies the representation formula \eqref{eq:main-fixed-point} in each of the subsets $A_1, \dotsc, A_5$. 

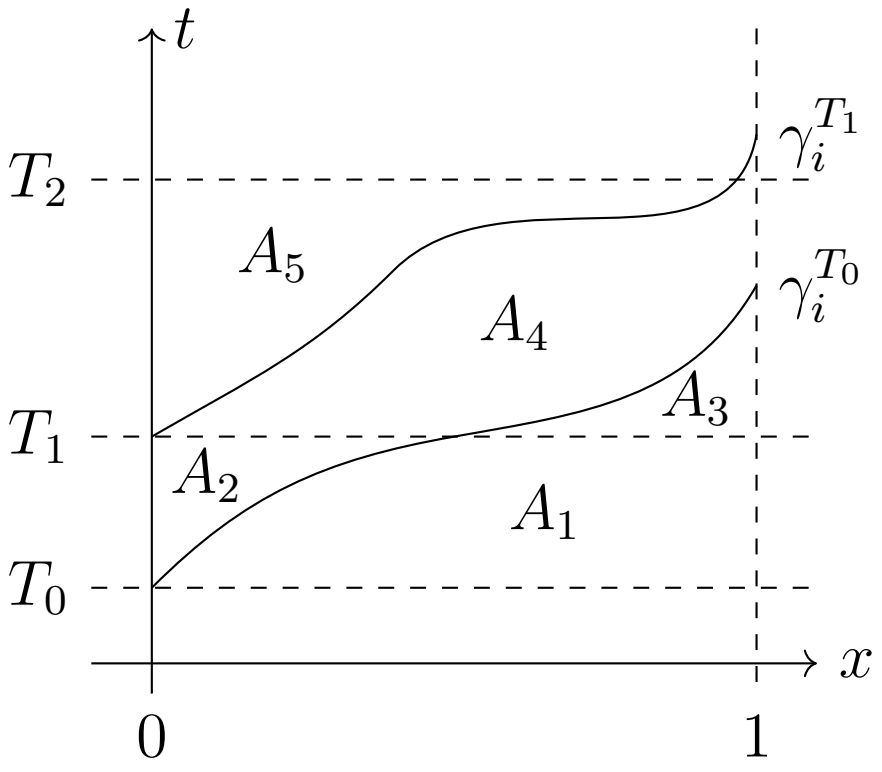
\begin{figure}[ht]
\centering
\begin{tikzpicture}[x = 2cm, y = 1cm]
\draw[->] (-0.2, 0) -- (2.2, 0) node[right] {$x$};
\draw[->] (0, -0.2) -- (0, 4.2) node[right] {$t$};
\draw[dashed] (2, 4.2) -- (2, -0.2) node[below] {$1$};
\draw[dashed] (-0.2, 0.5) node[left] {$T_0$} -- (2.2, 0.5);
\draw[dashed] (-0.2, 1.5) node[left] {$T_1$} -- (2.2, 1.5);
\draw[dashed] (-0.2, 3.2) node[left] {$T_2$} -- (2.2, 3.2);
\draw (0, 0.5) to[out=45, in=190] (1, 1.5) to[out=10, in=-120] (2, 2.5) node[right] {$\gamma_i^{T_0}$};
\draw (0, 1.5) to[out=30, in=-135] (0.8, 2.6) to[out=45, in=-100] (2, 3.5) node[right] {$\gamma_i^{T_1}$};
\draw (0, -0.2) node[below] {$0$};
\node at (1.3, 1) {$A_1$};
\node at (0.18, 1.24) {$A_2$};
\node at (1.8, 1.75) {$A_3$};
\node at (1.2, 2.25) {$A_4$};
\node at (0.4, 2.7) {$A_5$};
\end{tikzpicture}
\caption{Subdivision of $[T_0, T_2] \times [0, 1]$ used in the proof of Lemma~\ref{lemma:recollement}.}
\label{fig:A1A2A3A4A5}
\end{figure}

We first notice that, for $(t, x) \in A_1$, $u_i(t, x)$ is represented by the first equation of \eqref{eq:ui-recollement}, which coincides with \eqref{eq:main-fixed-point}. Similarly, we get the same conclusion for $A_2$ and $A_5$ since $u_i(t, x)$ is represented by the second and fourth equations of \eqref{eq:ui-recollement} for $(t, x) \in A_2$ and $(t, x) \in A_5$, respectively.

For $(t, x) \in A_3 \cup A_4$, $u_i(t, x)$ is represented by the third formula of \eqref{eq:ui-recollement}, which does not read as the representation formula \eqref{eq:main-fixed-point}. If $(t, x) \in A_3$, then $x \geq \Phi_i(t, T_0, 0)$ and, using the fact that $\Phi_i(T_1, t, \cdot)$ is increasing and standard properties of the flow $\Phi_i$, we deduce that 
\[
\Phi_i(T_1, t, x) \geq \Phi_i(T_1, t, \Phi_i(t, T_0, 0)) = \Phi_i(T_1, T_0, 0),
\]
showing that $(T_1, \Phi_i(T_1, t, x)) \in A_1$. Hence, using the first expression in \eqref{eq:ui-recollement}, we have
\begin{equation}
\label{eq:ui-A3}
\begin{aligned}
u_i(T_1, \Phi_i(T_1, t, x)) & = u_{0i}(\Phi_i(T_0, T_1, \Phi_i(T_1, t, x))) + \int_{T_0}^{T_1} g_i(s, \Phi_i(s, T_1, \Phi_i(T_1, t, x)), \mathbf u_{|s}) \diff s \\
& = u_{0i}(\Phi_i(T_0, t, x)) + \int_{T_0}^{T_1} g_i(s, \Phi_i(s, t, x), \mathbf u_{|s}) \diff s.
\end{aligned}
\end{equation}
Combining the above with the third equation of \eqref{eq:ui-recollement}, we deduce the desired representation formula for $(t, x) \in A_3$.

If $(t, x) \in A_4$, then $t \leq \Phi_i(t, T_0, 0)$ and, using once again the monotonicity of $\Phi_i(T_1, t, \cdot)$, we deduce that $\Phi_i(T_1, t, x) \leq \Phi_i(T_1, T_0, 0)$, yielding that $(T_1, \Phi_i(T_1, t, x)) \in A_2$. Notice also that, by definition of $\tau_i$ in Proposition~\ref{prop:definition-tau} and using standard properties of the flow $\Phi_i$, we have
\[
0 = \Phi_i(\tau_i(T_1, \Phi_i(T_1, t, x)), T_1, \Phi_i(T_1, t, x)) = \Phi_i(\tau_i(T_1, \Phi_i(T_1, t, x)), t, x).
\]
By the uniqueness of $\tau_i$ asserted in Proposition~\ref{prop:definition-tau}, we conclude that $\tau_i(T_1, \Phi_i(T_1, t, x)) = \tau_i(t, x)$. Using now the second expression in \eqref{eq:ui-recollement}, we have
\begin{equation}
\label{eq:ui-A4}
\begin{aligned}
u_i(T_1, \Phi_i(T_1, t, x)) & = v_i(\tau_i(T_1, \Phi_i(T_1, t, x))) + \int_{\tau_i(T_1, \Phi_i(T_1, t, x))}^{T_1} g_i(s, \Phi_i(s, T_1, \Phi_i(T_1, t, x)), \mathbf u_{|s}) \diff s \\
& = v_i(\tau_i(t, x)) + \int_{\tau_i(t, x)}^{T_1} g_i(s, \Phi_i(s, t, x), \mathbf u_{|s}) \diff s.
\end{aligned}
\end{equation}
Combining the above with the third equation of \eqref{eq:ui-recollement}, we deduce the desired representation formula for $(t, x) \in A_4$, which concludes the proof of the lemma.
\end{proof}

We next give the second technical lemma needed for our general result.

\begin{lemma}[Restriction of a mild solution of $\Sigma(\Lambda, \mathbf g)$]
\label{lemma:restriction}
Let $p \in [1, +\infty]$, $T_0, T_1, T_2 \in \mathbb R$ with $T_0 < T_1 < T_2$, $\mathbf u_0 \in \overline{\mathsf Y}^p$, and $\mathbf v \in \mathsf Y^p(T_0, T_2)$, and suppose that Assumptions~\ref{assumption:lambda} and \ref{assump:g} hold. Let $\mathbf u$ be a mild solution of $\Sigma(\Lambda, \mathbf g)$ in $\mathsf X^p(T_0, T_2)$ with initial condition $\mathbf u_0$ and boundary condition $\mathbf v$. Then $\mathbf u\rvert_{(T_1, T_2) \times (0, 1)}$ is a mild solution of $\Sigma(\Lambda, \mathbf g)$ in $\mathsf X^p(T_1, T_2)$ with initial condition $\mathbf u_{|t = T_1}$ and boundary condition $\mathbf v\rvert_{(T_1, T_2)}$.
\end{lemma}

\begin{proof}
Fix $i \in \llbracket 1, N\rrbracket$ and consider the subdivision $A_1, \dotsc, A_5$ introduced in the proof of Lemma~\ref{lemma:recollement}. Note that the $i$-th component of the restriction $\mathbf u\rvert_{(T_1, T_2) \times (0, 1)}$ only involves the sets $A_3, A_4, A_5$ in this subdivision. For $(t, x) \in A_5$, we have $(t, x) \in \Gamma_i^-(T_0)$, hence $u_i$ is expressed by the second case of \eqref{eq:main-fixed-point}. We thus only need to show that, in $A_3 \cup A_4$, $u_i$ is expressed as the first equation of \eqref{eq:main-fixed-point} with $u_{0i}(\cdot)$ replaced by ${u_i}_{|t = T_1}$. To do so, for $(t, x) \in A_3$, it suffices to notice that $(t, x) \in \Gamma_i^+(T_0)$ and combine the first equation of \eqref{eq:main-fixed-point} with \eqref{eq:ui-A3} and, for $(t, x) \in A_4$, we have $(t, x) \in \Gamma_i^-(T_0)$ and it suffices to combine the second equation of \eqref{eq:main-fixed-point} with \eqref{eq:ui-A4}.
\end{proof}

We can state the main result of this section.

\begin{theorem}\label{th-p-finite}
Let $p \in [1, +\infty]$, $T_0 \in \mathbb R$, $\mathbf u_0 \in \overline{\mathsf Y}^p$, and $\mathbf v \in \mathsf Y^p(T_0)$. Suppose that Assumptions~\ref{assumption:lambda} and \ref{assump:g} hold. Then there exists a unique mild solution $\mathbf u$ of $\Sigma(\Lambda, \mathbf g)$ in $\mathsf X^p(T_0)$ with initial condition $\mathbf u_0$ and boundary condition $\mathbf v$.

Moreover, if $p < +\infty$, the function $t \mapsto \mathbf u_{|t}$ belongs to $\mathcal C([T_0, +\infty), \overline{\mathsf Y}^p)$ and, if Assumption~\ref{assumption:lambda-including-lambda-min} is also satisfied, then the function $x \mapsto \mathbf u_{|x}$ belongs to $\mathcal C([0, 1], \mathsf Y^p(T_0))$. If $p = +\infty$ then, for every $q \in [1, +\infty)$, the function $t \mapsto \mathbf u_{|t}$ belongs to $\mathcal C([T_0, +\infty), \overline{\mathsf Y}^q)$ and, if in addition Assumption~\ref{assumption:lambda-including-lambda-min} is satisfied, then the function $x \mapsto \mathbf u_{|x}$ belongs to $\mathcal C([0, 1], \mathsf Y^q(T_0))$.

Finally, for $T_1 > T_0$, let
\begin{align*}
\mathfrak C_p & = \begin{dcases*}
2 \frac{p-1}{p} \max(C_g(T_0, T_1), 1) + \frac{C_g(T_0, T_1)}{p}, & if $p < +\infty$, \\
1 + C_g(T_0, T_1), & if $p = +\infty$,
\end{dcases*} \displaybreak[0] \\
\mathfrak D_p & = \begin{dcases*}
\norm{\mathbf u_0}_{\overline{\mathsf Y}^p} + \lambda_{\max}^{1/p} \norm{\mathbf v}_{\mathsf Y^p(T_0, T_1)} + C^0_g(T_0,T_1), & if $p < +\infty$, \\
\max\left(\norm{\mathbf u_0}_{\overline{\mathsf Y}^\infty}, \norm{\mathbf v}_{\mathsf Y^\infty(T_0, T_1)}, C^0_g(T_0,T_1)\right), & if $p = +\infty$.
\end{dcases*}
\end{align*}
Then, for $p < +\infty$, we have the estimates
\begin{align}
\norm{\mathbf u}_{\mathsf X^p(T_0, T_1)} & \leq \left[(T_1 - T_0) \mathcal E(p \mathfrak C_p (T_1 - T_0)) M(T_0, T_1)\right]^{\frac{1}{p}} \mathfrak D_p, \label{eq:estim-u}\\
\sup_{t \in [T_0, T_1]} \norm{\mathbf u_{|t}}_{\overline{\mathsf Y}^p} & \leq e^{\mathfrak C_p(T_1 - T_0)}
M(T_0, T_1)^{\frac{1}{p}} \mathfrak D_p, \label{eq:estim-u-cont-t} \\
\intertext{and, if Assumption~\ref{assumption:lambda-including-lambda-min} is also satisfied, we also have}
\sup_{x \in [0, 1]} \norm{\mathbf u_{|x}}_{\mathsf Y^p(T_0, T_1)} & \leq \lambda_{\min}^{-1/p} \left[\mathfrak A_p + \mathfrak B_p \left[(T_1 - T_0) \mathcal E(p \mathfrak C_p (T_1 - T_0)) M(T_0, T_1)\right]^{\frac{1}{p}} \mathfrak D_p\right] \label{eq:estim-u-cont-x},
\intertext{where $\mathfrak A_p$ and $\mathfrak B_p$ are given in \eqref{eq:mathfrak-A} and \eqref{eq:mathfrak-B}, respectively. For $p = +\infty$, we have the estimate}
\norm{\mathbf u}_{\mathsf X^\infty(T_0, T_1)} & \leq e^{\mathfrak C_\infty (T_1 - T_0)} \mathfrak D_\infty. \label{eq:estim-u-inf}
\end{align}
\end{theorem}

\begin{proof}
Let $T_1 \in (T_0, +\infty)$. We will prove all assertions of the theorem in the time interval $(T_0, T_1)$, and the conclusion will follow immediately since $T_1 > T_0$ is arbitrary.

Fix $h > 0$ such that $\frac{T_1 - T_0}{h}$ is a positive integer $k_\ast$ and $c_\ast := h M(T_0, T_1)^{1/p} C_g(T_0, T_1) < 1$. Let $t_k = T_0 + k h$ for $k \in \llbracket 0, k_\ast\rrbracket$. The desired solution $\mathbf u$ on $(T_0, T_1)$ will be built iteratively in $(T_0, t_k)$ for $k \in \llbracket 1, k_\ast\rrbracket$. For $k = 1$, thanks to Proposition~\ref{prop:Upsilon}\ref{item:Psi-Lipschitz}, the operator $\mathbf u \mapsto \Upsilon_{T_0}^{t_1}(\cdot, \cdot, \mathbf u)$ with initial condition $\mathbf u_0$ and boundary condition $\mathbf v\rvert_{(T_0, t_1)}$ is Lipschitz continuous in $\mathsf X^p(T_0, t_1)$ with Lipschitz constant upper bounded by $c_\ast < 1$. Hence, by applying Banach fixed-point theorem, $\Sigma(\Lambda, \mathbf g)$ admits a unique mild solution $\mathbf u^{(1)}$ in $\mathsf X^p(T_0, t_1)$ with initial condition $\mathbf u_0$ and boundary condition $\mathbf v\rvert_{(T_0, t_1)}$.

Once a unique mild solution $\mathbf u^{(k)}$ of $\Sigma(\Lambda, \mathbf g)$ in $\mathsf X^p(T_0, t_k)$ with initial condition $\mathbf u_0$ and boundary condition $\mathbf v\rvert_{(T_0, t_k)}$ is constructed for some $k \in \llbracket 1, k_\ast-1\rrbracket$, we proceed iteratively by remarking that the operator $\mathbf u \mapsto \Upsilon_{t_k}^{t_{k+1}}(\cdot, \cdot, \mathbf u)$ with initial condition ${\mathbf u^{(k)}}_{|t = t_k}$ and boundary condition $\mathbf v\rvert_{(t_k, t_{k+1})}$ is Lipschitz continuous in $\mathsf X^p(t_{k}, t_{k+1})$ with Lipschitz constant upper bounded by $c_\ast < 1$ (note that $c_\ast$ is independent of the initial and boundary conditions). Denoting by $\widetilde{\mathbf u}^{(k+1)}$ the unique fixed point of $\Upsilon_{t_k}^{t_{k+1}}$, we construct a mild solution $\mathbf u^{(k+1)}$ of $\Sigma(\Lambda, \mathbf g)$ in $\mathsf X^p(T_0, t_{k+1})$ with initial condition $\mathbf u_0$ and boundary condition $\mathbf v\rvert_{(T_0, t_{k+1})}$ by concatenating $\mathbf u^{(k)}$ and $\widetilde{\mathbf u}^{(k+1)}$ and using Lemma~\ref{lemma:recollement}. It remains to prove that $\mathbf u^{(k+1)}$ is the unique mild solution on $(T_0, t_{k+1})$. Let $\widehat{\mathbf u}$ be a mild solution on $(T_0, t_{k+1})$ with initial condition $\mathbf u_0$ and boundary condition $\mathbf v\lvert_{(T_0, t_{k+1})}$. Then $\widehat u\lvert_{(T_0, t_k) \times (0, 1)}$ is a mild solution on $(T_0, t_k)$ with initial condition $\mathbf u_0$ and boundary condition $\mathbf v\lvert_{(T_0, t_{k})}$ and, by uniqueness of such a solution, we deduce that $\widehat u\lvert_{(T_0, t_k) \times (0, 1)} = \mathbf u^{(k)}$. By Lemma~\ref{lemma:restriction}, $\widehat{\mathbf u}\lvert_{(t_k, t_{k+1}) \times (0, 1)}$ is a mild solution on $(t_k, t_{k+1})$ with initial condition ${\widehat{\mathbf u}}_{|t = t_k} = {\mathbf u^{(k)}}_{|t = t_k}$ and boundary condition $\mathbf v\lvert_{(t_k, t_{k+1})}$. Then $\widehat{\mathbf u}\lvert_{(t_k, t_{k+1}) \times (0, 1)} = \widetilde{\mathbf u}^{(k+1)}$ by uniqueness of the fixed point of $\Upsilon_{t_k}^{t_{k+1}}$, yielding that $\widehat{\mathbf u} = \mathbf u^{(k+1)}$.

At step $k_\ast$ of this iterative procedure, we obtain that $\mathbf u := \mathbf u^{(k_\ast)}$ is the unique mild solution of $\Sigma(\Lambda, \mathbf g)$ in $\mathsf X^p(T_0, T_1)$ with initial condition $\mathbf u_0$ and boundary condition $\mathbf v$. Note that, in this argument, we have taken traces of mild solutions at the times $t_k$, $k \in \llbracket 1, k_\ast-1\rrbracket$, which is possible thanks to Corollary~\ref{coro:continuous}. As a byproduct, Corollary~\ref{coro:continuous} also yields the continuity properties stated in the theorem.

We next turn to the proofs of Estimates~\eqref{eq:estim-u}--\eqref{eq:estim-u-cont-x} for $p < +\infty$. For $k \in \llbracket 1, k_\ast\rrbracket$, define
\begin{align*}
\alpha_k & = \sup_{t \in [t_{k-1}, t_k]} \norm{\mathbf u_{|t}}_{\overline{\mathsf Y}^p}^p, & c_k & = C^0_g(t_{k-1}, t_k)^p, \\
w_k & = \norm{\mathbf v}_{\mathsf Y^p(t_{k-1}, t_k)}^p, & m_k & = M(t_{k-1}, t_k).
\intertext{We define also}
\alpha_0 & = \norm{\mathbf u_0}_{\overline{\mathsf Y}^p}^p, & 
\gamma & = C_g(T_0, T_1).
\end{align*}
Applying Lemma~\ref{lemm:estim-cont-t-power-p} to the restriction of the solution $\mathbf u$ to $(t_{k-1}, t_k) \times (0, 1)$, we have, for $k \in \llbracket 1, k_\ast\rrbracket$ and every $\varepsilon > 0$,
\[
\alpha_k \leq (1 + \varepsilon)^{p-1} m_k \left[\norm{\mathbf u_{|t = t_{k-1}}}_{\overline{\mathsf Y}^p}^p + \lambda_{\max} w_k + \left(\frac{2 h}{\varepsilon}\right)^{p-1} \left(c_k + \gamma^p \norm{\mathbf u}_{\mathsf X^p(t_{k-1}, t_k)}^p\right)\right].
\]

For $k \in \llbracket 1, k_\ast \rrbracket$, we have $\norm{\mathbf u_{|t = t_{k-1}}}_{\overline{\mathsf Y}^p}^p \leq \alpha_{k-1}$ and
\[
\norm{\mathbf u}_{\mathsf X^p(t_{k-1}, t_k)}^p = \int_{t_{k-1}}^{t_k} \norm{\mathbf u_{|t}}_{\overline{\mathsf Y}^p}^p \diff t \leq h \alpha_k.
\]
Fixing $\varepsilon = \varepsilon_{k_\ast} = 2 h\max(\gamma, 1)$, we deduce that
\[
\alpha_k \leq (1 + \varepsilon_{k_\ast})^{p-1} m_k \left[\alpha_{k-1} + \lambda_{\max} w_k + c_k + \gamma h \alpha_k\right].
\]
Hence, for $k_\ast \in \mathbb N^\ast$ large enough and every $k \in \llbracket 1, k_\ast \rrbracket$, we have
\[
\alpha_k \leq \rho_k \alpha_{k-1} + \rho_k \beta_k,
\]
where
\[
\rho_k = \frac{(1 + \varepsilon_{k_\ast})^{p-1} m_k}{1 - (1 + \varepsilon_{k_\ast})^{p-1} m_k \gamma h} > 1, \qquad \beta_k = \lambda_{\max} w_k + c_k.
\]
By an immediate induction argument, one gets that, for every $k \in \llbracket 1, k_\ast\rrbracket$,
\[
\alpha_k \leq \left(\prod_{j=1}^k \rho_j\right) \alpha_0 + \sum_{j=1}^k \left(\prod_{i=j}^k \rho_i\right) \beta_j.
\]
Noticing that $\rho_k > 1$ and $\beta_k \geq 0$ for every $k \in \llbracket 1, k_\ast\rrbracket$, we deduce that
\begin{align}
\sup_{t \in [T_0, T_1]} \norm{\mathbf u_{|t}}_{\overline{\mathsf Y}^p}^p  = \max_{k \in \llbracket 1, k_\ast\rrbracket} \alpha_k & \leq \left(\prod_{j=1}^{k_\ast} \rho_j\right) \norm{\mathbf u_0}_{\overline{\mathsf Y}^p}^p + \sum_{j=1}^{k_\ast} \left(\prod_{i=j}^{k_\ast} \rho_i\right) \beta_j \label{eq:pre-estim-u-cont-t} \\
& \leq \left(\prod_{j=1}^{k_\ast} \rho_j\right) \left[\norm{\mathbf u_0}_{\overline{\mathsf Y}^p}^p + \lambda_{\max} \norm{\mathbf v}_{\mathsf Y^p(T_0, T_1)}^p + 
C_g^0(T_0, T_1)^p\right]. \label{eq:estimate-without-convolution}
\end{align}
In the above equation, we will take the limit as $k_\ast \to +\infty$. For that purpose, we have
\begin{equation}
\label{eq:prod-rho_i}
\prod_{j=1}^{k_\ast} \rho_j = (1 + \varepsilon_{k_\ast})^{(p-1) k_\ast} M(T_0, T_1) \left[\prod_{j = 1}^{k_\ast} (1 - (1 + \varepsilon_{k_\ast})^{p-1} m_j \gamma h)\right]^{-1}.
\end{equation}
Moreover, it is immediate that
\begin{equation}
\label{eq:estim-1-prod-rho_i}
(1 + \varepsilon_{k_\ast})^{(p-1) {k_\ast}} = e^{(p-1) {k_\ast} \log(1 + \varepsilon_{k_\ast})} = \left(1 + O\left(\frac{1}{{k_\ast}}\right)\right) e^{2 \max(\gamma, 1) (p-1)(T_1 - T_0)}.
\end{equation}
On the other hand,
\[
\left[\prod_{j = 1}^{k_\ast} (1 - (1 + \varepsilon_{k_\ast})^{p-1} m_j \gamma h)\right]^{-1} = \exp\left[-\sum_{j = 1}^{k_\ast} \log\left(1 - (1 + \varepsilon_{k_\ast})^{p-1} m_j \gamma h\right)\right],
\]
and, since $(1 + \varepsilon_{k_\ast})^{p-1} m_j \gamma h = O\left(\frac{1}{{k_\ast}}\right)$ uniformly with respect to $j$, one deduces that
\[
\left[\prod_{j = 1}^{k_\ast} (1 - (1 + \varepsilon_{k_\ast})^{p-1} m_j \gamma h)\right]^{-1} = \left(1 + O\left(\frac{1}{{k_\ast}}\right)\right) \exp\left[\gamma \sum_{j = 1}^{k_\ast} m_j h\right].
\]
Since $m \in L^1_{\loc}(\mathbb R, \mathbb R_+)$, the function $F\colon [T_0, T_1] \to [1, +\infty)$ defined by $F(t) = \exp \int_{t}^{T_1} m(s) \diff s$ is continuous and non-increasing. In particular, $F$ is uniformly continuous and $F(t_j) = F(t_{j-1}) + o(1)$ where $o(1)$ is uniform with respect to $j \in \llbracket 1, {k_\ast}\rrbracket$. Since $m_j = \frac{F(t_{j-1})}{F(t_{j})}$, one deduces that
\begin{equation}
\label{eq:estim-2-prod-rho_i}
\left[\prod_{j = 1}^{k_\ast} (1 - (1 + \varepsilon_{k_\ast})^{p-1} m_j \gamma h)\right]^{-1} = \left(1 + o\left(1\right)\right) e^{\gamma (T_1 - T_0)}.
\end{equation}
Inserting \eqref{eq:estim-1-prod-rho_i} and \eqref{eq:estim-2-prod-rho_i} into \eqref{eq:prod-rho_i}, we deduce that
\begin{equation}
\label{eq:estim-rho_i-final}
\prod_{j = 1}^{k_\ast} \rho_j = (1 + o(1)) e^{p \mathfrak C (T_1 - T_0) + \int_{T_0}^{T_1} m(s) \diff s}.
\end{equation}
By inserting \eqref{eq:estim-rho_i-final} into \eqref{eq:estimate-without-convolution} and letting ${k_\ast} \to +\infty$, one gets
\begin{equation}
\label{eq:estim-u-cont-t-almost-there}
\sup_{t \in [T_0, T_1]} \norm{\mathbf u_{|t}}_{\overline{\mathsf Y}^p}^p \leq e^{p \mathfrak C_p(T_1 - T_0) + \int_{T_0}^{T_1} m(s) \diff s} \left[\norm{\mathbf u_0}_{\overline{\mathsf Y}^p}^p + \lambda_{\max} \norm{\mathbf v}_{\mathsf Y^p(T_0, T_1)}^p + C_g^0(T_0, T_1)^p\right],
\end{equation}
and \eqref{eq:estim-u-cont-t} finally follows by taking the power $\frac{1}{p}$.

To get \eqref{eq:estim-u}, it suffices to first apply \eqref{eq:estim-u-cont-t-almost-there} to the restriction of $\mathbf u$ to $(T_0, t) \times (0, 1)$ for each $t \in (T_0, T_1)$, and then to integrate with respect to $t$. Finally, \eqref{eq:estim-u-cont-x} results by combining \eqref{eq:estim-Psi-cont-x} and \eqref{eq:estim-u}.

We now consider the case $p = +\infty$. We let ${k_\ast}$, $h$, and $t_0, \dotsc, t_{k_\ast}$ be defined as before, and we define, $\alpha_k = \norm{\mathbf u}_{\mathsf X^\infty(t_{k-1}, t_k)}$ for $k \in \llbracket 1, {k_\ast}\rrbracket$ and $\alpha_0 = \norm{\mathbf u_0}_{\overline{\mathsf Y}^\infty}$.  For every $k \in \llbracket 1, {k_\ast}\rrbracket$, we have
\begin{align*}
(1 - h C_g(T_0, T_1)) \alpha_k & \leq \max(\alpha_{k-1}, \norm{\mathbf v}_{\mathsf Y^\infty(T_0, T_1)}) + h C_g^0(T_0, T_1) \\
& \leq (1 + h) \max(\alpha_{k-1}, \norm{\mathbf v}_{\mathsf Y^\infty(T_0, T_1)}, C_g^0(T_0, T_1)),
\end{align*}
where the first inequality follows from Proposition~\ref{prop:Upsilon}\ref{item:Psi-in-Lp}. Setting $\beta_k = \max(\alpha_k,\allowbreak \norm{\mathbf v}_{\mathsf Y^\infty(T_0, T_1)},\allowbreak C_g^0(T_0, T_1))$ for $k \in \llbracket 0, {k_\ast}\rrbracket$, we deduce that, if $h C_g(T_0, T_1) < 1$, then $\beta_k \leq \rho \beta_{k-1}$ for every $k \in \llbracket 1, {k_\ast}\rrbracket$, where $\rho = \frac{1 + h}{1 - h C_g(T_0, T_1)}$. Noticing that $\rho > 1$, we obtain at once that
\[
\norm{\mathbf u}_{\mathsf X^\infty(T_0, T_1)} = \sup_{k \in \llbracket 1, {k_\ast}\rrbracket} \alpha_k \leq \rho^{k_\ast} \max(\norm{\mathbf u_0}_{\overline{\mathsf Y}^\infty}, \norm{\mathbf v}_{\mathsf Y^\infty(T_0, T_1)}, C_g^0(T_0, T_1)).
\]
The conclusion follows by letting $h \to 0$.
\end{proof}

\begin{remark}
\label{remk:ux-not-optimal}
Note that the estimate \eqref{eq:estim-u-cont-x} is not optimal: as $T_1 \to T_0^+$, the left-hand side of \eqref{eq:estim-u-cont-x} tends to $0$, while in general the right-hand side does not. This is due to the lack of optimality of \eqref{eq:estim-U-cont-x}, already discussed in Remark~\ref{remk:Ux-not-optimal}.
\end{remark}

\begin{remark}
For $p \in [1, +\infty)$, we can obtain estimates similar to \eqref{eq:estim-u}--\eqref{eq:estim-u-cont-x} in a simpler fashion in the following way: for every $t \in (T_0, T_1)$, we apply \eqref{eq:Upsilon-in-Lp} to the restriction of $\mathbf u$ to the time interval $(T_0, t)$ to get that
\begin{equation*}
\norm*{\mathbf u}_{\mathsf X^p(T_0, t)} \leq (T_1 - T_0)^{\frac{1}{p}} \mathfrak A + \mathfrak B \left[\int_{T_0}^{t} \norm{\mathbf u}_{\mathsf X^p(T_0, s)}^p \diff s\right]^{\frac{1}{p}}.
\end{equation*}
By taking the $p$th power of the above inequality and applying Grönwall's lemma, we deduce
\begin{equation}
\label{eq:estim-u-Gronwall}
\norm{\mathbf u}_{\mathsf X^p(T_0, T_1)} \leq 2^{1 - \frac{1}{p}} (T_1 - T_0)^{\frac{1}{p}} \mathfrak A e^{\frac{2^{p-1} \mathfrak B^p}{p} (T_1 - T_0)},
\end{equation}
which is similar to \eqref{eq:estim-u}. Using this inequality together with \eqref{eq:estim-Psi-cont-t} and \eqref{eq:estim-Psi-cont-x}, we also deduce that
\[
\sup_{t \in [T_0, T_1]} \norm{\mathbf u_{|t}}_{\overline{\mathsf Y}^p} \leq \mathfrak A \left(1 + 2^{1 - \frac{1}{p}} (T_1 - T_0)^{\frac{1}{p}} \mathfrak B e^{\frac{2^{p-1} \mathfrak B^p}{p} (T_1 - T_0)}\right)
\]
and
\[
\sup_{x \in [0, 1]} \norm{\mathbf u_{|x}}_{\mathsf Y^p(T_0, T_1)} \leq \lambda_{\min}^{-1} \mathfrak A \left(1 + 2^{1 - \frac{1}{p}} (T_1 - T_0)^{\frac{1}{p}} \mathfrak B e^{\frac{2^{p-1} \mathfrak B^p}{p} (T_1 - T_0)}\right).
\]
However, note that the above estimates are weaker than \eqref{eq:estim-u}--\eqref{eq:estim-u-cont-x} because the estimate for the exponential rate given in \eqref{eq:estim-u-Gronwall} blows up to infinity as $p$ tends to infinity in general.
\end{remark}

\begin{remark}
One can refine the estimate \eqref{eq:estim-u-cont-t} by taking the limit as ${k_\ast} \to +\infty$ in \eqref{eq:pre-estim-u-cont-t}, instead of in \eqref{eq:estimate-without-convolution}, which yields
\begin{equation}
\label{eq:estim-u-cont-t-power-p}
\sup_{t \in [T_0, T_1]} \norm{\mathbf u_{|t}}_{\overline{\mathsf Y}^p}^p \leq e^{p \mathfrak C(T_1 - T_0) + \int_{T_0}^{T_1} m(s) \diff s} \norm{\mathbf u_0}_{\overline{\mathsf Y}^p}^p + \int_{T_0}^{T_1} e^{p \mathfrak C (T_1 - t) + \int_{t}^{T_1} m(s) \diff s} \beta(t) \diff t,
\end{equation}
where the function $\beta\colon (T_0, T_1) \to \mathbb R$ is defined by
\[
\beta(t) = \lambda_{\max} \abs{\mathbf v(t)}^p + \norm{\mathbf g(t, \cdot, \mathbf 0)}_{\overline{\mathsf Y}^p}^p.\qedhere
\]
\end{remark}

\begin{remark}
\label{remk:estimate-power-p}
Note that \eqref{eq:estim-u-cont-t-power-p} is more precise than \eqref{eq:estim-u-cont-t} and the proof provided above for \eqref{eq:estim-u} actually yields the more precise estimate
\begin{equation*}
\norm{\mathbf u}_{\mathsf X^p(T_0, T_1)}^p \leq (T_1 - T_0) \mathcal E(p \mathfrak C_p (T_1 - T_0)) M(T_0, T_1) \left(\norm{\mathbf u_0}_{\overline{\mathsf Y}^p}^p + \lambda_{\max} \norm{\mathbf v}_{\mathsf Y^p(T_0, T_1)}^p + C_g^0(T_0, T_1)^p\right).
\end{equation*}
\end{remark}

\begin{remark}
One may wonder whether it is possible to deduce an estimate in the spirit of \eqref{eq:estim-u-inf} from \eqref{eq:estim-u} or \eqref{eq:estim-u-cont-t} by letting $p \to +\infty$. The obstacle of this strategy lies in the fact that satisfying Assumption~\ref{assump:g} for $p = +\infty$ does not imply, in general, that it holds true for finite $p$, as shown in Example~\ref{expl:assump:g} in Appendix~\ref{app:hypo-g}.
\end{remark}

\begin{remark}
\label{remk:distributions}
Theorem~\ref{th-p-finite} asserts the existence and uniqueness of mild solutions of $\Sigma(\Lambda, \mathbf g)$. We now provide an argument for the fact that solutions in the sense of distributions and mild solutions of $\Sigma(\Lambda, \mathbf g)$ coincide.

Indeed, fix $p \in [1, +\infty]$, $T_0<T_1$, $\mathbf u_0\in  \overline{\mathsf Y}^p$ and $\mathbf v\in \mathsf Y^p(T_0, T_1)$. Let $\mathbf u \in L^\infty((T_0, T_1), \overline{\mathsf Y}^p)$ be a solution of $\Sigma(\Lambda, \mathbf g)$ in the sense of distributions. Define $c\colon (T_0, T_1) \times (0, 1) \to \mathbb R^N$ by $c(t, x) = \mathbf g(t, x, \mathbf u_{|t})$ and notice that, for each $i \in \llbracket 1, N\rrbracket$, $u_i$ solves $\partial_t u_i + \lambda_i \partial_x u_i = c_i$. Hence, arguing as in \cite[Proposition~2.2]{Ambrosio2008Transport}, $u_i$ satisfies the representation formula \eqref{eq:main-fixed-point}, i.e., $\mathbf u$ is a mild solution of $\Sigma(\Lambda, \mathbf g)$.

Conversely, assuming $p < +\infty$, let $\mathbf u \in \mathsf X^p(T_0, T_1)$ be a mild solution of $\Sigma(\Lambda, \mathbf g)$ and notice that, by Corollary~\ref{coro:continuous}, we have $\mathbf u \in L^\infty((T_0, T_1), \overline{\mathsf Y}^p)$. Define $c\colon (T_0, T_1) \times (0, 1) \to \mathbb R^N$ by $c(t, x) = \mathbf g(t, x, \mathbf u_{|t})$. Let us consider sequences $(\mathbf u_{0, n})_{n \in \mathbb N}$, $(\mathbf v_n)_{n \in \mathbb N}$, $(\Lambda_n)_{n \in \mathbb N}$, and $(c_n)_{n \in \mathbb N}$ of sufficiently regular functions converging to $\mathbf u_0$, $\mathbf v$, $\Lambda$, and $c$, respectively, in the suitable topologies. For $n\in \mathbb N$, let $\mathbf u_n$ be the classical solution of \eqref{eq:Hyperbolic} with velocity matrix $\Lambda_n$, initial condition $\mathbf u_{0, n}$, boundary condition $\mathbf v_n$, and with the term $\mathbf g(t, x, \mathbf u_{|t})$ replaced by $c_n(t, x)$. One can then obtain that $\mathbf u_n$ satisfies a representation formula similar to that in \eqref{eq:main-fixed-point} (once again with $\mathbf g$ replaced by $c_n$), i.e.,
\[
u_{n, i}(t, x) = \begin{dcases*}
u_{0, n, i}(\Phi_{n, i}(T_0, t, x)) + \int_{T_0}^t c_{n, i}(s, \Phi_{n, i}(s, t, x)) \diff s, & if $(t, x) \in \Gamma_{n, i}^+(T_0)$, \\
v_{n, i}\left(\tau_{n, i}(t, x)\right) + \int_{\tau_{n, i}(t, x)}^{t} c_{n, i}(s, \Phi_{n, i}(s, t, x)) \diff s, & if $(t, x) \in \Gamma_{n, i}^-(T_0)$.
\end{dcases*}
\]
We claim that $\mathbf u_n \to \mathbf u$ in $\mathsf X^p(T_0, T_1)$. To see that, we only provide an argument for the convergence of $u_{0, n, i}(\Phi_{n, i}(T_0, \cdot, \cdot))$ to $u_{0, i}(\Phi_i(T_0, \cdot, \cdot))$ in $\mathsf X^p(T_0, T_1)$ for fixed $i \in \llbracket 1, N\rrbracket$, as all the other terms in the above representation formula can be handled in a similar way. In turn, after writing
\begin{align*}
u_{0, n, i}(\Phi_{n, i}(T_0, \cdot, \cdot)) - u_{0, i}(\Phi_i(T_0, \cdot, \cdot)) & = u_{0, n, i}(\Phi_{n, i}(T_0, \cdot, \cdot)) - u_{0, i}(\Phi_{n, i}(T_0, \cdot, \cdot)) \\
& \hphantom{ = } + u_{0, i}(\Phi_{n, i}(T_0, \cdot, \cdot)) - u_{0, i}(\Phi_i(T_0, \cdot, \cdot)),
\end{align*}
one can see that the first term of the right-hand side of the equality tends to $0$ as $n \to +\infty$ because $\mathbf u_{0, n}$ tends to $\mathbf u_0$ in $\overline{\mathsf Y}^p$, while one shows that the second term also tends to $0$ by exploiting the continuity of translations in $L^p$. Since all solutions $\mathbf u_n$ for $n \in \mathbb N$ are in particular solutions in the sense of distributions, we then deduce, by taking the limit $n \to +\infty$ in the distributional formulation of the equation satisfied by $\mathbf u_n$, that $\mathbf u$ is a solution of $\Sigma(\Lambda, \mathbf g)$ in the sense of distributions. The case $p = +\infty$ can be treated by similar arguments, but using a different topology for convergences, namely convergence in $L^q$ for every finite $q$ and weak-$\ast$ convergence in $L^\infty$.
\end{remark}

We now explicit the dependence of solutions with respect to initial and boundary conditions, showing in particular Lipschitz continuity of mild solutions of \eqref{eq:Hyperbolic} with respect to these data.

\begin{proposition}
\label{prop:Lipschitz}
Let $p \in [1, +\infty]$, $T_0, T_1 \in \mathbb R$ with $T_1 > T_0$, $\mathbf u_{0, 1}, \mathbf u_{0, 2} \in \overline{\mathsf Y}^p$, and $\mathbf v_1, \mathbf v_2 \in \mathsf Y^p(T_0)$. Suppose that Assumptions~\ref{assumption:lambda} and \ref{assump:g} hold and, for $i \in \{1, 2\}$, let $\mathbf u_i$ be the mild solution of $\Sigma(\Lambda, \mathbf g)$ in $\mathsf X^p(T_0, T_1)$ with initial condition $\mathbf u_{0, i}$ and boundary condition $\mathbf v_i$. Let $\widetilde{\mathfrak A}_p$ $\widetilde{\mathfrak D}_p$ be given by
\[
\widetilde{\mathfrak D}_p = \begin{dcases*}
\norm{\mathbf u_{0, 1} - \mathbf u_{0, 2}}_{\overline{\mathsf Y}^p} + \lambda_{\max}^{1/p} \norm{\mathbf v_1 - \mathbf v_2}_{\mathsf Y^p(T_0, T_1)}, & if $p < +\infty$, \\
\max\left(\norm{\mathbf u_{0, 1} - \mathbf u_{0, 2}}_{\overline{\mathsf Y}^\infty}, \norm{\mathbf v_1 - \mathbf v_2}_{\mathsf Y^\infty(T_0, T_1)}\right), & if $p = +\infty$,
\end{dcases*} \qquad \widetilde{\mathfrak A}_p = M(T_0, T_1)^{\frac{1}{p}} \widetilde{\mathfrak D}_p,
\]
with the convention that $M(T_0, T_1)^{\frac{1}{p}} = 1$ if $p = +\infty$. Then all estimates \eqref{eq:estim-u}--\eqref{eq:estim-u-inf} from Theorem~\ref{th-p-finite} hold with $\mathbf u$ replaced by $\mathbf u_1 - \mathbf u_2$ in their left-hand sides and ${\mathfrak A}_p$ ${\mathfrak D}_p$ replaced by $\widetilde{\mathfrak A}_p$ $\widetilde{\mathfrak D}_p$, respectively, in their right-hand sides.
\end{proposition}

\begin{proof}
Set $\mathbf u_0=\mathbf u_{0,1}-\mathbf u_{0,2}$, $\mathbf v = \mathbf v_1 - \mathbf v_2$, $\mathbf u = \mathbf u_1 - \mathbf u_2$ and $\widetilde{\mathbf g}(t, x, \mathbf w) = \mathbf g(t, x, \mathbf u_2(t, \cdot) + \mathbf w) - \mathbf g(t, x, \mathbf u_2(t, \cdot))$ for $(t, x) \in (T_0, T_1) \times (0, 1)$ and $\mathbf w \in \mathsf X^p(T_0)$. One verifies that $\widetilde{\mathbf g}$ satisfies Assumption~\ref{assump:g} with $C_{\widetilde g}^0(T_0, T_1) = 0$ and $C_{\widetilde g}(T_0, T_1) = C_g(T_0, T_1)$, and that $\mathbf u$ is a mild solution of $\Sigma(\Lambda, \widetilde{\mathbf g})$ with initial condition $\mathbf u_0$ and boundary condition $\mathbf v$. The conclusions follow from estimates \eqref{eq:estim-u}--\eqref{eq:estim-u-inf} from Theorem~\ref{th-p-finite}.
\end{proof}

\subsection{Further properties for traces of solutions at \texorpdfstring{$x = 1$}{x = 1}}
\label{sec:trace}

The study of the closed-loop system in Section~\ref{sec:closed-loop} requires additional properties of the trace of solutions $\mathbf u$ of $\Sigma(\Lambda, \mathbf g)$ at $x = 1$, which are the topic of the present section. We start by refining the estimate \eqref{eq:estim-u-cont-x} for the trace at $x = 1$ for small time intervals.

\begin{proposition}\label{prop:trace2}
Let $p \in [1, +\infty]$, $T_0 \in \mathbb R$, $T_1 \in \left(T_0, T_0 + \frac{1}{\lambda_{\max}}\right]$, $\mathbf u_0 \in \overline{\mathsf Y}^p$, and $\mathbf v \in \mathsf Y^p(T_0, T_1)$. Suppose that Assumptions~\ref{assumption:lambda-including-lambda-min} and \ref{assump:g} hold. Then the unique mild solution $\mathbf u$ of $\Sigma(\Lambda, \mathbf g)$ with initial condition $\mathbf u_0$ and boundary condition $\mathbf v$ satisfies
\begin{equation}
\label{eq:estim-x-1}
\norm{\mathbf u_{|x = 1}}_{\mathsf Y^p(T_0, T_1)} \leq \mathfrak E_p \norm{\mathbf u_0}_{\overline{\mathsf Y}^p} + \mathfrak F_p (T_1 - T_0) \norm{\mathbf v}_{\mathsf Y^p(T_0, T_1)} + \mathfrak G_p C_g^0(T_0, T_1),
\end{equation}
where
\begin{equation}
\label{eq:def-mathfrak-Ep}
\mathfrak E_p = \begin{dcases*}
\left(\frac{M(T_0, T_1)}{\lambda_{\min}}\right)^{1/p} \Bigl[1 & \\
\qquad {} + 2^{1 - \frac{1}{p}} (T_1 - T_0) C_g(T_0, T_1) \left(\mathcal E\left(p \mathfrak C_p (T_1 - T_0) \right) M(T_0, T_1)\right)^{1/p}\Bigr] & if $p < +\infty$, \\
1 + (T_1 - T_0) C_g(T_0, T_1) e^{\mathfrak C_\infty(T_1 - T_0)} & if $p = +\infty$,
\end{dcases*}
\end{equation}
\begin{equation}
\label{eq:def-mathfrak-Fp}
\mathfrak F_p = \begin{dcases*}
2 C_g(T_0, T_1) \left[M(T_0, T_1)^2 \mathcal E\left(p \mathfrak C_p (T_1 - T_0)\right) \frac{\lambda_{\max}}{2 \lambda_{\min}}\right]^{1/p} & if $p < +\infty$, \\
C_g(T_0, T_1) e^{\mathfrak C_\infty (T_1 - T_0)} & if $p = +\infty$,
\end{dcases*}
\end{equation}
and
\begin{equation}
\label{eq:def-mathfrak-Gp}
\mathfrak G_p = \begin{dcases*}
\left(\frac{M(T_0, T_1)}{\lambda_{\min}}\right)^{1/p} \left(2 (T_1 - T_0)\right)^{1 - \frac{1}{p}} \Bigl[1 & \\
\qquad {} + C_g(T_0, T_1) \bigl(M(T_0, T_1) (T_1 - T_0) \mathcal E\left(p \mathfrak C_p (T_1 - T_0)\right) \bigr)^{1/p}\Bigr] & if $p < +\infty$, \\
(T_1 - T_0)\left[1 + C_g(T_0, T_1) e^{\mathfrak C_\infty (T_1 - T_0)}\right] & if $p = +\infty$.
\end{dcases*}
\end{equation}
\end{proposition}

\begin{proof}
Since $0 < T_1 - T_0 \leq \frac{1}{\lambda_{\max}}$, we have $(t, 1) \in \Gamma_i^+(T_0)$ for every $i \in \llbracket 1, N\rrbracket$ and $t \in [T_0, T_1]$. In particular, from \eqref{eq:fixed-point-compact}, \eqref{eq:def-psi-T}, and \eqref{eq:V}, we have
\[
\mathbf u_{|x = 1} = \mathbf U_{|x = 1} + \mathbf G(\cdot, 1, \mathbf u).
\]
We consider in the sequel the case $p < +\infty$, the case $p = +\infty$ being treated similarly. By Lemmas~\ref{lemma:U} and \ref{lemma:G}, we obtain that,
\begin{multline*}
\norm{\mathbf u_{|x = 1}}_{\mathsf Y^p(T_0, T_1)} \leq \left(\frac{M(T_0, T_1)}{\lambda_{\min}}\right)^{1/p} \Bigl[\norm{\mathbf u_0}_{\overline{\mathsf Y}^p} \\ + (2(T_1 - T_0))^{1 - \frac{1}{p}} \left(C_g^0(T_0, T_1) + C_g(T_0, T_1) \norm{\mathbf u}_{\mathsf X^p(T_0, T_1)}\right)\Bigr].
\end{multline*}
Using \eqref{eq:estim-u} from Theorem~\ref{th-p-finite} to estimate $\norm{\mathbf u}_{\mathsf X^p(T_0, T_1)}$ and the fact that $T_1 \leq T_0 + \frac{1}{\lambda_{\max}}$, we obtain \eqref{eq:estim-x-1}.
\end{proof}

\begin{remark}
\label{remk:estim-x-1-infty-improved}
In the case $p = +\infty$, \eqref{eq:estim-x-1} can be refined to get
\begin{align*}
\norm{\mathbf u_{|x = 1}}_{\mathsf Y^\infty(T_0, T_1)} \leq {} & \norm{\mathbf u_0}_{\overline{\mathsf Y}^\infty} + (T_1 - T_0) \Bigl[C_g^0(T_0, T_1) \\ & {} + C_g(T_0, T_1) e^{\mathfrak C_\infty (T_1 - T_0)} \max\left(\norm{\mathbf u_0}_{\overline{\mathsf Y}^\infty}, \norm{\mathbf v}_{\mathsf Y^\infty(T_0, T_1)}, C_g^0(T_0, T_1)\right)\Bigr]. \qedhere
\end{align*}
\end{remark}

For $\mathbf u_0\in \overline{\mathsf Y}^p$, one can define, by using Theorem~\ref{th-p-finite}, the function
\begin{equation}\label{eq:Vu_0}
\mathcal T_{\mathbf u_0}\colon
\left\{
\begin{aligned}
\mathsf Y^p(T_0) & \to \mathsf Y^p(T_0), \\
\mathbf v & \mapsto \mathbf u_{|x = 1},
\end{aligned}
\right.
\end{equation}
where $\mathbf u$ is the mild solution of $\Sigma(\Lambda, \mathbf g)$ with initial condition $\mathbf u_0$ and boundary condition $\mathbf v$. According to Proposition~\ref{prop:Lipschitz}, $\mathcal T_{\mathbf u_0}$ is Lipschitz continuous under Assumptions~\ref{assumption:lambda-including-lambda-min} and \ref{assump:g}. Moreover, thanks to Proposition~\ref{prop:trace2}, one can improve the estimate for the Lipschitz constant of $\mathcal T_{\mathbf u_0}$ on small time intervals.

\begin{proposition}\label{prop:trace1}
Let $p \in [1, +\infty]$, $T_0 \in \mathbb R$, $T_1 \in \left(T_0, T_0 + \frac{1}{\lambda_{\max}}\right]$, and $\mathbf u_0 \in \overline{\mathsf Y}^p$. Suppose that Assumptions~\ref{assumption:lambda-including-lambda-min} and \ref{assump:g} hold. Then the Lipschitz constant of the map $\mathcal T_{\mathbf u_0}\colon \mathsf Y^p(T_0, T_1) \to \mathsf Y^p(T_0, T_1)$ can be upper bounded by $(T_1 - T_0) \mathfrak F_p$, where $\mathfrak F_p$ is the constant defined in \eqref{eq:def-mathfrak-Fp}.
\end{proposition}

\begin{proof}
Let $\mathbf v_1, \mathbf v_2 \in \mathsf Y^p(T_0, T_1)$ and denote by $\mathbf u_1$ and $\mathbf u_2$ the mild solutions of $\Sigma(\Lambda, \mathbf g)$ with initial condition $\mathbf u_0$ and boundary conditions $\mathbf v_1$ and $\mathbf v_2$, respectively. Similarly to the proof of Proposition~\ref{prop:Lipschitz}, we set $\mathbf v = \mathbf v_1 - \mathbf v_2$, $\mathbf u = \mathbf u_1 - \mathbf u_2$ and $\widetilde{\mathbf g}(t, x, \mathbf w) = \mathbf g(t, x, \mathbf u_2(t, \cdot) + \mathbf w) - \mathbf g(t, x, \mathbf u_2(t, \cdot))$ for $(t, x) \in (T_0, T_1) \times (0, 1)$ and $\mathbf w \in \overline{\mathsf Y}^p$, and then $\widetilde{\mathbf g}$ satisfies Assumption~\ref{assump:g} with $C_{\widetilde g}^0(T_0, T_1) = 0$ and $C_{\widetilde g}(T_0, T_1) = C_g(T_0, T_1)$ and $\mathbf u$ is a mild solution of $\Sigma(\Lambda, \widetilde{\mathbf g})$ with initial condition $\mathbf 0$ and boundary condition $\mathbf v$. The conclusion now follows immediately from Proposition~\ref{prop:trace2}.
\end{proof}

\subsection{Further properties in the local case}
\label{ssec:local}
When $\mathbf g$ is local, i.e., when Assumption~\ref{assump:g-local} is satisfied, one can obtain an additional property of solutions of $\Sigma(\Lambda, \mathbf g)$, stating that, in a certain subdomain of $(T_0, +\infty) \times (0, 1)$, solutions do not depend on the boundary condition $\mathbf v$. This property, which has also been observed in \cite[Lemma~4.3]{BastinGlobal} for systems of conservation laws, is crucial for our strategy for the study of the closed-loop system in the local case in Section~\ref{sec:closed-loop-local}. We start with a preliminary result on $\Upsilon_{T_0}^{T_1}$.

\begin{lemma}
\label{lem:delta}
Let $p \in [1, +\infty]$, $T_0, T_1 \in \mathbb R$ with $T_0 \leq T_1$, $\mathbf u_0 \in \overline{\mathsf Y}^p$, $\mathbf v \in \mathsf Y^p(T_0, T_1)$, and consider the function $\Upsilon_{T_0}^{T_1}\colon (T_0, T_1) \times (0, 1) \times \mathsf X^p(T_0, T_1) \to \mathbb R^N$ defined by \eqref{eq:def-psi-T}. Suppose that Assumption~\ref{assump:g-local} holds true. Define
\begin{equation}
\label{eq:Delta}
\Delta_{T_0}^{T_1} = \{(t, x) \in [T_0, T_1] \times [0, 1] \suchthat (t - T_0) \lambda_{\max} \leq x\}.
\end{equation}
Then, for every $\mathbf u \in \mathsf X^p(T_0, T_1)$, the restriction $\Upsilon_{T_0}^{T_1}(\cdot, \cdot, \mathbf u)_{|\Delta_{T_0}^{T_1}}$ only depends on $\mathbf u_0$ and $\mathbf u_{|\Delta_{T_0}^{T_1}}$, i.e., it is independent of $\mathbf v$ and of the values of $\mathbf u$ outside $\Delta_{T_0}^{T_1}$.
\end{lemma}

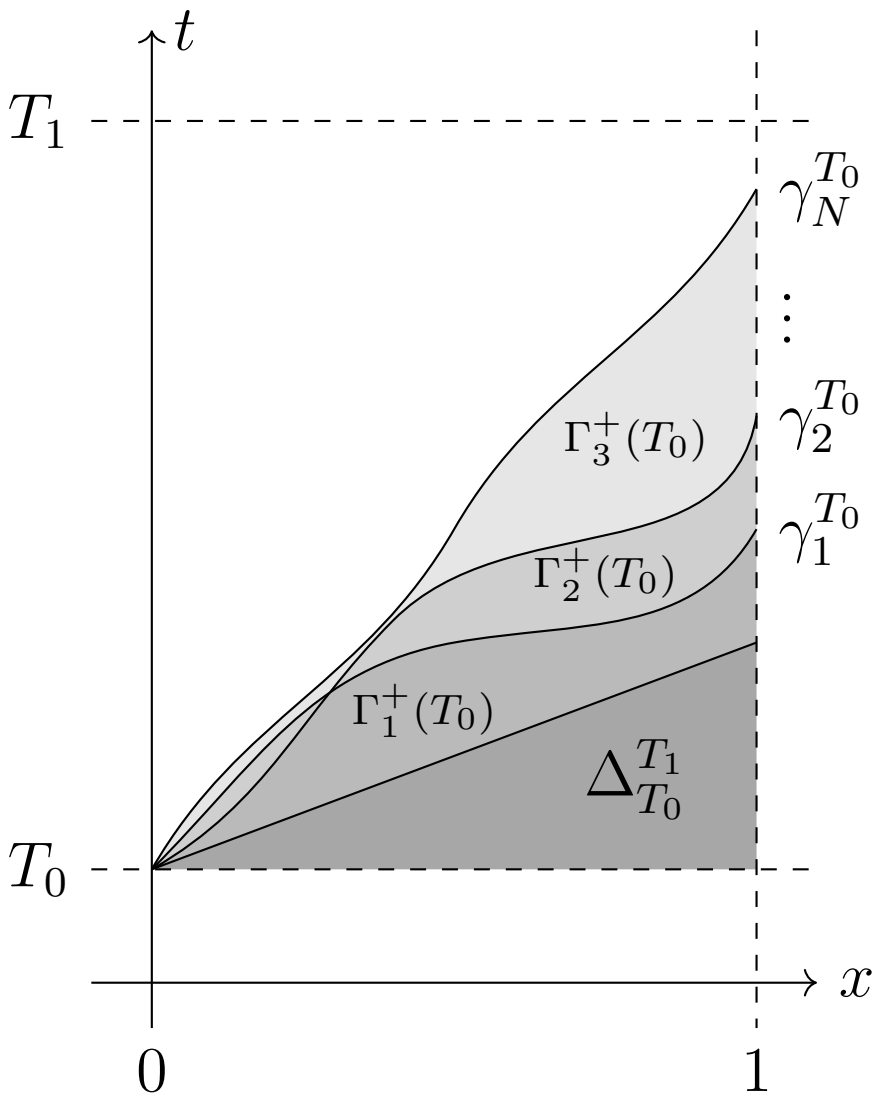
\begin{figure}[ht]
\centering
\begin{tikzpicture}[x = 2cm, y = 1.5cm]
\fill[opacity = 0.1] (0, 0.5) to[out=45, in=190] (1, 1.5) to[out=10, in=-120] (2, 2) -- (2, 0.5) -- cycle;
\fill[opacity = 0.1] (0, 0.5) to[out=30, in=-135] (0.8, 1.6) to[out=45, in=-100] (2, 2.5) -- (2, 0.5) -- cycle;
\fill[opacity = 0.1] (0, 0.5) to[out=60, in=-120] (1, 2) to[out=60, in=-120] (2, 3.5) -- (2, 0.5) -- cycle;
\fill[opacity = 0.1] (0, 0.5) -- (2, 1.5) -- (2, 0.5) -- cycle;

\draw[->] (-0.2, 0) -- (2.2, 0) node[right] {$x$};
\draw[->] (0, -0.2) -- (0, 4.2) node[right] {$t$};
\draw[dashed] (2, 4.2) -- (2, -0.2) node[below] {$1$};
\draw[dashed] (-0.2, 0.5) node[left] {$T_0$} -- (2.2, 0.5);
\draw[dashed] (-0.2, 3.8) node[left] {$T_1$} -- (2.2, 3.8);
\draw (0, 0.5) to[out=45, in=190] (1, 1.5) to[out=10, in=-120] (2, 2) node[right] {$\gamma_1^{T_0}$};
\draw (0, 0.5) to[out=30, in=-135] (0.8, 1.6) to[out=45, in=-100] (2, 2.5) node[right] {$\gamma_2^{T_0}$};
\draw (0, 0.5) to[out=60, in=-120] (1, 2) to[out=60, in=-120] (2, 3.5) node[right] {\(\gamma_N^{T_0}\)};
\draw (0, -0.2) node[below] {$0$};
\node[right] at (2, 3) {\(\vdots\)};
\draw (0, 0.5) -- (2, 1.5);

\node at (1.6, 0.9) {\(\Delta_{T_0}^{T_1}\)};
\node at (0.9, 1.2) {\scriptsize \(\Gamma_1^+(T_0)\)};
\node at (1.5, 1.8) {\scriptsize \(\Gamma_2^+(T_0)\)};
\node at (1.6, 2.4) {\scriptsize \(\Gamma_3^+(T_0)\)};
\end{tikzpicture}
\caption{Illustration of the set \(\Delta_{T_0}^{T_1}\) from \eqref{eq:Delta}.}
\label{fig:DeltaT0T1}
\end{figure}

An illustration of the set \(\Delta_{T_0}^{T_1}\) from \eqref{eq:Delta} is provided in Figure~\ref{fig:DeltaT0T1}, which also represents the sets \(\Gamma_i^+(T_0)\). The construction of \(\Delta_{T_0}^{T_1}\) ensures that it is included in \(\Gamma_i^+(T_0)\) for every \(i \in \llbracket 1, N\rrbracket\).

\begin{proof}
Recalling that $\Upsilon_{T_0}^{T_1}$ is defined as the right-hand side of \eqref{eq:main-fixed-point} and using the fact that $\Delta_{T_0}^{T_1} \subset \Gamma_i^+(T_0)$ for every $i \in \llbracket 1, N\rrbracket$, we have that, for $i \in \llbracket 1, N\rrbracket$ and $(t, x) \in \Delta_{T_0}^{T_1}$,
\begin{equation}
\label{eq:Upsilon-in-Delta}
(\Upsilon_{T_0}^{T_1})_i (t, x, \mathbf u) = u_{0i}(\Phi_i(T_0, t, x)) + \int_{T_0}^t g_i(s, \Phi_i(s, t, x), \mathbf u(s, \Phi_i(s, t, x))) \diff s,
\end{equation}
where $g_i$ denotes the $i$-th component of the function $g\colon \mathbb R \times (0, 1) \times \mathbb R^N \to \mathbb R^N$ from Assumption~\ref{assump:g-local}. 

We now remark that
\begin{equation}
\label{eq:remains-in-Delta}
(t, x) \in \Delta_{T_0}^{T_1} \implies \forall s \in [T_0, t],\, (s, \Phi_i(s, t, x)) \in \Delta_{T_0}^{T_1}.
\end{equation}
Indeed, we have
\[
x - \Phi_i(s, t, x) \leq \lambda_{\max} (t - s) \leq x - \lambda_{\max}(s - T_0)
\]
since $(t, x) \in \Delta_{T_0}^{T_1}$, i.e., $\lambda_{\max} (t - T_0) \leq x$. Hence $\Phi_i(s, t, x) \geq \lambda_{\max}(s - T_0)$, yielding the conclusion of \eqref{eq:remains-in-Delta}.

Finally, the conclusion follows from \eqref{eq:remains-in-Delta} since, in the right-hand side of \eqref{eq:Upsilon-in-Delta}, $\mathbf u$ is evaluated only in points belonging to $\Delta_{T_0}^{T_1}$.
\end{proof}

\begin{proposition}
\label{prop:triangle}
Let $p \in [1, +\infty]$, $T_0, T_1 \in \mathbb R$ with $T_0 \leq T_1$, and $\Delta_{T_0}^{T_1}$ be defined by \eqref{eq:Delta}. Suppose that Assumptions~\ref{assumption:lambda} and \ref{assump:g-local} holds true. Given $\mathbf u_0 \in \overline{\mathsf Y}^p$ and $\mathbf v \in \mathsf Y^p(T_0, T_1)$, let $\mathbf u$ be the unique mild solution of $\Sigma(\Lambda, \mathbf g)$ in $\mathsf X^p(T_0, T_1)$ with initial condition $\mathbf u_0$ and boundary condition $\mathbf v$. Then $\mathbf u_{|\Delta_{T_0}^{T_1}}$ only depends on $\mathbf u_0$, i.e., it is independent of $\mathbf v$.
\end{proposition}

\begin{proof}
Let $\mathsf Z = L^p(\Delta_{T_0}^{T_1}, \mathbb R^N)$ and define $\Gamma\colon \mathsf Z \to \mathsf Z$ as the mapping that associates, with every $\mathbf w\in \mathsf Z$, the function $\Upsilon_{T_0}^{T_1} (\cdot, \cdot, \mathbf w)$ as given in \eqref{eq:Upsilon-in-Delta}. Note that this mapping is well-defined thanks to Lemma~\ref{lem:delta}. Recall that $\mathbf u$ being a mild solution of $\Sigma(\Lambda, \mathbf g)$ is equivalent to saying that $\mathbf u$ is a fixed point of $\mathbf w \mapsto \Upsilon_{T_0}^{T_1}(\cdot, \cdot, \mathbf w)$ on $\mathsf X^p(T_0,T_1)$, and hence after taking restrictions to $\Delta_{T_0}^{T_1}$ and using again Lemma~\ref{lem:delta} one gets that $\mathbf u_{|\Delta_{T_0}^{T_1}}$ is a fixed point of $\Gamma$, yielding the conclusion since $\Gamma$ does not depend on $\mathbf v$.
\end{proof}

\section{Closed-loop system}
\label{sec:closed-loop}

We now address the main issue of this paper, which consists in establishing existence results in the case where the boundary condition $\mathbf{v}(\cdot)$ in \eqref{eq:Hyperbolic}, seen as a control function, takes the form of a feedback, i.e., is a function of the state $\mathbf{u}_{|x = 1}$. More precisely, we aim at investigating the well-posedness for mild solutions of systems of the type \(\Sigma(\Lambda, \mathbf g, F)\) from \eqref{eq:HyperbolicClosed}, where $\Lambda$ and $\mathbf g$ satisfy Assumption~\ref{assumption:lambda} and Assumption~\ref{assump:g} respectively, while the feedback map $F$ is a set-valued map defined on $\mathsf Y^p(T_0)$ and taking as values nonempty subsets of $\mathsf Y^p(T_0)$. Note that such a general definition for $F$ allows one to cover non-causal phenomena on the feedback relation between $\mathbf u_{|x = 0}$ and $\mathbf u_{|x = 1}$. However, as already mentioned in Introduction, we will not address such issues in the present paper and we will restrict to the causal case, in the sense of Definition~\ref{def:static-causal}\ref{item:def-causal}.

The construction given below provides an appropriate concept of restriction to finite intervals of the form $(T_1, T_2)$ for set-valued maps $F\colon \mathsf Y^p(T_0) \rightrightarrows \mathsf Y^p(T_0)$. Note that, as $F(\mathbf w)(t)$ depends not only on $\mathbf w(t)$ but also on all values of $\mathbf w$ in $(T_0, t)$, such a restriction is not canonical and depends on a given ``history'' of $F$ between $(T_0, T_1)$.

\begin{definition}\label{def:restriction}
Let $F\colon \mathsf Y^p(T_0) \rightrightarrows \mathsf Y^p(T_0)$ be causal, $T_1, T_2 \in \mathbb R \cup \{+\infty\}$ be such that $T_0 < T_1 < T_2$, and $\overline{\mathbf v}, \overline{\mathbf w} \in \mathsf Y^p(T_0, T_1)$ with $\overline{\mathbf v} \in F(\overline{\mathbf w})$. We define the \emph{$(\overline{\mathbf v}, \overline{\mathbf w})$-restriction} of $F$ to $(T_1, T_2)$ as the set-valued map $\overline F\colon \mathsf Y^p(T_1, T_2) \rightrightarrows \mathsf Y^p(T_1, T_2)$ given by
\[
\overline F(\mathbf w) = \{\mathbf v \in \mathsf Y^p(T_1, T_2) \suchthat \overline{\mathbf v} \diamond \mathbf v\in F(\overline{\mathbf w}\diamond \mathbf w)\}.
\]
\end{definition}

\begin{remark}
\label{remk:causal-nonempty}
If $F$ is causal and takes nonempty values, then any $(\overline{\mathbf v}, \overline{\mathbf w})$-restriction of $F$ also takes nonempty values. Indeed, for every $\mathbf w \in \mathsf Y^p(T_1, T_2)$, we have
\[
\overline{\mathbf v} \in F(\overline{\mathbf w}) = F(\overline{\mathbf w} \diamond \mathbf w)_{|(T_0, T_1)},
\]
where the equality follows from causality. Hence, $F(\overline{\mathbf w} \diamond \mathbf w)$ contains an element of the form $\overline{\mathbf v} \diamond \mathbf v$ for some $\mathbf v \in \mathsf Y^p(T_1, T_2)$.
\end{remark}

\begin{remark}
An important particular case of the boundary condition of \eqref{eq:HyperbolicClosed} is the case \(\mathbf u(t, 0) = f(\mathbf u(t, 1))\) for some single-valued function \(f\colon \mathbb R^N \to \mathbb R^N\). This can be written under the form \eqref{eq:HyperbolicClosed} by defining \(F\colon \mathsf Y^p(T_0) \rightrightarrows \mathsf Y^p(T_0)\) for \(\mathbf w \in \mathsf Y^p(T_0)\) by
\[
F(\mathbf w) = \{\mathbf v \in \mathsf Y^p(T_0) \suchthat \mathbf v(t) = f(\mathbf w(t)) \text{ for a.e.\ } t \in (T_0, +\infty)\}.
\]
Note that, in order for \(F\) to take non-empty values, one must ensure that \(f \circ \mathbf w\) belongs to \(\mathsf Y^p(T_0)\) for every \(\mathbf w \in \mathsf Y^p(T_0)\). This is the case if \(f\) is universally measurable (i.e., measurable with respect to the universal \(\sigma\)-algebra of \(\mathbb R^N\); see, e.g., \cite[Section~8.4]{Cohn2013Measure}) and has linear growth. Note that, for \(N = 1\) and \(p < +\infty\), this is a necessary and sufficient condition (see \cite{Chitour2021One}). In the case \(p = +\infty\), the linear growth condition on \(f\) can be replaced by the assumption that \(f\) maps bounded sets onto bounded sets.
\end{remark}

We next provide a definition for mild solutions of \eqref{eq:HyperbolicClosed}.

\begin{definition}\label{def:HyperbolicClosed}
Let $p \in [1, +\infty]$, $T_0 \in \mathbb R$, and $F\colon \mathsf Y^p(T_0) \rightrightarrows \mathsf Y^p(T_0)$ be causal. Assume that $\Lambda$ and $\mathbf g$ satisfy Assumptions~\ref{assumption:lambda-including-lambda-min} and \ref{assump:g}, respectively. Let $\mathbf u_0 \in \overline{\mathsf Y}^p$. For $T_1 > T_0$, we say that $\mathbf u \in \mathsf X^p(T_0, T_1)$ is a \emph{mild solution} of $\Sigma(\Lambda, \mathbf g, F)$ in $\mathsf X^p(T_0, T_1)$ with initial condition $\mathbf u_0$ if there exists $\mathbf v \in \mathsf Y^p(T_0, T_1)$ such that
the following assertions hold true.
\begin{enumerate}
\item The function $\mathbf u$ is a mild solution of $\Sigma(\Lambda, \mathbf g)$ in $\mathsf X^p(T_0, T_1)$ with initial condition $\mathbf u_0$ and boundary condition $\mathbf v$. 
\item We have that $\mathbf v \in F(\mathbf u_{|x = 1})$.
\end{enumerate}
Similarly, we say that $\mathbf u \in \mathsf X^p(T_0)$ is a \emph{mild solution} of $\Sigma(\Lambda, \mathbf g, F)$ in $\mathsf X^p(T_0)$ with initial condition $\mathbf u_0$ if, for every $T_1 > T_0$, $\mathbf u$ is a mild solution of $\Sigma(\Lambda, \mathbf g, F)$ in $\mathsf X^p(T_0, T_1)$ with initial condition $\mathbf u_0$.
\end{definition}

\begin{remark}
Using the notations of the definition, one gets by Theorem~\ref{th-p-finite} that, for every $\mathbf v \in \mathsf Y^p(T_0, T_1)$, $\Sigma(\Lambda, \mathbf g)$ admits a unique mild solution $\mathbf u \in \mathsf X^p(T_0, T_1)$ with initial condition $\mathbf u_0$ and boundary condition $\mathbf v$, and this solution further verifies that $\mathbf u_{|x = 1}$ belongs to $\mathsf Y^p(T_0, T_1)$. In particular, $F(\mathbf u_{|x = 1})$ is well-defined.
\end{remark}

Using the trace function $\mathcal T_{\mathbf u_0}$ defined in \eqref{eq:Vu_0}, one can provide the following characterization of mild solutions of $\Sigma(\Lambda, \mathbf g, F)$ in terms of a fixed-point of a set-valued map, which is trivially equivalent to Definition~\ref{def:HyperbolicClosed}.

\begin{lemma}\label{lem:fixed-point}
Let $p \in [1, +\infty]$, $T_0 \in \mathbb R$, $\mathbf u_0 \in \overline{\mathsf Y}^p$, $F\colon \mathsf Y^p(T_0) \rightrightarrows \mathsf Y^p(T_0)$ be causal, and $\Lambda$ and $\mathbf g$ satisfy Assumptions~\ref{assumption:lambda-including-lambda-min} and \ref{assump:g}, respectively. Then, $\mathbf u \in \mathsf X^p(T_0)$ (respectively, for every $T_1>T_0$, $\mathbf u \in \mathsf X^p(T_0, T_1)$) is a mild solution of $\Sigma(\Lambda, \mathbf g, F)$ with initial condition $\mathbf u_0$ if and only 
there exists $\mathbf v \in \mathsf Y^p(T_0)$ (respectively, $\mathbf v \in \mathsf Y^p(T_0, T_1)$)
such that $\mathbf u$ is the mild solution of $\Sigma(\Lambda, \mathbf g)$ with initial condition $\mathbf u_0$ and boundary condition $\mathbf v$ and $\mathbf v$ is a fixed point of the set-valued map $F \circ \mathcal T_{\mathbf u_0}$ (respectively, the restriction of the set-valued map $F \circ \mathcal T_{\mathbf u_0}$ to $\mathsf Y^p(T_0, T_1)$).
\end{lemma}

We also have the following elementary property on the concatenation of solutions of $\Sigma(\Lambda, \mathbf g, F)$.

\begin{lemma}[Concatenation of two mild solutions of $\Sigma(\Lambda, \mathbf g, F)$]
\label{lemma:recollement-closed-loop}
Let $p \in [1, +\infty]$, $T_0, T_1, T_2 \in \mathbb R$ with $T_0 < T_1 < T_2$, $\mathbf u_0 \in \overline{\mathsf Y}^p$, and $F\colon \mathsf Y^p(T_0) \rightrightarrows \mathsf Y^p(T_0)$ be causal. Suppose that Assumptions~\ref{assumption:lambda} and \ref{assump:g} hold. Let $\mathbf u^{(1)}$ be a mild solution of $\Sigma(\Lambda, \mathbf g, F)$ in $\mathsf X^p(T_0, T_1)$ with initial condition $\mathbf u_0$, and define $\mathbf u_1 := {\mathbf u^{(1)}}_{|t = T_1} \in \overline{\mathsf Y}^p$, $\overline{\mathbf v} := {\mathbf u^{(1)}}_{|x = 0}$, and $\overline{\mathbf w} := {\mathbf u^{(1)}}_{|x = 1}$. Let $\mathbf u^{(2)}$ be a mild solution of $\Sigma(\Lambda, \mathbf g, \overline F)$ in $\mathsf X^p(T_1, T_2)$ with initial condition $\mathbf u_1$, where $\overline F$ is the $(\overline{\mathbf v}, \overline{\mathbf w})$-restriction of $F$ to $(T_1, T_2)$. Define $\mathbf u \in \mathsf X^p(T_0, T_2)$ by
\[
\mathbf u(t, x) = \begin{dcases*}
\mathbf u^{(1)}(t, x), & if $t \in (T_0, T_1)$, \\
\mathbf u^{(2)}(t, x), & if $t \in (T_1, T_2)$.
\end{dcases*}
\]
Then $\mathbf u$ is a mild solution of $\Sigma(\Lambda, \mathbf g, F)$ in $\mathsf X^p(T_0, T_2)$ with initial condition $\mathbf u_0$.
\end{lemma}

\begin{proof}
Define ${\mathbf v}\in \mathsf Y^p(T_0, T_2)$ by $\mathbf v = \overline{\mathbf v} \diamond \mathbf u^{(2)}_{|x = 0}$. Note that $\mathbf u^{(1)}$ (resp., $\mathbf u^{(2)}$) is a mild solution of $\Sigma(\Lambda, g)$ in $\mathsf X^p(T_0, T_1)$ (resp., $\mathsf X^p(T_1, T_2)$) with initial condition $\mathbf u_0$ (resp., $\mathbf u_1$) and boundary condition $\mathbf v_{|(T_0, T_1)}$ (resp., $\mathbf v_{|(T_1, T_2)}$). Thus, by Lemma~\ref{lemma:recollement}, $\mathbf u$ is a mild solution of $\Sigma(\Lambda, g)$ with initial condition $\mathbf u_0$ and boundary condition $\mathbf v$. The conclusion follows since $\mathbf v = \overline{\mathbf v} \diamond \mathbf u^{(2)}_{|x = 0} \in F(\overline{\mathbf w} \diamond \mathbf u^{(2)}_{|x = 1} ) = F(\mathbf u_{|x = 1})$.
\end{proof}

In the sequel, we prove existence of mild solutions for \eqref{eq:HyperbolicClosed}. In the case where the source term $\mathbf g$ of \eqref{eq:Hyperbolic} is nonlocal (as it is in the previous part of the paper), we must also provide specific assumptions on the feedback map $F$ in order to get such an existence relying on a fixed point result given in Appendix. Instead, in the case where the source term $\mathbf g$ is local, we derive an existence result with basically no specific assumptions on $F$.

\subsection{Local source term \texorpdfstring{$\mathbf g$}{g}}
\label{sec:closed-loop-local}

In this section, we consider the particular case in which $\mathbf g$ depends locally on its third variable, i.e., we assume that it satisfies Assumption~\ref{assump:g-local}. In that case, our main result on the existence of mild solutions of $\Sigma(\Lambda, \mathbf g, F)$ is the following.

\begin{theorem}

\label{thm:exist-closed-local}
Let $p \in [1, +\infty]$, $T_0 \in \mathbb R$, $\mathbf u_0 \in \overline{\mathsf Y}^p$, $\Lambda$ and $\mathbf g$ satisfy Assumptions~\ref{assumption:lambda-including-lambda-min} and \ref{assump:g-local}, respectively, and $F\colon \mathsf Y^p(T_0) \rightrightarrows \mathsf Y^p(T_0)$ be causal and take nonempty values. Then there exists a mild solution $\mathbf u \in \mathsf X^p(T_0)$ of $\Sigma(\Lambda, \mathbf g, F)$ given in \eqref{eq:HyperbolicClosed} with initial condition $\mathbf u_0$, which, in addition, is unique if $F$ is single-valued.
\end{theorem}

\begin{proof}
Let $h = \frac{1}{\lambda_{\max}}$ and, for $k \in \mathbb N$, define $t_k = T_0 + k h$. We construct the solution on the time intervals $(T_0, t_k)$ inductively on $k \in \mathbb N^\ast$. The construction for $k = 1$ is similar to that of the general inductive step, and we thus only provide an argument for the latter. Let $k \in \mathbb N^\ast$ and $\mathbf u \in \mathsf X^p(T_0, t_k)$ be a mild solution of $\Sigma(\Lambda, \mathbf g, F)$ with initial condition $\mathbf u_0$, which, in addition, is unique if $F$ is single-valued. 

Let $\mathbf v_k = \mathbf u_{|x = 0} \in \mathsf Y^p(T_0, t_k)$, $\mathbf w_k = \mathbf u_{|x = 1} \in \mathsf Y^p(T_0, t_k)$, and $\mathbf u_k = \mathbf u_{|t = t_k} \in \overline{\mathsf Y}^p$. Let $F_k$ be the $(\mathbf v_k, \mathbf w_k)$-restriction of $F$ to $(t_k, t_{k+1})$ and note that, since $F$ is causal and takes nonempty values, $F_k$ takes nonempty values thanks to Remark~\ref{remk:causal-nonempty}. Moreover, if $F$ is single-valued, so is $F_k$.

Let $\Delta_{t_k}^{t_{k+1}}$ be defined as in \eqref{eq:Delta}. Applying Proposition~\ref{prop:triangle}, we deduce that any mild solution of $\Sigma(\Lambda, \mathbf g)$ in $\mathsf X^p(t_k, t_{k+1})$ with initial condition $\mathbf u_k$ has the same restriction to $\Delta_{t_k}^{t_{k+1}}$, and we use $\mathbf w \in \mathsf Y^p(t_k, t_{k+1})$ to denote its restriction to $x = 1$. Pick any $\mathbf v \in F_k(\mathbf w) \in \mathsf Y^p(t_k, t_{k+1})$ and denote by $\widetilde{\mathbf u}$ the unique mild solution of $\Sigma(\Lambda, \mathbf g)$ in $\mathsf X^p(t_k, t_{k+1})$ with initial condition $\mathbf u_k$ and boundary condition $\mathbf v$. Since $\widetilde{\mathbf u}_{|x = 1} = \mathbf w$, then $\widetilde{\mathbf u}$ is a mild solution of $\Sigma(\Lambda, \mathbf g, F_k)$ with initial condition $\mathbf u_k$, and it is the unique such mild solution if $F$ is single-valued since, in this case, the choice of $\mathbf v$ is unique. We obtain the desired solution in $\mathsf X^p(T_0, t_{k+1})$ by Lemma~\ref{lemma:recollement-closed-loop} applied to $\mathbf u$ and $\widetilde{\mathbf u}$.
\end{proof}

\subsection{Nonlocal source term \texorpdfstring{$\mathbf g$}{g}}
\label{sec:nonlocal-g-mild}

We consider in this section a general nonlocal source term $\mathbf g$, and a feedback map $F$ satisfying the following assumptions.

\begin{assumption}
\label{assump:F1-F2}
Let $p \in [1, +\infty]$ and $T_0 \in \mathbb R$. The feedback map $F\colon \mathsf Y^p(T_0) \rightrightarrows \mathsf Y^p(T_0)$ is given, for $\mathbf w \in \mathsf Y^p(T_0)$, by
\begin{equation}
\label{eq:F_sum_F1_F2}
F(\mathbf w) = F_1(\mathbf w) + F_2(\mathbf w),
\end{equation}
where $F_i\colon \mathsf Y^p(T_0) \rightrightarrows \mathsf Y^p(T_0)$ for $i \in \{1, 2\}$ and the set-valued maps $F_1$ and $F_2$ are causal, take nonempty closed convex values, and satisfy the following assumptions.
\begin{enumerate}
\item\label{assump:F1} There exist $T_\ast > 0$ and $a_1 > 0$ such that, for every $T_1 \in (T_0, +\infty)$, the set $F_1(\mathbf 0)_{\rvert (T_0, T_1)}$ is a bounded subset of $\mathsf Y^p(T_0, T_1)$ and, for every $\overline{\mathbf w} \in \mathsf Y^p(T_0, T_1)$, and $\overline{\mathbf v}_1 \in F_1(\overline{\mathbf w})$, the 
$(\overline{\mathbf v}_1, \overline{\mathbf w})$-restriction of $F_1$ to $(T_1, T_1 + T_\ast)$ (in the sense of Definition~\ref{def:restriction}), denoted by $\overline{F}_1$, is Lipschitz continuous with constant $a_1$ with respect to the Hausdorff distance, i.e., for all $\mathbf w_{a}, \mathbf w_{b}$ in $\mathsf Y^p(T_1, T_1 + T_\ast)$, we have
\begin{equation}
\label{eq:TT'}
d_H(\overline{F}_1(\mathbf w_{a}), \overline{F}_1(\mathbf w_{b})) \leq a_1 \norm{\mathbf w_{a} - \mathbf w_{b}}_{\mathsf Y^p(T_1, T_1 + T_\ast)},
\end{equation}
where $d_{H}$ denotes the Hausdorff distance in $\mathsf Y^p(T_1, T_1 + T_\ast)$.

\item\label{assump:F2} $F_2$ has closed graph and, for every $T_1 > T_0$, the image of a bounded subset of $\mathsf Y^p(T_0, T_1)$ by $F_2$ is relatively compact in $\mathsf Y^p(T_0, T_1)$. In addition, there exists $T_\ast > 0$ such that, for every $T_1 \in (T_0, +\infty)$, there exist constants $a_2 > 0$ and $b_2 > 0$ such that, for every $\overline{\mathbf w} \in \mathsf Y^p(T_0, T_1)$ and $\overline{\mathbf v}_2 \in F_2(\overline{\mathbf w})$, the $(\overline{\mathbf v}_2, \overline{\mathbf w})$-restriction of $F_2$ to $(T_1, T_1 + T_\ast)$ (in the sense of Definition~\ref{def:restriction}), denoted by $\overline{F}_2$, has linear growth with constants $a_2$ and $b_2$, i.e., for every \(\mathbf w \in \mathsf Y^p(T_1, T_1 + T_\ast)\) and \(\mathbf v \in \overline{F}_2(\mathbf w)\), we have
\begin{equation}
\label{eq:linear-growth}
\norm{\mathbf v}_{\mathsf Y^p(T_1, T_1 + T_\ast)} \leq a_2 \norm{\mathbf w}_{\mathsf Y^p(T_1, T_1 + T_\ast)} + b_2.
\end{equation}
\end{enumerate}
\end{assumption}

We now show that, if Assumptions~\ref{assump:F1-F2}\ref{assump:F1} and \ref{assump:F2} are satisfied for some $T_\ast > 0$, then they are also satisfied for any $T \in (0, T_\ast)$. We start with \ref{assump:F1}.

\begin{lemma}\label{lem:F1}
Suppose that $F_1\colon \mathsf Y^p(T_0) \rightrightarrows \mathsf Y^p(T_0)$ is causal, takes nonempty values, and satisfies Assumption~\ref{assump:F1-F2}\ref{assump:F1}. Then, for every $T \in (0, T_*]$, $T_1 \in (T_0, +\infty)$, $\overline{\mathbf w} \in \mathsf Y^p(T_0, T_1)$, and $\overline{\mathbf v}_1 \in F_1(\overline{\mathbf w})$, the $(\overline{\mathbf v}_1, \overline{\mathbf w})$-restriction of $F_1$ to $(T_1, T_1 + T)$, denoted by $\widetilde F_1$, is Lipschitz continuous with constant $a_1$, i.e., for all $\mathbf w_{a}, \mathbf w_{b}$ in $\mathsf Y^p(T_1, T_1 + T)$, we have
\begin{equation}
\label{eq:tilde-F1-Lip}
d_H(\widetilde F_1(\mathbf w_{a}), \widetilde F_1(\mathbf w_{b})) \leq a_1 \norm{\mathbf w_{a} - \mathbf w_{b}}_{\mathsf Y^p(T_1, T_1 + T)}.
\end{equation}
As a consequence, there exists $b_1 > 0$ depending only on $T_1$ and $T_\ast$ such that, for every $T \in (0, T_\ast]$, $\overline{\mathbf w} \in \mathsf Y^p(T_0, T_1)$, and $\overline{\mathbf v}_1 \in F_1(\overline{\mathbf w})$, the map $\widetilde F_1$ has linear growth with constants $a_1$ and $b_1$, i.e., for every $\mathbf w \in \mathsf Y^p(T_1, T_1 + T)$ and $\mathbf v \in \widetilde F_1(\mathbf w)$, we have
\begin{equation}
\label{eq:tilde-F1-lin-growth}
\norm{\mathbf v}_{\mathsf Y^p(T_1, T_1 + T)} \leq a_1 \norm{\mathbf w}_{\mathsf Y^p(T_1, T_1 + T)} + b_1.
\end{equation}
\end{lemma}

\begin{proof}
The first part of the statement follows from the facts that, using the notations of the lemma, one has
\[
\widetilde F_1(\mathbf w) = \overline F_1(\mathbf w \diamond \xi)_{|(T_1, T_1 + T)},
\]
for every $\xi\in \mathsf Y^p(T_1 + T, T_1 + T_*)$, and that $\overline F_1(\mathbf w \diamond \xi)_{|(T_1, T_1 + T)}$ can be seen as the projection of the set $\overline F_1(\mathbf w \diamond \xi)$ onto $\mathsf Y^p(T_1, T_1 + T)$.

As for the linear growth of $\widetilde F_1$, note that, from \eqref{eq:tilde-F1-Lip}, we have, for every $\mathbf w \in \mathsf Y^p(T_1, T_1 + T)$ and $\mathbf v \in \widetilde F_1(\mathbf w)$,
\[
\begin{split}
a_1 \norm{\mathbf w}_{\mathsf Y^p(T_1, T_1 + T)} & \geq d_H(\widetilde F_1(\mathbf w), \widetilde F_1(\mathbf 0)) \geq d(\mathbf v, \widetilde F_1(\mathbf 0)) \\
& \geq \norm{\mathbf v}_{\mathsf Y^p(T_1, T_1 + T)} - \sup_{\zeta \in \widetilde F_1(\mathbf 0)} \norm{\zeta}_{\mathsf Y^p(T_1, T_1 + T)} \\
& \geq \norm{\mathbf v}_{\mathsf Y^p(T_1, T_1 + T)} - \sup_{\zeta \in F_1(\mathbf 0)} \norm{\zeta}_{\mathsf Y^p(T_0, T_1 + T_\ast)},
\end{split}
\]
and hence \eqref{eq:tilde-F1-lin-growth} holds with $b_1 = \sup_{\zeta \in F_1(\mathbf 0)} \norm{\zeta}_{\mathsf Y^p(T_0, T_1 + T_\ast)}$, which is finite by assumption.
\end{proof}

We next provide a result for Assumption~\ref{assump:F1-F2}\ref{assump:F2} similar to Lemma~\ref{lem:F1}.

\begin{lemma}
\label{lem:F2}
Suppose that $F_2\colon \mathsf Y^p(T_0) \rightrightarrows \mathsf Y^p(T_0)$ is causal, takes nonempty values, and satisfies Assumption~\ref{assump:F1-F2}\ref{assump:F2}. Then, for every $T \in (0, T_\ast]$, $T_1 \in (T_0, +\infty)$, $\overline{\mathbf w} \in \mathsf Y^p(T_0, T_1)$, and $\overline{\mathbf v}_2 \in F_2(\overline{\mathbf w})$, the $(\overline{\mathbf v}_2, \overline{\mathbf w})$-restriction of $F_2$ to $(T_1, T_1 + T)$, denoted by $\widetilde F_2$, has closed graph and the image of a bounded subset of $\mathsf Y^p(T_1, T_1 + T)$ by $\widetilde F_2$ is relatively compact in $\mathsf Y^p(T_1, T_1 + T)$. In addition, $\widetilde F_2$ has linear growth with constants $a_2$ and $b_2$, as in \eqref{eq:linear-growth}.
\end{lemma}

\begin{proof}
One deduces that $\widetilde F_2$ has closed graph and maps bounded sets into relatively compact sets from the corresponding assumptions on $F_2$ and the fact that $\widetilde F_2(\mathbf w) = F_2(\overline{\mathbf w} \diamond \mathbf w)_{\rvert (T_1, T_1 + T)}$.

To show the second part of the statement, let $\mathbf w \in \mathsf Y^p(T_1, T_1 + T)$ and note that, by causality, we have $\widetilde F_2(\mathbf w) = \overline F_2(\mathbf w \diamond \mathbf 0)_{\rvert (T_1, T_1 + T)}$, where $\mathbf 0$ denotes the zero function in $\mathsf Y^p(T_1 + T, T_1 + T_\ast)$. Given $\mathbf v \in \widetilde F_2(\mathbf w) = \overline F_2(\mathbf w \diamond \mathbf 0)_{\rvert (T_1, T_1 + T)}$, by definition of the restriction, there exists $\zeta \in \mathsf Y^p(T_1 + T, T_1 + T^\ast)$ such that $\mathbf v \diamond \zeta \in \overline F_2(\mathbf w \diamond \mathbf 0)$. Using the linear growth of $\overline F_2$, we deduce that
\[
\norm{\mathbf v}_{\mathsf Y^p(T_1, T_1 + T)} \leq \norm{\mathbf v \diamond \zeta}_{\mathsf Y^p(T_1, T_1 + T_\ast)} \leq a_2 \norm{\mathbf w \diamond \mathbf 0}_{\mathsf Y^p(T_1, T_1 + T_\ast)} + b_2 = a_2 \norm{\mathbf w}_{\mathsf Y^p(T_1, T_1 + T)} + b_2. \qedhere
\]
\end{proof}

\begin{remark}
\label{remk:Tast}
Thanks to Lemma~\ref{lem:F1}, if Assumption~\ref{assump:F1-F2}\ref{assump:F1} is satisfied for some $T_\ast > 0$, then it is also satisfied for all $T \in (0, T_\ast)$. Similarly, thanks to Lemma~\ref{lem:F2}, if Assumption~\ref{assump:F1-F2}\ref{assump:F2} is satisfied for some $T_\ast > 0$, then it is also satisfied for all $T \in (0, T_\ast)$. In particular, Lemmas~\ref{lem:F1} and \ref{lem:F2} allow one to assume, with no loss of generality, that the time $T_\ast > 0$ from Assumption~\ref{assump:F1-F2}\ref{assump:F1} and that of \ref{assump:F2} are equal.
\end{remark}

\begin{remark}
\label{remk:lin-growth}
Let $T_\ast > 0$ be as in Remark~\ref{remk:Tast} and fix $T_1 \in (T_0, +\infty)$. Let $a_1, a_2, b_2$ be as in Assumption~\ref{assump:F1-F2} and $b_1$ be as in Lemma~\ref{lem:F1}. As an immediate consequence of Lemmas~\ref{lem:F1} and \ref{lem:F2}, we obtain that, for every $T \in (0, T_\ast]$, $\overline{\mathbf w} \in \mathsf Y^p(T_0, T_1)$, and $\overline{\mathbf v} \in F(\overline{\mathbf w})$, the $(\overline{\mathbf v}, \overline{\mathbf w})$-restriction of $F$ to $(T_1, T_1 + T)$ has linear growth with constants $a_1 + a_2$ and $b_1 + b_2$.

More generally, given $T_1 \in (T_0, +\infty)$, one can decompose the interval $(T_0, T_1)$ in $k_\ast$ subintervals $(t_{k-1}, t_k)$, $k \in \llbracket 1, k_\ast\rrbracket$, of same length $T \leq T_\ast$. For every $\mathbf w \in \mathsf Y^p(T_0, T_1)$ and $\mathbf v \in F(\mathbf w)$, writing $\mathbf v = \mathbf v_1 + \mathbf v_2$ with $\mathbf v_i \in F_i(\mathbf w)$ for $i \in \{1, 2\}$ we have, by Assumption~\ref{assump:F1-F2}\ref{assump:F1} and Lemma~\ref{lem:F1}, that the $({\mathbf v_1}_{\rvert (T_0, t_k)}, {\mathbf w}_{\rvert (T_0, t_k)})$-restriction of $F_1$ to $(t_k, t_{k+1})$ has linear growth with constants $a_1 > 0$ (given by Assumption~\ref{assump:F1-F2}\ref{assump:F1}) and $b_1^{(k)} > 0$ (depending only on $k$ and $T_\ast$), while, by Assumption~\ref{assump:F1-F2}\ref{assump:F2} and Lemma~\ref{lem:F2}, the $({\mathbf v_2}_{\rvert (T_0, t_k)}, {\mathbf w}_{\rvert (T_0, t_k)})$-restriction of $F_2$ to $(t_k, t_{k+1})$ has linear growth with constants $a_2^{(k)} > 0$ and $b_1^{(k)} > 0$ (depending only on $k$ and $T_\ast$). It is then easy to obtain that $F$ has linear growth in $(T_0, T_1)$ with constants $A = k_\ast a_1 + \sum_{k = 1}^{k_\ast} a_2^{(k)}$ and $B = \sum_{k = 1}^{k_\ast} (b_1^{(k)} + b_2^{(k)})$.

Note that, when $F$ does not satisfy such a linear growth property, System $\Sigma(\Lambda, \mathbf g, F)$ may fail to have solutions, as illustrated by Example~\ref{exemple:linear-growth}.
\end{remark}

\begin{remark}
\label{remk:F1-lhc-bounded}
In Assumption~\ref{assump:F1-F2}\ref{assump:F1}, the Lipschitz continuity assumption on $\overline F_1$ implies that this set-valued map is lower hemicontinuous, and also that $F_1(\mathbf w)$ is bounded in $\mathsf Y^p(T_0, T_1)$ for every $\mathbf w \in \mathsf Y^p(T_0, T_1)$.
\end{remark}

\begin{remark}
\label{remk:F-local}
The hypotheses on \(F_1\) from Assumption~\ref{assump:F1-F2} are satisfied if \(F_1\) is \emph{local} in time, i.e., if \(F_1\colon \mathsf Y^p(T_0) \rightrightarrows \mathsf Y^p(T_0)\) is given, for \(\mathbf w \in \mathsf Y^p(T_0)\), by
\[
F_1(\mathbf w) = \{\mathbf v \in \mathsf Y^p(T_0) \suchthat \mathbf v(t) \in f_1(\mathbf w(t)) \text{ for a.e.\ } t \in (T_0, +\infty)\},
\]
where \(f_1\colon \mathbb R^N \rightrightarrows \mathbb R^N\) takes nonempty closed convex values, is Lipschitz continuous with respect to the Hausdorff distance, and satisfies that \(f_1(0)\) is bounded. Indeed, this is trivial to verify in the case where \(f_1\) is single-valued. For general set-valued \(f_1\), the argument is more delicate, and we defer it to Proposition~\ref{prop:local_Hausdorff} in Appendix~\ref{app:misc}.
\end{remark}

We can now provide the main existence result of this section.

\begin{theorem}\label{th:closed-loop}
Let $p \in [1, +\infty]$, $T_0 \in \mathbb R$, $\mathbf u_0 \in \overline{\mathsf Y}^p$, and  $\Lambda$, $\mathbf g$, and $F$ satisfy Assumptions~\ref{assumption:lambda-including-lambda-min}, \ref{assump:g}, and \ref{assump:F1-F2}, respectively. Then there exists a mild solution $\mathbf u \in \mathsf X^p(T_0)$ of $\Sigma(\Lambda, \mathbf g, F)$ given in \eqref{eq:HyperbolicClosed} with initial condition $\mathbf u_0$.
\end{theorem}

\begin{proof}
Let $T_\ast > 0$ be as in Remark~\ref{remk:Tast}. Thanks to Lemma~\ref{lemma:recollement-closed-loop}, it suffices to prove the following statement: for every $T_1 \in (T_0, +\infty)$, $\overline{\mathbf u} \in \overline{\mathsf Y}^p$, and $\overline{\mathbf v}$, $\overline{\mathbf w}$ in $\mathsf Y^p(T_0, T_1)$ with $\overline{\mathbf v} \in F(\overline{\mathbf w})$, there exists a mild solution $\mathbf u \in \mathsf X^p(T_1, T_1 + T_\ast)$ of $\Sigma(\Lambda, \mathbf g, \overline F)$ with initial condition $\overline{\mathbf u}$ at time $T_1$, where $\overline F$ is the $(\overline{\mathbf v}, \overline{\mathbf w})$-restriction of $F$ to $(T_1, T_1 + T_\ast)$. Since $\overline{\mathbf v} \in F(\overline{\mathbf w})$, for $i \in \{1, 2\}$, there exists $\overline{\mathbf v}_i \in F_1(\overline{\mathbf w})$ such that $\overline{\mathbf v} = \overline{\mathbf v}_1 + \overline{\mathbf v}_2$. For $i \in \{1, 2\}$, we denote by $\overline F_i$ the $(\overline{\mathbf v}_i, \overline{\mathbf w})$-restriction of $F_i$ to $(T_1, T_1 + T_\ast)$. By a slight abuse of notation (justified by Lemmas~\ref{lem:F1} and \ref{lem:F2}), we also denote by $\overline F$ (respectively, $\overline F_1$, $\overline F_2$) the $(\overline{\mathbf v}, \overline{\mathbf w})$- (respectively, $(\overline{\mathbf v}_1, \overline{\mathbf w})$-, $(\overline{\mathbf v}_2, \overline{\mathbf w})$-) restriction of $F$ (respectively, $F_1$, $F_2$) to $(T_1, T_1 + T)$ for any $T \in (0, T_\ast]$.

Let $a_1$, $a_2$, $b_2$ be the constants from Assumption~\ref{assump:F1-F2}, $b_1$ be the constant from Lemma~\ref{lem:F1}, and define $a = \max\{a_1, a_2\}$ and $b = \max\{b_1, b_2\}$. Let $\mathfrak F_p$ be the constant from \eqref{eq:def-mathfrak-Fp} with the interval $(T_0, T_1)$ replaced by $(T_1, T_1 + T_\ast)$, which in particular depends only on $T_1$, $T_\ast$, $\Lambda$, $p$, and $\mathbf g$. Let ${k_\ast} \in \mathbb N^\ast$ be such that
\[k_\ast > \max\left\{\lambda_{\max}, 4 a\mathfrak F_p\right\} T_\ast,\]
$h = \frac{T_\ast}{k_\ast}$, and set $t_k = T_1 + k h$ for $k \in \llbracket 0, k_\ast\rrbracket$. In particular, we have
\begin{equation}\label{eq:h}
h < \frac{1}{\lambda_{\max}}\quad \text{ and } \quad h a \mathfrak F_p < \frac{1}{4}.
\end{equation}

Similarly to the proof of Theorem~\ref{th-p-finite}, we construct the desired solution $\mathbf u$ on $(T_1, T_1 + T_\ast)$ iteratively in $(T_1, t_k)$ for $k \in \llbracket 1, {k_\ast}\rrbracket$. We only provide an argument for the inductive step, since the construction of a solution on $(T_1, t_1)$ follows from similar arguments. Hence, let $k \in \llbracket 1, {k_\ast}-1 \rrbracket$ and $\mathbf u_k$ be a solution of $\Sigma(\Lambda, \mathbf g, \overline F)$ on $(T_1, t_k)$ and set $\mathbf v_k = \overline{\mathbf v} \diamond {\mathbf u_k}_{|x = 0}$ and $\mathbf w_k = \overline{\mathbf w} \diamond {\mathbf u_k}_{|x = 1}$. In particular, we have $\mathbf v_k \in F(\mathbf w_k)$ and we use $F^{(k)}$ (respectively, $F_1^{(k)}$, $F_2^{(k)}$) to denote the $(\mathbf v_k, \mathbf w_k)$-restriction of $F$ (respectively, $F_1$, $F_2$) to $(t_k, t_{k+1})$. Note that $F^{(k)}$ coincides with the $({\mathbf u_k}_{|x = 0}, {\mathbf u_k}_{|x = 1})$-restriction of $\overline F$ to $(t_k, t_{k + 1})$. Finally, set $M = F^{(k)} \circ \mathcal T$, where $\mathcal T\colon \mathsf Y^p(t_k, t_{k+1}) \to \mathsf Y^p(t_k, t_{k+1})$ is the map defined in \eqref{eq:Vu_0} for the system $\Sigma(\Lambda, \mathbf g, F^{(k)})$ in the interval $(t_k, t_{k+1})$ and with initial condition ${\mathbf u_k}_{|t = t_k}$. Thanks to \eqref{eq:h}, it follows from Proposition~\ref{prop:trace1} that $\mathcal T$ is Lipschitz continuous with Lipschitz constant upper bounded by $h \mathfrak F_p$ and, by Proposition~\ref{prop:trace2}, it has linear growth. More precisely,
\begin{equation}\label{eq:tau0}
\norm{\mathcal T \mathbf v}_{\mathsf Y^p(t_k, t_{k+1})} \leq C_k + h \mathfrak F_p \norm{\mathbf v}_{\mathsf Y^p(t_k, t_{k+1})} \qquad \text{ for every } \mathbf v \in \mathsf Y^p(t_k, t_{k+1}),
\end{equation}
where $C_k$ depends only on $p$, $T_0$, $\Lambda$, $C_g(t_k, t_{k+1})$, $C_g^0(t_k, t_{k+1})$, and ${\mathbf u_k}_{|t = t_k}$. Note that $M = M_1 + M_2$, where $M_i = F_i^{(k)} \circ \mathcal T$ for $i \in \{1, 2\}$.

The solution of $\Sigma(\Lambda, \mathbf g, F^{(k)})$ on $(t_k, t_{k+1})$ with initial condition ${\mathbf u_k}_{|t = t_k}$ is provided by first applying Theorem~\ref{thm:fixed-point} from Appendix~\ref{app:fixed-point} to the map $M = M_1 + M_2$ and then invoking Lemma~\ref{lem:fixed-point}. We then use Lemma~\ref{lemma:recollement-closed-loop} to build a solution $\mathbf u_{k+1}$ of $\Sigma(\Lambda, \mathbf g, \overline F)$ on $(T_1, t_{k+1})$. For that purpose, given $R > 0$, let $B_R$ be the closed ball centered at the origin and of radius $R$ in $\mathsf Y^p(t_k, t_{k+1})$.

We first remark that, for $i \in \{1, 2\}$ and $\mathbf v \in \mathsf Y^p(t_k, t_{k+1})$, we have
\[
M_i(v) = \left\{\widetilde{\mathbf v} \in \mathsf Y^p(t_k, t_{k+1}) \suchthat \mathbf v_k \diamond \widetilde{\mathbf v} \in F_i(\mathbf w_k \diamond \mathcal T(\mathbf v))\right\}. 
\]
From the above expression, $M_i$ takes closed convex values as an immediate consequence of the corresponding assumption on $F_i$, and it takes nonmepty values thanks to Remark~\ref{remk:causal-nonempty}. In addition, $M_2$ has closed graph and maps bounded subsets of $\mathsf Y^p(t_k, t_{k+1})$ into relatively compact subsets thanks to the corresponding assumptions on $F_2$. By applying Lemma~\ref{lem:F1} to the $(\overline{\mathbf v}_k, \overline{\mathbf w}_k)$-restriction $F_1^{(k)}$ of $F_1$ to $(t_k, t_{k+1})$, we deduce that $F_1^{(k)}$ is Lipschitz continuous with respect to the Hausdorff distance with constant $a_1$ (recall that $a_1$ is independent of the choice of $T_1$ in Assumption~\ref{assump:F1-F2}\ref{assump:F1}), and hence $M_1$ is Lipschitz continuous with respect to the Hausdorff distance with constant $h a_1 \mathfrak F_p < 1$. As in Remark~\ref{remk:F1-lhc-bounded}, $M_1$ is lower hemicontinuous.

Let us set $U_k = \norm{{\mathbf u_k}_{\rvert x = 1}}_{\mathsf Y^p(T_1, t_k)}$,, and $R_k = 4 (a (C_k + U_k) + b)$. Note that, for $i \in \{1, 2\}$ and $\mathbf v \in \mathsf Y^p(t_k, t_{k+1})$, we have
\[
M_i(v) = \left\{\widetilde{\mathbf v} \in \mathsf Y^p(t_k, t_{k+1}) \suchthat {\mathbf u_k}_{x = 0} \diamond \widetilde{\mathbf v} \in \overline F_i({\mathbf u_k}_{x = 1} \diamond \mathcal T(\mathbf v))\right\}.
\]
We restrict $M_1$ and $M_2$ to $B_{R_k}$, keeping the same notation for simplicity. Notice first that the range of $M_2$ is included in $B_{\frac{R_k}{2}}$. Indeed, for all $\mathbf v \in B_{R_k}$ and $\widetilde{\mathbf v} \in M_2(\mathbf v)$, one has, using Lemma~\ref{lem:F2} with $T = t_{k+1}$, \eqref{eq:h}, and \eqref{eq:tau0}, that
\[
\begin{split}
\norm{\widetilde{\mathbf v}}_{\mathsf Y^p(t_k, t_{k+1})} & \leq \norm{{\mathbf u_k}_{\rvert x = 0} \diamond \widetilde{\mathbf v}}_{\mathsf Y^p(T_1, T_{k + 1})} \leq a \norm{{\mathbf u_k}_{\rvert x = 1} \diamond \mathcal T(\mathbf v)}_{\mathsf Y^p(T_1, t_{k+1})} + b \\
& \leq a(U_k + C_k + h \mathfrak F_p R_k) + b \leq \frac{R_k}{2}.
\end{split}
\]
By similar computations based on Lemma~\ref{lem:F1} with $T = t_{k+1}$, \eqref{eq:h}, and \eqref{eq:tau0}, we also deduce that, for every $\mathbf v \in B_{R_k}$ and $\widetilde{\mathbf v} \in B_{\frac{R_k}{2}}$, we have $M_1(\mathbf v) + \widetilde{\mathbf v} \subset B_{R_k}$. We can thus apply Theorem~\ref{thm:fixed-point} to obtain a fixed point of $M$, concluding the proof of the theorem.
\end{proof}

\begin{remark}
\label{remk:a1}
Assumption~\ref{assump:F1-F2}\ref{assump:F1} requires the existence of $a_1 > 0$ such that, for every $T_1 \in (T_0, +\infty)$, any restriction of $F_1$ to $(T_1, T_1 + T_\ast)$ is $a_1$-Lipschitz continuous. We can relax the uniformity on $a_1$ with respect to $T_1$ by allowing $a_1$ to depend on $T_1$ on a locally bounded manner, i.e., for every $T_2 \in (T_0, +\infty)$, there exists $a_1 > 0$ such that, for every $T_1 \in (T_0, T_2)$,  any restriction of $F_1$ to $(T_1, T_1 + T_\ast)$ is $a_1$-Lipschitz continuous. Indeed, the proof of Theorem~\ref{th:closed-loop} only constructs a solution in an interval of the form $(T_1, T_1 + T_\ast)$, and $a_1$ can be chosen to be uniform on any of its closed subintervals under the above relaxed assumption.
\end{remark}

\begin{remark}
In the case where \(F_2\) is identically equal to zero, the conclusion of Theorem~\ref{th:closed-loop} remains true without the convexity assumption on the values of \(F_1\). Indeed, in this case, instead of applying Theorem~\ref{thm:fixed-point} in the proof of Theorem~\ref{th:closed-loop}, one can apply the classical Nadler fixed-point theorem (see, e.g., \cite[Theorem~17.61]{aliprantis2006infinite}), which does not require the values of the set-valued map to be convex.
\end{remark}

\begin{remark}
\label{remk:semigroup}
When the assumptions of Theorem~\ref{thm:exist-closed-local} or Theorem~\ref{th:closed-loop} are satisfied, and under additional conditions ensuring uniqueness of solutions (such as those from Corollary~\ref{coro:uniqueness-condition} below), one can define, for every \(T_0 \in \mathbb R\) and \(t \in [T_0, +\infty)\), the nonlinear operator \(S(t, T_0)\colon \overline{\mathsf Y}^p \to \overline{\mathsf Y}^p\) that associates, with each initial condition \(\mathbf u_0 \in \overline{\mathsf Y}^p\), the value at time \(t\) of the unique mild solution of \eqref{eq:HyperbolicClosed} with initial condition \(\mathbf u_0\). Note that \(\{S(t, T_0)\}_{t \geq T_0}\) is a nonlinear evolution family, which enjoys, for \(p < +\infty\), the continuity property that \(t \mapsto S(t, T_0) \mathbf u_0\) is continuous from \([T_0, +\infty)\) to \(\overline{\mathsf Y}^p\) thanks to Corollary~\ref{coro:continuous}. If \(\Lambda\) and \(\mathbf g\) do not depend explicitly on \(t\) and if \(F\) satisfies suitable translation-invariance properties, then \(S(t, T_0)\) only depends on \(t\) and \(T_0\) through the difference \(t - T_0\), and one has thus a nonlinear semigroup \(\mathcal S(t) = S(t, 0)\).
\end{remark}

\begin{remark}
Theorems~\ref{thm:exist-closed-local} and \ref{th:closed-loop} are concerned with the existence of mild solutions only. A natural question, in particular at the light of Remark~\ref{remk:semigroup}, is whether one can prove the existence of solutions in a stronger sense (for instance, belonging to \(\mathcal C([T_0, +\infty), W^{1, p}((0, 1), \mathbb R^N)) \cap\,  \mathcal C^1([T_0, +\infty), \overline{\mathsf Y}^p)\), at least for \(p < +\infty\)). There are at least three possible paths to pursue such an objective.

The first one would be to adjust the computations of the present paper, replacing the functional spaces \(\mathsf X^p\) and \(\mathsf Y^p\) with higher-regularity ones, and adapting Assumptions~\ref{assumption:lambda-including-lambda-min}, \ref{assump:g}, and \ref{assump:F1-F2} accordingly.

The second one would be to make use of the results in the present paper to assert the existence of a mild solution \(\mathbf u\). Once this mild solution is fixed, one can regard the source term \(\mathbf g(t, x, \mathbf u_{\rvert t})\) in \eqref{eq:HyperbolicClosed} as a function of \((t, x)\) only, and prove the existence of a unique strong solution to the corresponding system. As \(\mathbf u\) is a solution to such a system, we then get that \(\mathbf u\) would have the required higher regularity. This technique requires additional assumptions on the regularity of \(\mathbf g\) with respect to its first two variables, as illustrated by Example~\ref{ex:discontinuity} in Appendix~\ref{app:misc}.

Finally, under additional assumptions on the boundary condition, one can apply the classical techniques on nonlinear monotone operators from \cite{miyadera1992nl_sg, Barbu1993Analysis, Brezis1973Operateurs} in order to obtain existence of strong solutions, as done, for instance, in \cite{Dus2020Linfty, Hayat2021Global} in the case where \(F\) has a local dependence on time, as in Remark~\ref{remk:F-local}.
\end{remark}

\subsection{Energy estimates and uniqueness results}
\label{sec:energy-closed}

In this section, we provide energy estimates for mild solutions of the closed-loop system $\Sigma(\Lambda, \mathbf g, F)$ similar to what was done in Theorem~\ref{th-p-finite} for mild solutions of the open-loop system $\Sigma(\Lambda, \mathbf g)$. More precisely, we have the following result.

\begin{theorem}
\label{th:estimates-cl}
Let $p \in [1, +\infty]$, $T_0, T_1 \in \mathbb R$ with $T_0 < T_1$, $\mathbf u_0 \in \overline{\mathsf Y}^p$, $\Lambda$, $\mathbf g$ and $F$ satisfy Assumptions~\ref{assumption:lambda-including-lambda-min}, \ref{assump:g}, and Assumption~\ref{assump:F1-F2}, respectively. Let $A$ and $B$ be the constants from Remark~\ref{remk:lin-growth} associated with the interval $(T_0, T_1)$. Then there exist constants $C \geq 1$ and $\alpha > 0$ only depending on $p$, $C_g(T_0, T_1)$, $\lambda_{\min}$, $\lambda_{\max}$, $A$, and the restriction of the function $m$ from Assumption~\ref{assumption:lambda}\ref{assumption:lambda-Lipschitz-x} to the interval $(T_0, T_1)$, such that, if $\mathbf u \in \mathsf X^p(T_0, T_1)$ denotes the mild solution of
$\Sigma(\Lambda, \mathbf g, F)$ with initial condition $\mathbf u_0$, then it holds 
\begin{align}
\norm{\mathbf u}_{\mathsf X^p(T_0, T_1)} & \leq C (T_1 - T_0)^{1/p} M(T_0, T_1)^{1/p} e^{\alpha (T_1 - T_0)} \left(\norm{\mathbf u_0}_{\overline{\mathsf Y}^p} + C_g^0(T_0, T_1) + B\right), \label{eq:estim-cl-u} \\
\sup_{t \in [T_0, T_1]}\norm{\mathbf u_{|t}}_{\overline{\mathsf Y}^p} & \leq C M(T_0, T_1)^{1/p} e^{\alpha (T_1 - T_0)} \left(\norm{\mathbf u_0}_{\overline{\mathsf Y}^p} + C_g^0(T_0, T_1) + B\right), \\
\sup_{x \in [0, 1]}\norm{\mathbf u_{|x}}_{\mathsf Y^p(T_0, T_1)} & \leq C M(T_0, T_1)^{2/p} e^{\alpha (T_1 - T_0)} \left(\norm{\mathbf u_0}_{\overline{\mathsf Y}^p} + C_g^0(T_0, T_1) + B\right), \label{eq:estim-cl-u-x}
\end{align}
with $(T_1 - T_0)^{1/p} = M(T_0, T_1)^{1/p} = 1$ if $p = +\infty$. 
\end{theorem}

\begin{proof}
Let $T_0, T_1 \in \mathbb R$ with $T_0 < T_1$ and $p \in [1, +\infty]$. Let ${k_\ast} \in \mathbb N^\ast$ and $h = \frac{T_1 - T_0}{{k_\ast}}$. We also set $t_k = T_0 + k h$ for $k \in \llbracket 0, {k_\ast}\rrbracket$.

We first consider the case $p \in [1, +\infty)$. We choose ${k_\ast}$ large enough so that
\begin{equation}
\label{eq:conditions-h}
h < \frac{1}{\lambda_{\max}}\quad \text{ and } \quad M(t_k, t_{k+1}) \leq 2 \quad \text{ for every } k \in \llbracket 0, {k_\ast}-1\rrbracket.
\end{equation}

Thanks to the linear growth property of $F$ from Remark~\ref{remk:lin-growth}, for every $\mathbf w \in \mathsf Y^p(T_0, T_1)$ and $\mathbf v \in F(\mathbf w)$,
\[
\norm{\mathbf v}_{\mathsf Y^p(T_0, T_1)}^p \leq 2^{p-1} A^p \norm{\mathbf w}_{\mathsf Y^p(T_0, T_1)}^p + 2^{p-1} B^p.
\]
Since $F$ is causal, we also have, for every $k \in \llbracket 0, {k_\ast}\rrbracket$,
\begin{equation}
\label{eq:estim-cl-1}
\norm{\mathbf v}_{\mathsf Y^p(T_0, t_k)}^p \leq 2^{p-1} A^p \norm{\mathbf w}_{\mathsf Y^p(T_0, t_k)}^p + 2^{p-1} B^p.
\end{equation}

Let $\mathbf u \in \mathsf X^p(T_0, T_1)$ be a mild solution of $\Sigma(\Lambda, \mathbf g, F)$ with initial condition $\mathbf u_0$. We set $\mathbf v = \mathbf u_{|x = 0}$ and we note that $\mathbf u$ is a mild solution of $\Sigma(\Lambda, \mathbf g)$ with initial condition $\mathbf u_0$ and boundary condition $\mathbf v$. By Remark~\ref{remk:estimate-power-p} applied to the time interval $(t_k, t_{k+1})$, $k \in \llbracket 0, {k_\ast}-1\rrbracket$, we have the estimate
\begin{equation}
\label{eq:estim-cl-2}
\norm{\mathbf u_{|t_{k+1}}}_{\overline{\mathsf Y}^p}^p \leq e^{p \mathfrak C_p h} M(t_k, t_{k+1}) \left(\norm{\mathbf u_{|t_k}}_{\overline{\mathsf Y}^p}^p + \lambda_{\max} \norm{\mathbf v}_{\mathsf Y^p(t_k, t_{k+1})}^p +C_g^0(t_k, t_{k+1})^p
\right).
\end{equation}
In addition, by Proposition~\ref{prop:trace2}, we also have
\begin{multline}
\label{eq:estim-cl-3}
\norm{\mathbf u_{|x = 1}}_{\mathsf Y^p(t_k, t_{k+1})}^p \leq 3^{p-1} \mathfrak E_p(k)^p \norm{\mathbf u_{|t = t_k}}_{\overline{\mathsf Y}^p}^p + 3^{p-1} \mathfrak F_p(k)^p h^p \norm{\mathbf v}_{\mathsf Y^p(t_k, t_{k+1})}^p \\ {} + 3^{p-1} \mathfrak G_p(k)^p 
C_g^0(t_k, t_{k+1})^p,
\end{multline}
where $\mathfrak E_p(k)$, $\mathfrak F_p(k)$, and $\mathfrak G_p(k)$ are the constants defined in \eqref{eq:def-mathfrak-Ep}, \eqref{eq:def-mathfrak-Fp}, and \eqref{eq:def-mathfrak-Gp}, respectively, but with the time interval $(T_0, T_1)$ replaced by $(t_k, t_{k+1})$. These constants involve the term $C_g(t_k, t_{k+1})$, which we bound uniformly by $C_g := C_g(T_0, T_1)$. Taking into account \eqref{eq:conditions-h}, we have, for $k \in \llbracket 0, {k_\ast}-1\rrbracket$, that $\mathfrak E_p(k) \leq \mathfrak E$, $\mathfrak F_p(k) \leq \mathfrak F$, $\mathfrak G_p(k) \leq \mathfrak G$, where
\begin{align*}
\mathfrak E & = \left(\frac{2}{\lambda_{\min}}\right)^{1/p} \left[1 + \frac{2^{1 - \frac{1}{p}}}{\lambda_{\max}} C_g \left(2 \mathcal E\left(\frac{p \mathfrak C}{\lambda_{\max}} \right)\right)^{1/p}\right], \\
\mathfrak F & = 2 C_g \left[2 \mathcal E\left(\frac{p \mathfrak C}{\lambda_{\max}}\right) \frac{\lambda_{\max}}{\lambda_{\min}}\right]^{1/p}, \\
\mathfrak G & = \frac{2}{\lambda_{\min}^{\frac{1}{p}} \lambda_{\max}^{1 - \frac{1}{p}}} \left[1 + C_g \left(\frac{2}{\lambda_{\max}} \mathcal E\left(\frac{p \mathfrak C}{\lambda_{\max}}\right) \right)^{1/p}\right],
\end{align*}
with
\[
\mathfrak C = 2 \frac{p-1}{p} \max(C_g, 1) + \frac{C_g}{p}.
\]

To simplify the notations, we set, for $k \in \llbracket 0, {k_\ast}\rrbracket$,
\begin{align*}
\alpha_k & = \norm{\mathbf u_{|x=1}}_{\mathsf Y^p(T_0, t_{k})}^p, & \beta_k & = \sum_{j=0}^k \norm{\mathbf u_{|t_j}}_{\overline{\mathsf Y}^p}^p, \\
v_k & = \norm{\mathbf v}_{\mathsf Y^p(T_0, t_{k})}^p, & \gamma_k & = 
C_g^0(T_0,t_k)^p.
\end{align*}
Then \eqref{eq:estim-cl-1}, \eqref{eq:estim-cl-2}, and \eqref{eq:estim-cl-3} yield, for every $k \in \llbracket 1, {k_\ast}\rrbracket$,
\begin{subequations}
\begin{align}
v_k & \leq 2^{p-1} A^p \alpha_k + 2^{p-1} B^p, \label{eq:estim-cl-4} \\
\beta_k & \leq 2 e^{p \mathfrak C h} \left(\beta_{k-1} + \lambda_{\max} v_k + \gamma_k\right)+ \beta_0, \label{eq:estim-cl-5} \\
\alpha_k & \leq 3^{p-1} \mathfrak E^p \beta_{k-1} + 3^{p-1} \mathfrak F^p h^p v_k + 3^{p-1} \mathfrak G^p \gamma_k. \label{eq:estim-cl-6}
\end{align}
\end{subequations}
Using \eqref{eq:estim-cl-6}, one can rewrite \eqref{eq:estim-cl-4} as
\[
v_k \leq 6^{p-1} A^p \mathfrak E^p \beta_{k-1} + 6^{p-1} A^p \mathfrak F^p h^p v_k + 6^{p-1} \mathfrak G^p \gamma_k + 2^{p-1} B^p.
\]
By choosing $h \leq \frac{5^{1/p}}{6 A \mathfrak F}$, the above inequality yields
\begin{equation}
\label{eq:estim-cl-7}
v_k \leq \left(6 A \mathfrak E\right)^p \beta_{k-1} + \left(6 \mathfrak G\right)^p \gamma_k + \left(6 B\right)^p.
\end{equation}
After inserting the above equation in \eqref{eq:estim-cl-5} and further choosing $h$ such that $h \leq \frac{\ln 2}{p \mathfrak C}$, one gets
\[
\beta_k \leq 4 \left(1 + \lambda_{\max} \left(6 A \mathfrak E\right)^p\right) \beta_{k-1} + 4 \left(1 + \lambda_{\max} \left(6 \mathfrak G\right)^p\right) \gamma_k + 4 \lambda_{\max} \left(6 B\right)^p + \beta_0.
\]
Hence, for $k \in \llbracket 0, {k_\ast}\rrbracket$, we have
\[
\beta_k \leq e^{\alpha (t_k - T_0)} \bigl(2 \beta_0 + 4 \left(1 + \lambda_{\max} \left(6 \mathfrak G\right)^p\right) \gamma_k + 4 \lambda_{\max} \left(6 B\right)^p\bigr)
\]
with $\alpha = \frac{1}{h}\left[\ln 4 + \ln \left(1 + \lambda_{\max} \left(6 A \mathfrak E\right)^p\right)\right]$. Combining with \eqref{eq:estim-cl-7}, we deduce that
\[
v_{k_\ast} \leq \left(6 A \mathfrak E\right)^p e^{\alpha (T_1 - T_0)} \Bigl(2 \beta_0 + 4 \left(1 + \lambda_{\max} \left(6 \mathfrak G\right)^p\right) \gamma_{k_\ast} + 4 \lambda_{\max} \left(6 B\right)^p\Bigr) + \left(6 \mathfrak G\right)^p \gamma_{k_\ast} + \left(6 B\right)^p.
\]
One concludes by using the above estimate in \eqref{eq:estim-u}, \eqref{eq:estim-u-cont-t}, and \eqref{eq:estim-u-cont-x} from Theorem~\ref{th-p-finite}.

To treat the case $p = +\infty$, we start by choosing ${k_\ast}$ large enough so that $h < \frac{1}{\lambda_{\max}}$. Similarly to what precedes, using the linear growth of $F$, equation \eqref{eq:estim-u-inf}, and Remark~\ref{remk:estim-x-1-infty-improved}, we have, for every $k \in \llbracket 0, {k_\ast}\rrbracket$,
\begin{equation}
\label{eq:estim-v-infty}
\norm{\mathbf v}_{\mathsf Y^\infty(T_0, t_k)} \leq A \norm{\mathbf u_{|x = 1}}_{\mathsf Y^\infty(T_0, t_k)} + B,
\end{equation}
and, for every $k \in \llbracket 0, {k_\ast}-1\rrbracket$,
\begin{equation}
\label{eq:estim-beta-infty}
\norm{\mathbf u}_{\mathsf X^\infty(t_k, t_{k+1})} \leq e^{\mathfrak C_\infty h} \max\left(\norm{\mathbf u_{|t=t_k}}_{\overline{\mathsf Y}^\infty}, \norm{\mathbf v}_{\mathsf Y^\infty(t_k, t_{k+1})}, C_g^0(t_k,t_{k+1})\right)
\end{equation}
and
\begin{multline}
\label{eq:estim-alpha-infty}
\norm{\mathbf u_{|x = 1}}_{\mathsf Y^\infty(t_k, t_{k+1})} \leq \norm{\mathbf u_{|t = t_k}}_{\overline{\mathsf Y}^\infty} + h \Bigl[C_g^0(t_k,t_{k+1})
\\ {} + C_g(t_k, t_{k+1}) e^{\mathfrak C_\infty h} \max\left(\norm{\mathbf u_{|t = t_k}}_{\overline{\mathsf Y}^\infty}, \norm{\mathbf v}_{\mathsf Y^\infty(t_k, t_{k+1})}, C_g^0(t_k,t_{k+1})\right)\Bigr].
\end{multline}
Setting $\beta_0 = \norm{\mathbf u_0}_{\overline{\mathsf Y}^\infty}$ and, for $k \in \llbracket 1, {k_\ast}\rrbracket$,
\begin{align*}
\alpha_k & = \norm{\mathbf u_{|x=1}}_{\mathsf Y^\infty(T_0, t_{k})}, & \beta_k & = \norm{\mathbf u}_{\mathsf X^\infty(T_0, t_k)}, \\
v_k & = \norm{\mathbf v}_{\mathsf Y^\infty(T_0, t_{k})}, & \gamma_k & = 
C_g^0(T_0,t_k),
\end{align*}
equations \eqref{eq:estim-v-infty}, \eqref{eq:estim-beta-infty}, and \eqref{eq:estim-alpha-infty} imply that, for every $k \in \llbracket 1, {k_\ast}\rrbracket$,
\begin{subequations}
\begin{align}
v_k & \leq A \alpha_k + B, \label{eq:eee1}\\
\beta_{k} & \leq e^{\mathfrak C_\infty h} \max(\beta_{k-1}, v_{k}, \gamma_{k}), \label{eq:eee2}\\
\alpha_k & \leq \beta_{k-1} + h \left[\gamma_k + C_g(T_0, T_1) e^{\mathfrak C_\infty h} \max(\beta_{k-1}, v_k, \gamma_k)\right]. \label{eq:eee3}
\end{align}
\end{subequations}
Up to reducing $h$ in order to have
\[h A C_g(T_0, T_1) e^{\mathfrak C_\infty h} \leq \frac{1}{2}, \quad h C_g(T_0, T_1) e^{\mathfrak C_\infty h} \leq \frac{1}{2}, \quad \text{ and } \quad h \leq \frac{1}{2 A},\]
one gets the conclusion after manipulations similar to the case of finite $p$.
\end{proof}

\begin{remark}
Similarly to the estimate \eqref{eq:estim-u-cont-x} in Theorem~\ref{th-p-finite}, the estimate \eqref{eq:estim-cl-u-x} in Theorem~\ref{th:estimates-cl} is not optimal for $p < +\infty$, since its left-hand side tends to zero as $T_1 \to T_0^+$, but in general its right-hand side does not. This is due to the same reason already discussed in Remarks~\ref{remk:Ux-not-optimal} and \ref{remk:ux-not-optimal}.
\end{remark}

\begin{remark}
The constants $C$ and $\alpha$ in Theorem~\ref{th:estimates-cl} depend on the restriction of $m$ to $[T_0, T_1]$ only through the choice of ${k_\ast}$ large enough ensuring that \eqref{eq:conditions-h} holds true. In particular, if $m \in L^\infty(\mathbb R, \mathbb R_+)$, such a ${k_\ast}$ can be chosen independently of $[T_0, T_1]$, and only depending on $\norm{m}_{L^\infty(\mathbb R, \mathbb R_+)}$.
\end{remark}

As an immediate corollary of Theorem~\ref{th:estimates-cl}, we have the following uniqueness result for single-valued Lipschitz continuous boundary conditions $F$.

\begin{corollary}
\label{coro:uniqueness-condition}
Let $p \in [1, +\infty]$, $T_0 \in \mathbb R$, $\mathbf u_0 \in \overline{\mathsf Y}^p$, $\Lambda$ and $\mathbf g$ satisfy Assumptions~\ref{assumption:lambda-including-lambda-min} and \ref{assump:g}, respectively, and $F\colon \mathsf Y^p(T_0) \to \mathsf Y^p(T_0)$ be a causal single-valued function. Assume moreover that $F$ is Lipschitz continuous in the following sense: for every $T_1 > T_0$, there exists $A > 0$ such that $\norm{F(\mathbf w_1) - F(\mathbf w_2)}_{\mathsf Y^p(T_0, T_1)} \leq A \norm{\mathbf w_1 - \mathbf w_2}_{\mathsf Y^p(T_0, T_1)}$ for every $\mathbf w_1$ and $\mathbf w_2$ in $\mathsf Y^p(T_0, T_1)$. Then there exists a unique mild solution $\mathbf u \in \mathsf X^p(T_0)$ of $\Sigma(\Lambda, \mathbf g, F)$ given in \eqref{eq:HyperbolicClosed} with initial condition $\mathbf u_0$.
\end{corollary}

\begin{proof}
Note that $F$ satisfies the relaxed version of Assumption~\ref{assump:F1-F2} from Remark~\ref{remk:a1} with $F_1 = F$ and $F_2 = 0$. Hence, existence of a mild solution for $\Sigma(\Lambda, \mathbf g, F)$ follows from Theorem~\ref{th:closed-loop}.

Let $\mathbf u_1$ and $\mathbf u_2$ be two mild solutions of $\Sigma(\Lambda, \mathbf g, F)$ with the same initial condition $\mathbf u_0$ and let $T_1 > T_0$. Similarly to the proofs of Propositions~\ref{prop:Lipschitz} and \ref{prop:trace1}, set $\mathbf u = \mathbf u_1 - \mathbf u_2$, $\widetilde{\mathbf g}(t, x, \mathbf w) = \mathbf g(t, x, \mathbf u_2(t, \cdot) + \mathbf w) - \mathbf g(t, x, \mathbf u_2(t, \cdot))$, and $\widetilde F(\mathbf z) = F(\mathbf u_2(\cdot, 1) + \mathbf z) - F(\mathbf u_2(\cdot, 1))$ for $(t, x) \in (T_0, T_1) \times (0, 1)$, $\mathbf w \in \overline{\mathsf Y}^p$, and $\mathbf z \in \mathsf Y^p(T_0, T_1)$. Then $\widetilde{\mathbf g}$ satisfies Assumption~\ref{assump:g} with $C^0_{\widetilde g}(T_0, T_1) = 0$ and $C_{\widetilde g}(T_0, T_1) = C_g(T_0, T_1)$, $\widetilde F$ still satisfies the relaxed version of Assumption~\ref{assump:F1-F2} from Remark~\ref{remk:a1} with $B = 0$ in Remark~\ref{remk:lin-growth}, and $\mathbf u$ is a mild solution of $\Sigma(\Lambda, \widetilde{\mathbf g}, \widetilde F)$ with initial condition $\mathbf 0$. One deduces at once from \eqref{eq:estim-cl-u} that $\mathbf u = 0$ on $(T_0, T_1) \times (0, 1)$, yielding the conclusion since $T_1 > T_0$ is arbitrary.
\end{proof}

\begin{remark}
Under the assumptions of Corollary~\ref{coro:uniqueness-condition}, one can define a nonlinear evolution family \(\bigl(\Xi(t, s)\bigr)_{T_0 \leq s \leq t}\) by defining \(\Xi(t, s) \mathbf u_0\), for a given \(\mathbf u_0 \in \mathsf X^p(T_0)\), as the trace at time \(t\) of the unique mild solution of \(\Sigma(\Lambda, \mathbf g, F)\) in \((s, +\infty)\) with initial condition \(\mathbf u(s, \cdot) = \mathbf u_0\). For \(p < +\infty\), this evolution family is strongly continuous.
\end{remark}

\begin{remark}\label{rem:strong-solutions}
In this paper, we have considered only mild solutions of \(\Sigma(\Lambda, \mathbf g, F)\). It is also possible to consider stronger notions of solutions, as it has been done for some particular cases of \(\Sigma(\Lambda, \mathbf g, F)\) for instance in \cite{Bastin2016Stability, Dus2020Linfty, Hayat2021Global, Vanspranghe2020Control, Vanspranghe2022Velocity}. Some possible functional spaces for such solutions are the spaces $\mathsf Z_1$ and $\mathsf Z_2$ defined as 
\begin{align*}
\mathsf Z_1 & = \mathcal C\bigl([T_0, T_1], W^{1, p}((0, 1), \mathbb R^N)\bigr) \cap \mathcal C^1\bigl([T_0, T_1], L^p((0, 1), \mathbb R^N)\bigr), \\
\mathsf Z_2 & = W^{1, p}((T_0, T_1) \times (0, 1), \mathbb R^N).
\end{align*}
The above references consider the space \(\mathsf Z_1\) in the Hilbertian setting \(p = 2\), while a natural generalization of the techniques of the present paper would be to consider solutions in \(\mathsf Z_2\), due to the symmetric roles of the time and space variables in many of our proofs. Note that \(\mathsf Z_1\) is a proper subset of \(\mathsf Z_2\).

In order to obtain any stronger notion of solution, Assumptions~\ref{assumption:lambda}, \ref{assump:g}, and \ref{assump:F1-F2} must be adapted accordingly. For instance, one should require at least continuity of \(\Lambda\) with respect to time and continuous differentiability with respect to space, while the boundary condition \(F\) should preserve the space \(W^{1, p}_{\loc}((T_0, +\infty), \mathbb R^N)\).

In the above references, the main technique for obtaining strong solutions in \(\mathsf Z_1\) with \(p = 2\) is to write the considered system in terms of a nonlinear dissipative operator. In order to obtain strong solutions for other values of \(p\), including \(p = +\infty\), an alternative approach would be to adapt the techniques of the present paper, leading to strong solutions in \(\mathsf Z_2\). However, further assumptions should be required in the case of the larger space \(\mathsf Z_2\), in particular the differentiability of \(\mathbf g\) with respect to its third variable.
\end{remark}

\section{Examples}
\label{sec:expls}

We now detail how our previous results can be applied to some particular settings of hyperbolic systems in order to obtain well-posedness results for weak solutions. For that purpose, we shall consider a selection of works in the literature that deal with nonlinear hyperbolic systems that can be written under the form \eqref{eq:HyperbolicClosed}. The papers presented below do not constitute an exhaustive list of works on nonlinear hyperbolic systems that can be written under the form \eqref{eq:HyperbolicClosed}, but were chosen instead in order to cover the most common applications of \eqref{eq:HyperbolicClosed}. Moreover, several of these references also provide existence results for strong solutions, a subject that is out of the scope of the present paper and that will be addressed in a future work.

\subsection{Local source term \texorpdfstring{$\mathbf g$}{g}}
\label{sec:expls-local}

We start by presenting works considering a local source term $\mathbf g$, i.e., of the form \eqref{eq:g-local}. In this case, existence and uniqueness of mild solutions can be obtained through an application of Theorem~\ref{sec:closed-loop-local}, which requires weaker assumptions on the boundary condition $F$. We split our presentation according to whether the boundary conditions are static (in the sense of Definition~\ref{def:static-causal}\ref{item:def-static}) or not.

\subsubsection{Static boundary conditions}
\label{sec:expl-local-static}

\paragraph*{Wave equation with a set-valued boundary condition.}
The motivation of the present paper finds its origin in \cite{Chitour2021One}, which deals with a wave equation with a set-valued boundary condition of the form
\begin{equation}
\label{eq:Chitour2021One}
\left\{
\begin{aligned}
& \partial_{tt}^2 z(t, x) = \partial_{xx}^2 z(t, x) , & \qquad & (t, x) \in \mathbb R_+ \times (0, 1), \\
& (\partial_t z(t, 1), -\partial_x z(t, 1)) \in \Sigma, & & t \in \mathbb R_+, \\
& z(t, 0) = 0, & & t \in \mathbb R_+,
\end{aligned}
\right.
\end{equation}
where $\Sigma \subset \mathbb R^2$ is a given set. System~\eqref{eq:Chitour2021One} can be formally put under the form \eqref{eq:HyperbolicClosed} by considering the Riemann invariants defined by
\begin{equation}
\label{eq:Riemann-invariants}
\mathbf u(t, x) = \frac{1}{\sqrt{2}} \begin{pmatrix}
\partial_t z(t, x) - \partial_x z(t, x) \\
\partial_t z(t, 1 - x) + \partial_x z(t, 1 - x)
\end{pmatrix}.
\end{equation}
Indeed, $\mathbf u$ satisfies
\begin{equation}
\label{eq:Chitour2021One-transport}
\left\{
\begin{aligned}
& \partial_t \mathbf u(t, x) + \partial_x \mathbf u(t, x) = 0, & \qquad & (t, x) \in \mathbb R_+ \times (0, 1), \\
& u_1(t, 0) = - u_2(t, 1), & & t \in \mathbb R_+, \\
& (u_1(t, 1), u_2(t, 0)) \in R \Sigma, & & t \in \mathbb R_+,
\end{aligned}
\right.
\end{equation}
where
\begin{equation}
\label{eq:R}
R = \frac{1}{\sqrt{2}} \begin{pmatrix}
1 & 1 \\
1 & -1
\end{pmatrix},
\end{equation}
and \eqref{eq:Chitour2021One-transport} is under the form \eqref{eq:HyperbolicClosed} with $\Lambda(t, x) = \Id$, $\mathbf g(t, x, \mathbf u) = 0$, and $F$ given by \eqref{eq:F-static} with $f\colon \mathbb R^2 \rightrightarrows \mathbb R^2$ given, for $\mathbf v \in \mathbb R^2$, by
\begin{equation}
\label{eq:Chitour2021One-f}
f(\mathbf w) = \{\mathbf v \in \mathbb R^2 \suchthat v_1 = - w_2 \text{ and } (w_1, v_2) \in R \Sigma\}.
\end{equation}

Clearly, $\Lambda$ and $\mathbf g$ satisfy Assumptions~\ref{assumption:lambda-including-lambda-min} and \ref{assump:g-local}, respectively, and $F$ is causal thanks to Remark~\ref{remk:F}\ref{item:F-static-is-causal}. Assuming that $R \Sigma$ contains the graph of a universally measurable function with linear growth, it follows from Remark~\ref{remk:F}\ref{item:F-univ-meas-lin-growth} and Theorem~\ref{thm:exist-closed-local} that, for every $p \in [1, +\infty]$ and every initial condition in $\overline{\mathsf Y}^p$, System~\eqref{eq:Chitour2021One-transport} admits a mild solution, which, in addition, is unique if $R\Sigma$ is the graph of a function. Note that such a result was already obtained for \eqref{eq:Chitour2021One} in \cite[Theorems~3.1 and 3.2]{Chitour2021One}, and hence the results of the present paper can be seen as an extension of the existence and uniqueness results of \cite{Chitour2021One} to the more general system \eqref{eq:HyperbolicClosed}. In addition, our results also allow to treat the case where the set \(\Sigma\) in \eqref{eq:Chitour2021One} is replaced by a time-dependent set \(\Sigma(t)\). Indeed, in this case, \(R \Sigma\) is replaced by \(R \Sigma(t)\) in \eqref{eq:Chitour2021One-transport}, the function \(f\) defined in \eqref{eq:Chitour2021One-f} becomes a function of the pair \((t, \mathbf w)\), and, thanks to Remark~\ref{remk:F}, our results apply as soon as one can find a function \(\varphi\colon \mathbb R \times \mathbb R^2 \to \mathbb R^2\) such that the graph of \(\varphi(t, \cdot)\) is in \(R \Sigma(t)\) for every \(t\) and satisfying the linear growth and universal mesurability assumptions from Remark~\ref{remk:F}.

\paragraph*{Diagonal semilinear hyperbolic systems with saturated boundary condition}

In \cite{Dus2020Linfty}, the authors consider the hyperbolic system
\begin{equation}
\label{eq:Dus2020Linfty}
\left\{
\begin{aligned}
& \partial_t \mathbf u(t, x) + \Lambda \partial_x \mathbf u(t, x) = g(\mathbf u(t, x)), & \qquad & (t, x) \in \mathbb R_+ \times (0, 1), \\
& \mathbf u(t, 0) = H \mathbf u(t, 1) + B \sigma(K \mathbf u(t, 1)), & & t \in \mathbb R_+,
\end{aligned}
\right.
\end{equation}
where $\Lambda$, $H$, $B$, and $K$ all belong to $\mathcal M_N(\mathbb R)$, $\Lambda$ is a diagonal matrix with positive diagonal entries, $g\colon \mathbb R^N \to \mathbb R^N$ is assumed to be of class $\mathcal C^1$, globally Lipschitz continuous, and with $g(0) = 0$, and $\sigma\colon \mathbb R^d \to \mathbb R^d$ is assumed to be Lipschitz continuous and bounded. While further assumptions are made in \cite{Dus2020Linfty} (namely, that $g$ is diagonal in the sense that the $i$th component of $g(\mathbf v)$ only depends on $v_i$, and that $\sigma$ is a saturation function), these are not needed for the well-posedness results for \eqref{eq:Dus2020Linfty}, as discussed in \cite[Remark~2.8]{Dus2020Linfty}. Note however that, even though the Lipschitz continuity of $\sigma$ is not explicitly stated in \cite[Remark~2.8]{Dus2020Linfty}, it is a key assumption for the proof of dissipativity given in \cite[Theorem~A.1]{Dus2020Linfty}.

The strategy used in \cite{Dus2020Linfty} to obtain existence and uniqueness of solutions of \eqref{eq:Dus2020Linfty} is made of several steps, including proposing a suitable concept of (weak) solutions imposed by the techniques used in the reference. In the first step, the authors consider a sequence of $C^1$ functions $(\sigma_n)_{n\in \mathbb{N}}$ approximating the function $\sigma$ uniformly on $\mathbb{R}^d$, and similarly for the initial condition $\mathbf{u}_0$, supposed to be in $L^2((0, 1))$, and which is approximated by a sequence $(\mathbf{u}_{0, n})_{n\in \mathbb{N}}$ of functions in $H^2((0, 1))$ satisfying a suitable compatibility condition. Then one aims at solving the approximated problem corresponding to \eqref{eq:Dus2020Linfty} with $\sigma$ replaced by $\sigma_n$ and with initial condition given by $\mathbf u_{0, n}$, obtaining thus a sequence of solutions which belong to $\mathcal C^0([0, T], H^1((0, 1))) \cap \mathcal C^1([0, T], L^2((0, 1)))$. For that purpose, the authors make use of the theory of nonlinear semigroups, defining a suitable nonlinear operator which is proved to satisfy the standard conditions for generating a nonlinear $\mathcal C^0$ semigroup.

The second step consists in obtaining a unique weak solution for \eqref{eq:Dus2020Linfty} for a given initial condition $\mathbf u_0 \in L^2((0, 1))$, by first providing a suitable notion of weak solution in $\mathcal C^0([0, T], L^2((0, 1)))$ (defined as the limits of solutions of the approximated problem of the first step), and then proving that such a limit exists and does not depend on the approximating sequences for $\sigma$ and $\mathbf u_0$.

Using the theory developed in the present paper, we obtain existence and uniqueness of mild solutions for \eqref{eq:Dus2020Linfty} by an application of Theorem~\ref{thm:exist-closed-local}, without the need of going through approximating sequences in order to define the notion of solution. One can also verify that our concept of mild solution contains the weak solutions of \cite{Dus2020Linfty}: by using the method of characteristics, the strong solution $\mathbf u_n$ of the approximated problem with $\sigma_n$ and $\mathbf u_{0, n}$ from \cite{Dus2020Linfty} can be shown to satisfy the representation formula from \eqref{eq:main-fixed-point}, and the energy estimates from Section~\ref{sec:energy-closed} allow one to pass to the limit and deduce that the limit of $\mathbf u_n$ also satisfies \eqref{eq:main-fixed-point} and is a mild solution in the sense of Definition~\ref{def:HyperbolicClosed}. Note that Theorem~\ref{thm:exist-closed-local} also allows us to obtain existence and uniqueness of solutions of \eqref{eq:Dus2020Linfty} under more general assumptions than those from \cite{Dus2020Linfty}; in particular, from Remark~\ref{remk:F}\ref{item:F-univ-meas-lin-growth}, $\sigma$ is only assumed to be universally measurable and with linear growth.
It is clear that one can extend the existence of mild solutions for systems of the type \eqref{eq:Dus2020Linfty} in the case where both the source term $\mathbf g$ and the nonlinearity $\sigma$ depend on the time $t$.

\subsubsection{Dynamic boundary conditions}

\paragraph*{Wave equation with a Venttsel' boundary condition.}

In \cite{Vanspranghe2022Velocity, Vanspranghe2020Control}, the authors consider a wave equation in a segment with a nonlinear static boundary condition in one extremity and with a dynamic (Venttsel') boundary condition in the other extremity. More precisely, the authors consider the system
\begin{equation}
\label{eq:Vanspranghe2020Control}
\left\{
\begin{aligned}
& \partial_{tt}^2 z(t, x) = \partial_{xx}^2 z(t, x), & \qquad & (t, x) \in \mathbb R_+ \times (0, 1), \\
& \partial_{tt}^2 z(t, 0) - \partial_x z(t, 0) = h_1(\partial_t z(t, 0)), & & t \in \mathbb R_+, \\
& \partial_x z(t, 1) = -h_2(\partial_t z(t, 1)), & & t \in \mathbb R_+,
\end{aligned}
\right.
\end{equation}
where $h_1\colon \mathbb R \to \mathbb R$ is assumed to be globally Lipschitz continuous and $h_2\colon \mathbb R \to \mathbb R$ is assumed to be continuous and nondecreasing. In that reference, one also assumes that $h_1(0) = h_2(0) = 0$, but this is not necessary for well-posedness results.

To state well-posedness results for \eqref{eq:Vanspranghe2020Control}, one considers such a system as the coupling between a wave equation and an ordinary differential equation given by rewriting it as
\begin{equation}
\label{eq:Vanspranghe2020Control-1}
\left\{
\begin{aligned}
& \partial_{tt}^2 z(t, x) = \partial_{xx}^2 z(t, x), & \qquad & (t, x) \in \mathbb R_+ \times (0, 1), \\
& y^\prime(t) - h_1(y(t)) = \partial_x z(t, 0), & & t \in \mathbb R_+, \\
& \partial_{t} z(t, 0) = y(t), & & t \in \mathbb R_+, \\
& \partial_x z(t, 1) = -h_2(\partial_t z(t, 1)), & & t \in \mathbb R_+.
\end{aligned}
\right.
\end{equation}
With this point of view, the state of the system at time $t$ is the triple $(z(t, \cdot), \partial_t z(t, \cdot), y(t))$. Note that, for smooth solutions of \eqref{eq:Vanspranghe2020Control}, one should require in particular the compatibility condition $y(0) = \partial_t z(0, 0)$ between $y$ and $\partial_t z$, but this condition does not make sense when $\partial_t z(0, \cdot)$ belongs only to $\overline{\mathsf Y}^p$.

The strategy for obtaining well-posedness of \eqref{eq:Vanspranghe2020Control} in \cite{Vanspranghe2020Control} is based on the theory of nonlinear semigroups, by defining a suitable nonlinear operator and proving that it is maximal monotone. For the latter, the hypothesis that $h_2$ is nondecreasing plays a crucial role. As a result, the authors obtain first existence of strong solutions, and then existence of weak solutions in a suitable sense by a limiting procedure. The results of the present paper allow one to obtain existence and uniqueness of \eqref{eq:Vanspranghe2020Control} without requiring the monotonicity assumption on $h_2$.

To apply the previous theory to \eqref{eq:Vanspranghe2020Control-1}, we first rewrite it under the form \eqref{eq:HyperbolicClosed}. To do that, we proceed as in the first example of Section~\ref{sec:expl-local-static} and define $\mathbf u\colon \mathbb R_+ \times (0, 1) \to \mathbb R^2$ by \eqref{eq:Riemann-invariants}. One can then check that $(\mathbf u, y)$ satisfies
\begin{equation}
\label{eq:Vanspranghe2020Control-2}
\left\{
\begin{aligned}
& \partial_t \mathbf u(t, x) + \partial_x \mathbf u(t, x) = 0, & \qquad & (t, x) \in \mathbb R_+ \times (0, 1), \\
& y^\prime(t) + y(t) - h_1(y(t)) = \sqrt{2} u_2(t, 1), & & t \in \mathbb R_+, \\
& u_1(t, 0) = \sqrt{2} y(t) - u_2(t, 1), & & t \in \mathbb R_+, \\
& u_2(t, 0) \in H_2(u_1(t, 1)), & & t \in \mathbb R_+, \\
\end{aligned}
\right.
\end{equation}
where $H_2\colon \mathbb R \rightrightarrows \mathbb R$ is the set-valued map defined, for $w \in \mathbb R$, by
\begin{equation}
\label{eq:def-H2}
H_2(w) = \left\{v \in \mathbb R \suchthat h_2\left(\frac{w + v}{\sqrt{2}}\right) = \frac{w - v}{\sqrt{2}}\right\},
\end{equation}
and which, as in Section~\ref{sec:expl-local-static}, corresponds to the linear transformation of the graph of $h_2$ by the matrix $R$ from \eqref{eq:R}.

Given an initial condition $y_0 \in \mathbb R$ for $y$, one can write \eqref{eq:Vanspranghe2020Control-2} under the form \eqref{eq:HyperbolicClosed} by defining the function $F\colon \mathsf Y^p(T_0) \rightrightarrows \mathsf Y^p(T_0)$ for $\mathbf w \in \mathsf Y^p(T_0)$ by
\[
\begin{aligned}
F(\mathbf w) = \{\mathbf v \in \mathsf Y^p(T_0) \suchthat {} & v_2(t) \in H_2(w_1(t)) \text{ for a.e.\ } t \in (T_0, +\infty) \text{ and} \\
& y = \frac{v_1 + w_2}{\sqrt{2}} \text{ is a solution of } y^\prime + y - h_1(y) = \sqrt{2} w_2 \text{ on } (T_0, +\infty) \\
& \text{with initial condition } y(T_0) = y_0\}.
\end{aligned}
\]
Hence, \eqref{eq:Vanspranghe2020Control-2} is under the form \eqref{eq:HyperbolicClosed} with $\Lambda = \Id_2$, $\mathbf g = 0$, and $F$ given as above. The set-valued map $F$ is clearly causal and, using the fact that $h_1$ is Lipschitz continuous and assuming that $H_2$ contains the graph of a universally measurable function with linear growth and arguing as in Remark~\ref{remk:F}\ref{item:F-univ-meas-lin-growth}, one deduces that $F$ takes nonempty values. Hence, by Theorem~\ref{thm:exist-closed-local}, \eqref{eq:Vanspranghe2020Control-1} admits a mild solution for every initial condition $\mathbf u(T_0, \cdot) = \mathbf u_0 \in \overline{\mathsf Y}^p$ and $y(T_0) = y_0 \in \mathbb R$, which is in addition unique if $H_2$ is single-valued.

Note that the application of Theorem~\ref{thm:exist-closed-local} to \eqref{eq:Vanspranghe2020Control-1} requires weaker assumptions than those from \cite{Vanspranghe2020Control}: the assumption on $h_1$ is the same, but, while the above quoted reference requires $h_2$ to be continuous and nondecreasing, Theorem~\ref{thm:exist-closed-local} requires only $H_2$ to contain the graph of a universally measurable function with linear growth (and to be single-valued for uniqueness). It is easy to verify from \eqref{eq:def-H2} that the latter is more general: if $h_2$ is continuous and nondecreasing, then $\id + h_2$ is invertible and $H_2(w)$ is the graph of the single-valued function $w \mapsto -w + \sqrt{2} (\id + h_2)^{-1}(\sqrt{2} w)$, which is continuous (hence universally measurable) and has linear growth.

\paragraph*{Boundary sliding mode control of a wave equation}

In \cite{GutierrezOribio2022Tracking, GutierrezOribio2022Advances}, the authors (essentially) consider a wave equation in a segment with a source term independent of the unknown function and the boundary conditions are of Dirichlet type at one extremity and a nonlinear one in the other extremity. More precisely, the authors consider a system of the form
\begin{equation}
\label{eq:GOP}
\left\{
\begin{aligned}
& \partial_{tt}^2 z(t, x) = \partial_{xx}^2 z(t, x)+(1-x)f(t), & \qquad & (t, x) \in \mathbb R_+ \times (0, 1), \\
& \partial_{x} z(t, 0) \in \lambda_1\sm{z(t,0)}^a+\lambda_2\sm{\partial_t z(t,0)}^a, & & t \in \mathbb R_+, \\
& z(t, 1) = 0, & & t \in \mathbb R_+,
\end{aligned}
\right.
\end{equation}
where $f\colon \mathbb{R}_+\to\mathbb{R}$ is measurable and locally bounded, the coefficients $\lambda_1,\lambda_2$ are positive real numbers, $a \in [0,1]$, and $\sm{\cdot}^a$ denotes the set-valued function defined, for $z \in \mathbb R$, by
\begin{equation}\label{eq:sma}
\sm{z}^a = \begin{dcases*}
\sign(z)\abs{z}^a, & if $a > 0$, \\
\sign(z), & if $a = 0$,
\end{dcases*}
\qquad \text{with} \qquad 
\sign\colon \left\{
\begin{aligned}
\mathbb R & \rightrightarrows \mathbb R \\
z & \mapsto \begin{dcases*}
\frac{z}{\abs{z}} & if $z \neq 0$, \\
[-1, 1], & if $z = 0$.
\end{dcases*}
\end{aligned}
\right.
\end{equation}
Note that $\sm{\cdot}^a$ is single-valued if $a > 0$, while, for $a = 0$, the only case where $\sm{z}^a$ is not a singleton is for $z = 0$.

The coefficients $\lambda_1,\lambda_2$ are chosen in \cite{GutierrezOribio2022Tracking, GutierrezOribio2022Advances} so that an input-to-state stability property holds for $z$ with respect to $f$ (see \cite[Definition~1]{GutierrezOribio2022Tracking} for a precise definition). The well-posedness analysis of \eqref{eq:GOP}
is not addressed in these references and it is assumed that there exist strong solutions. 

Using the results of our paper, we are able to prove existence and uniqueness of weak solutions of \eqref{eq:GOP}. To do that, we proceed as for \eqref{eq:Vanspranghe2020Control} and we first rewrite \eqref{eq:GOP} as a wave equation coupled with a differential equation to obtain
\begin{equation}
\label{eq:GOP-1}
\left\{
\begin{aligned}
& \partial_{tt}^2 z(t, x) = \partial_{xx}^2 z(t, x)+(1-x)f(t), & \qquad & (t, x) \in \mathbb R_+ \times (0, 1), \\
& \partial_{x} z(t, 0) \in \lambda_1\sm{y(t)}^a+\lambda_2\sm{y^\prime(t)}^a, & & t \in \mathbb R_+, \\
& z(t, 0) = y(t), & & t \in \mathbb R_+, \\
& z(t, 1) = 0, & & t \in \mathbb R_+.
\end{aligned}
\right.
\end{equation}
Then, we again define $\mathbf u \colon \mathbb R_+ \times (0, 1) \to \mathbb R^2$ by \eqref{eq:Riemann-invariants} and obtain the system
\begin{equation}
\label{eq:GOP-2}
\left\{
\begin{aligned}
& \partial_t \mathbf u(t, x) + \partial_x \mathbf u(t, x) = \mathbf g(t, x), & \qquad & (t, x) \in \mathbb R_+ \times (0, 1), \\
& (\id + \lambda_2\sm{\cdot}^a)(y^\prime(t)) + \lambda_1\sm{y(t)}^a \ni \sqrt{2} u_2(t, 1), & & t \in \mathbb R_+, \\
& u_1(t, 0) = - u_2(t, 1) + \sqrt{2} y^\prime(t), & & t \in \mathbb R_+, \\
& u_2(t, 0) = - u_1(t, 1), & & t \in \mathbb R_+.
\end{aligned}
\right.
\end{equation}
where $\mathbf g(t, x) = \begin{pmatrix}
\frac{1-x}{\sqrt{2}}\\ \frac{x}{\sqrt{2}}
\end{pmatrix}f(t)$ for $t\in \mathbb R_+$ and $x\in (0, 1)$. Given an initial condition $y_0 \in \mathbb R$ for $y$, System~\eqref{eq:GOP-2} is under the form \eqref{eq:HyperbolicClosed} with $\Lambda(t, x) = \Id$, $\mathbf g$ independent of $\mathbf u$, and $F\colon \mathsf Y^p(T_0) \rightrightarrows \mathsf Y^p(T_0)$ defined as follows: for $\mathbf w \in \mathsf Y^p(T_0)$, 
$F(\mathbf w)$ is the set of $\mathbf v\in \mathsf Y^p(T_0)$ verifying $v_2 = - w_1$ and $v_1 = -w_2 + \sqrt{2} y^\prime$, where $y \in W^{1, p}_{\loc}((T_0, +\infty)$ satisfies
\begin{equation}
\label{eq:Cauchy-problem-y}
\left\{
\begin{aligned}
& (\id + \lambda_2\sm{\cdot}^a)(y^\prime(t)) + \lambda_1\sm{y(t)}^a \ni \sqrt{2} w_2(t), & \qquad & \text{for a.e.\ } t \in (T_0, +\infty), \\
& y(T_0) = y_0.
\end{aligned}
\right.
\end{equation}

Let us prove the following technical result.

\begin{lemma}\label{lem:varphi}
Let $\lambda_1$ and $\lambda_2$ be nonnegative real numbers, $a \in [0, 1]$, and $w_2 \in L^p_{\loc}((T_0, +\infty), \mathbb R)$. Then, for every $(T_0, y_0) \in \mathbb R^2$, there exists a unique $y \in W^{1, p}_{\loc}((T_0, +\infty), \mathbb R)$ satisfying \eqref{eq:Cauchy-problem-y}.
\end{lemma}

\begin{proof}
Standard computations imply that $\id + \lambda_2 \sm{\cdot}^a$ is invertible, and its inverse $\varphi$ is an odd, nondecreasing, $1$-Lipschitz continuous function. Note also that, for $a=0$, one has that $\varphi(x)=x - \lambda_2 \sign(x)$ for $\abs{x} \geq \lambda_2$ and $\varphi(x)=0$ for $x\in [-\lambda_2,\lambda_2]$.

Since $\varphi$ is single-valued and odd, one can rewrite \eqref{eq:Cauchy-problem-y} in an equivalent way as the differential inclusion
\begin{equation}
\label{eq:Cauchy-problem-y1}
\left\{
\begin{aligned}
y^\prime(t) & \in -\varphi\left(\lambda_1\sm{y(t)}^a - \sqrt{2} w_2(t)\right), & \qquad & \text{for a.e.\ } t \in (T_0, +\infty), \\
y(T_0) & = y_0.
\end{aligned}
\right.
\end{equation}
The above Cauchy problem is of the form $y^\prime \in -F(t,y)$. Note that the set-valued map $F$  is monotone with respect to $y$, i.e., for a.e.\ $t\in (T_0, +\infty)$, $y_1,y_2\in \mathbb{R}$, $z_1\in F(t,y_1)$ and $z_2\in F(t,y_2)$, one has
\begin{equation}\label{eq:monotoneF}
(z_1-z_2)(y_1-y_2)\geq 0,
\end{equation}
which is an easy consequence of the monotony of $\varphi$. One gets local existence of (absolutely continuous) solutions of \eqref{eq:Cauchy-problem-y1} since $F$ verifies all the assumptions of \cite[Theorem~5, page~83]{Filippov1988Differential}.
We also claim that such solutions are unique, thanks to the monotony of $F$. 
Indeed, if $y_1,y_2$ two solutions of \eqref{eq:Cauchy-problem-y1} defined on some interval $[T_0,T_1)$ with $T_1\in (T_0,\infty]$, consider the nonnegative and absolutely continuous function $\Psi$ defined on  $[T_0,T_1)$
by $\Psi(t)=(y_1(t)-y_2(t))^2$. Then, for a.e.\ $t\in (T_0,T_1)$, 
it is immediate to check from \eqref{eq:monotoneF} that $\Psi^\prime(t)\leq 0$ and hence $\Psi\equiv 0$ on $[T_0,T_1)$, yielding the claim. 

As for global existence of solutions of \eqref{eq:Cauchy-problem-y1}, we rely on the linear growth of $\varphi$. More precisely, $|\varphi(x)|\leq |x|$ for every $x\in\mathbb{R}$ since $\varphi(0)=0$ and  $\varphi$ is $1$-Lipschitz continuous. Since $\abs{\sm{y}^a} \leq 1 + \abs{y}$ for all $y \in \mathbb R$ and $a \in [0, 1]$, it follows that, for every solution $y$ of \eqref{eq:Cauchy-problem-y1} defined on some nontrivial interval $I=[T_0,T_1)$ with $T_1\in (T_0,\infty]$, one has, for a.e.\ $t\in I$,
\begin{equation}\label{eq:upper-varphi}
|y^\prime(t)|\leq \lambda_1 (1 + \abs{y(t)}) + \sqrt{2} |w_2(t)|.
\end{equation}
Since $w_2\in L^p_{\loc}((T_0, +\infty), \mathbb R)$, one first deduces that $y$ remains bounded on every bounded interval of the form $[T_0,T'_1)$ with $T'_1\in (T_0,\infty)$ an hence $\lim_{t\to T'_1}y(t)$ exists and is finite 
since $y$ is absolutely continuous. It is then immediate to derive global existence of solutions of \eqref{eq:Cauchy-problem-y1} and then $y \in W^{1, p}_{\loc}((T_0, +\infty), \mathbb R)$ because 
$y^\prime\in L^p_{\loc}((T_0, +\infty), \mathbb R)$
thanks to \eqref{eq:upper-varphi}. The proof of the lemma is complete.
\end{proof}

Using Lemma~\ref{lem:varphi}, we obtain that the set-valued function $F$ considered previously is causal, takes nonempty values, and is actually single-valued. Then all the assumptions of Theorem~\ref{thm:exist-closed-local} are satisfied and one deduces that, given an initial condition $\mathbf u_0 \in \overline{\mathsf Y}^p$, System~\eqref{eq:GOP-2} admits a unique mild solution in $\mathsf X^p(T_0)$.

\subsection{Nonlocal source term \texorpdfstring{$\mathbf g$}{g}}

We now turn to models in which the source term $\mathbf g$ is nonlocal, i.e., it cannot be written under the form \eqref{eq:g-local}. In this case, our main results for existence of mild solutions is Theorem~\ref{th:closed-loop}, and uniqueness results can be obtained by relying on Corollary~\ref{coro:uniqueness-condition}. As in Section~\ref{sec:expls-local}, we split our analysis according to the nature of the boundary condition $F$.

\subsubsection{Static boundary conditions}
\label{sec:expl-nonlocal-static}

\paragraph*{Quasilinear hyperbolic systems.}

In \cite[Appendix~B]{Bastin2016Stability}, the authors study the existence of strong solutions for the quasilinear hyperbolic system
\begin{equation}
\label{eq:Bastin2016Stability}
\left\{
\begin{aligned}
& \partial_t \mathbf z(t, x) + \Lambda(x, \mathbf z(t, x)) \partial_x \mathbf z(t, x) = \mathbf g(x, \mathbf z(t, x)), & \qquad & (t, x) \in \mathbb R_+ \times (0, 1), \\
& \begin{pmatrix}
\mathbf z_+(t, 0) \\
\mathbf z_-(t, 1) \\
\end{pmatrix} = \mathcal H \begin{pmatrix}
\mathbf z_+(t, 1) \\
\mathbf z_-(t, 0)
\end{pmatrix}, & & t \in \mathbb R_+,
\end{aligned}
\right.
\end{equation}
under the assumptions that $\Lambda\colon (0, 1) \times \mathbb R^d \to \mathcal M_d(\mathbb R)$ is of class $\mathcal C^2$, $\Lambda(x, \mathbf z)$ is a diagonal matrix\footnote{In \cite[Appendix~B]{Bastin2016Stability}, the diagonality assumption is made only on $\Lambda(x, \mathbf 0)$, but assuming $\Lambda(x, \mathbf z)$ to be diagonal for all $\mathbf z$ is not a restriction for quasilinear strictly hyperbolic systems under suitable assumptions, as detailed in \cite{Majda1984Compressible}, and such assumptions are satisfied in both applications of \cite[Theorem~B.1]{Bastin2016Stability} in \cite{Bastin2016Stability}.} for all $x \in (0, 1)$ and $\mathbf z \in \mathbb R^d$ with entries $\lambda_1(x, \mathbf z), \dotsc, \lambda_m(x, \mathbf z), -\lambda_{m+1}(x, \mathbf z), \dotsc, -\lambda_d(x, \mathbf z)$ where $m \in \llbracket 0, d\rrbracket$ and $\lambda_j(x, \mathbf z) > 0$, $\mathbf g\colon (0, 1) \times \mathbb R^d \to \mathbb R^d$ is of class $\mathcal C^2$ with $\mathbf g(x, \mathbf 0) = \mathbf 0$ for every $x \in (0, 1)$, $\mathcal H\colon \mathbb R^d \to \mathbb R^d$ is of class $\mathcal C^2$ with $\mathcal H(\mathbf 0) = \mathbf 0$, and the state $\mathbf z$ is decomposed according to the positive and negative diagonal entries of $\mathbf \Lambda(x, \mathbf 0)$ as $\mathbf z(t, x) = (\mathbf z_+(t, x), \mathbf z_-(t, x))$ with $\mathbf z_+(t, x) \in \mathbb R^m$ and $\mathbf z_-(t, x) \in \mathbb R^{d - m}$. The main existence result stated in \cite[Theorem~B.1]{Bastin2016Stability} concerns existence and uniqueness of classical solutions of \eqref{eq:Bastin2016Stability} in $\mathcal C([0, T), H^2((0, 1), \mathbb R^d))$ under the assumption that the initial condition on $\mathbf z$ is small enough in $H^2$ norm.

System~\eqref{eq:Bastin2016Stability} is quasilinear in $\mathbf z$ due to the term $\Lambda(x, \mathbf z(t, x)) \partial_x \mathbf z(t, x)$, and hence it cannot be writen under the semilinear form of $\Sigma(\Lambda, \mathbf g, F)$ of \eqref{eq:HyperbolicClosed}. However, in order to study \eqref{eq:Bastin2016Stability} in \cite[Appendix~B]{Bastin2016Stability}, the authors proceed by a fixed-point argument by considering, for a given initial condition $\mathbf z_0$, the map $\mathcal F$ (defined on a suitable functional space $H$) that, with each $\widetilde{\mathbf z}$, associates the solution $\mathbf z$ of the linear hyperbolic system
\begin{equation}
\label{eq:Bastin2016Stability-fixedpoint}
\left\{
\begin{aligned}
& \partial_t \mathbf z(t, x) + \Lambda(x, \widetilde{\mathbf z}(t, x)) \partial_x \mathbf z(t, x) = \mathbf g(x, \widetilde{\mathbf z}(t, x)), & \qquad & (t, x) \in \mathbb R_+ \times (0, 1), \\
& \begin{pmatrix}
\mathbf z_+(t, 0) \\
\mathbf z_-(t, 1) \\
\end{pmatrix} = \mathcal H \begin{pmatrix}
\widetilde{\mathbf z}_+(t, 1) \\
\widetilde{\mathbf z}_-(t, 0)
\end{pmatrix}, & & t \in \mathbb R_+.
\end{aligned}
\right.
\end{equation}
with initial condition $\mathbf z_0$. The authors then prove that $\mathcal F$ is a contraction on an appropriate subset of $H$ under a smallness assumption on the norm of $\mathbf z_0$.

Note that, up to the standard transformation described in Remark~\ref{remk:more-general}, one may assume that the diagonal entries of $\Lambda(x, \widetilde{\mathbf z}(t, x))$ are all positive and, in this case, \eqref{eq:Bastin2016Stability-fixedpoint} is of the form of $\Sigma(\widetilde \Lambda, \widetilde{\mathbf g})$ from \eqref{eq:Hyperbolic}, with $\widetilde \Lambda(t, x) = \Lambda(x, \widetilde{\mathbf z}(t, x))$ and $\widetilde{\mathbf g}(t, x, \mathbf z) = \mathbf g(x, \widetilde{\mathbf z}(t, x))$, which is independent of $\mathbf z$ (and hence local in the sense of Assumption~\ref{assump:g-local}). Hence, Theorem~\ref{th-p-finite} can be used to obtain existence and uniqueness of a mild solution $\mathbf z$ for \eqref{eq:Bastin2016Stability-fixedpoint} for a given initial condition $\mathbf z_0 \in \overline{\mathsf Y}^p$, under weaker regularity assumptions on $\Lambda$, $\mathbf g$, and $\mathcal H$. This remark can be seen as a starting point to generalizing the existence result of \cite[Theorem~B.1]{Bastin2016Stability} to weaker notions of solutions, under weaker assumptions of $\Lambda$, $\mathbf g$, and $\mathcal H$. However, a full analysis of such a generalization is not immediate and falls out of the scope of the present paper.

We also remark that an alternative strategy for obtaining existence and uniqueness of solutions of \eqref{eq:Bastin2016Stability} for a given initial condition $\mathbf z_0$ would be to search for a fixed point of the map $\widetilde{\mathcal F}$ that, with each $\widetilde{\mathbf z}$, associates the solution $\mathbf z$ of the linear hyperbolic system obtained after replacing $\widetilde{\mathbf z}$ by $\mathbf z$ in the source term $\mathbf g$ and the boundary term $\mathcal{H}$ in \eqref{eq:Bastin2016Stability-fixedpoint}. In that case, the corresponding hyperbolic system is a closed-loop system of the form \eqref{eq:HyperbolicClosed}, with a nonlocal source term after the transformation from Remark~\ref{remk:more-general}, and existence and uniqueness of mild solutions for such a system can be obtained through Theorems~\ref{th:closed-loop} and \ref{th:estimates-cl} and Corollary~\ref{coro:uniqueness-condition}.

\paragraph*{Semilinear hyperbolic systems with nonlocal source terms}

In \cite{Hayat2021Global}, the author considers the semilinear hyperbolic system
\begin{equation}
\label{eq:Hayat2021Global}
\left\{
\begin{aligned}
& \partial_t \mathbf u(t, x) + \Lambda(x) \partial_x \mathbf u(t, x) = B(\mathbf u(t, \cdot), x), & \qquad & (t, x) \in \mathbb R_+ \times (0, 1), \\
& \mathbf u(t, 0) = G(\mathbf u(t, 1)), & & t \in \mathbb R_+,
\end{aligned}
\right.
\end{equation}
under the assumptions that $\Lambda\colon (0, 1) \to \mathcal M_N(\mathbb R)$ is of class $\mathcal C^1$ and takes values in the set of diagonal matrices with positive diagonal terms, $B\colon L^2((0, 1), \mathbb R^N) \times (0, 1) \to \mathbb R^N$ with $B(\mathbf v, \cdot) \in L^2((0, 1), \mathbb R^N)$ for every $\mathbf v \in L^2((0, 1), \mathbb R^N)$ and such that $\mathbf v \mapsto B(\mathbf v, \cdot)$ is Lipschitz continuous in $L^2((0, 1), \mathbb R^N)$, and $G\colon \mathbb R^N \to \mathbb R^N$ is Lipschitz continuous. Note that, while the first presentation of the system under consideration in \cite{Hayat2021Global} allows for $\Lambda(x)$ to have negative diagonal entries, this case is reduced to $\Lambda(x)$ with positive diagonal entries only in \cite[(A.5)]{Hayat2021Global}, as we previously described in Remark~\ref{remk:more-general}.

Note that \eqref{eq:Hayat2021Global} can be seen as a generalization of \eqref{eq:Dus2020Linfty} to the case where $\Lambda$ depends on $x$ and the right-hand side of the transport equation is nonlocal. As in \cite{Dus2020Linfty}, the notion of $L^2$ solution (over any time interval $(0, T)$) used in \cite{Hayat2021Global} is based on an approximation argument as limits of sequences of weak solutions in $\mathcal C([0, T], H^1((0, 1), \mathbb R^N))$, for which the boundary condition is well-defined. Note that, contrarily to \cite{Dus2020Linfty}, the notion of solution used in \cite{Hayat2021Global} does not require an approximation of the boundary condition function $G$.

The proof of well-posedness of \eqref{eq:Hayat2021Global} in \cite{Hayat2021Global} follows the same strategy as that of \eqref{eq:Dus2020Linfty} in \cite{Dus2020Linfty}, using the theory of nonlinear semigroups to obtain solutions in $\mathcal C([0, T], H^1((0, 1), \mathbb R^N))$ and deduce the existence of $L^2$ solutions by a limit argument.

As for \eqref{eq:Dus2020Linfty}, one can also apply the theory developed in the present paper to study mild solutions of \eqref{eq:Hayat2021Global} and obtain their existence through Theorem~\ref{th:closed-loop}, as well as energy estimates through Theorem~\ref{th:estimates-cl} and uniqueness conditions using Corollary~\ref{coro:uniqueness-condition}. To do that, we rewrite \eqref{eq:Hayat2021Global} under the form \eqref{eq:HyperbolicClosed} where \(F\) is decomposed as in \eqref{eq:F_sum_F1_F2} with \(F_2 = 0\) and \(F_1\colon \mathsf Y^p(T_0) \rightrightarrows \mathsf Y^p(T_0)\) given by \(F_1(\mathbf w) = \{t \mapsto G(\mathbf w(t))\}\). Then \(F\) satisfies Assumption~\ref{assump:F1-F2} thanks to Remark~\ref{remk:F-local}, under the assumption that \(G\) is globally Lipschitz continuous. Note that our results allow one to relax assumptions on $\Lambda$ (less regular and time-dependent) but, contrarily to \eqref{eq:Dus2020Linfty} in Section~\ref{sec:expl-local-static}, one cannot relax the Lipschitz continuity assumption on the function $G$ determining the boundary condition, as we now need to apply Theorem~\ref{th:closed-loop} instead of Theorem~\ref{thm:exist-closed-local}.
More importantly, the main advantage of our approach is to provide mild solutions in $\mathsf X^p(T_0)$ for any $p \in [1, +\infty]$, and not only in the Hilbert setting. One can also provide strong solutions but we will not do that in the present paper; see Remark~\ref{rem:strong-solutions} on that issue. 

\subsubsection{Dynamic boundary conditions}

Motivated by the propagation of mechanical waves on drilling devices, several works, such as \cite{TerrandJeanne2020Regulation, Barreau2021Practical, Basturk2017Observer}, have considered hyperbolic systems of the form
\begin{equation}
\label{eq:expl-drilling}
\left\{
\begin{aligned}
& \partial_{tt}^2 \phi(t, x) = \partial_x \left(c(x)^2 \partial_x \phi(t, x)\right) - \beta(x) \partial_t \phi(t, x), & & (t, x) \in \mathbb R_+ \times (0, 1), \\
& \partial_x \phi(t, 0) = \alpha \partial_t \phi(t, 0) + U(t), & & t \in \mathbb R_+, \\
& \partial_{tt}^2 \phi(t, 1) \in -\gamma_1 \partial_x \phi(t, 1) - \gamma_2 {\mathcal T}(\partial_t \phi(t, 1)), & & t \in \mathbb R_+,
\end{aligned}
\right.
\end{equation}
where the one-dimensional domain $(0, 1)$ represents a drilling string, with $x = 0$ representing the upper extremity, where the control is applied, and $x = 1$ representing the lower extremity, where the drilling bit drills the rock. The quantity $\phi(t, x)$ denotes the angular displacement of the drilling string at time $t$ and position $x$ of the drilling string, and it is assumed to satisfy, inside the domain, a damped linear wave equation with possibly nonconstant velocity. The upper extremity is actuated by a control input $U(t)$, while the lower extremity is submitted to an angular dynamics with a nonlinear torque ${\mathcal T}$, which depends on the angular velocity of the drilling bit. The function $c$ is assumed to take positive values only.

The nonlinear torque ${\mathcal T}$ models the interaction between the drilling bit and the rock being drilled, and standard models for ${\mathcal T}$ take into account stick-slip friction phenomena, which are nonsmooth and, from a mathematical point of view, can be represented by set-valued maps. For instance, \cite{Barreau2021Practical} considers that ${\mathcal T}$ is the sum of a linear part and a set-valued map ${\mathcal T}_{\mathrm{nl}}$ given by
\[
{\mathcal T}_{\mathrm{nl}}(\theta) = (\mu + \nu e^{-\gamma \abs{\theta}}) \sign(\theta),
\]
where $\sign(\cdot)$ is defined in \eqref{eq:sma}.

In both \cite{Barreau2021Practical, TerrandJeanne2020Regulation}, the authors consider that the control input $U$ is chosen as a proportional-integral controller in order to regulate the angular speed of the top of the drilling string to a reference value $\Omega_0$. More precisely, these references consider the control law
\begin{equation}
\label{eq:control-PI-drilling}
\left\{
\begin{aligned}
U(t) & = k_p (\partial_t \phi(t, 0) - \Omega_0) + k_i z(t), \\
z^\prime(t) & = \partial_t \phi(t, 0) - \Omega_0,
\end{aligned}
\right.
\end{equation}
where $k_p$ and $k_i$ are real constants. Both works consider first an affine model for $\mathcal T$, providing techniques for designing the control law (i.e., selecting the parameters $k_p$ and $k_i$) in such a way that the desired equilibrium of the corresponding affine system is exponentially stable. Then, the effect of a nonlinear (and possibly set-valued) torque $\mathcal T$ is analyzed, from the point of view of practical stability in \cite{Barreau2021Practical} and from a numerical approach in \cite{TerrandJeanne2020Regulation}.

We claim that \eqref{eq:expl-drilling} with the control law \eqref{eq:control-PI-drilling} falls into the scope of the present paper, i.e., it can be written under the form \eqref{eq:HyperbolicClosed}, and Theorem~\ref{th:closed-loop} can be applied to this system, under suitable assumptions on $c$ and $\beta$, to obtain existence of weak solutions. Indeed, let us consider the Riemann invariants $u_1$ and $u_2$ of the wave equation of \eqref{eq:expl-drilling}, given by
\[
\begin{aligned}
u_1(t, x) & = \partial_t \phi(t, x) - c(x) \partial_x \phi(t, x), \\
u_2(t, x) & = \partial_t \phi(t, 1 - x) + c(1 - x) \partial_x \phi(t, 1 - x),
\end{aligned}
\]
and define
\[
\zeta(t) = \partial_t \phi(t, 1).
\]
Then, under the assumption that $(\alpha + k_p) c(0) \neq -1$, \eqref{eq:expl-drilling} can be formally rewritten as
\begin{equation}
\label{eq:drilling-transformed}
\left\{
\begin{aligned}
\partial_t u_1(t, x) + c(x) \partial_x u_1(t, x) & = -\eta_1(x) u_1(t, x) + \eta_2(x) u_2(t, 1 - x), \\
\partial_t u_2(t, x) + c(1 - x) \partial_x u_2(t, x) & = -\eta_1(1 - x) u_1(t, 1 - x) + \eta_2(1 - x) u_2(t, x), \\
u_1(t, 0) & = \Gamma u_2(t, 1) - \widetilde k_i z(t) + \widehat\Omega_0, \\
u_2(t, 0) & = - u_1(t, 1) + 2 \zeta(t), \\
z^\prime(t) & = \kappa z(t) + \widetilde\Gamma u_2(t, 1) + \widetilde\Omega_0, \\
\zeta^\prime(t) & \in - \widetilde\gamma_1 \zeta(t) - \gamma_2 {\mathcal T}(\zeta(t)) + \widetilde\gamma_1 u_1(t, 1),
\end{aligned}
\right.
\end{equation}
where
\begin{align*}
\eta_1(x) & = \frac{c^\prime(x) + \beta(x)}{2}, &
\eta_2(x) & = \frac{c^\prime(x) - \beta(x)}{2}, \\
\widetilde\alpha & = \alpha + k_p, &
\widetilde\gamma_1 & = \frac{\gamma_1}{c(1)}, &
\widetilde k_i & = \frac{2 c(0) k_i}{1 + \widetilde\alpha c(0)}, \\
\Gamma & = \frac{1 - \widetilde\alpha c(0)}{1 + \widetilde\alpha c(0)}, &
\widetilde\Gamma & = \frac{1 + \Gamma}{2}, &
\kappa & = - \frac{k_i c(0)}{1 + \widetilde\alpha c(0)}, \\
\widetilde\Omega_0 & = \left[\frac{k_p c(0)}{1 + \widetilde\alpha c(0)} - 1\right] \Omega_0, &
\widehat\Omega_0 & = \frac{2 c(0) k_p \Omega_0}{1 + \widetilde\alpha c(0)}.
\end{align*}

Let $z_0 \in \mathbb R$ and $\zeta_0 \in \mathbb R$ be fixed initial conditions for $z$ and $\zeta$, respectively, at time $t = 0$. Let $\operatorname{Sol}_1\colon \mathsf Y^p(0) \rightrightarrows \mathsf Y^p(0)$ and $\operatorname{Sol}_2\colon \mathsf Y^p(0) \to \mathsf Y^p(0)$ be the operators defined by
\begin{align*}
\operatorname{Sol}_1(w_1) & = \{\zeta \in \mathsf Y^p(0) \suchthat \zeta(0) = \zeta_0 \text{ and } \zeta^\prime(t) \in - \widetilde\gamma_1 \zeta(t) - \gamma_2 {\mathcal T}(\zeta(t)) + \widetilde\gamma_1 w_1(t) \text{ for a.e.\ } t \in \mathbb R_+\}, \\
\operatorname{Sol}_2(w_2)(t) & = e^{\kappa t} z_0 + \int_0^t e^{\kappa(t - s)} \left(\widetilde\Gamma w_2(s) + \widetilde\Omega_0\right) \diff s, \qquad t \in \mathbb R_+.
\end{align*}
Then \eqref{eq:drilling-transformed} is indeed under the form \eqref{eq:HyperbolicClosed}, with
\begin{equation}
\label{eq:transformations-drilling}
\begin{aligned}
\mathbf u(t, x) & = \begin{pmatrix}
u_1(t, x) \\
u_2(t, x)
\end{pmatrix}, \quad \Lambda(t, x) = \begin{pmatrix}
c(x) & 0 \\
0 & c(1 - x) \\
\end{pmatrix}, \\
\mathbf g(t, x, \mathbf u) & = \begin{pmatrix}
-\eta_1(x) u_1(x) + \eta_2(x) u_2(1 - x) \\
-\eta_1(1 - x) u_1(1 - x) + \eta_2(1 - x) u_2(x)
\end{pmatrix}, \\
F(\mathbf w) & = F_1(\mathbf w) + F_2(\mathbf w), \\
F_1(\mathbf w) & = \begin{pmatrix}
\Gamma w_2 - \widetilde k_i \operatorname{Sol}_2(w_2) + \widehat\Omega_0 \\
-w_1
\end{pmatrix},
\quad F_2(\mathbf w) = \begin{pmatrix}
0 \\
2 \operatorname{Sol}_1(w_1)
\end{pmatrix},
\end{aligned}
\end{equation}
where we make the slight abuse of notation of considering a standard single-valued function as a set-valued map taking singleton values.

Assuming \(c \in W^{1, \infty}((0, 1), \mathbb R_+^\ast)\) and \(\beta \in L^\infty((0, 1), \mathbb R)\), it is immediate to verify that \(\Lambda\) and \(\mathbf g\) defined in \eqref{eq:transformations-drilling} satisfy Assumptions~\ref{assumption:lambda-including-lambda-min} and \ref{assump:g}, respectively. The map \(F_1\) is a single-valued map from \(\mathsf Y^p(0)\) into itself, which is clearly causal, affine, and any of its restrictions to bounded time intervals (in the sense of Definition~\ref{def:restriction}) is globally Lipschitz continuous, which shows that \(F_1\) verifies Assumption~\ref{assump:F1-F2}\ref{assump:F1}.

In order to verify the assumptions on \(F_2\), we assume that \(\gamma_2 \geq 0\) and take \(\mathcal T\) under the form
\[\mathcal T(\theta) = \mathcal T_1(\theta) + \mathcal T_2(\theta) \sign(\theta),\]
where \(\mathcal T_1\) and \(\mathcal T_2\) are globally Lipschitz continuous and \(\mathcal T_2 \geq 0\). Note that these assumptions are satisfied in the case of the function \(\mathcal T\) considered in \cite{Barreau2021Practical}, for instance. It follows from Lemma~\ref{lem:unicite-solutions} (see below) that the map \(F_2\) is a single-valued map from \(\mathsf Y^p(0)\) into itself. It is also easy to verify that \(F_2\) is causal and, for every \(T > 0\), the image of a bounded subset of \(\mathsf Y^p(0, T)\) by \(F_2\) is relatively compact on \(\mathsf Y^p(0, T)\). Finally, Lemma~\ref{lem:unicite-solutions} also yields that any of the restrictions of \(F_2\) to bounded time intervals (in the sense of Definition~\ref{def:restriction}) is globally Lipschitz continuous, so that \(F_2\) satisfies Assumption~\ref{assump:F1-F2}\ref{assump:F2}.

We thus get existence of weak solutions to \eqref{eq:drilling-transformed} thanks to Theorem~\ref{th:closed-loop}.

\begin{remark}
Since $\operatorname{Sol}_2$ is the operator associating, with a given function $f_2$, the unique solution of the ordinary differential equation $z^\prime(t) = \kappa z(t) + \widetilde\Gamma f_2(t) + \widetilde\Omega_0$ with $z(0) = z_0$, it is immediate to verify that, for every $T > 0$, $\operatorname{Sol}_2\colon \mathsf Y^p(0, T) \to \mathsf Y^p(0, T)$ is Lipschitz continuous and the image of a bounded subset of $\mathsf Y^p(0, T)$ under $\operatorname{Sol}_2$ is relatively compact in $\mathsf Y^p(0, T)$. Hence, instead of the decomposition $F = F_1 + F_2$ as above, one could also have decomposed $F$ as
\[
F(\mathbf w) = \widetilde F_1(\mathbf w) + \widetilde F_2(\mathbf w) \quad \text{with} \quad \widetilde F_1(\mathbf w) = \begin{pmatrix}
\Gamma w_2 + \widehat\Omega_0 \\
-w_1
\end{pmatrix},
\quad \widetilde F_2(\mathbf w) = \begin{pmatrix}
-\widetilde k_i \operatorname{Sol}_2(w_2) \\
2 \operatorname{Sol}_1(w_1)
\end{pmatrix},
\]
and the assumptions of Theorem~\ref{th:closed-loop} would still be satisfied. Finally, note that $\operatorname{Sol}_1$ is also Lipschitz according to Lemma~\ref{lem:unicite-solutions}, hence one can also decompose $F$ by taking $F_2=0$. 
\end{remark}

\begin{remark}
Motivated by drilling applications, other works, such as \cite{Chitour2024Lyapunov, Dahmani2026One}, have considered simpler versions of \eqref{eq:expl-drilling} with linear boundary conditions of Venttsel' type. The above approach can easily be adapted to these cases, with corresponding operators $\operatorname{Sol}_1$ and $\operatorname{Sol}_2$ being linear and Lipschitz continuous, allowing one to apply Theorem~\ref{th:closed-loop} to obtain existence of solutions in $\mathsf X^p(T_0)$, $p \in [1, +\infty]$. Note that \cite{Dahmani2026One} had also previously considered well-posedness issues in the non-Hilbertian framework of $L^p$ solutions with $p \in [1, +\infty]$.
\end{remark}

\begin{remark}
Other control strategies have been proposed for \eqref{eq:expl-drilling}, more general than the pro\-por\-tio\-nal-integral controller from \eqref{eq:control-PI-drilling}. For instance, \cite{Basturk2017Observer} considers that part of $\mathcal T$ is unknown (namely, the value $\mathcal T(\omega_r)$ for a prescribed reference angular velocity $\omega_r$) and that only a delayed measure of the angular velocity at the upper extremity is available. The control strategy in \cite{Basturk2017Observer} is thus to design a Luenberger-type observer for the unknown quantities and to design a control law from this observer. The proposed observer is linear and involves a time delay and a transport equation (see \cite[(38)--(40)]{Basturk2017Observer}), and it is immediate to adapt our previous discussion to show that the results of the present paper also generalize to \eqref{eq:expl-drilling} with \eqref{eq:control-PI-drilling} replaced by the observer-based controller \cite[(38)--(40) and (48)]{Basturk2017Observer}.
\end{remark}

We conclude this part by stating and proving the following result.

\begin{lemma}
\label{lem:unicite-solutions}
Consider the differential inclusion
\begin{equation}
\label{eq:inclusion0}
\theta^\prime(t) \in h_1(\theta(t)) + h_2(\theta(t)) \sign(\theta(t)) + g(t),
\end{equation}
where \(h_1\colon \mathbb R \to \mathbb R\) and \(h_2\colon \mathbb R \to \mathbb R\) are globally Lipschitz continuous with \(h_2 \leq 0\) in a neighborhood of \(0\), and \(g \in \mathsf Y^p(0)\) with \(p \in [1, +\infty]\). Then, for every \(\theta_0 \in \mathbb R\), \eqref{eq:inclusion0} admits a unique solution $t\mapsto\varphi(\theta_0,t)$ with initial condition \(\theta_0\) defined on $\mathbb{R}$, which satisfies \(\varphi(\theta_0, \cdot) \in \mathsf Y^p(0)\). In addition, for every \(T > 0\), there exists a constant $C_T>0$ such that, for every \(\theta_0^{(1)}, \theta_0^{(2)}\) in \(\mathbb R\) and \(g^{(1)}, g^{(2)}\) in \(\mathsf Y^p(0)\), we have
\begin{equation}\label{eq:est-varphi}
\norm{\varphi(\theta_0^{(1)},\cdot)-
\varphi(\theta_0^{(2)},\cdot)}_{\mathsf Y^p(0,T)}\leq C_T\big(|\theta_0^{(1)}-\theta_0^{(2)}|+\norm{g^{(1)}-g^{(2)}}_{\mathsf Y^p(0, T)}\big).
\end{equation}
\end{lemma}

\begin{proof}
It is enough to show the result under the assumption \(h_2 \leq 0\) everywhere, since one can modify \(h_1\) and \(h_2\) in order for this to be satisfied.

The existence of local solutions to the differential inclusion \eqref{eq:inclusion0} follows from \cite[Theorem~5, p.~83]{Filippov1988Differential} combined with \cite[Corollary~III.3 and Theorem~III.6]{Castaing1977Convex}. These solutions are global since $\theta\mapsto h_1(\theta(t)) + h_2(\theta(t)) \sign(\theta(t))$ has linear growth, thanks once again to the estimate of the existence time from \cite[Theorem~5, p.~83]{Filippov1988Differential}. Clearly, since these solutions are absolutely continuous, they belong to \(\mathsf Y^p(0)\).

To proceed with the argument, consider the bounded functions   $\bar{h}_i$ with $i\in\{1,2\}$, defined (almost everywhere) on $\mathbb{R}^2$ by 
\[
h_i(\alpha_1)-h_i(\alpha_2)=
(\alpha_1-\alpha_2)\bar{h}_i(\alpha_1,\alpha_2),
\quad (\alpha_1,\alpha_2)\in\mathbb{R}^2,
\]
and set $H_i=\norm{\bar{h}_i}_{\infty}<\infty$ with $i\in\{1,2\}$.

Let $\theta_1$ and $\theta_2$ be two solutions of \eqref{eq:inclusion0} starting at any \(\theta_0^{(1)}\in\mathbb R\) and \(\theta_0^{(2)}\in\mathbb R\), respectively, and associated with some \(g^{(1)}\in\mathsf Y^p(0)\) and 
\(g^{(2)}\in\mathsf Y^p(0)\), respectively. Note that both $\theta_1$ and $\theta_2$ are defined on $\mathbb{R}$. Fix an arbitrary $T>0$. Set $e:=\theta_1-\theta_2$ and $V:=e^2$. Both $e$ and $V$ are absolutely continuous  functions defined on $[0,T]$. Computing the time derivative $\dot V$ of $V$, one gets, for a.e.\ $t\in (0, T)$, that
\begin{equation}
\label{eq:dot V1}
\begin{aligned}
\dot V(t) = 2e(t)\dot e(t) \in {} &
2V(t)\bar{h}_1\big(\theta_1(t),\theta_2(t)\big) + 
2e(t)\Big(h_2\big(\theta_1(t)\big)\sign\big(\theta_1(t)\big)-h_2\big(\theta_2(t)\big)\sign\big(\theta_2(t)\big)\Big)\\
& {} +
2e(t)\big(g^{(1)}(t)-g^{(2)}(t)\big).
\end{aligned}
\end{equation}
One also has, for every $t\in [0,T]$ such that \(\theta_1(t) \neq 0\), that
\begin{equation}
\label{eq:factorization-sign}
e\big(h_2(\theta_1)\sign(\theta_1)-h_2(\theta_2)\sign(\theta_2)\big)=(|\theta_1|-
\sign(\theta_1\theta_2)|\theta_2|)
\big(h_2(\theta_1)-\sign(\theta_1\theta_2)h_2(\theta_2)\big),
\end{equation}
where we have dropped the time $t$ for sake of clarity. We claim that, for every \(t \in [0, T]\), we have
\begin{equation}
\label{eq:estimate-h2}
e\big(h_2(\theta_1)\sign(\theta_1)-h_2(\theta_2)\sign(\theta_2)\big) \leq H_2 e^2,
\end{equation}
where the inequality should be understood in the sense that any element of the set in its left-hand side is upper bounded by \(H_2 e^2\). Indeed, whenever \(\abs{\theta_1(t)} \geq \abs{\theta_2(t)}\), \(\theta_1(t) \neq 0\), and \(\sign(\theta_1 \theta_2) \in (0, 1]\), the right-hand side of \eqref{eq:factorization-sign} can be upper bounded by \((\abs{\theta_1} - \abs{\theta_2})(h_2(\theta_1) - h_2(\theta_2))\), and this can be upper bounded by \(H_2 e^2\). Whenever \(\abs{\theta_1(t)} \geq \abs{\theta_2(t)}\), \(\theta_1(t) \neq 0\), and \(\sign(\theta_1 \theta_2) \in [-1, 0]\), the right-hand side of \eqref{eq:factorization-sign} is nonpositive, and hence upper bounded by \(H_2 e^2\). Whenever \(\abs{\theta_2(t)} \geq \abs{\theta_1(t)}\) and \(\theta_2(t) \neq 0\), one can proceed by exchanging the role of \(\theta_1\) and \(\theta_2\) in \eqref{eq:factorization-sign} and performing the same analysis. Finally, \eqref{eq:estimate-h2} is clearly satisfied when \(\theta_1(t) = \theta_2(t) = 0\).

Plugging \eqref{eq:estimate-h2} in 
\eqref{eq:dot V1}, one obtains, for a.e.\ $t\in (0, T)$, that 
\[
\dot V(t)\leq 2(H_1+H_2)V(t)+2V^{\frac12}(t)
|g^{(1)}(t)-g^{(2)}(t)|.
\]
Let \(\varepsilon > 0\). Setting $W_\varepsilon(t) := e^{-(H_1+H_2)t} \sqrt{V(t) + \varepsilon}$, one gets, for a.e.\ $t\in (0, T)$, that 
\[
\dot W_{\varepsilon}(t)\leq G(t), \quad
\text{ where }
G(t):=e^{-(H_1+H_2)t}
|g^{(1)}(t)-g^{(2)}(t)|.
\]
Integrating over \((0, t)\) for \(t \in [0, T]\) and then letting \(\varepsilon \to 0\), we deduce that, for every \(t \in [0, T]\), we have
\[
\abs{e(t)} \leq e^{(H_1 + H_2) t} \abs{e(0)} + \int_0^t e^{(H_1 + H_2)(t - s)} \abs{g^{(1)}(s) - g^{(2)}(s)} \diff s,
\]
which immediately yields \eqref{eq:est-varphi} with a constant \(C_T\) depending only on \(H_1 + H_2\) and \(T\). Uniqueness is an immediate consequence of the resulting inequality since it corresponds to the case where $\theta_0^{(1)}=\theta_0^{(2)}$ and $g^{(1)}=g^{(2)}$, for which we get $\theta_1\equiv\theta_2$ on $[0,T]$ and hence $\theta_1=\theta_2$ since $T>0$ is arbitrary.
\end{proof}

\begin{remark}
The assumption that \(h_2 \leq 0\) in a neighborhood of \(0\) is important in Lemma~\ref{lem:unicite-solutions}, since, for instance, the set of solutions of the the differential inclusion \(\theta^\prime(t) \in \sign(\theta(t))\) with initial condition \(\theta(0) = 0\) is the set of functions \(\theta\colon \mathbb R_+ \to \mathbb R\) of the form
\[
\theta(t) = \begin{dcases*}
0 & if \(t \in [0, t_0)\), \\
\epsilon t & if \(t \in [t_0, +\infty)\),
\end{dcases*}
\]
for \(\epsilon \in \{-1, 1\}\) and \(t_0 \in [0, +\infty]\). In particular, solutions are not unique and \eqref{eq:est-varphi} does not hold true. Note also that this set of solutions is not convex.
\end{remark}

\begin{remark}
In this example, checking that the map $F_2$ has convex values actually consisted in showing that $F_2$ is single-valued. We next provide an example where \(F_2\) is not single-valued and still has nonempty convex values. Let \(A \in \mathcal M_N(\mathbb R)\), \(\gamma \in \mathbb R\), and \(C \subset \mathbb R^N\) be convex. One can check that the set-valued map \(F_2 \colon \mathsf Y^p(0) \rightrightarrows \mathsf Y^p(0)\) given by
\[
F_2(w) = \{\zeta \in \mathsf Y^p(0) \suchthat \zeta(0) = \zeta_0 \text{ and } \zeta^\prime(t) \in A \zeta(t) + \gamma w(t) + C \text{ for a.e.\ } t \in \mathbb R_+\}.
\]
takes nonempty convex values.
\end{remark}

\appendix

\section{Nonsmooth change of variables and flow estimates}
\label{app:app}

We recall the following result from \cite[Lemma~3.2 and Theorem~3.9]{Evans2015Measure}.

\begin{proposition}
\label{prop:Evans-Gariepy}
Let $d$ be a positive integer, $f\colon \mathbb R^d \rightarrow \mathbb R^d$ be a Lipschitz continuous function, and $\varphi \in L^1(\mathbb R^d, \mathbb R)$. Then the following assertions hold true.
\begin{enumerate}
\item\label{item:EG-measurable} The function $\displaystyle y \mapsto \sum_{x \in f^{-1}(y)} \varphi(x)$ is measurable.
\item\label{item:EG-change-of-vars} We have
\[
\int_{\mathbb R^d} \varphi(x) \abs*{J f(x)} \diff x = \int_{\mathbb R^d} \sum_{x \in f^{-1}(y)} \varphi(x) \diff y,
\]
where $J f(x)$ denotes the Jacobian determinant of $f$ at $x$.
\end{enumerate}
\end{proposition}

\begin{lemma}
\label{lemma:Phii-Partial}
Let $T_0\in \mathbb R$, $m$ be the function defined in Assumption~\ref{assumption:lambda}\ref{assumption:lambda-Lipschitz-x} and assume that Assumption~\ref{assumption:lambda} is satisfied. Then the flows $\Phi_1, \dotsc, \Phi_N$ introduced in Definition~\ref{def:flow} are locally Lipschitz and, more precisely, we have the following assertions.
\begin{enumerate}
\item\label{item:Phii-Partial1} For every $(s, x) \in [T_0,+\infty) \times [0, 1]$ and $i \in \llbracket 1, N\rrbracket$, the function $[T_0,+\infty) \ni t \mapsto \Phi_i(t, s, x) \in \mathbb R$ is Lipschitz continuous, with Lipschitz constant $\lambda_{\max}$.

\item\label{item:Phii-Partial2} For every $(t, x) \in [T_0,+\infty) \times [0, 1]$ and $i \in \llbracket 1, N\rrbracket$, the function $[T_0, +\infty) \ni s \mapsto \Phi_i(t, s, x) \in \mathbb R$ is locally Lipschitz continuous, and, for every $S\geq T_0$, its Lipschitz constant in the interval $[T_0, S]$ is $\lambda_{\max} e^{\int_{T_0}^{\max(t, S)} m(\zeta) \diff\zeta}$.

\item\label{item:Phii-Partial3} For every $(t, s) \in [T_0,+\infty)^2$ and $i \in \llbracket 1, N\rrbracket$, the function $[0, 1] \ni x \mapsto \Phi_i(t, s, x) \in \mathbb R$ is Lipschitz continuous, with Lispchitz constant $e^{\abs*{\int_s^t m(\zeta) \diff \zeta}}$.
\end{enumerate}
As a consequence, the following hold true.
\begin{enumerate}[resume]
\item\label{item:lower-Lipschitz-tau} For every $t \in [T_0,+\infty)$ and $x_1, x_2 \in [0, 1]$ with $(t, x_1), (t, x_2) \in \Gamma_i^-(T_0)$, we have
\[
\abs{\tau_i(t, x_1) - \tau_i(t, x_2)} \geq \frac{1}{\lambda_{\max}} e^{-\int_{T_0}^t m(s) \diff s} \abs{x_1 - x_2}.
\]
\item\label{item:lower-Lipschitz-Phi} For every $(t, s) \in [T_0,+\infty)^2$ and $x_1, x_2 \in [0, 1]$, we have
\begin{equation}
\label{eq:estim-lower-Lipschitz-Phi}
\abs*{\Phi_i(t, s, x_1) - \Phi_i(t, s, x_2)} \geq e^{-\abs*{\int_s^t m(r) \diff r}} \abs{x_1 - x_2}.
\end{equation}
\end{enumerate}
If, in addition, Assumption~\ref{assumption:lambda-including-lambda-min} holds, then
\begin{enumerate}[resume]
\item\label{item:lower-Lipschitz-tau-lambda-min} For every $(t_1, t_2) \in [T_0,+\infty)^2$ and $x \in [0, 1]$ with $(t_1, x), (t_2, x) \in \Gamma_i^-(T_0)$, we have
\[
\abs{\tau_i(t_1, x) - \tau_i(t_2, x)} \geq \frac{\lambda_{\min}}{\lambda_{\max}} e^{-\int_{T_0}^{\max(t_1, t_2)} m(r) \diff r} \abs{t_1 - t_2}.
\]
\item\label{item:lower-Lipschitz-Phi-lambda-min} For every $(t, s_1, s_2) \in [T_0,+\infty)^3$ and $x \in [0, 1]$, we have
\begin{equation*}
\abs*{\Phi_i(t, s_1, x) - \Phi_i(t, s_2, x)} \geq \lambda_{\min} e^{-\abs*{\int_{s_1}^t m(r) \diff r}} \abs{s_1 - s_2}.
\end{equation*}

\item\label{item:Lipschitz-tau-x} For every $t \in [T_0, +\infty)$ and $x_1, x_2 \in [0, 1]$ with $(t, x_1), (t, x_2) \in \Gamma_i^-(T_0)$, we have
\[
\abs*{\tau_i(t, x_1) - \tau_i(t, x_2)} \leq \frac{e^{\int_{T_0}^t m(r) \diff r}}{\lambda_{\min}} \abs*{x_1 - x_2}.
\]

\item\label{item:Lipschitz-tau-t} For every $t_1, t_2 \in [T_0, +\infty)$ and $x \in [0, 1]$, we have
\[
\abs*{\tau_i(t_1, x) - \tau_i(t_2, x)} \leq \frac{\lambda_{\max}}{\lambda_{\min}} e^{\int_{T_0}^{t_2} m(r) \diff r} \abs*{t_1 - t_2}.
\]
\end{enumerate}
\end{lemma}

\begin{proof}
Item \ref{item:Phii-Partial1} is immediate from the definition of the flows and Assumption~\ref{assumption:lambda}\ref{assumption:lambda-max}. To prove \ref{item:Phii-Partial2}, let $s_1, s_2 \in [T_0, +\infty)$ and $x \in [0, 1]$. Using Assumption~\ref{assumption:lambda}\ref{assumption:lambda-Lipschitz-x}, we have, for every $t \in [T_0, +\infty)$,
\begin{align*}
\abs*{\Phi_i(t, s_1, x) - \Phi_i(t, s_2, x)} & = \abs*{\int_{s_1}^t \lambda_i(\zeta, \Phi_i(\zeta, s_1, x)) \diff \zeta - \int_{s_2}^t \lambda_i(\zeta, \Phi_i(\zeta, s_2, x)) \diff \zeta} \\
& \leq \lambda_{\max} \abs{s_2 - s_1} + \abs*{\int_{\max(s_1, s_2)}^t m(\zeta) \abs*{\Phi_i(\zeta, s_1, x) - \Phi_i(\zeta, s_2, x)} \diff\zeta},
\end{align*}
and thus, by Grönwall's lemma,
\[
\abs*{\Phi_i(t, s_1, x) - \Phi_i(t, s_2, x)} \leq \lambda_{\max} e^{\abs*{\int_{\max(s_1, s_2)}^{t} m(\zeta) \diff\zeta}} \abs{s_2 - s_1},
\]
yielding the conclusion.

Let us now prove \ref{item:Phii-Partial3}. Let $x_1, x_2 \in [0, 1]$. We have
\[
\Phi_i(t, s, x_1) - \Phi_i(t, s, x_2) = x_1 - x_2 + \int_s^t \left[\lambda_i(\zeta, \Phi_i(\zeta, s, x_1)) - \lambda_i(\zeta, \Phi_i(\zeta, s, x_2))\right] \diff \zeta,
\]
and thus, by Grönwall's lemma and Assumption~\ref{assumption:lambda}\ref{assumption:lambda-Lipschitz-x},
\[
\abs{\Phi_i(t, s, x_1) - \Phi_i(t, s, x_2)} \leq \abs{x_1 - x_2} e^{\abs*{\int_s^t m(\zeta) \diff\zeta}}.
\]

Item \ref{item:lower-Lipschitz-tau} follows by remarking that $\Phi_i(t, \tau_i(t, x), 0) = w$ for every $(t, x) \in \Gamma_i^-(T_0)$ and applying \ref{item:Phii-Partial2}, and item \ref{item:lower-Lipschitz-Phi} is a consequence of \ref{item:Phii-Partial3} and the fact that $\Phi_i(t, s, \Phi_i(s, t, x)) = x$ for every $s, t \in [T_0,+\infty)$ and $x \in [0, 1]$.

To prove \ref{item:lower-Lipschitz-tau-lambda-min}, we use that, for $j \in \{1, 2\}$, we have $\Phi_i(t_j, \tau_i(t_j, x), 0) = x$, and thus
\[
\Phi_i(t_1, \tau_i(t_1, x), 0) - \Phi_i(t_1, \tau_i(t_2, x), 0) = \Phi_i(t_2, \tau_i(t_2, x), 0) - \Phi_i(t_1, \tau_i(t_2, x), 0).
\]
Using \ref{item:Phii-Partial2}, we have
\[
\abs*{\Phi_i(t_1, \tau_i(t_1, x), 0) - \Phi_i(t_1, \tau_i(t_2, x), 0)} \leq \lambda_{\max} e^{\int_{T_0}^{\max(t_1, t_2)} m(r) \diff r} \abs{\tau_i(t_1, x) - \tau_i(t_2, x)}.
\]
We also have
\[
\abs*{\Phi_i(t_2, \tau_i(t_2, x), 0) - \Phi_i(t_1, \tau_i(t_2, x), 0)} = \abs*{\int_{t_1}^{t_2} \lambda_i(s, \Phi_i(s, \tau_i(t_2, x), 0)) \diff s} \geq \lambda_{\min} \abs*{t_1 - t_2},
\]
which yields the conclusion.

To prove \ref{item:lower-Lipschitz-Phi-lambda-min}, we use that, for $j \in \{1, 2\}$, we have $\Phi_i(s_j, t, \Phi_i(t, s_j, x)) = x$, and thus
\[
\Phi_i(s_1, t, \Phi_i(t, s_1, x)) - \Phi_i(s_1, t, \Phi_i(t, s_2, x)) = \Phi_i(s_2, t, \Phi_i(t, s_2, x)) - \Phi_i(s_1, t, \Phi_i(t, s_2, x)).
\]
Using \ref{item:Phii-Partial3}, we have
\[
\abs*{\Phi_i(s_1, t, \Phi_i(t, s_1, x)) - \Phi_i(s_1, t, \Phi_i(t, s_2, x))} \leq e^{\abs*{\int_{s_1}^t m(r) \diff r}} \abs*{\Phi_i(t, s_1, x) - \Phi_i(t, s_2, x)}.
\]
We also have
\begin{multline*}
\abs*{\Phi_i(s_2, t, \Phi_i(t, s_2, x)) - \Phi_i(s_1, t, \Phi_i(t, s_2, x))} \\ = \abs*{\int_{s_1}^{s_2} \lambda_i(\zeta, \Phi_i(\zeta, t, \Phi_i(t, s_2, x))) \diff \zeta} \geq \lambda_{\min} \abs*{s_1 - s_2},
\end{multline*}
which yields the conclusion.

Let us now prove \ref{item:Lipschitz-tau-x}. From the definition of $\tau_i$ given in Proposition~\ref{prop:definition-tau} and standard properties of the flow $\Phi_i$, we have that $\Phi_i(t, \tau_i(t, x), 0) = x$ for every $x \in [0, 1]$ with $(t, x) \in \Gamma_i^-(T_0)$. One deduces from \ref{item:lower-Lipschitz-Phi-lambda-min} that 
\[
\abs{x_1 - x_2} = \abs{\Phi_i(t, \tau_i(t, x_1), 0) - \Phi_i(t, \tau_i(t, x_2), 0)} \geq \lambda_{\min} e^{-\abs*{\int_t^{\tau_i(t, x_1)} m(r) \diff r}} \abs{\tau_i(t, x_1) - \tau_i(t, x_2)},
\]
yielding the conclusion.

Finally, to prove \ref{item:Lipschitz-tau-t}, notice that
$\Phi_i(t_1, \tau_i(t_1, x), 0) = \Phi_i(t_2, \tau_i(t_2, x), 0) = x$, and hence
\[
\abs*{\Phi_i(t_1, \tau_i(t_1, x), 0) - \Phi_i(t_2, \tau_i(t_1, x), 0)} = \abs*{\Phi_i(t_2, \tau_i(t_2, x), 0) - \Phi_i(t_2, \tau_i(t_1, x), 0)}.
\]
The conclusion follows by using \ref{item:Phii-Partial1} to provide an upper bound on the left-hand side and \ref{item:lower-Lipschitz-Phi-lambda-min} to estimate from below the right-hand side.
\end{proof}

\section{On Assumption~\ref{assump:g}}
\label{app:hypo-g}

In this section, we first describe a change of variables in space for a solution of \eqref{eq:Hyperbolic} and then provide examples of functions $\mathbf g$, of local and nonlocal type, which satisfy Assumption~\ref{assump:g}.

Let us consider the case of a change of variables in space in \eqref{eq:Hyperbolic}. More precisely, for $i \in \llbracket 1, N\rrbracket$, we take a $\mathcal C^2$-diffeomorphism $\psi_i\colon [0, 1] \to [0, 1]$ and we perform the change of variable defined by $\psi_i$ in the $i$-th component of the first equation in \eqref{eq:Hyperbolic}, i.e., we consider the function $\mathbf v$ defined by $v_i(t, x) = u_i(t, \psi_i(x))$ for $i \in \llbracket 1, N\rrbracket$ and $(t, x) \in (T_0, +\infty) \times (0, 1)$. Then $\mathbf v$ satisfies
\[
\partial_t v_i(t, x) + \mu_i(t, x) \partial_x v_i(t, x) = h_i(t, x, \mathbf v_{|t}),
\]
where $\mu_i$ and $h_i$ are defined for $i \in \llbracket 1, N\rrbracket$, $(t, x) \in \mathbb R \times (0, 1)$, and $\mathbf w \in \overline{\mathsf Y}^p$ by
\begin{align}
\mu_i(t, x) & = \frac{\lambda_i(t, \psi_i(x))}{\psi_i^\prime(x)}, \notag \\
h_i(t, x, \mathbf w) & = g_i\left(t, \psi_i(x), \left(w_j \circ \psi_j^{-1}\right)_{j \in \llbracket 1, N\rrbracket}\right). \label{eq:defi-hi}
\end{align}
Clearly, if $\lambda_1, \dotsc, \lambda_N$ satisfy Assumption~\ref{assumption:lambda}\ref{assumption:lambda-measurable-t} and \ref{assumption:lambda-Lipschitz-x}, the same is also true for $\mu_1, \dotsc, \mu_N$. In addition, if each $\lambda_i$ is always nonvanishing, has a constant sign, and is bounded, then the same holds true for $\mu_i$. In particular, by choosing $\psi_i(x) = x$ or $\psi_i(x) = 1-x$ according to the sign of $\lambda_i$, one ends up with $\mu_i$ positive and satisfying Assumption~\ref{assumption:lambda}\ref{assumption:lambda-max} as well.
Similarly, if $\mathbf g$ satisfies Assumption~\ref{assump:g}, it is also the case for $h$ thanks to the following proposition.

\begin{proposition}[Change of variables]
\label{prop:change-vars}
Let $p \in [1, +\infty]$ and $\mathbf g\colon \mathbb R \times (0, 1) \times \overline{\mathsf Y}^p \to \mathbb R^N$ satisfying Assumption~\ref{assump:g}. For $i \in \llbracket 1, N\rrbracket$, let $\psi_i\colon [0, 1] \to [0, 1]$ be a bi-Lipschitz continuous function and define $h\colon \mathbb R \times (0, 1) \times \overline{\mathsf Y}^p \to \mathbb R^N$ from $\mathbf g$ and $\psi_1, \dotsc, \psi_N$ as in \eqref{eq:defi-hi}. Then $h$ satisfies Assumption~\ref{assump:g}.
\end{proposition}

\begin{proof}
We start by proving that $h$ satisfies Assumption~\ref{assump:g}\ref{assump:g-measurable}. Let $\mathbf v \in \mathsf X^p$ and define $\widetilde{\mathbf v}\colon \mathbb R \times (0, 1) \to \mathbb R^N$ by $\widetilde v_i = v_i \circ \psi_i^{-1}$ for $i \in \llbracket 1, N\rrbracket$. Applying Proposition~\ref{prop:Evans-Gariepy}, we deduce that $\widetilde{\mathbf v} \in \mathsf X^p$. Note that $h_i(t, x, \mathbf v_{|t}) = g_i(t, \psi_i(x), \widetilde{\mathbf v}_{|t})$ for $i \in \llbracket 1, N\rrbracket$ and $(t, x) \in \mathbb R \times (0, 1)$, and thus the conclusion follows once again by Proposition~\ref{prop:Evans-Gariepy}.

Regarding Assumption~\ref{assump:g}\ref{assump:g-g0}, we note that $h_i(t, x, \mathbf 0) = g_i(t, \psi_i(x), \mathbf 0)$, for $i \in \llbracket 1, N\rrbracket$ and $(t, x) \in \mathbb R_+ \times (0, 1)$, and the conclusion follows again by Proposition~\ref{prop:Evans-Gariepy}, as wells as the fact that $h$ satisfies Assumption~\ref{assump:g}\ref{assump:g-Lip}.
\end{proof}

We now turn to providing examples of functions $\mathbf g$ for which Assumption~\ref{assump:g} holds. We start by considering the case where $\mathbf g$ is local.

\begin{proposition}[Local case]
\label{prop:g-local}
Let $p \in [1, +\infty]$ and $g\colon \mathbb R \times (0, 1) \times \mathbb R^N \to \mathbb R^N$ be a function satisfying Items~\ref{item:tildeg-measurable}--\ref{item:tildeg-Lip} from Assumption~\ref{assump:g-local}. Let $\psi\colon [0, 1] \to [0, 1]$ be a measurable function and assume that there exists $k > 0$ such that, for every $x, y \in [0, 1]$, we have $\abs{\psi(x) - \psi(y)} \geq k \abs{x - y}$. Then the function $\mathbf g\colon \mathbb R \times (0, 1) \times \overline{\mathsf Y}^p \to \mathbb R^N$ defined by $\mathbf g(t, x, \mathbf v) = g(t, x, \mathbf v \circ \psi (x))$ satisfies Assumption~\ref{assump:g}.
\end{proposition}

\begin{proof}
We first remark that, for every $\mathbf u \in \mathsf X^p$, the function $(t, x) \mapsto \mathbf u(t, \psi(x))$ also belongs to $\mathsf X^p$ thanks to Proposition~\ref{prop:Evans-Gariepy}.

To prove Assumption~\ref{assump:g}\ref{assump:g-measurable}, it suffices to verify the measurability of $(t, x) \mapsto \mathbf g(t, x, \mathbf u_{|t})$ on $(T_0, T_1) \times (0, 1)$ for every $T_0, T_1 \in \mathbb R$ with $T_0 < T_1$. We then fix in the sequel $T_0, T_1 \in \mathbb R$ with $T_0 < T_1$ and we first prove that, for every simple function $\mathbf u \in \mathsf X^p$, the function $(t, x) \mapsto \mathbf g(t, x, \mathbf u_{|t}) = g(t, x, \mathbf u(t, \psi(x)))$ is measurable on $(T_0, T_1) \times (0, 1)$.

Fix a simple function $\mathbf u \in \mathsf X^p$ and notice that $(t, x) \mapsto \mathbf u(t, \psi(x))$ is also a simple function in $\mathsf X^p$. We then take $J \in \mathbb N$, $w_1, \dotsc, w_J \in \mathbb R^N$, and a partition $B_1, \dotsc, B_J$ of $(T_0, T_1) \times (0, 1)$ made of measurable sets such that
\begin{equation}
\label{eq:simple-fct}
\mathbf u(t, \psi(x)) = \sum_{j=1}^J w_j \ind_{B_j}(t, x).
\end{equation}
Note that, for every open set $A \subset \mathbb R^N$, its inverse image by $(t, x) \mapsto g(t, x, \mathbf u(t, \psi(x)))$ is equal to
\[
\bigcup_{j=1}^{J} \{(t, x) \in B_j \suchthat g(t, x, w_j) \in A\}.
\]
For every $j \in \llbracket 1, J\rrbracket$, the $j$-th set in the above union is Lebesgue measurable since it is the inverse image of $A$ by the measurable map $(t, x) \mapsto g(t, x, w_j)$. Hence $(t, x) \mapsto g(t, x, \mathbf u(t, \psi(x)))$ is measurable.

Let us now handle the case of any $\mathbf u \in \mathsf X^p(T_0, T_1)$. Consider a sequence $(\mathbf u_n)_{n \in \mathbb N}$ of simple functions  such that $\mathbf u_n(t, x) \to \mathbf u(t, x)$ for every $(t, x) \in (T_0, T_1) \times (0, 1)$ (see, e.g., \cite[Corollary~4.37]{aliprantis2006infinite}) and notice that $\mathbf u_n(t, \psi(x)) \to \mathbf u(t, \psi(x))$ for every $(t, x) \in (T_0, T_1) \times (0, 1)$. Hence, for every $(t, x) \in (T_0, T_1) \times (0, 1)$, we have $g(t, x, \mathbf u_n(t, x)) \to g(t, x, \mathbf u(t, x))$ as $n \to +\infty$, and thus $(t, x) \mapsto g(t, x, \mathbf u(t, x))$ is measurable as the limit of a sequence of measurable functions (see, e.g., \cite[Theorem~4.27]{aliprantis2006infinite}).

The fact that $\mathbf g$ satisfies Assumption~\ref{assump:g}\ref{assump:g-g0} is an immediate consequence of \ref{item:tildeg-0}. Let us finally prove that $\mathbf g$ satisfies Assumption~\ref{assump:g}\ref{assump:g-Lip}. Take $(\mathbf u, \mathbf v) \in \overline{\mathsf Y}^p \times \overline{\mathsf Y}^p$. If $p < +\infty$, we have
\[
\int_0^1 \abs*{\mathbf g(t, x, \mathbf u) - \mathbf g(t, x, \mathbf v)}^p \diff x \leq c_g(t)^p \int_0^1 \abs*{\mathbf u \circ \psi(x) - \mathbf v \circ \psi(x)}^p \diff x.
\]
Applying Proposition~\ref{prop:Evans-Gariepy}, one gets the conclusion. The case $p = +\infty$ is immediate from \ref{item:tildeg-Lip}.
\end{proof}

\begin{remark}
The result of Proposition~\ref{prop:g-local} can be easily extended to the case where the function $\mathbf g\colon \mathbb R \times (0, 1) \times \overline{\mathsf Y}^p \to \mathbb R^N$ is now defined from $g$ by
\[\mathbf g(t, x, \mathbf v) = \left(g_i(t, x, \left(v_j \circ \psi_{ij}(x)\right)_{j \in \llbracket 1, N\rrbracket})\right)_{i \in \llbracket 1, N\rrbracket},\]
where, for $i, j \in \llbracket 1, N\rrbracket$, $\psi_{ij}\colon [0, 1] \to [0, 1]$ satisfies the same assumptions as $\psi$ given in the statement of Proposition~\ref{prop:g-local}.
\end{remark}

We now turn to another class of functions $\mathbf g$ which satisfy Assumption~\ref{assump:g}, for which we assume a continuity property with respect to the functional variable $\mathbf u$. Such a continuity property is typically satisfied for functions $\mathbf g$ for which the dependence on $\mathbf u$ is of a nonlocal nature.

\begin{proposition}[Nonlocal case]
\label{prop:g-nonlocal}
Let $p \in [1, +\infty]$ and $\mathbf g\colon \mathbb R \times (0, 1) \times \overline{\mathsf Y}^p \to \mathbb R^N$ be a function such that
\begin{enumerate}[label = {(\roman*)}]
\item\label{assump:g-meas} For every $\mathbf u \in \overline{\mathsf Y}^p$, the function $(t, x) \mapsto \mathbf g(t, x, \mathbf u)$ is measurable.
\item\label{assump:g-cont} There exists $q \in [1, p]$ with $q < +\infty$ such that, for almost every $(t, x) \in \mathbb R \times (0, 1)$, the function $\overline{\mathsf Y}^p \ni \mathbf u \mapsto \mathbf g(t, x, \mathbf u) \in \mathbb R^N$ is continuous with respect to the $\overline{\mathsf Y}^q$ norm.
\end{enumerate}
Then $\mathbf g$ satisfies Assumption~\ref{assump:g}\ref{assump:g-measurable}.
\end{proposition}

\begin{proof}
Fix $\mathbf u \in \mathsf X^p$. Assume first that $\mathbf u$ is independent of $t$, i.e., there exists $\mathbf w \in \overline{\mathsf Y}^p$ such that $\mathbf u_{|t} = \mathbf w$ for every $t \geq 0$. In this case, $(t, x) \mapsto \mathbf g(t, x, \mathbf u_{|t})$ is measurable by \ref{assump:g-meas}.

Let us now consider the case where $t \mapsto \mathbf u_{|t}$ is a simple function with respect to $t$, i.e., there exist $J \in \mathbb N$, $\mathbf w_1, \dotsc, \mathbf w_J$ in $\overline{\mathsf Y}^p$, and a partition $B_1, \dotsc, B_J$ of $[T_0, T_1]$ made of measurable sets such that
\begin{equation}
\label{eq:simple-fct-wrt-t}
\mathbf u_{|t} = \sum_{j=1}^J \mathbf w_j \ind_{B_j}(t).
\end{equation}
Note that, for every open set $A \subset \mathbb R$, its inverse image by $(t, x) \mapsto g_i(t, x, \mathbf u_{|t})$ is equal to
\[
\bigcup_{j=1}^{J} \{(t, x) \in B_j \times (0, 1) \suchthat g_i(t, x, \mathbf w_j) \in A\}.
\]
For every $j \in \llbracket 1, J\rrbracket$, the $j$-th set in the above union is Lebesgue measurable since it is the inverse image of $A$ by the measurable map $(t, x) \mapsto g_i(t, x, \mathbf w_j)$. Hence $(t, x) \mapsto g_i(t, x, \mathbf u_{|t})$ is measurable.

Let us finally handle the case of any $\mathbf u \in \mathsf X^p(T_0, T_1)$. Consider a sequence $(\mathbf u_n)_{n \in \mathbb N}$ of simple functions (in the sense of \eqref{eq:simple-fct}) such that $\mathbf u_n \to \mathbf u$ in $\mathsf X^q(T_0, T_1)$ as $n \to +\infty$ (see, e.g., \cite[Theorems~8.15(ii) and 8.28]{Leoni2017First}). We next claim that, up to extracting a subsequence, we can further assume that $\mathbf{u_n}_{|t} \to \mathbf u_{|t}$ in $\overline{\mathsf Y}^q$ as $n \to +\infty$ for almost every $t \in (T_0, T_1)$. Indeed, by \cite[Theorem~13.6]{aliprantis2006infinite},  there exists $\mathbf w \in \mathsf X^q(T_0, T_1)$ such that, up to extracting a subsequence, we have $\mathbf u_n(t, x) \to \mathbf u(t, x)$ as $n \to +\infty$ and $\abs{\mathbf u_n(t, x)} \leq \mathbf w(t, x)$ for almost every $(t, x) \in (T_0, T_1) \times (0, 1)$. The fact that $\mathbf{u_n}_{|t} \to \mathbf u_{|t}$ in $\overline{\mathsf Y}^q$ as $n \to +\infty$ now follows by Lebesgue dominated convergence theorem since $\mathbf w_{|t} \in \overline{\mathsf Y}^q$ for almost every $t \in (T_0, T_1)$. We denote by $Z_1 \subset (T_0, T_1)$ a set of zero Lebesgue measure such that $\mathbf{u_n}_{|t} \to \mathbf u_{|t}$ in $\overline{\mathsf Y}^q$ as $n \to +\infty$ for every $t \in (T_0, T_1) \setminus Z_1$.

By Assumption~\ref{assump:g}\ref{assump:g-cont}, there exists a set $Z_2 \subset (T_0, T_1) \times (0, 1)$ of zero Lebesgue measure such that $\mathbf g(t, x, \cdot)$ is continuous with respect to the $\overline{\mathsf Y}^q$ norm for every $(t, x) \in ((T_0, T_1) \times (0, 1)) \setminus Z_2$. Hence $Z = Z_2 \cup (Z_1 \times (0, 1))$ is a set of zero Lebesgue measure and, for every $(t, x) \in ((T_0, T_1) \times (0, 1)) \setminus Z$, we have
\[
g_i(t, x, \mathbf{u_n}_{|t}) \to g_i(t, x, \mathbf u_{|t}) \qquad \text{ as } n \to +\infty.
\]
Hence, $(t, x) \mapsto g_i(t, x, \mathbf u_{|t})$ is measurable as the limit almost everywhere of a sequence of measurable functions (see, e.g., \cite[Theorem~4.27]{aliprantis2006infinite}).
\end{proof}

As an application of Proposition~\ref{prop:g-nonlocal}, we provide the following result, which presents a class of functions $\mathbf g$ satisfying Assumption~\ref{assump:g} defined through an integral kernel. We use below $\mathcal M_N(\mathbb R))$ to denote the set of $N\times N$ matrices with real entries.

\begin{proposition}
Let $p \in [1, +\infty]$ and denote by $p' \in [1, +\infty]$ its conjugate exponent. For every $k \in L^\infty_{\loc}\Bigl(\mathbb R, L^p\bigl((0, 1), L^{p^\prime}((0, 1), \mathcal M_N(\mathbb R))\bigr)\Bigr)$ and $g\colon \mathbb R \times (0, 1) \times \mathbb R^N \to \mathbb R^N$ satisfying \ref{item:tildeg-measurable}--\ref{item:tildeg-Lip} from Assumption~\ref{assump:g-local}, define the function $\mathbf g\colon \mathbb R \times (0, 1) \times \overline{\mathsf Y}^p \to \mathbb R^N$ by
\[
\mathbf g(t, x, \mathbf u) = \int_0^1 k(t, x, y) g(t, y, \mathbf u(y)) \diff y.
\]
Assume that one of the following assertions holds.
\begin{enumerate}
\item $p < +\infty$;
\item $p = +\infty$ and there exists $q' \in (1, +\infty]$ such that, for almost every $(t, x) \in \mathbb R \times (0, 1)$, $k(t, x, \cdot) \in L^{q'}((0, 1), \mathcal M_N(\mathbb R))$.
\end{enumerate}
Then $\mathbf g$ satisfies Assumption~\ref{assump:g}.
\end{proposition}

\begin{proof}
In order to verify that $\mathbf g$ satisfies Assumption~\ref{assump:g}\ref{assump:g-measurable}, it suffices to verify that \ref{assump:g-meas}--\ref{assump:g-cont} from Proposition~\ref{prop:g-nonlocal} are satisfied. Clearly, Statement \ref{assump:g-meas} from Proposition~\ref{prop:g-nonlocal} follows from standard results on integrals depending on parameters. To prove Statement \ref{assump:g-cont} from Proposition~\ref{prop:g-nonlocal}, we take $q = p$ if $p < +\infty$ and $q$ as the conjugate index of $q^\prime$ in the case $p = +\infty$. For almost every $(t, x) \in \mathbb R \times (0, 1)$ and $\mathbf u, \mathbf v \in \overline{\mathsf Y}^p$, we have
\begin{align*}
\abs*{\mathbf g(t, x, \mathbf u) - \mathbf g(t, x, \mathbf v)} & = \abs*{\int_0^1 k(t, x, y) \left[g(t, y, \mathbf u(y)) - g(t, y, \mathbf v(y))\right] \diff y} \\
& \leq c_g(t) \int_0^1 \abs*{k(t, x, y)} \abs*{\mathbf u(y) - \mathbf v(y)} \diff y \\
& \leq c_g(t) \norm{k(t, x, \cdot)}_{L^{q^\prime}((0, 1), \mathcal M_N(\mathbb R))} \norm{\mathbf u - \mathbf v}_{\overline{\mathsf Y}^q},
\end{align*}
yielding the conclusion. Assumptions~\ref{assump:g}\ref{assump:g-g0} and \ref{assump:g-Lip} follow by similar computations.
\end{proof}

We conclude this section by providing an example of function $\mathbf g\colon \mathbb R \times (0, 1) \times \overline{\mathsf Y}^p \to \mathbb R^N$ satisfying Assumption~\ref{assump:g}\ref{assump:g-Lip} but such that, for every $q < p$, $\mathbf g$ does not admit an extension to $\mathbb R \times (0, 1) \times \overline{\mathsf Y}^q$ satisfying Assumption~\ref{assump:g}\ref{assump:g-Lip}.

\begin{example}
\label{expl:assump:g}
Consider for simplicity the case $N = 1$ with $p \in (1, +\infty]$ and $p^{\prime} \in [1, +\infty)$ the conjugate index of $p$. Let $\alpha\colon (0, 1] \to \mathbb R_+$ be a continuous decreasing function such that $\alpha \in L^{p'}((0, 1), \mathbb R)$ and, for every $\varepsilon > 0$, we have $\alpha \notin L^{p' + \varepsilon}((0, 1), \mathbb R)$. Define $\mathbf g\colon \mathbb R \times (0, 1) \times \overline{\mathsf Y}^p \to \mathbb R$ by
\[
\mathbf g(t, x, \mathbf u) = \int_0^x \alpha(y) \mathbf u(y) \diff y.
\]
It is immediate to verify that $\mathbf g$ satisfies Assumption~\ref{assump:g}\ref{assump:g-Lip} with $c_g(t) = \norm{\alpha}_{L^{p'}((0, 1), \mathbb R)}$. However, for every $q \in [1, p)$, the function $\mathbf u = \alpha^{\frac{p'}{q}}$ belongs to $\overline{\mathsf Y}^q$ but, for every $x \in (0, 1]$, $\mathbf g(t, x, \mathbf u) = +\infty$.
\end{example}

\section{Fixed-point results}
\label{app:fixed-point}

Classical fixed-point results for a given map $F$, such as the Banach or Schauder fixed-point theorems, require typically that $F$ is either a contraction or that it is continuous and its range is relatively compact. A generalization of these results is provided by Krasnoselskii's theorem (see, e.g., \cite[Theorem~4.4.1]{Smart1974Fixed}), which assumes that $F$ is the sum of a contraction with a continuous operator with relatively compact range. In order to prove Theorem~\ref{th:closed-loop}, we need a set-valued version of Krasnoselskii's theorem, which is the subject of the present appendix.

Classical proofs of Krasnoselskii's theorem, such as the one provided in \cite[Theorem~4.4.1]{Smart1974Fixed}, rely on a parametric version of the Banach fixed-point theorem for contractions, which gives continuity of the fixed point with respect to the parameter, and on the Schauder fixed-point theorem. For our purposes, we will follow a similar strategy. For a generalization of Schauder's theorem, we rely on the Bohnenblust--Karlin Theorem (see, e.g., \cite[Theorem~17.57]{aliprantis2006infinite}). As for Banach's theorem, its classical generalization to the set-valued setting is given by Nadler's fixed-point theorem (see, e.g., \cite[Theorem~17.61]{aliprantis2006infinite}), and we establish
a parametric version of Nadler's theorem in this appendix.

Before starting, we need some definitions on continuity notions for set-valued maps. Recall that the \emph{Hausdorff distance} between two subsets $A,B$ of a metric space $(X,d_X)$ is defined as 
\[
\mathrm{d}_{HX}(A,B)=\max\Big(\sup_{a\in A}d_X(a,B),\sup_{b\in B}d_X(b,A)\Big),
\]
where $d_X(x,C)=\inf_{c\in C}d_X(x,c)$, $x\in X$ and $C\subset X$.

\begin{definition}
Let $X$ and $Y$ be two topological spaces, $F\colon X \rightrightarrows Y$ be a set-valued map, and $x \in X$.
\begin{enumerate}
\item We say that $F$ is \emph{upper hemicontinuous} at $x$ if, for every neighborhood $U$ of $F(x)$ in $Y$, there exists a neighborhood $V$ of $x$ in $X$ such that $z \in V$ implies $F(z) \subset U$.

\item We say that $F$ is \emph{lower hemicontinuous} at $x$ if, for every open set $U \subset Y$ such that $F(x) \cap U \neq \emptyset$, there exists a neighborhood $V$ of $x$ such that $z \in V$ implies $F(z) \cap U \neq \emptyset$.

\item If $Y$ is a metric space with distance $d_Y$, we say that $F$ is \emph{Hausdorff continuous} at $x$ if, for every $\varepsilon > 0$, there exists a neighborhood $V$ of $x$ such that, if $z \in V$, then $\mathrm{d}_{HY}(F(z), F(x)) < \varepsilon$, where $\mathrm{d}_{HY}$ denotes the Hausdorff distance in $Y$.

\item We say that $F$ is \emph{upper hemicontinuous} (resp., \emph{lower hemicontinuous}, \emph{Hausdorff continuous}) if it is upper hemicontinuous (resp., lower hemicontinuous, Hausdorff continuous) at every point $x \in X$.
\end{enumerate}
\end{definition}

We recall that, if $F(x)$ is nonempty and compact for every $x \in X$, then $F$ is Hausdorff continuous if and only if it is lower and upper hemicontinuous (see, e.g., \cite[Theorem~17.15]{aliprantis2006infinite}).

Our first fixed-point result is a parametric version of the Nadler fixed-point theorem.

\begin{proposition}
\label{prop:fixed-point-contraction}
Let $(X, \norm{\cdot}_X)$ be a Banach space, $Y$ be a Fréchet space, $K_Y \subset Y$ be nonempty, and $K_X \subset X$ be nonempty and closed. Let $F\colon K_X \times K_Y \rightrightarrows K_X$ be a lower hemicontinuous set-valued map with nonempty closed convex values and assume that there exists $c \in (0, 1)$ such that, for every $y \in K_Y$ and $x_1, x_2 \in K_X$, we have
\[
\mathrm d_{HX}(F(x_1, y), F(x_2, y)) \leq c \norm{x_1 - x_2}_X.
\]
Then there exists a continuous function $P\colon K_Y \to K_X$ such that, for every $y \in K_Y$, $P(y)$ is a fixed point of $F(\cdot, y)$, i.e., $P(y) \in F(P(y), y)$.
\end{proposition}

The proof of Proposition~\ref{prop:fixed-point-contraction} follows the same strategy as in the argument given in 
\cite[Theorem~17.61]{aliprantis2006infinite} but requires 
some adaptation to obtain a continuous selection of fixed points. To proceed, we need the following technical result, which is an adaptation of \cite[Lemma~17.65]{aliprantis2006infinite}.

\begin{lemma}\label{lem:LHC}
Let $Y$ be a topological space and $X$ be a normed vector space endowed with a norm $\norm{\cdot}$. Let $F\colon Y \rightrightarrows X$ be a lower hemicontinuous set-valued map, $c\colon Y \to X$ be a continuous function, and $r\colon Y \to \mathbb R_+^\ast$ be a lower semicontinuous function. Let $G\colon Y \rightrightarrows X$ be defined by
\[
G(y) = F(y) \cap B(c(y), r(y)),
\]
where $B(c(y), r(y))$ denotes the open ball in $X$ centered in $c(y)$ and with radius $r(y)$. Then $G$ is lower hemicontinuous.
\end{lemma}

\begin{proof}
Let $y_0 \in Y$ and $U \subset X$ be an open set such that $F(y_0) \cap B(c(y_0), r(y_0)) \cap U \neq \emptyset$. Let $x_0 \in F(y_0) \cap B(c(y_0), r(y_0)) \cap U$. In particular, $x_0 \in B(c(y_0), r(y_0)) \cap U$ and, since this set is open, there exists $\eta > 0$ such that $B(x_0, 3\eta) \subset B(c(y_0), r(y_0)) \cap U$. We also remark that $B(x_0, \eta) \subset U$.

Let $W = c^{-1}\bigl(B(c(y_0), \eta)\bigr) \cap r^{-1}\bigl((r(y_0) - \eta, +\infty)\bigr)$, which is an open set containing $y_0$ thanks to the continuity of $c$ and the lower semicontinuity of $r$. For every $y \in W$, we have
\begin{equation}
\label{eq:claim-inclusion-balls}
B(x_0, \eta) \subset B(c(y), r(y)).
\end{equation}
Indeed, let $y \in W$ and $x \in B(x_0, \eta)$. There is nothing to prove if $x = c(y)$, and hence we assume in the sequel that $x \neq c(y)$ Define $v = x - x_0$, $z = c(y_0) - c(y)$, and $e = \frac{x - c(y)}{\norm{x - c(y)}} \eta$, and note that $\norm{v} < \eta$, $\norm{z} < \eta$, and $\norm{e} = \eta$. In particular, $x_0 + v + z + e \in B(x_0, 3\eta) \subset B(c(y_0), r(y_0))$, showing that
\[
\norm{x_0 + v + z + e - c(y_0)} < r(y_0).
\]
On the other hand, we compute $x_0 + v + z + e - c(y_0) = x - c(y) + e$ and
\[\norm{x - c(y) + e} = \norm*{(x - c(y))\left(1 + \frac{\eta}{\norm{x - c(y)}}\right)} = \norm{x - c(y)} + \eta.\]
Hence
\[
\norm{x - c(y)} < r(y_0) - \eta < r(y),
\]
yielding \eqref{eq:claim-inclusion-balls}.

Now, since $x_0 \in F(y_0) \cap B(x_0, \eta)$ and $F$ is lower hemicontinuous, there exists a neighborhood $V$ of $y_0$ in $Y$ such that, for every $y \in V$, we have $F(y) \cap B(x_0, \eta) \neq \emptyset$.

Consider the neighborhood $W \cap V$ of $y_0$ in $Y$. If $y \in W \cap V$, then, by \eqref{eq:claim-inclusion-balls} and the fact that $B(x_0, \eta) \subset U$, we have
\begin{align*}
\emptyset & \neq F(y) \cap B(x_0, \eta) \\
& \subset F(y) \cap B(c(y), r(y)) \cap U \\
& = G(y) \cap U,
\end{align*}
yielding the lower hemicontinuity of $G$.
\end{proof}

We are now in position to prove our parametric version of Nadler fixed-point theorem.

\begin{proof}[Proof of Proposition~\ref{prop:fixed-point-contraction}]
We construct a sequence $(w_n)_{n \in \mathbb N}$ of continuous functions from $K_Y$ to $K_X$ inductively as follows. Let $w_0\colon K_Y \to K_X$ be an arbitrary constant function. Since $F$ is lower hemicontinuous, the set-valued map $y \mapsto F(w_0(y), y)$ defined on $K_Y$ and taking values in subsets of $X$ is lower hemicontinuous, and thus, by Michael Selection Theorem (see, e.g., \cite[Theorem~17.66]{aliprantis2006infinite}), there exists a continuous function $w_1\colon K_Y \to X$ such that $w_1(y) \in F(w_0(y), y)$ for every $y \in K_Y$. In particular, $w_1$ takes values in $K_X$.

Let $n \in \mathbb N^\ast$ be such that the continuous functions $w_{n-1}\colon K_Y \to K_X$ and $w_n\colon K_Y \to K_X$ are constructed in such a way that $w_n(y) \in F(w_{n-1}(y), y)$ for every $y \in K_Y$. Consider the set-valued map $G_n\colon K_Y \rightrightarrows X$ defined by
\[
G_n(y) = \overline{F(w_n(y), y) \cap B_X(w_n(y), c \norm{w_n(x) - w_{n-1}(x)}_X + c^n)},
\]
where $\overline{A}$ denotes the closure of a subset $A$ and $B_X(x,r)$ denotes the open ball of center $x\in X$ and radius $r>0$. For every $y \in K_Y$, since $w_n(y) \in F(w_{n-1}(y), y)$, it follows that 
\[
\inf_{z \in F(w_n(y), y)} \norm{w_n(y) - z}_X = 
d_X(w_n(y), F(w_n(y), y)) \leq \mathrm d_{HX}(F(w_n(y), y), F(w_{n-1}(y), y)),
\]
and noticing that 
\[G_n(y) \supset F(w_n(y), y) \cap B_X(w_n(y), \mathrm d_{HX}(F(w_n(y), y), F(w_{n-1}(y), y)) + c^n).\]
one deduces that $G_n(y)\neq \emptyset$. In addition, $G_n(y)$ is clearly closed and convex for every $y \in K_Y$. Finally, $G_n$ is lower hemicontinuous as a consequence of Lemma~\ref{lem:LHC} and the fact that the pointwise closure of a lower hemicontinuous set-valued map remains lower hemicontinuous (see, e.g., \cite[Lemma~17.22]{aliprantis2006infinite}). Hence, by Michael Selection Theorem, there exists a continuous function $w_{n+1}\colon K_Y \to X$ such that $w_{n+1}(y) \in G_n(y)$ for every $y \in K_Y$. In particular, $w_{n+1}(y) \in F(w_n(y), y)$, since the latter set is closed, and hence $w_{n+1}$ takes values in $K_X$. Following now the lines of the argument of \cite[Theorem~17.61]{aliprantis2006infinite}, one deduces that, for every $y \in K_Y$, $n, m \in \mathbb N$, we have
\[
\norm{w_n(y) - w_{n+m}(y)}_X \leq \alpha_n \norm{w_0(y) - w_1(y)}_X + \beta_n,
\]
where $\alpha_n,\beta_n$ tend to zero as $n$ tends to infinity. Hence $(w_n)_{n \in \mathbb N}$ is a Cauchy sequence in $\mathcal C(K_Y, X)$ with respect to the topology of uniform convergence on compact subsets of $K_Y$, and thus it admits a limit $w_\infty \in \mathcal C(K_Y, X)$ since the latter space is complete (see, e.g., \cite[Corollary~3, page~X.9]{Bourbaki1974Elements}). In addition, since $K_X$ is closed, $w_\infty$ takes values in $K_X$, and it is straightforward to verify $w_\infty$ is a fixed point for $F$.
\end{proof}

We finally provide our generalization of Krasnoselskii's fixed-point theorem to set-valued maps. 

\begin{theorem}
\label{thm:fixed-point}
Let $K$ and $Y$ be nonempty closed convex subsets of a Banach space $(X, \norm{\cdot}_X)$. Let $F_1\colon K \rightrightarrows X$ and $F_2\colon K \rightrightarrows Y$ be set-valued maps taking nonempty closed convex values and satisfying the following assumptions.
\begin{enumerate}
\item\label{item:assump-m1} $F_1$ is lower hemicontinuous and there exists $c \in (0, 1)$ such that, for every $x, y \in K$, we have
\[
\mathrm d_{HX}(F_1(x), F_1(y)) \leq c \norm{x - y}_X.
\]

\item\label{item:assump-m2} $F_2$ has closed graph and its range is relatively compact.

\item\label{item:assump-sum} For every $x \in K$ and $y \in Y$, we have $F_1(x) + y \subset K$.
\end{enumerate}

Then there exists a fixed point of $F_1 + F_2$, i.e., there exists $x \in K$ such that $x \in F_1(x) + F_2(x)$.
\end{theorem}

\begin{proof}
Consider the set-valued map $F\colon K \times Y \rightrightarrows X$ given, for  $(x, y) \in K \times Y$, by $F(x, y) = F_1(x) + y$. Then, by \ref{item:assump-sum}, $F(x, y) \subset K$ for every $(x, y) \in K \times Y$. Clearly, $F$ takes nonempty closed convex values. In addition, by \cite[Theorems~17.23 and 17.28]{aliprantis2006infinite}, we obtain that $F$ is lower hemicontinuous. Since $\mathrm d_{HX}(F(x_1, y), F(x_2, y)) = \mathrm d_{HX}(F_1(x_1), F_1(x_1))$ for every $(x_1, x_2, y) \in K \times K \times Y$, we deduce from \ref{item:assump-m1} and Proposition~\ref{prop:fixed-point-contraction} that there exists a continuous function $P\colon Y \to K$ such that, for every $y \in Y$, $P(y) \in F_1(P(y)) + y$.

Consider now the map $G \colon Y \rightrightarrows Y$ given by $G = F_2 \circ P$. Clearly, $G$ takes nonempty convex values and, since $P$ is continuous and $F_2$ has closed graph, then $G$ has closed graph as well. In addition, since the range of $F_2$ is relatively compact, so is that of $G$. Hence, by \cite[Theorem~17.57]{aliprantis2006infinite}, $G$ admits a fixed point, i.e., there exists $y \in Y$ such that $y \in F_2(P(y))$. Then $x = P(y) \in K$ is a fixed point of $F_1 + F_2$.
\end{proof}

\section{Miscellaneous results}
\label{app:misc}

\subsection{Proof of Proposition~\ref{prop:local_Hausdorff}}
The goal of this paragraph is to prove the following proposition.
\begin{proposition}\label{prop:local_Hausdorff}
Let \(f_1 \colon \mathbb R^N \rightrightarrows \mathbb R^N\) take nonempty closed convex values with $f_1(0)\subset \mathbb{R}^N$ bounded, and assume that \(f_1\) is Lipchitz continuous with respect to the Hausdorff distance. Let \(F_1 \colon \mathsf Y^p(T_0) \rightrightarrows \mathsf Y^p(T_0)\) be given, for \(\mathbf w \in \mathsf Y^p(T_0)\), by
\[F_1(\mathbf w) = \{\mathbf v \in \mathsf Y^p(T_0) \suchthat \mathbf v(t) \in f_1(\mathbf w(t)) \text{ for a.e.\ } t \in (T_0, +\infty)\}.\]
Then \(F_1\) is causal, takes nonempty closed convex values, and satisfies Assumption~\ref{assump:F1-F2}\ref{assump:F1}.
\end{proposition}

\begin{proof}
Clearly, \(F_1\) is causal and takes closed convex values.

Since $f_1(0)$ is bounded and $f_1$ is Lipschitz continuous, it is immediate to deduce that $f_1$ takes bounded values and hence nonempty compact values. Given \(\mathbf w \in \mathsf Y^p(T_0)\), the map \((T_0, +\infty) \ni t \mapsto f_1(\mathbf w(t))\) is weakly measurable (in the sense of \cite[Definition~18.1]{aliprantis2006infinite}) as the composition of a Hausdorff continuous set-valued map (and hence lower hemicontinuous, \cite[Theorem~17.15]{aliprantis2006infinite}) and a Lebesgue measurable single-valued function, and thus, by \cite[Theorem~18.13]{aliprantis2006infinite}, it admits a measurable selector, i.e., there exists a measurable function \(\mathbf v \colon (T_0, +\infty) \to \mathbb R^N\) such that \(\mathbf v(t) \in f_1(\mathbf w(t))\) for almost every \(t \in (T_0, +\infty)\). Thanks to the fact that $f_1$ is Lipschitz continuous, it is easy to get that $\mathbf v\in \mathsf Y^p(T_0)$, and hence \(\mathbf v \in F_1(\mathbf w)\), showing that \(F_1\) takes nonempty values.

We now verify Assumption~\ref{assump:F1-F2}\ref{assump:F1} with \(T_\ast = 1\). Let \(T_1 \in (T_0, +\infty)\) and note that \(F_1(\mathbf 0)_{\rvert (T_0, T_1)}\) is bounded in \(\mathsf Y^p(T_0, T_1)\) thanks to the boundedness assumption on \(f_1(0)\). Take \(\overline{\mathbf w} \in \mathsf Y^p(T_0, T_1)\), \(\overline{\mathbf v}_1 \in F_1(\overline{\mathbf w})\), and \(\mathbf w_a, \mathbf w_b\) in \(\mathsf Y^p(T_1, T_1 + 1)\) and, as in Assumption~\ref{assump:F1-F2}\ref{assump:F1}, denote by \(\overline F_1\) the \((\overline{\mathbf v}_1, \overline{\mathbf w})\)-restriction of \(F_1\) to \((T_1, T_1 + 1)\). Note that, for \(\mathbf w \in \mathsf Y^p(T_1,T_1+1)\)
\[F_1(\mathbf w) = \{\mathbf v \in \mathsf Y^p(T_1,T_1+1) \suchthat \mathbf v(t) \in f_1(\mathbf w(t)) \text{ for a.e.\ } t \in (T_1, T_1+1)\}.\]

Let $L$ be the Lipschitz constant of \(f_1\). Fix 
\(\varepsilon > 0\) and let \(\mathbf v_a \in \overline F_1(\mathbf w_a)\). Consider the set-valued map \(\mathcal F_\varepsilon\colon [T_1, T_1 + 1] \rightrightarrows \mathbb R^N\) defined, for \(t \in [T_1, T_1 + 1]\), by
\begin{align*}
\mathcal F_\varepsilon(t) & = \left\{\mathbf v \in f_1(\mathbf w_b(t)) \suchthat \abs{\mathbf v_a(t) - \mathbf v} \leq L \abs{\mathbf w_a(t) - \mathbf w_b(t)} + \varepsilon\right\} \\
& = f_1(\mathbf w_b(t)) \cap \overline B(\mathbf v_a(t), L\abs{\mathbf w_a(t) - \mathbf w_b(t)} + \varepsilon).
\end{align*}
The Lipschitz continuity of \(f_1\) yields that \(\mathcal F_\varepsilon\) takes nonempty values, and since \(f_1\) takes compact values, this is also the case for \(\mathcal F_\varepsilon\). As before, the set-valued map \(t \mapsto f_1(\mathbf w_b(t))\) is weakly measurable. In addition, since \((x, R) \mapsto \overline B(x, R)\) is a lower hemicontinuous set-valued map, we deduce as before that \(t \mapsto \overline B(\mathbf v_a(t), L \abs{\mathbf w_a(t) - \mathbf w_b(t)} + \varepsilon)\) is weakly measurable. Hence, by \cite[Lemma~18.4]{aliprantis2006infinite}, \(\mathcal F_\varepsilon\) is weakly measurable and, by \cite[Theorem~18.13]{aliprantis2006infinite}, it admits a measurable selector \(\mathbf v_b\colon [T_1, T_1 + 1] \to \mathbb R^N\). Clearly, \(\mathbf v_b \in \mathsf Y^p(T_1, T_1 + 1)\), so that \(\mathbf v_b \in \overline F_1(\mathbf w_b)\), and one computes that
\begin{equation}
\label{eq:Hausdorff-Lipschitz}
\norm{\mathbf v_a - \mathbf v_b}_{\mathsf Y^p(T_1, T_1 + 1)} \leq 2L \norm{\mathbf w_a - \mathbf w_b}_{\mathsf Y^p(T_1, T_1 + 1)} +  2\varepsilon.
\end{equation}

We have thus shown that, for every \(\mathbf v_a \in \overline F_1(\mathbf w_a)\) and \(\varepsilon > 0\), there exists \(\mathbf v_b \in \overline F_1(\mathbf w_b)\) such that \eqref{eq:Hausdorff-Lipschitz} is satisfied, showing, using the fact that \(\varepsilon > 0\) is arbitrary, that
\[
\sup_{\mathbf v_a \in \overline F_1(\mathbf w_a)} \inf_{\mathbf v_b \in \overline F_1(\mathbf w_b)} \norm{\mathbf v_a - \mathbf v_b}_{\mathsf Y^p(T_1, T_1 + 1)} \leq 2L \norm{\mathbf w_a - \mathbf w_b}_{\mathsf Y^p(T_1, T_1 + 1)}.
\]
By exchanging the roles of \((\mathbf v_a, \mathbf w_a)\) and \((\mathbf v_b, \mathbf w_b)\), we conclude that $\overline F_1$ is $2L$-Lipschitz continuous with respect to the Hausdorff distance.
\end{proof}

\subsection{Counterexamples}
\label{app:counterexamples}

\begin{example}\label{exemple:linear-growth} Note that
\eqref{eq:tilde-F1-lin-growth} and Lemma~\ref{lem:F2} imply that, for every pair of times $T_0\leq T_1$, the restrictions of $F$ to $(T_0,T_1)$ have linear growth.

We next provide an example of blow-up in finite time for a mild solution of $\Sigma(\Lambda, \mathbf g,\allowbreak F)$ in case $\mathbf g$ is nonlocal and $F$ does not have linear growth. More precisely, given \(T_0 \in \mathbb R\), consider the system
\begin{equation}\label{eq:CE1}
\left\{
\begin{aligned}
& \partial_t u(t, x) + \partial_x u(t, x) = \int_0^1 u(t, \xi) \diff \xi, & \quad & (t, x) \in (T_0, +\infty) \times (0, 1), \\
& u(t, 0) = f\left(\int_{T_0}^t u(s, 1) \diff s\right), & & t \in (T_0, +\infty), \\
& u(0, x) = u_0(x), & & x \in (0, 1),
\end{aligned}
\right.
\end{equation}
where $f\colon \mathbb{R}\to \mathbb{R}$ is a polynomial function of degree larger than one to be chosen later. Clearly, for every $p\in [1, +\infty]$, the corresponding $F$ is causal, maps $\mathsf Y^p(T_0)$ to itself, and, for \(T_1 > T_0\), the image of any bounded subset of $\mathsf Y^p(T_0, T_1)$ is relatively compact. What is then missing is \eqref{eq:linear-growth}. In the sequel, we choose $T_0 = 0$ and $T_1 = \pi/2$. 

We will construct an explicit solution \(u\) of \eqref{eq:CE1} which is continuously differentiable with respect to $(t,x)\in [0,\pi/2)\times [0,1]$ and which blows up in time $t = \pi/2$. The construction starts by assuming the existence of such a solution \(u\). We define \(v\colon [0, \pi/2) \to \mathbb R\) and \(w\colon [0, \pi/2) \to \mathbb R\) by
\begin{equation}\label{eq:VW}
v(t) = \int_0^1 u(t, \xi) \diff \xi,\quad  w(t) = \int_0^t u(s, 1) \diff s,\quad t\in [0,\pi/2),
\end{equation}
and our construction allows one to easily recover the solution \(u\).

Integrating the first equation of \eqref{eq:CE1}, one gets, for $0\leq h\leq \min(t,x)$, that
\[u(t, x) - u(t - h, x - h) = \int_{t-h}^t \int_0^1 u(s, \xi) \diff \xi \diff s,\]
and, in particular, for $t \in [0, 1]$,
\begin{equation}
\label{eq:derW}
u(t, 1) - u_0(1 - t) = \int_0^t \int_0^1 u(s, \xi) \diff \xi \diff s.
\end{equation}
Moreover, one has, for $t \in [0, \pi/2)$,
\begin{align}
\frac{\diff}{\diff t} \int_0^1 u(t, \xi) \diff \xi & = \int_0^1 \partial_t u(t, \xi) \diff \xi \nonumber\\
& = \int_0^1 \left[\int_0^1 u(t, \zeta) \diff\zeta - \partial_x u(t, \xi)\right] \diff \xi \nonumber\\
& = \int_0^1 u(t, \xi) \diff\xi - u(t, 1) + u(t, 0).\label{eq:derV}
\end{align}
Using the functions $v,w$ defined in \eqref{eq:VW}, one gets that $w'(t)=u(t,1)$ and we deduce from \eqref{eq:derW} and \eqref{eq:derV} that
\[
\left\{
\begin{aligned}
v'(t) & = v(t) - w'(t) + f(w(t)), \\
w'(t) & = u_0(1-t)+\int_0^t v(s) \diff s,
\end{aligned}
\right.
\]
and then
\[
\left\{
\begin{aligned}
v'(t) & = v(t) - w'(t) + f(w(t)), \\
w''(t) & = v(t)-u_0'(1-t).
\end{aligned}
\right.
\]
We finally obtain that \(w\) satisfies the ordinary differential equation
\begin{equation}
\label{eq:EDO-w}
\left\{
\begin{aligned}
w'''(t) & = u_0''(1-t)+u_0'(1-t)+w''(t) - w'(t) + f(w(t)) \\
w(0) & = 0, \\
w'(0) & = u_0(1), \\
w''(0) & =-u_0'(1)+\int_0^1 u_0(\xi) \diff \xi.
\end{aligned}
\right.
\end{equation}
We choose \(u_0(x) = \frac{e}{e - 1} (1 - e^{-x})\), so that \(u_0(1) = 1\), \(u_0^\prime(1) = \int_0^1 u_0(\xi) \diff \xi\), and \(u_0^{\prime\prime}(x) + u_0^\prime(x) = 0\) for \(x \in [0, 1]\). We then observe that, if \(f(X) = (1 + X^2)(6X^2 - 2 X  + 3)\), the unique solution of \eqref{eq:EDO-w} for non negative times $t$ is \(w(t) = \tan t\), which blows up in time \(\pi/2\).
\end{example}

\begin{example}
\label{example:lambda-max}
To illustrate the importance of Assumption~\ref{assumption:lambda}\ref{assumption:lambda-max}, consider the open-loop system \(\Sigma(\Lambda, \mathbf g)\) from \eqref{eq:Hyperbolic} with \(\mathbf g \equiv 0\), \(T_0 = 0\), \(N = 1\), and \(p \in [1, +\infty)\). Since \(N = 1\) and \(T_0 = 0\), we drop the index \(i\) and the variable \(T_0\) from all the notations in this example. Let \(\lambda\colon \mathbb R \times (0, 1) \to \mathbb R_+^\ast\) be defined for \(x \in (0, 1)\) and \(t > 0\) by \(\lambda(t, x) = \frac{1}{2 \sqrt{t}}\) (with an arbitrary definition for \(t \leq 0\), since we consider here \(T_0 = 0\)). Note that \(\lambda\) trivially satisfies Assumption~\ref{assumption:lambda}\ref{assumption:lambda-measurable-t} and \ref{assumption:lambda-Lipschitz-x}, but not \ref{assumption:lambda-max}.

The sets \(\Gamma^+\) and \(\Gamma^-\) from Definition~\ref{def:flow} are given by
\begin{align*}
\Gamma^+ & = \left\{(t, x) \in \mathbb R_+ \times [0, 1] \suchthat x \geq \sqrt{t}\right\}, \\
\Gamma^- & = \left\{(t, x) \in \mathbb R_+ \times [0, 1] \suchthat x \leq \sqrt{t}\right\},
\end{align*}
and the function \(\tau\colon \Gamma^- \to \mathbb R_+\) from Proposition~\ref{prop:definition-tau} is given, for \((t, x) \in \Gamma^-\), by
\[
\tau(t, x) = \left(\sqrt{t} - x\right)^2.
\]

Let \(v\colon \mathbb R_+ \to \mathbb R\) be defined for \(t \in \mathbb R_+^\ast\) by \(v(t) = \abs{t}^{-\frac{1}{2 p}}\) and consider the function \(V\) defined from \(v\) and \(\tau\) by \eqref{eq:V}. We have \(v \in \mathsf Y^p(0)\), but \(V(t, x) = \abs*{\sqrt{t} - x}^{-\frac{1}{p}}\) for \((t, x)\) in the interior of \(\Gamma^-\), which yields \(\int_{0}^{\sqrt{t}} \abs{V(t, x)}^p \diff x = +\infty\) for every \(t \in (0, 1]\), and so \(V \notin \mathsf X^p(0, T_1)\) for any \(T_1 > 0\). This shows that the conclusion of Lemma~\ref{lemma:V}\ref{item:V-in-Lp} does not hold true in this example, illustrating the importance of Assumption~\ref{assumption:lambda}\ref{assumption:lambda-max}.
\end{example}

\begin{example}
\label{example:lambda-min}
To illustrate the importance of Assumption~\ref{assumption:lambda-including-lambda-min}\ref{assumption:lambda-min}, consider, as in Example~\ref{example:lambda-max}, the open-loop system \(\Sigma(\Lambda, \mathbf g)\) from \eqref{eq:Hyperbolic} with \(\mathbf g \equiv 0\), \(T_0 = 0\), \(N = 1\), and \(p \in [1, +\infty)\). As before, we drop the index \(i\) and the variable \(T_0\) from all the notations. Let \(\lambda\colon \mathbb R \times (0, 1) \to \mathbb R_+^\ast\) be defined for \(x \in (0, 1)\) and \(t \in (0, 1]\) by \(\lambda(t, x) = 2 t\) (with an arbitrary definition for \(t \leq 0\) and \(t > 1\)). Note that \(\lambda\) trivially satisfies Assumption~\ref{assumption:lambda}, but not Assumption~\ref{assumption:lambda-including-lambda-min}.

The sets \(\Gamma^+\) and \(\Gamma^-\) from Definition~\ref{def:flow} are given by
\begin{align*}
\Gamma^+ & = \left\{(t, x) \in \mathbb R_+ \times [0, 1] \suchthat x \geq t^2\right\}, \\
\Gamma^- & = \left\{(t, x) \in \mathbb R_+ \times [0, 1] \suchthat x \leq t^2\right\},
\end{align*}
and the flow \(\Phi\) from Definition~\ref{def:flow} satisfies, for \((t, x) \in \Gamma^+\),
\[
\Phi(0, t, x) = x - t^2.
\]

Let \(u_0\colon (0, 1) \to \mathbb R\) be defined for \(x \in (0, 1)\) by \(u_0(x) = \abs{1 - x}^{-\frac{1}{2 p}}\) and consider the function \(U\) defined from \(u_0\) and \(\Phi\) by \eqref{eq:U0}. We have \(u_0 \in \overline{\mathsf Y}^p\), but \(U(t, x) = \abs*{1 - x + t^2}^{-\frac{1}{2 p}}\) for \((t, x) \in \Gamma^+\) with \(t > 0\), which yields \(\int_{0}^{1} \abs{U(t, 1)}^p \diff t = +\infty\), and so \(U(\cdot, 1) \notin \mathsf Y^p(0, 1)\). This shows that the conclusion of Lemma~\ref{lemma:U}\ref{item:U-cont-x} does not hold true in this example, illustrating the importance of Assumption~\ref{assumption:lambda-including-lambda-min}.
\end{example}

\begin{example}\label{ex:discontinuity}
Consider the system \(\Sigma(\Lambda, \mathbf g, F)\) from \eqref{eq:HyperbolicClosed} with \(N = 1\), \(T_0 = 0\), \(\Lambda(t, x) = 1\) for every \((t, x) \in \mathbb R_+ \times (0, 1)\), \(\mathbf u_0(\cdot) = 0\), and \(\mathbf g(t, x, \mathbf u) = \ind_{A}(t, x)\), where \(A = \left\{(t, x) \in \mathbb R \times (0, 1) \suchthat t \leq x - \frac{1}{2}\right\}\). Clearly, \(\Lambda\) satisfies Assumption~\ref{assumption:lambda-including-lambda-min} and \(\mathbf g\) satisfies Assumption~\ref{assump:g-local}, so that, by Theorem~\ref{thm:exist-closed-local}, \eqref{eq:HyperbolicClosed} admits a mild solution as soon as \(F\) is assumed to be causal and take nonempty values. Note in addition that, if \(p < +\infty\), then we also have that \(t \mapsto \mathbf g(t, \cdot, \mathbf u)\) belongs to \(\mathcal C(\mathbb R, \overline{\mathsf Y}^p)\).

With the notation of Definition~\ref{def:flow} (and dropping the index \(i\) since \(N = 1\) here), we have \(\Phi(t, t_0, x_0) = x_0 + t - t_0\) and \(\Gamma^+(0) = \{(t, x) \in \mathbb R_+ \times [0, 1] \suchthat x \geq t\}\). Then, by \eqref{eq:main-fixed-point}, any mild solution \(\mathbf u\) of \eqref{eq:HyperbolicClosed} satisfies, for \((t, x) \in \Gamma^+(0)\),
\[\mathbf u(t, x) = \int_0^t \ind_A(s, x + s - t) \diff s = \begin{dcases*}
t & if \(t \leq x - \frac{1}{2}\), \\
0 & otherwise.
\end{dcases*}\]
Hence, for \(t \in \left(0, \frac{1}{2}\right)\), the function \(x \mapsto \mathbf u(t, x)\) is discontinuous at \(x = \frac{1}{2} + t\), so that \(\mathbf u(t, \cdot)\) does not belong to the higher regularity space \(W^{1, p}((0, 1), \mathbb R)\). In particular, even though the initial condition \(\mathbf u_0 = 0\) is regular, mild solutions of \eqref{eq:HyperbolicClosed} do not belong to the higher regularity spaces \(\mathcal C(\mathbb R_+, W^{1, p}((0, 1), \mathbb R))\) and \(W^{1, p}((0, T) \times (0, 1))\), and one cannot expect to have existence of any reasonable notion of strong solution for \eqref{eq:HyperbolicClosed}.
\end{example}

\bibliographystyle{abbrv}
\bibliography{hyperbolic}

\end{document}